\documentclass[11pt]{amsart}
\usepackage{amsmath, amsfonts, amsthm}
\usepackage{amssymb}
\usepackage{mathrsfs}
\usepackage[a4paper, margin=1in]{geometry}
\usepackage{tikz-cd}
\usepackage{quiver}
\usepackage{enumitem}
\usepackage{tikz}
\usepackage{circuitikz}
\usepackage{subfigure}
\usepackage{booktabs}
\usepackage{stmaryrd}
\usepackage{array,tabularx,booktabs}
\newcolumntype{Q}{>{\raggedright\arraybackslash}X}

\usepackage{hyperref}
\hypersetup{
    colorlinks=true,
    linkcolor=blue,
    filecolor=magenta,      
    urlcolor=cyan,
    citecolor=red
}
\makeatletter
\renewcommand{\subsubsection}{%
  \@startsection{subsubsection}{3}%
  \z@{.5\linespacing\@plus.7\linespacing}{-.5em}%
  {\normalfont\bfseries}}
\makeatother

\newcommand{\startintroduction}{%
    \section*{Introduction}%
    \begingroup
    \renewcommand{\thesection}{I}%
}
\newcommand{\introend}{%
    \endgroup
}

\newcommand{\Mod}[1]{\ (\mathrm{mod}\ #1)}

\newtheorem{theorem}{Theorem}[section]
\newtheorem{lemma}[theorem]{Lemma}
\newtheorem{proposition}[theorem]{Proposition}
\newtheorem{corollary}[theorem]{Corollary}

\theoremstyle{remark}
\newtheorem{remark}[theorem]{Remark}

\theoremstyle{definition}
\newtheorem{definition}[theorem]{Definition}

\newtheorem{notation}[theorem]{Notation}
\newtheorem{claim}[theorem]{Claim}

\newtheorem*{claim*}{Claim}

\newcommand{\Acal}{\mathcal{A}}
\newcommand{\Mcal}{\mathcal{M}}
\newcommand{\Ecal}{\mathcal{E}}
\newcommand{\Ocal}{\mathcal{O}}

\newcommand{\Lcal}{\mathcal{L}}
\newcommand{\Xcal}{\mathcal{X}}
\newcommand{\Ccal}{\mathcal{C}}
\newcommand{\Scal}{\mathcal{S}}
\newcommand{\Ucal}{\mathcal{U}}
\newcommand{\Rcal}{\mathcal{R}}
\newcommand{\Zcal}{\mathcal{Z}}

\newcommand{\Hcal}{\mathcal{H}}
\newcommand{\Fcal}{\mathcal{F}}
\newcommand{\Dcal}{\mathcal{D}}
\newcommand{\Vcal}{\mathcal{V}}
\newcommand{\Tcal}{\mathcal{T}}

\newcommand{\Qcal}{\mathcal{Q}}
\newcommand{\Ycal}{\mathcal{Y}}
\newcommand{\Bcal}{\mathcal{B}}
\newcommand{\Kcal}{\mathcal{K}}

\newcommand{\Jcal}{\mathcal{J}}

\newcommand{\Sscr}{\mathscr{S}}

\newcommand{\Rscr}{\mathscr{R}}
\newcommand{\Bscr}{\mathscr{B}}
\newcommand{\Pscr}{\mathscr{P}}
\newcommand{\Ascr}{\mathscr{A}}
\newcommand{\Tscr}{\mathscr{T}}
\newcommand{\Qscr}{\mathscr{Q}}
\newcommand{\Hscr}{\mathscr{H}}
\newcommand{\Cscr}{\mathscr{C}}
\newcommand{\Fscr}{\mathscr{F}}

\newcommand{\Nscr}{\mathscr{N}}
\newcommand{\Kscr}{\mathscr{K}}
\newcommand{\Wscr}{\mathscr{W}}
\newcommand{\Escr}{\mathscr{E}}
\newcommand{\Jscr}{\mathscr{J}}

\newcommand{\PP}{\mathbb{P}}
\renewcommand{\AA}{\mathbb{A}}
\newcommand{\CC}{\mathbb{C}}

\newcommand{\ZZ}{\mathbb{Z}}
\newcommand{\QQ}{\mathbb{Q}}

\newcommand{\GG}{\mathbb{G}}
\newcommand{\FF}{\mathbb{F}}

\newcommand{\gfrak}{\mathfrak{g}}

\newcommand{\ra}{\rightarrow}

\newcommand{\mg}{\Mcal_g}

\newcommand{\Rsix}{\Rcal_6}

\newcommand{\mfrak}{\mathfrak{m}}

\newcommand{\B}{\mathrm{B}}

\newcommand{\Spec}{\mathrm{Spec}}

\newcommand{\Ram}{\mathrm{Ram}}
\newcommand{\R}{\mathrm{R}}

\newcommand{\CH}{\mathrm{CH}}
\renewcommand{\H}{\mathrm{H}}
\newcommand{\mult}{\mathrm{mult}}

\newcommand{\Hom}{\mathrm{Hom}}
\newcommand{\Ker}{\mathrm{Ker}}
\renewcommand{\Im}{\mathrm{Im}}

\newcommand{\Pic}{\mathrm{Pic}}

\newcommand{\Aut}{\mathrm{Aut}}
\newcommand{\ram}{\mathrm{ram}}
\newcommand{\supp}{\mathrm{supp}}

\newcommand{\td}{\mathrm{td}}
\newcommand{\ch}{\mathrm{ch}}

\newcommand{\rk}{\mathrm{rk}}

\newcommand{\PGL}{\mathrm{PGL}}
\newcommand{\GL}{\mathrm{GL}}
\newcommand{\SL}{\mathrm{SL}}
\newcommand{\Sym}{\mathrm{Sym}}

\newcommand{\sing}{\mathrm{sing}}
\newcommand{\Sing}{\mathrm{Sing}}
\newcommand{\Bl}{\mathrm{Bl}}
\newcommand{\disc}{\mathrm{disc}}
\newcommand{\BSL}{\mathrm{BSL}}
\newcommand{\mc}{\mathcal}
\newcommand{\po}{\forall}
\newcommand{\ol}{\overline}

\newcommand{\Mat}{\mathrm{Mat}}

\newcommand{\Proj}{\mathrm{Proj}}
\newcommand{\BN}{\mathrm{BN}}
\newcommand{\st}{\mathrm{st}}

\begin{document}
\author{Bogdan Carasca \& Riccardo Redigolo}
\address{\vskip 1.5em Humboldt Universität zu Berlin, Unter den Linden 6, 10117 Berlin}
\email{bogdan.carasca@hu-berlin.de}

\address{Humboldt Universität zu Berlin, Unter den Linden 6, 10117 Berlin}
\email{riccardo.redigolo@hu-berlin.de}

\date{}

\begin{abstract}
In recent years the moduli space $\mathcal R_g$ parametrising smooth Prym curves of genus $g$ has been an object of significant attention. The range $g\leq 6$, and particularly the case of $\mathcal R_6$, has been especially useful due to the fact that the Prym map $\mathcal P:\mc R_g\rightarrow\mathcal A_{g-1}$ is dominant, in fact, for $g=6$, generically finite. In this paper, we establish that the Chow ring of $\mathcal R_6$ is entirely tautological. Doing so will require understanding not only the generic point of each stratum, but the moduli space in its entirety.

Finally, we show how our results can be exploited to give generators of the Chow ring of $\mathcal A_5$.
\end{abstract}

\title[The Chow ring of $\Rcal_6$] {The Rational Chow Ring of $\Rcal_6$}
\maketitle

\begingroup
\renewcommand{\thefootnote}{}
\footnotetext{%
  
  During the preparation of this article, B.C. and R.R. were partially supported by the DFG under Germany's Excellence Strategy – The Berlin Mathematics Research Center MATH+ (EXC-2046/1, EXC-2046/2, project ID: 390685689) and
  by the DFG Research Training Group 2965 ``From geometry to numbers" project number 512730679 involving Humboldt-Universität zu Berlin and Leibniz Universität Hannover.
  
  This work will be part of B.C. and R.R. PhD theses.}
\addtocounter{footnote}{-1}
\endgroup

\begingroup
\hypersetup{linkcolor=black}
\tableofcontents
\endgroup

\startintroduction

The main object of study in this paper is the moduli space of smooth genus $g$ Prym curves, $\mc R_g$. This space parametrises isomorphism classes of pairs $(C,\eta)$ where $C$ is a smooth irreducible curve of genus $g$ and $\eta$ is a non--trivial $2$--torsion sheaf in $\Pic^0(C)$.

\vskip 0.5 em

This moduli space has proven itself extremely interesting not only due to its fascinating geometry, but also because of it naturally sitting between the moduli spaces of curves, $\mc M_g$, and of principally polarised abelian varieties, $\mc A_{g}$:
\[
\begin{tikzcd}
    \mc M_g  & \mc R_g \arrow[r,"\mc P_g"] \arrow[l,"u"']& \mc A_{g-1}.
\end{tikzcd}
\]
Indeed, by definition, the morphism $u:\mc R_g\ra \mc M_g$ forgetting the $2$--torsion sheaf, realises $\mc R_g$ as a $2^{2g}-1$ \'etale cover of the moduli space of curves. At the same time, since a Prym curve naturally corresponds to a connected $2:1$ \'etale cover of a genus $g$ curve, sending this cover to its associated Prym variety, i.e. the connected component of $0\in \Ker(J\widetilde C\ra JC)$, we obtain the Prym map $\mc P_g:\mc R_g\ra \mc A_{g-1}$. When $g\leq 6$, this map is dominant and, when $g=6$ it is generically finite of degree $27$, see \cite{donagi1981prym}. This map served a crucial role in the study of the geometry of $\mc A_g$, see for example \cite{donagiA5}, \cite{grushManni} or \cite{farkas2014singThetaDiv}. Even though it is an \'etale cover of $\mc M_g$, this space carries distinctly different geometry. For example, while $\mc M_g$ is uniruled for each $g\leq 16$, see for example \cite{farkasVerraM16} for the most up to date description of the current state of the art, it is shown in \cite{farkasLudwig}, \cite{burnsR15} that $\mc R_g$ is of general type for each $g \geq 14$. In this paper, our focus is its intersection theory with coefficients in $\QQ$. 

\vskip 0.5 em

In \cite{mumford1983towardEnumerativeGeometryMg}, Mumford raised for the first time the question of whether the Chow ring of $\mg$ could be generated by a \symbol{96}\symbol{96}tautological" set of generators, which he called $\kappa$--classes. Recall that these classes are defined as $\kappa_i := f_*(c_1(\omega_f)^{i + 1})$, where $f : \Ccal_g \ra \mg$ is the universal curve over $\mg$ and $\omega_f$ is the relative dualising sheaf of $f$. The tautological ring $\R^\bullet(\mg)$ is then the $\QQ$--subalgebra of $\CH^\bullet(\mg)$ generated by the $\kappa_i$--s. This idea of understanding the intersection theory and cohomology of spaces defined by some universal property through the use of some \symbol{96}\symbol{96}obvious" set of classes has then proven itself very useful in many other contexts. See for example \cite{geerTautAg1999} where a tautological ring for $\mc A_g$ is defined or \cite{canning2024hurwitzTaut} where they define a tautological ring for the Hurwitz stack of degree $k$ covers of $\PP^1$.

\vskip 0.5 em

In complete analogy with $\mc M_g$, denoting again by $f:\mc C\ra \mc R_g$ the universal family and by $\xi$ the universal $2$--torsion class on $\mc C$, one defines the tautological ring of $\mc R_g$ to be the $\QQ$--subalgebra of $\CH^\bullet(\mc R_g)$ generated by $\kappa_{i,j}:=f_*\left(c_1(\omega_g)^{i+1}\xi^j\right)$. With rational coefficients, one shows that this is the pullback to $\mc R_g$ of the tautological ring of $\mg$.

\vskip 0.5 em

Through the efforts of many authors, see \cite{mumford1983towardEnumerativeGeometryMg}, \cite{faber199ChowRingM3}, \cite{faber1990chowM4}, \cite{izadi1995chowM5}, \cite{vakil2015chowRingM6} and \cite{canning789}, it has been proven that the Chow ring of $\mc M_g$ is generated by tautological classes for every $g\leq 9$.
In particular, using work by Faber in \cite{faber1999conjDescTautMg}, in all the cases above, the ring structure is completely determined.

\vskip 0.5 em
Aside from the divisorial case, which has been shown to be generated by the pullback to $\mc R_g$ of the Hodge class in \cite[Corollary 1.2]{putmanPicard}, much less is known about the intersection theory of $\mc R_g$. Recent work of A. Cel\'a and A. I. Lopez in \cite{celaAitor} shows that, with integral coefficients, the Chow ring of $\mc R_2$ is tautological. More generally, in the series of works \cite{celaLandiI}, \cite{celaLandiII} and \cite{celaLandiIII}, A. Cel\'a and A. Landi show that, again with integral coefficients, the Chow ring of the hyperelliptic locus is generated by restrictions of tautological classes in every genus. Recent work of the authors in \cite{carascaRedigoloR8} shows that for every even genus $g\geq 8$, the Chow ring of $\mc R_g$ is not tautological as the fundamental class of one of the components of the bi--elliptic locus is not tautological even in cohomology. 

\vskip 0.5 em
The main objective of this work is showing that the Chow ring of the moduli space of Prym curves of genus $6$ is instead entirely tautological. Precisely, we show the following.

\begin{theorem}[Theorem \ref{thm: R6}]\label{thm: MAIN thm}
    The Chow ring of $\mc R_6$ is generated by tautological classes. In particular, with the above notation, we have:
    \[
    \CH^\bullet(\mc R_6)_\QQ\cong \frac{\QQ[\kappa_1, \kappa_2]}{\langle 127\kappa_1^3 - 2304\kappa_1\kappa_2,\, 113\kappa_1^4 - 36864\kappa_2^2 \rangle}.
    \]
\end{theorem}

\vskip 1 em

In proving the result, we also find generators for a partial compactification of $\widetilde{\mc R}_6^\BN$ of the locus of smooth non--trigonal genus $6$ curves that are neither bi--elliptic nor plane quintics. Using the fact that, by \cite{donagi1981prym} and \cite{beauvilleVarietePrym}, the Prym map extends to a proper surjective morphism $\mc P:\widetilde{\mc R}_6\ra \mc A_5$ we then use this to find an explicit set of generators for the Chow ring of $\mc A_5$. Indeed, we show that, calling $\mc A_5^\circ\subseteq \mc A_5$ the locus of indecomposable abelian varieties that are neither a Jacobian, nor the intermediate Jacobian of a cubic $3$--fold nor the Prym of a bi--elliptic curve, the restriction of the Prym map to $\widetilde{\mc R}_6^\BN$ still defines a proper map onto $\mc A_5^\circ$. In particular, combining this with the fact that the Chow ring of $\mc M_5^{\mathrm{ct}}$ is tautological, denoting by $\mc A_5'$ the complement in $\mc A_5$ of $\mc A_1\times \mc A_4$ and the locus of Prym bi--elliptic curves, we have the following.
\begin{theorem}\label{thm: corollary on A5}
The Chow ring of $\mc A_5'$ is finitely generated, cf. Corollary \ref{cor: corollary on A5}.
\end{theorem}

We would also like to point out ongoing work by Samir Canning, Lycka Drakengren, and Iribar Aitor Lopez on the Chow ring of $\Acal_4$. Using the Prym map to study this Chow ring, they make significant progress towards establishing that it is generated by tautological classes.

\vskip 0.5 em
The techniques we develop to prove Theorem \ref{thm: MAIN thm} also allow us to establish that the of the Chow rings of $\mc R_3$ and $\mc R_4$ are tautological. In particular we have the following.

\begin{theorem}[Corollary \ref{cor: R3}, Corollary \ref{cor: R4}]\label{thm: coro R34}
    For each $g=3,4$, the Chow ring of $\mc R_g$ is generated by tautological classes. In particular, with the above notation, we have:
    \[
    \CH^\bullet(\mc R_g)_\QQ\cong \frac{\QQ[\kappa_1]}{\langle \kappa_1^{g-1}\rangle}.
    \]
\end{theorem}

Our analysis moreover grants us the ability to prove that the Chow ring of each bi--elliptic component is trivial in every genus.
\begin{theorem}\label{prop: beill chow free}
    For genus $g\geq 6$, if $X$ is any component of the locus of Prym bi--elliptic curves of genus $g$, we have that:
    \[
    \CH^\bullet(X) \cong \QQ.
    \]
    In particular, denoting by $\mc B_g$ the bi--elliptic locus in $\mc M_g$, we have $\CH^\bullet(\Bcal_g) \cong \QQ$.
\end{theorem}
This fact is particularly remarkable as bi--elliptic loci have historically proven to be one of the majour obstacles towards showing that $\CH^\bullet(\mg)$ is tautological.

\vskip 0.5 em

A natural question that naturally arises as a result of the previous discussion is whether $8$ is the first genus where $\mc R_g$ stops having tautological Chow ring or if this pattern already breaks at $g=7$.

\subsection{Outline of the Proof}
Our basic approach to prove that $\mc R_6$ has tautological Chow ring is to first stratify it by gonality.
Denoting by ${\mc R}_g^{^{\leq k}}\subseteq \mc R_g$ the locus of smooth $k$--gonal Prym curves of genus $g$, by $\mc R_g^k$ the locus of non $(k-1)$--gonal $k$--gonal curves, we have:
\[
\mc R_6^2\subseteq  {\mc R}_6^{^{\leq 3}}\subseteq {\mc R}_6^{^{\leq 4}}=\mc R_6.
\]
\subsubsection{Hyperelliptic curves}\label{subsub: hyp} Since, with rational coefficients, $\mc R_6^2$ is Chow--free, what is left for us to prove is that the fundamental class of each of its components is tautological in $\mc R_6$. To do that, we will first prove that one component of this locus is tautological in every genus. Then, by pulling it back to $\mc R_g^{(2)}:=\mc R_g\times_{\mc M_g}\mc R_g\backslash\Delta$ and pushing it forward to $\mc R_g$ through the finite map 
\[
w:\mc R_g^{(2)}\ra \mc R_g\ |\ (C,\eta_1,\eta_2)\mapsto (C,\eta_1\otimes \eta_2),
\]
we deduce that a linear combination of the components of $\mc R_6^2$ is tautological. Finally, combining the fact that $\mc M_6$ has tautological Chow and $\mc R_6^2$ has three components, we deduce that the fundamental classes of each of them is tautological. This method actually shows that the same is true for each $g\leq 6$.

\subsubsection{Trigonal curves}
Since $\mc R_g^3$ is irreducible for each $g\geq 3$ and, by \cite{vakilHurwitz}, the fundamental class of the locus of trigonal curves in $\mc M_g$ is tautological, the goal of the section will just be to prove that the Chow ring of $\mc R_6^3$ is generated by restrictions of tautological classes. To that end, we will use a result of S. Recillas that gives an isomorphism between non--hyperelliptic trigonal Prym curves of genus $g$ and an open $U$ in the Hurwitz space $\mc H_{4,g-1}$ parametrising degree $4$ covers of $\PP^1$ from a smooth curve of genus $g-1$. In this section, we will first show that this map preserves tautological classes and then that, for each $g=5,6$, this open is contained in the locus $\mc H_{4,g-1}'\subseteq \mc H_{4,g-1}$ described in \cite[Section 5]{CanningLarsonLowDegHurw}, which has tautological Chow. For $g=3,4$ we will use respectively the rational parametrisation given in \cite{ratR3} and an explicit description of $\mc H_{4,3}$ to prove tautological generation for their Chow rings.

\subsubsection{Tetragonal Curves}
This locus will prove to be, as expected, the main challenge of this paper. First, denoting by $\mc R\mc B_g$ the locus of bi--elliptic Prym curves and by $\mc R\mc Q$ the locus in $\mc R_6$ of plane quintics, we split $\mc R_6^4$ as $\mc R\mc Q\sqcup \mc R\mc B_6\sqcup  {\mc R}_6^{\mathrm{BN}}$, where ${\mc R}_6^{\mathrm{BN}}$ denotes the locus of Brill--Noether general Prym curves of genus $6$. 

\vskip 0.5 em

For $\mc R\mc Q$, we will first use the parametrisations given in \cite{donagi1981prym} to show that every class supported there is the restriction of a polynomial in the tautological classes of $\mc R_6$. We will then use an argument similar to that of \ref{subsub: hyp} to first show that the component $\mc R\mc Q^-$ of odd parity is tautological. Since the locus of plane quintics is tautological in $\mc M_6$, this in turn implies that the fundamental class of both components of $\mc R\mc Q$ is tautological.

\vskip 0.5 em

$\mc R_6^{\mathrm{BN}}$ will the be further split into $3$ loci, $\mc R_6^0(2,2)$, $\mc R_6^1(2,2)$ and $\mc Q$. The first one, will parametrise Prym curves that arise as discriminant loci of conic bundles over $\PP^2$ as described in \cite{farkas2016Universal}. The second one arises when the Beauville presentation of the $2$--torsion line bundle in \cite{farkas2016Universal} acquires extra syzygies. In this case, the geometric model is given by K3 complete intersections of a $(2,2)$ and a $(1,1)$ divisor in $\PP^2\times \PP^2$. Finally, the last one will be the intersection with $\mc R_6^\BN$ of the locus $\widetilde Q\subseteq \widetilde{\mc R}_6$ defined by the ramification divisor of the Prym map. As noted in \cite{farkas2014singThetaDiv}, this generically coincides with the locus where the Prym curves admit a plane model with a totally tangent conic inducing the $2$--torsion bundle. When dealing with this locus, we will show that this description actually applies to every curve in this stratum.

\vskip 0.5 em

Our strategy to deal with $\mc R_6^0(2,2)$ will be to extend the Farkas--Verra model in \cite{farkas2016Universal} to account for higher singularities of the plane curve. After showing that the moduli maps onto each stratum in $\Rcal_6^0(2,2)$ are proper, the next task will be the computation of the Chow rings and push--forwards of fundamental classes.

\vskip 0.5 em
Similarly, for $\mc R^1_6(2,2)$, we stratify by singularity type. The new challenge compared to the previous locus is that a new singularity configuration will require treatment. This is nonetheless controlable, and the tautology of classes supported on this stratum is again achieved. 

\vskip 0.5 em
As for $\mc Q$, we will show that one may properly dominate this locus by extending the model provided in \cite{izadiContactConic}. To compute its Chow ring, we will again stratify it in terms of the singularities of its plane models and then prove that the fundamental classes of each stratum are tautological. This will prove to be one of the most technically involved tasks of the paper.

\vskip 0.5 em

In all these cases, the key observation that will allow us to swiftly compute the Chow rings of the strata, even when we allow our curves to degenerate to the boundary of the space of allowable covers, is the fact that, while the plane curve is allowed to acquire more singularities as it moves to the boundary, we may keep the (blow--up of the) variety giving us the model, i.e. the $(2,2)$--divisor of $\PP^2\times \PP^2$ in the case of $\mc R_6^0(2,2)$, the $\left((2,2), (1,1)\right)$ complete intersection in the case of $\Rcal^1_6(2,2)$, or the quartic surface of $\PP^3$ in the case of $\mc Q$, to be smooth.

\vskip 0.5 em
Finally, for $\mc R\mc B_6$, we commence by dominating each of its components by moduli spaces parametrising divisors on genus $1$ curves, which will allow us to show Proposition \ref{prop: beill chow free}. We then proceed to prove that the components $\mc R\mc B_6^0$, which parametrises \'etale covers $\widetilde C\ra C$ of bi--elliptic curves $C\ra E$ having the composition $\widetilde C\ra E$ factoring through another elliptic curve $\widetilde E$, and $\mc R\mc B_6^1$, which parametrises covers where $\widetilde C\ra E$ factors through a curve of genus $2$, are tautological. Since $\mc R\mc B_6$ has $4$ components, the same strategy as in \ref{subsub: hyp} will then show that the same is true for all of their fundamental classes. This will utilise techniques that are specific to genus $6$. As such, they should not be expected to work in higher genus. In fact, our results in \cite{carascaRedigoloR8} show that the fundamental class of $\mc R\mc B_{2g}^0$ is not tautological for each $g\geq 4$.

\subsection{Acknowledgments}
We thank our advisor Gavril Farkas for his guidance and support. We thank Samir Canning and Lyka Drakengren for many helpful conversations on these topics and for discussing an earlier version of their manuscript proving that the rational Chow ring of $\mc A_4$ is tautological. We also wish to thank Aitor Iribar Lopez, Angela Ortega, Rahul Pandharipande, Vlad Robu and Irene Spelta for helpful conversations.

\subsection{Use of AI} Sections \ref{section: preliminaries}, \ref{section: hyp locus}, \ref{section: R3}, \ref{section: trigonal loci}, \ref{section: the quintic locus} and \ref{section: biell locus} have been completed by July 2026. As such, no AI was used in their development.

\vskip 0.5em
As for the remaining sections, ChatGPT was used to aid in some of the computational tasks, for example, computing the classes of the discriminant loci in the Lemmas of Sections \ref{section: BN generla loc} and \ref{section: tot tg conic locus} and finding explicit formulas for the birational transformations in Lemmas \ref{lem: exclude the case points in the same fibre of pi x}, \ref{lem: Justification second fibre I}, \ref{lem: reduction of Chow R61}, \ref{lem: indebendence Z(h) of +-}. Furthermore, AI assisted in finding one of the relations appearing in the proof of Lemma \ref{lem: the bad lemma}.
Finally, we made use of AI for polishing the paper and to check the exposition of the proofs. The paper was entirely written by its authors, who take full responsibility for the results.

\introend

\section{Preliminaries on Intersection Theory and Prym Curves}\label{section: preliminaries}
Throughout this paper we work over $\CC$.
\subsection{Moduli spaces of Prym curves} The main objective of this section is to quickly introduce the main actors of our paper. For more details see \cite{celaAitor} and \cite{farkasLudwig}.

\begin{definition}
    We define $\mathscr R_g$ to be the stack over the big \'etale site $\mc Sch_{\text{\'et}}$ whose fibre category, $\Rscr(S)$, over a scheme $S$ is given by flat families of smooth genus $g$ curves $C_S\ra S$ together with a line bundle $\eta_S$ and an isomorphism $\beta_S:\eta_S^{\otimes 2}\ra \mc O_{C_S}$ that restricted to each fibre gives rise to a smooth genus $g$ Prym curve together with an isomorphism $\beta_s:\eta_s^{\otimes 2}\ra \mc O_{C_s}$. A morphism $\phi:(C_S,\eta_S,\beta_S)\ra(C'_S,\xi_S,\gamma_S)$ is the data of isomorphisms $\psi:C_S\ra C'_S$, $\tau:\eta_S\ra \psi^*\xi_S$ making the following diagrams commute.
    \[
    \begin{tikzcd}
        C_S \arrow[r,"\psi"] \arrow[d,] & C'_S \arrow[d,]\\
        S \arrow[r,equal] & S
    \end{tikzcd}
    \qquad 
    \begin{tikzcd}
        \eta_S^{\otimes 2} \arrow[r,"\tau^{\otimes 2}"] \arrow[d,"\beta_S"] & \psi^*\xi_S^{\otimes 2} \arrow[d,"\psi^*\gamma_S"]\\
        \mc O_{C_S} \arrow[r,equal] & \mc O_{C_S}
    \end{tikzcd}
    \]
\end{definition}

By construction, this stack comes equipped with a universal family, $\Cscr\ra \Rscr_g$ and a universal $2$--torsion sheaf $\Pscr$ over $\Cscr$. Note also that, by definition, each geometric point $(C,\eta,\beta)$ of $\Rscr_g$ carries an isomorphism of order $2$, $(id:C\ra C, -1:\eta\ra \eta)$, thus giving $\mu_2\leq \Aut(C,\eta,\beta)$.

\begin{definition}\label{definition: R_g}
    We define $\mc R_g$ to be the $\mu_2$--rigidification of $\Rscr_g$.
\end{definition}

By definition, the geometric points of $\mc R_g$ correspond to isomorphism classes $[C,\eta]$ where $C$ is a smooth genus $g$ curve and $\eta\in \Pic^0(C)[2]$. Forgetting the $2$--torsion class gives a $\left(2^{2g}-1\right):1$ \'etale cover $u:\mc R_g\ra \mc M_g$. 

\begin{remark}\label{rmk: u repr}
    Note that, although we also have a proper morphism $\Rscr_g\ra \mc M_g$, as noted in \cite{celaAitor}, this morphism is not representable. 
\end{remark}

\vskip 0.5 em 

While Remark \ref{rmk: u repr} seems to suggest that $\mc R_g$ is better behaved than $\Rscr_g$, the universal family of $\mc R_g$ no longer carries a universal line bundle, but just a class. This in turn makes describing some naturally defined subloci of $\mc R_g$ as degeneracy loci of maps of vector bundles much clunkier.

\vskip 0.5 em

Since $\Rscr_g$ is a $\mu_2$--banded gerbe over $\mc R_g$, calling $\pi:\Rscr_g\ra \mc R_g$ the rigidification morphism, we have an isomorphism:
\[
    \pi^*:\CH^\bullet(\mc R_g)_\QQ\ra \CH^\bullet(\Rscr_g)_\QQ.
\]
To make the arguments of the next sections more concise, instead of working on $\Rscr_g$ and then pushing forward to $\mc R_g$, we will act as if $\mc R_g$ carried both a representable $u:\mc R_g\ra \mc M_g$ and a universal $2$--torsion sheaf on its universal family.

\begin{definition}
    Calling $f:\mc C\ra \mc R_g$ the universal family and denoting by $\xi$ the universal $2$--torsion class in $\CH^1(\mc R_g)$, we define the tautological ring of $\mc R_g$ as the $\ZZ$--subalgebra, $\R^\bullet(\mc R_g)$, of $\CH^\bullet(\mc R_g)$ generated by $f_*\left(c_1(\omega_f)^{i+1}\xi^j\right)$. 
\end{definition}

As noted in the introduction, with $\QQ$ coefficients, $\R^\bullet(\mc R_g)$ is generated by $f_*\left(c_1(\omega_f)^{i+1}\right)$, i.e. by pullbacks via $u$ of the $\kappa$--classes. This is an immediate consequence of the Theorem of Grothendieck--Riemann--Roch.

\subsection{Background on Hurwitz spaces}\label{subsection: bg hurwitz}
In this section we will review some basic facts about Hurwitz spaces. For more details see \cite{CanningLarsonLowDegHurw}. Unless otherwise specified, from now on all Chow rings will be with $\QQ$--coefficients.

\begin{definition}
    We define the parametrised Hurwitz scheme of degree $k$ covers of $\PP^1$, $\mc H_{k,g}^\dagger$ to be the scheme representing the sheaf over the big \'etale site $\mc Sch_{\text{\'et}}$ whose fibre over a scheme $S$ is given by flat families of smooth genus $g$ curves $C_S\ra S$ together with a morphism $f:C_S\ra \PP^1_S$ with fibres $f_s:C_s\ra \PP^1_s$ flat of degree $k$.
\end{definition}

By definition, we have an action of $\PGL(2)$ on $\mc H_{k,g}^\dagger$.

\begin{definition}
    We define $\Hscr_{k,g}$ to be the quotient $\left[\mc H_{k,g}^\dagger/\SL(2)\right]$. We define the Hurwitz stack of degree $k$ covers, $\mc H_{k,g}$, to be the quotient $\left[\mc H_{k,g}^\dagger/\PGL(2)\right]$. 
\end{definition}

By definition, the universal family $\mc C\ra \Hscr_{k,g}$ factors through a universal degree $k$ morphism $\mc C\ra \mc P$ and a $\PP^1$--bundle $\mc P\ra \Hscr_{k,g}$. In particular, pulling back $\mc O_{\mc P}(1)$, we obtain a universal pencil $\Ascr$ on $\mc C$. However, the forgetful morphism $\Hscr_{k,g}\ra \mc M_g$ is not representable.

\vskip 0.5 em

At the same time, we have a representable forgetful morphism $\beta:\mc H_{k,g}\ra \mc M_g$, while the universal family of $\mc H_{k,g}$ only factors through a $\PP^1$ fibration over $\mc H_{k,g}$, which does not carry an $\mc O(1)$. Since, exactly as in the previous subsection, we may realise $\mathscr H_{k,g}$ as a $\mu_2$--banded gerbe over $\mc H_{k,g}$, in the future we will act as if $\mc H_{k,g}$ had both a representable forgetful morphism $\beta:\mc H_{k,g}\ra \mc M_g$ and a universal pencil $\Ascr$.

\begin{definition}
    Calling $f:\mc C\ra \mc H_{k,g}$ the universal family and denoting by $\Ascr$ the universal degree $k$ pencil, we define the tautological ring of $\mc H_{k,g}$ as the $\QQ$--subalgebra, $\R^\bullet(\mc H_{k, g})$, of $\CH^\bullet(\mc H_{k,g})$ generated by $\kappa_{i,j}:=f_*\left(c_1(\omega_f)^{i+1}c_1(\Ascr)^j\right)$. 
\end{definition}

In what follows we will make heavy use of the base change $\mc H\mc R_{k,g}$ of this space to $\mc R_g$. By construction, this space carries a universal family $f:\mc C\ra \mc H\mc R_{k,g}$, a universal $2$--torsion line bundle $\Pscr$ and a universal degree $k$ pencil $\Ascr$.

\begin{definition}
    With the above notation, we define the tautological ring of $\mc H\mc R_{k,g}$ as the $\QQ$--subalgebra, $\R^\bullet(\mc H\mc R_{k,g})$, of $\CH^\bullet(\mc H\mc R_{k,g})$ generated by $\kappa_{i,j}^R:=f_*\left(c_1(\omega_f)^{i+1}c_1(\Ascr)^j\right)$. For each locally closed $Z\subseteq \mc H\mc R_{k,g}$, we will define the tautological ring of $Z$ as the pullback to $Z$ of the tautological ring of $\mc H\mc R_{k,g}$.
\end{definition}

The crucial property of this ring is the following.
\begin{lemma}\label{lem: tautology push hurwitz}
    Let $k\in\{3,4,5\}$ and $g\geq 2$. Calling $\beta':\mc H\mc R_{k,g}\ra \mc R_g$ the forgetful morphism, $\mc M_g^k$ and $\mc R_{g}^k$ the loci in $\mc M_g$ and $\mc R_g$ of $k$--gonal non $(k-1)$--gonal curves and denoting by $\mc U_{k,g}$ and $\mc V_{k,g}$ their preimages in $\mc H_{k,g}$ and $\mc H\mc R_{k,g}$, the morphism
    \[
    \beta'_*:\R_\bullet(\mc V_{k,g})\ra \CH_\bullet(\mc R_g^k),
    \]
    has image generated by restrictions of tautological classes in $\mc R_g$.
\end{lemma}
\begin{proof}
    This basically follows immediately from \cite[Theorem 1.5]{CanningLarsonLowDegHurw} together with the fact that the following diagram is Cartesian
    \[
    \begin{tikzcd}
    \mc V_{k,g} \arrow[d,"\beta'"] \arrow[r,] \arrow[dr,phantom, "\square"] & \mc U_{k,g} \arrow[d,"\beta"]\\
    \mc R_g^k \arrow[r,"u"] & \mc M_g^k
    \end{tikzcd}
    \]
    and, with $\QQ$--coefficients, the tautological classes of $\mc H\mc R_{k,g}$ are pulled back from $\mc H_{k,g}$.
\end{proof}

\subsection{Equivariant intersection theory}

Since one of the main tools that will allow us to explicitly compute the Chow rings of our stratifications will be presenting them as quotient stacks $\left[U/G\right]$, where $U$ is an open in a flag variety and $G$ is a linear algebraic group, we recall a result by Vistoli which explicitly computes the Chow rings of such spaces.
\begin{theorem}[Vistoli, {\cite[Theorem 2]{vistoli1987chowGroupsQutients}}]\label{thm: vistoli thm chow groups of quotients}
	Suppose $G \le \GL(r)$, which is either $\GL(r)$ or $\SL(r)$, or $G = U \rtimes T$ where $T$ is a torus and $U$ is a unipotent subgroup of the unitriangular matrices, acts on a quasi-projective variety $X$ and let $\pi : X \ra Y := X/G$ be the quotient. Let $\mc V_1,\dots, \mc V_\ell$ be the pullbacks to $Y$ of the universal locally free sheaves on $\B G$. The following hold:
	\begin{enumerate}
		\item The pullback $\pi^* : \CH^\bullet(Y) \ra \CH^\bullet(X)$ is surjective.
		\item The kernel of $\pi^*$ is generated as a group by classes of the form $c_i(\Vcal_j) \cap [Z]$ where $i > 0$, $1\leq j\leq \ell$ and $[Z] \in \CH^\bullet(Y)$.
		\item If $X$ (hence $Y$) are smooth, then $\CH^\bullet(Y)$ is generated as a ring by the $c_i(\Vcal_j)$--s and any chosen set of lifts of generators for $\CH^\bullet(X)$.
	\end{enumerate}
\end{theorem}
\section{The Hyperelliptic Locus}\label{section: hyp locus}
This short section focuses on the first element of our stratification: the hyperelliptic locus. 

\vskip 0.5 em

Recall that, for example by \cite[Exercise 26, p.287]{ACGH}, one can understand hyperelliptic Prym curves in terms of Weierstrass points. Indeed, we have the following.
\begin{proposition}\label{prop: Prym structures on hyperell curves}
    Let $C$ be a hyperelliptic curve with a hyperelliptic divisor $D$, $\{p_1, \dots, p_{2g +2}\}$ be the set of Weierstrass points. The non-trivial 2--torsion line bundles on $C$ are given by
    \[
    \eta = \Ocal_C\left(\sum_{i \in S} p_i - \sum_{j \in T}p_j\right)
    \]
    where $S, T \subset \{1, \dots, 2g+2\}$ are disjoint subsets such that $\#S = \#T$.
\end{proposition}

Proposition \ref{prop: Prym structures on hyperell curves} allows us to relate $\Rcal\Hcal_g$ to $\Mcal_{0, 2g + 2}$. Indeed, we have morphisms
\[
\alpha_k : \Mcal_{0, 2g + 2} \ra \Rcal\Hcal_g\ |\ [\PP^1, q_1, \dots, q_{2g + 2}] \mapsto \left[C, \Ocal_C\left(\sum_{i = 1}^k (p_i - p_{i + k})\right)\right],
\] where $f :C \ra \PP^1$ is the unique hyperelliptic curve branched at $q_1, \dots, q_{2g + 2}$ and $\{p_i\} = f^{-1}(q_i)$ are the ramification points. This immediately implies that all the connected components of $\Rcal\Hcal_g$ are Chow free. 

\begin{definition}
    We define $\Rcal\Hcal_g^k$ to be the stack theoretic image of $\Mcal_{0, 2g +2}$ under $\alpha_k$.
\end{definition}

By definition, each $\mc R\mc H_g^k$ is an irreducible subvariety of $\Rcal\Hcal_g$ of dimension $2g - 1$.

\begin{lemma}\label{lem: hyp0}
    The subvarieties $\Rcal\Hcal_g^k$ are the irreducible components of $\Rcal\Hcal_g$. Moreover, the fundamental class $[\Rcal\Hcal_g^1] \in \CH^\bullet(\Rcal\Hcal_g)$ is tautological for each $g\geq 2$.
\end{lemma}
\begin{proof}
    The first assertion follows immediately from the construction.
    
    \vskip 0.5em
    Notice now that, as noted for example in \cite[Lemma 2.1]{ciliberto2020PrymCanNotEmbedding}, $\Rcal\Hcal_g^1$ coincides with the locus where the Prym--canonical map is not base point--free. In particular we may naturally realise it as a degeneracy locus as follows.
    \vskip 0.5 em
    Consider the diagram:
    \[
    \begin{tikzcd}
        \mathcal{C}^{(2)}:=\Rcal_{g;1}\times_{\Rcal_g}\Rcal_{g;1} \arrow[r, "p_1"] \arrow[d, "p_2"] & \mathcal{C}:=\Rcal_{g;1} \arrow[d, "\pi_2"]\\
        \mathcal{C}:=\Rcal_{g;1} \arrow[r, "\pi_1"] & \mathcal{R}_g
    \end{tikzcd}
    \]
    Let $\mathcal{D}\subseteq \mathcal{C}^{(2)}$ be the universal divisor (or, equivalently, the diagonal), $\mathscr{P}\in \Pic^0(\mathcal{C})$ the universal $2$--torsion line bundle. By construction, we then have an exact sequence:
    \[
    \begin{tikzcd}
        0 \arrow[r,] &[-1 em] p_2^*\left(\mathscr{P}\otimes \omega_{\mathcal{C}/\mathcal{R}_g}\right)\left(-\mathcal D\right)\arrow[r,] & p_2^*\left(\mathscr{P}\otimes \omega_{\mathcal{C}/\mathcal{R}_g}\right) \arrow[r,] & p_2^*\left(\mathscr{P}\otimes \omega_{\mathcal{C}/\mathcal{R}_g}\right)_{|_{\mathcal{D}}} \arrow[r,]  &[-1 em] 0
    \end{tikzcd}
    \]
    Pushing this forward via $\pi_1$ we get:
    \[\mathrm{ev} : \mathscr{E}:={p_{1}}_*\left(p_2^*\left(\mathscr{P}\otimes \omega_{\mathcal{C}/\mathcal{R}_g}\right)\right)\ra \mathscr{L}:={{p_1}_*}\left(p_2^*\left(\mathscr{P}\otimes \omega_{\mathcal{C}/\mathcal{R}_g}\right)_{|_{\mathcal{D}}}\right).\]
    Notice that, by Cohomology and Base Change, both $\mathscr{E}$ and $\mathscr{L}$ are locally free and that, for the same reason, $\mathrm{ev}$ is just the relative version of the evaluation  
    $
    ev_p:\H^0(\omega_C\otimes \eta)\ra \H^0(\mathcal{O}_p).
    $
    
    \vskip 0.5 em
    Calling $\mathcal W_g^1\subseteq \Rcal_{g;1}$ the degeneracy locus where $\mathrm{ev}$ has rank $0$, the above discussion shows that any closed point of $\mathcal W_g^1$ is of the form $(C,\eta,p)$ where $\eta+p\geq 0$. In particular this implies that $C$ is hyperelliptic, $p$ is a Weirstrass point and $\eta \cong \Ocal_C(q-p)$ for some Weirstrass point $q\in C$. This in turn shows that the forgetful morphism ${\pi_1}$ maps ${\mathcal W_g^1}$ isomorphically onto $\Rcal\Hcal_g^1$. Since:
    \[\mathrm{exp.codim}\left(\mathcal W_g^1,\mathcal C\right)=g-1=\mathrm{codim}\left(\Rcal\Hcal_g^1,\Rcal_g\right)+1,\]
    $\mathcal W_g^1$ has the expected dimension and hence its class is given by Porteus' formula. Thus:
    \[
    [\Rcal\Hcal_g^1]=\pi_{1,*}\left[\mathcal W_g^1\right]=\pi_{1,*}\left(c_{g-1}\left(\mathscr E^\vee\otimes \mathscr L\right)\right)=\pi_{1,*}\sum_{i=0}^{g-1}(-1)^ic_i(\mathscr E)c_1(\mathscr L)^{g-1-i}.
    \]
    By definition, $c_1(\mathscr L)=\psi_1+c_1(\mathscr P)=\psi_1$. The computation of $c(\mathscr E)$ is just an application of Grothendieck--Riemann--Roch.
    
    \vskip 0.5 em
    Ineed, by Cohomology and Base Change, $R\pi_{1,*}\left(\omega_{\mathcal C/\Rcal_g}\otimes \mathcal P\right)=\pi_{1,*}\left(\omega_{\mathcal C/\Rcal_g}\otimes \mathcal P\right)$. 
    Since $\pi_1$ is smooth with $1$--dimensional connected fibres, we also have that
    \[
    {R\pi_{1,*}\left(\omega_{\mathcal C/\Rcal_g}\right)=\pi_{1,*}\left(\omega_{\mathcal C/\Rcal_g}\right)[0]+\mathscr{O}_{\Rcal_g}[1]}.
    \]
    By Grothendieck--Riemann--Roch, we then have the following formulas:
    \[\mathrm{td}\left(\mathcal{R}_g\right)\mathrm{ch}\left(\left[\pi_{1,*}\omega_{\mathcal C/\Rcal_g}\otimes \mathcal P\right]\right)=\pi_{1,*}\left(\mathrm{td}(\mathcal C)\mathrm{ch}(\omega_{\mathcal C/\Rcal_g}\otimes \mathcal P)\right),\]
    \[\mathrm{td}(\mathcal{R}_g)\mathrm{ch}\left(\left[\pi_{1,*}\left(\omega_{\mathcal C/\Rcal_g}\right)\right]-\left[\mathscr{O}_{\Rcal_g}\right]\right)=\pi_{1,*}\left(\mathrm{td}(\mathcal C)\mathrm{ch}(\omega_{\mathcal C/\Rcal_g})\right).\]
    Using also the fact that, with $\mathbb Q$ coefficients, $c_1(\mathcal P)=0$, these imply that:
    \[\mathrm{ch}\left(\left[\pi_{1,*}\left(\omega_{\mathcal C/\Rcal_g}\otimes \mathcal P\right)\right]\right)=\mathrm{ch}\left(\left[\pi_{1,*}\left(\omega_{\mathcal C/\Rcal_g}\right)\right]\right)-1.\]
    In turn this gives that $c(\mathscr E)=\pi_2^*c(\pi_{1,*}\left(\omega_{\mathcal C/\Rcal_g}\otimes \mathcal P\right))=\sum_{0\leq i\leq g-1} \pi_2^*\lambda_i t^i$, showing:
    \[[\Rcal\Hcal_g^1]=\sum_{i=0}^{g-2} (-1)^i\lambda_i\kappa_{g-2-i}.\]
\end{proof}

\begin{corollary}\label{cor: hyp locus}
    The fundamental class of any component of $\Rcal\Hcal_g$ is tautological for any ${2\leq g\leq 6}$.
\end{corollary}
\begin{proof}
    The case $g=2$ is trivial as $\mc R\mc H_2=\mc R_2$. 
    
    \vskip 0.5 em   
    The cases where $g=3,4$ are similarly trivial. Indeed there $\mc R\mc H_g$ splits into $2$ irreducible components, $\mc R\mc H_g^i$, $i=1,2$. Now, calling $u:\mc R_g\ra \mc M_g$ be the forgetful morphism, since $u^*$ preserves tautology and $\left[\mc M_g^2\right]$ is tautological, we also have that the sum of the fundamental classes of all components of $\mc R\mc H_g$ is tautological. Combined Lemma \ref{lem: hyp0}, which gives tautology of $\mc R\mc H_g^1$ for each $g$, this fact implies that for $g=3,4$ also $\mc R\mc H_g^2$ is tautological.
    \vskip 0.5 em
    Assume now that $g=5,6$. In this case $\mc R\mc H_g$ splits into three irreducible components: $\mc R\mc H_g^i$, $i=1,2,3$. Consider the following Cartesian diagram:
    \[
    \begin{tikzcd}
        \Rcal_g\times_{\mathcal M_g}\Rcal_g \arrow[d,"p_1"] \arrow[r,"p_2"] &  \Rcal_g \arrow[d,"u"] \\
        \Rcal_g \arrow[r,"u"] & \mathcal M_g.
    \end{tikzcd}
    \]
    Let $\Delta\subseteq \Rcal_g\times_{\mathcal M_g}\Rcal_g$ be the connected component given by the diagonal and define $p$ to be the restriction of $p_1$ to $\Rcal_g\times_{\mathcal M_g}\Rcal_g\backslash \Delta$ and  $w:\Rcal_g\times_{\mathcal M_g}\Rcal_g\backslash \Delta\ra \Rcal_g$ to be the morphism mapping a tuple $(C,\eta_1,\eta_2)$ to $(C,\eta_1\otimes \eta_2)$.
    \vskip 0.5 em
    Notice that, since both $p$ and $w$ are finite and every tautological class on $\Rcal_g$ is pulled back from $\mathcal M_g$, push and pull implies that the morphism $w_*p^*:\CH^\bullet(\Rcal_g)\ra \CH^\bullet(\Rcal_g)$ preserves tautological classes. 
    In particular, $w_*p^*\left[\Rcal\Hcal_g^1\right]$ is tautological. By definition, one has that:
    \[w_*p^*\left[\Rcal\Hcal_g^1\right]=\alpha_1\left[\Rcal\Hcal_g^1\right]+\alpha_2\left[\Rcal\Hcal_g^2\right]+\alpha_3\left[\Rcal\Hcal_g^3\right] 
    \]
    where, fixed $(C,\eta_1)\in \Rcal\Hcal_g^1$, each $\alpha_i$ is equal to:
    \[\#\{\eta_2\in \Pic^0(C)[2]\backslash\{0\}\ |\ \eta_2=\eta+\eta_1\ \text{with } \eta\neq \eta_1,\ (C,\eta)\in \Rcal\Hcal_g^i\}.
    \]
    Since summing $\eta_1$ defines an automorphism of $\Pic^0(C)[2]$, we have $\alpha_i=\binom{2g+2}{2i}-\delta_{1,i}$ with $\delta_{1,i}=0$ for each $i\neq 1$, $\delta_{1,1}=1$. In particular, both when $g=5$ and when $g=6$, the classes $\left[\Rcal\Hcal_g^1\right], u^*\Hcal_g, w_*p^*\left[\Rcal\Hcal_g^1\right]$ generate the vector subspace of $\CH^{g-2}(\Rcal_g)$ spanned by $\Rcal\Hcal_g^1,\Rcal\Hcal_g^2$ and $\Rcal\Hcal_g^3$. Since they are all tautological, we are done. 
\end{proof}
\begin{remark}
    Notice that one may repeat the previous reasoning in arbitrary genus. Unfortunately, since the automorphism of the vector space $V:=\langle \left[\Rcal\Hcal_g^k\right]\ |\ k\leq \lfloor\frac{g+1}{2}\rfloor\rangle$ defined by $w_*p^*$ is represented by a matrix of the form: $A-\mathbb I\mathrm{d}$ with $A$ of rank $1$, we cannot use the same strategy to prove that the fundamental classes of all components of the hyperelliptic locus are tautological for $g\geq 7$. Indeed, we have $\dim\langle A^nu^*\left[\Hcal_g\right], A^m\left[\Rcal\Hcal_g^1\right]\ |\ n,m\geq 0\rangle=3$.
\end{remark}
\section{The Chow Ring of \texorpdfstring{$\mc R_3$}{}}\label{section: R3}
This section is devoted to showing that the Chow ring of $\mc R_3$ is tautological. As per usual, the strategy will be to stratify the space by gonality. 
\vskip 0.5 em
Let $\mc R\mc H_3$ be the locus of hyperelliptic Prym curves and denote its complement by $\mc R_3^3$. Corollary \ref{cor: hyp locus} shows that the fundamental classes of the components of $\mc R\mc H_3$ are tautological. Since, as noted in Section \ref{section: hyp locus}, with $\QQ$--coefficients the Prym--hyperelliptic loci are Chow--free, we are only left with proving that $\mc R_3^3$ has Chow ring generated by restrictions of tautological classes. This will be a consequence of the rational parametrisation given in \cite{ratR3}, which we now recall with some minor refinements that will allow us to explicitly give a presentation of $\mc R_3^3$ as a quotient stack.

\vskip 0.5 em

Let $(C,\eta)$ be a non--hyperelliptic Prym curve of genus $3$. Such a curve corresponds to a curve of genus $5$, $\widetilde C$, together with a fixed point--free involution $\tau:\widetilde C\ra \widetilde C$ with $\widetilde C/\tau$ non--hyperelliptic. Notice now that, if $\widetilde C$ were to be hyperelliptic, we would have $(C,\eta)\in \mc R\mc H_3$. Indeed, since the hyperelliptic involution lies in the centre of the automorphism group of the curve, if $\widetilde C$ were to be hyperelliptic, the involution would descend on $C$ making it also hyperelliptic. 
\vskip 0.5 em
We thus get an embedding $\widetilde C\hookrightarrow|\omega_{\widetilde C}|$ together with an involution $\sigma\in \PGL(5)$. Denoting by $V:=\H^0(\widetilde C, \omega_{\widetilde C})$, the involution $\sigma$ is induced by the decomposition of $V$:
\[
V=f^*\H^0(C,\omega_C)\oplus f^*\H^0(C,\omega_C\otimes \eta),
\]
where $f:\widetilde C\ra C$ is the $2:1$ \'etale cover, $f^*\H^0(C,\omega_C)$ corresponds to the $\sigma$--invariant subspace of $V$, which we shall denote by $V_+$, while the anti--invariant subspace of $V$, which we shall denote by $V_-$, corresponds to $ f^*\H^0(C,\omega_C\otimes \eta)$.

\vskip 0.5 em 

Since, when restricted to $\widetilde C$, the involution $\sigma_{|_{\widetilde C}}=\tau$ is fixed point free, the curve cannot be trigonal. Indeed, otherwise, calling $f:C\ra \PP^1$ the $3:1$ cover, we would have $f\circ \tau=f$. Since all orbits of $\tau$ have cardinality $2$, this contradicts the fact that $f$ has fibres of degree $3$.

\vskip 0.5 em

In turn this implies that we may realise $\widetilde C$ as the complete intersection of $3$ quadrics.
Notice also that, since $\tau$ does not have any fixed point, $\H^0(\mc I_{\widetilde C}(2))\leq (\Sym^2V)_+:=\Sym^2 V_+\oplus \Sym^2V_-$.  

\vskip 0.5 em

Conversely, if $V$ is a $\CC$--vector space of dimension $5$ coming with an automorphism $\sigma$ with eigenvalues $1$ and $-1$ and eigenspace decomposition $V_+\oplus V_-$ with $\dim(V_+)=3$, there is an open dense $U\subseteq Gr(3,(\Sym^2V)_+)$ such that, for each $H\in U$, the quadrics in $H$ have as base locus a smooth genus $5$ curve, $\widetilde C$. One checks that $\sigma$ restricts to $\widetilde C$ to a fixed point--free involution. 

\vskip 0.5 em

In \cite[Lemma 1.1]{ratR3}, it is shown that, denoting by $G'$ the subgroup of $\GL(V)$ given by $\GL(V_+)\times \GL(V_-)$, two such $H$ determine, up to automorphism, the same tuple $(\widetilde C,\tau)$ if and only if they differ by the action of $G'$. Note now that, by construction, the diagonal subgroup $\GG_m\hookrightarrow G\ |\ \lambda\mapsto \lambda\mathbb I_3\oplus \lambda\mathbb I_2$ acts trivially. Thus one may avoid $\mathbb G_m$ stabilisers by swapping out $G'$ for $G:=G'/\GG_m$.

\vskip 0.5 em

In a more modern language, the above discussion translates to the following corollary.

\begin{corollary}\label{cor: tizioR3}
    Let $V$ be a $5$--dimensional $\CC$--vector space together with an involution $\sigma$ with eigenspace decomposition $V_+\oplus V_-\cong \CC^3\oplus \CC^2$. Let $G\cong \left(\GL(V_+)\times \GL(V_-)\right)/\GG_m$ and let $W:=(\Sym^2V)_+$ be the space of $\sigma$--invariant quadratic forms on $V$. Denoting by $U\subseteq Gr(3,W)$ the open subscheme parametrising nets of quadrics in $\PP V$ having a smooth genus $5$ curve as base locus, we have an isomorphism of stacks:
    \[
    \mc K: \mc R_3^3\ra \left[U/G\right].
    \]
\end{corollary}

\vskip 0.5 em

This isomorphism immediately implies the following fact.
\begin{corollary}\label{cor: R3}
    The Chow ring of $\mc R_3$ is tautological. In particular, it is isomorphic to $\QQ[\lambda]/(\lambda^2)$, where $\lambda$ is the pullback to $\mc R_3$ of the Hodge class.
\end{corollary}
\begin{proof}
    The second part of the statement follows from the first one by noting that, calling $u:\mc R_3\ra \mc M_3$ the forgetful morphism, we have that $u^*:\R^\bullet(\mc M_3)\ra \R^\bullet(\mc R_3)$ is an isomorphism. 
    
    \vskip 0.5 em

    As noted at the beginning of this subsection, the only thing left to prove is that $\CH^\bullet(\mc R_3^3)$ is generated by restrictions of tautological classes. Corollary \ref{cor: tizioR3} together with excision implies that we have a surjective morphism
    \[
    \mc K^*:\CH^\bullet\left(\left[Gr(3,W)/(\GL_3\times \GL_2)/\GG_m\right]\right)\twoheadrightarrow \CH^\bullet(\mc R_3^3).
    \]
    Now, by having $\GL_3\times \GL_2$ act on $\GG_m$ via $(g_+,g_-)\cdot \lambda\mapsto \frac{\det(g_+)}{\det(g_-)}\lambda$, we may get an isomorphism $\left[U\times \GG_m/\GL_3\times \GL_2\right]\cong \left[U/(\GL_3\times \GL_2)/\GG_m)\right]$. In particular, pulling back by $\mc K$ gives us a surjection
    \[
    \CH^\bullet\left(\left[Gr(3,W)\times \GG_m/\GL_3\times \GL_2\right]\right)\twoheadrightarrow \CH^\bullet(\mc R_3^3).
    \]
    Calling $\mc S$ the universal rank $3$ bundle on $Gr(3,W)$ and $\mc V_+$, $\mc V_-$ the universal rank $3$ and $2$ bundles on $\left[Gr(3,W)/\GL_3\times \GL_2\right]$ (i.e. the pullbacks of the universal bundles on $B\GL_3\times B\GL_2$), Theorem \ref{thm: vistoli thm chow groups of quotients} tells us that the Chow ring of $\mc R_3^3$ is generated by pullbacks via $\mc K$ of Chern classes of $\mc S$, $\mc V_+$ and $\mc V_-$.
    
    \vskip 0.5 em

    Let now $\pi:\mc C\ra \mc R_3$ be the universal family and let $\omega_\pi$ and $\Pscr$ be the dualising sheaf of $\pi$ and the universal $2$--torsion sheaf on $\mc C$. Calling $f:\widetilde{\mc C}\ra \mc C$ the \'etale cover induced by $\Pscr$, the construction described in \cite{ratR3} gives a morphism:
    \[
    \begin{tikzcd}
        \widetilde{\mc C} \arrow[r,hook, "\iota"] \arrow[dr,"\pi\circ f"'] & \PP\left(\pi_*\omega_\pi\oplus \pi_*(\omega_\pi\otimes \Pscr)\right) \arrow[d,"p"]\\
        & \mc R_3.
    \end{tikzcd}
    \]
    By definition, we have $\mc K^*\mc S=p_*(\mc I_{\widetilde{\mc C}}(2))$. Notice now that, since for any smooth canonical curve of genus $5$, we have that $\H^1(\PP^4,\mc I_{\widetilde C}(2))=0$, by the Theorem of Cohomology and Base Change, we have that
    \[
    c(\mc K^*\mc S)=\frac{c\left(\mc Sym^2\left(\pi_*\omega_\pi\oplus \pi_*(\omega_\pi\otimes \Pscr)\right)\right)}{c\left(\pi_*\left(\omega_\pi^{\otimes 2}\right)\oplus \pi_*\left(\omega_\pi^{\otimes 2}\otimes \Pscr\right)\right)}.
    \]
    In particular all of its Chern classes are tautological.
    
    \vskip 0.5 em

    Also by construction, we have that $\mc K^*\mc V_+$ corresponds to $\pi_*\omega_\pi$ and $\mc K^*\mc V_-$ corresponds to $\pi_*\left(\omega_\pi\otimes \Pscr\right)$. Clearly their Chern classes are tautological, thus concluding the proof.
\end{proof}

\section{The Trigonal Locus}\label{section: trigonal loci}
This short section focuses on trigonal curves. Denoting by $\mc R_g^3$ the locus of non--hyperelliptic trigonal Prym curves, the main objective will be to prove that the Chow ring of $\mc R_6^3$ is generated by restrictions of tautological classes.

\vskip 0.5 em

The central tool we will use to do that is a construction of Recillas, see \cite{recillasConstr}, which provides a birational map $\mc Re:\mc H\mc R_{3,g}\ra \Hcal_{4,g-1} $ in arbitrary genus.
The existing literature on Hurwitz spaces then suffices to provide the tautology of $\CH^\bullet(\Rcal\Tcal_6)$.

\vskip 0.5 em

\subsection{Brief recap of Recillas' construction}
Since it will be crucial for our study, we begin this section with a brief recap of Recillas' construction. For more details on the matter see \cite{recillasConstr} or \cite[III]{donagi1981prym}.

\vskip 0.5 em

Let $(X,f:X\ra \PP^1)$ be a smooth tetragonal curve of genus $g - 1$. Denoting by $\widetilde C$ the closure of $\left(X\times_{\PP^1} X\backslash \Delta\right)/\mathfrak S_2$ in $\Sym^2(X/\PP^1)$, the two projections induce a $6:1$ cover $f^{(2)} :\widetilde C \ra \PP^1$. By construction, if $q \in \PP^1$ is not a branch point of $f$,  and $f^{-1}(q) = \{p_i\}_{i=1}^4$, the fibres of $f^{(2)}$ consist of unordered pairs
$\{\{p_i,p_j\}\}_{i<j}$. If every fibre of $f$ has at least one reduced point, $\widetilde C$ is smooth and irreducible.

\vskip 0.5 em

The curve $\widetilde C$ comes equipped with the involution $\tau : \widetilde C \ra \widetilde C$ which on closed points acts by sending a two point subset of a fibre of $f$ to its complement, e.g. $\tau(\{p_1,p_2\}) = \{p_3,p_4\}$. Let $C:= \widetilde C / \langle \tau\rangle$ with projection $\pi : \widetilde C \ra C$. 

\vskip 0.5 em

Conversely, if one starts with a non--hyperelliptic trigonal Prym curve $(C,\eta,g:C\ra \PP^1)$, the $2:1$ \'etale cover given by $\eta$ corresponds to an element of $\H^1_{\text{\'et}}(C,\underline{\ZZ/2\ZZ})$. Since $g$ is finite we have an isomorphism $\H^1_{\text{\'et}}(C,\underline{\ZZ/2\ZZ})\cong \H^1_{\text{\'et}}(\PP^1, g_*\underline{\ZZ/2\ZZ})$. In particular $\eta$ induces a ramified $8:1$ cover of $\PP^1$ which we denote by $\widetilde X\ra \PP^1$. $\widetilde X$ will be given by two isomorphic connected components. In particular, quotienting out by the sheet exchanging involution, we get a $4:1$--cover $f:X\ra \PP^1$. Since this cover is induced by a $3:1$ cover, one also has that every fibre of $f$ has at least a smooth point. 

\vskip 0.5 em

Denoting by $\Hcal_{4,g-1}$ the Hurwitz scheme parametrising degree $4$ covers $f : X \ra \PP^1$ from a curve of genus $g - 1$ and by $\mc H\mc R_{3, g}$ the open substack of $\mc H_{3,g}\times_{\mc M_g}\mc R_g$ parametrising non--hyperelliptic trigonal Prym curves of genus $g$, the following theorem summarises the results of \cite{recillasConstr} we will need. For a proof, see \cite{recillasConstr}, \cite[1.6]{donagi1981prym} or \cite[Theorem 2.9]{donagiPrymmap}.
\begin{theorem}[Recillas, Donagi]\label{thm: rec construction}
    Keeping the above notations, denoting by $U\subseteq \mc H_{4,g-1}$ the open substack parametrising covers $f:C\ra \PP^1$ having at least one \'etale point in every fibre, the two constructions above define isomorphisms
    \[
    \mc Re: \mc H\mc R_{3,g}\ra U\subseteq \mc H_{4,g-1} \qquad \text{and} \qquad U\ra \mc H\mc R_{3,g}
    \]
    that are inverses to each other.
\end{theorem}

In particular, with rational coefficients, $\mc Re^*$ gives an isomorphism between the Chow ring of the $\mu_2$--gerbes of $U$ and $\mc H\mc R_{g,3}$ given by quotienting the respective parametrised Hurwitz schemes by $\SL(2)$ instead of $\PGL(2)$, cf. Section \ref{section: preliminaries}.

\subsection{Classes supported on $\mc R_6^3$ are tautological} 

By understanding the families of degree $4$ covers giving rise to the map $\mc Re$ described in the previous subsection, we have the following lemma.
\begin{lemma}\label{lemma: trigonal}
    Keeping the previous notations, the morphism $\mc Re^*:\CH^\bullet(\mc H_{4,g-1})\twoheadrightarrow \CH^\bullet(\mc H\mc R_{3,g})$ maps tautological classes to tautological classes.
\end{lemma}
\begin{proof}
    By construction, denoting by $\pi:\mc X\ra\mc H_{4,g-1}$ the universal family, $p:\mc P\ra \mc H_{4,g-1}$ the universal $\PP^1$--bundle and by $f:\mc C\ra \mc P$ the universal $4:1$ cover, we have the following Cartesian diagrams:

    \[
    \begin{tikzcd}
    \mc X' \arrow[d,"g"] \arrow[dd, bend right=30,"\pi'"'] \arrow[r,] & \mc X \arrow[d,"f"'] \arrow[dd, bend left=30,"\pi"] \\
    \mc P' \arrow[d,"p'"] \arrow[r] & \mc P \arrow[d,"p"'] \\
    \mc H\mc R_{3,g} \arrow[r,"\mc Re"] & \mc H_{4,g-1},
    \end{tikzcd}
    \]
    where $p'$ is the universal $\PP^1$--bundle and, over each geometric point $x:=(C,\eta,C\overset{3:1}{\longrightarrow}\PP^1)$ the morphism $g$ is given by $\mc Re(x)$. In particular, the morphism $g$ is obtained as follows.
    
    \vskip 0.5 em
    
    An immediate consequence of Theorem \ref{thm: rec construction} is that, calling $q:\mc C\ra \mc H\mc R_{3,g}$, the universal family, $g:\mc C\ra \mc P'$ the universal $3:1$--cover, the branch locus $B\subseteq \mc P'$ of $g$ coincides with that of $f'$ and we have an isomorphism of the corresponding ramification divisors $\phi:\Ram_{f'}\ra \Ram_g$. Since
    \[
    \omega_{\pi'}\cong f'^*\omega_{p'}(\Ram_{f'}) \qquad \omega_{q}\cong g^*{\omega_{p'}}(\Ram_g),
    \]
    we have the following
    \[
    \mc Re^*\kappa_{i,j}=\pi'_*\left(c_1(\omega_{\pi'})^{i}f'^*c_1(\omega_{p'})^j\right)=\sum_{k\leq i}\binom{i}{k}\pi'_*\left(p'^*c_1(\omega_{p'})^{i+j-k}c_1(\mc O_{\mc C}(\Ram_{f'}))^{k}\right).
    \]
    Now, calling $\pi_{f'}:\Ram_{f'}\ra \mc H\mc R_{3,g}$ and $\pi_{g}:\Ram_g\ra \mc H\mc R_{3,g}$ the restrictions of $\pi'$ and $q$ to the ramification divisors, commutativity of the following diagram:
    \[
    \begin{tikzcd}
        \Ram_{f'} \arrow[r,hook,"j_{f'}"] \arrow[d,] \arrow[dd, bend right = 30, "\phi"'] & \mc X' \arrow[d,"f'"] \arrow[dr,"\pi'"]&\\
        B \arrow[r,hook] & \mc P' \arrow[r,"p'"] & \mc H\mc R_{3,g}\\
        \Ram_g \arrow[r,hook,"j_{g}"] \arrow[u,] & \mc C \arrow[u,"g"'] \arrow[ur,"q"'] & 
    \end{tikzcd}
    \]
    combined with adjunction, gives 
    \[
    \phi_*\mc N_{\Ram_{f'/\mc X'}}^{\otimes 2}=\mc N_{\Ram_g/\mc C}^{\otimes 2}. 
    \]
    In turn this gives us that, with rational coefficients, for each $k\geq 1$, we have 
    \[
    \pi'_*\left(f'^*c_1(\omega_{p'})^{i+j-k}c_1(\mc O_{\mc C}(  \Ram_{f'}))^k\right)=p'_*\left(c_1(\omega_{p'})^{i+j-k}\cdot (f'\circ j_{f'})_*c_1(\mc N_{\Ram_{f'}/\mc X'})^{k-1}\right)=\]
    \[
    =p'_*\left(c_1(\omega_{p'})^{i+j-k}\cdot (g\circ j_{g})_*c_1(\mc N_{\Ram_{g}/\mc C})^{k-1}\right)=q_*\left(g^*c_1(\omega_{p'})^{i+j-k}c_1(\mc O_{\mc C}(\Ram_{g}))^k\right).
    \]
    If $k=0$, we get that $\pi'_*\left(f'^*c_1(\omega_{p'})^{i+j}\right)=\frac{4}{3}q_*\left(g^*c_1(\omega_{p'})^{i+j}\right)$. 
    Putting everything together,
    \[
    \mc Re^*\kappa_{i,j}=\kappa_{i,j}^R+\frac{\kappa_{0,i+j}^R}{3},
    \]
    thus concluding the proof.
\end{proof}

This then allows us to prove the following.
\begin{corollary}\label{cor: trigonal done}
    The Chow ring of $\mc R_g^3$ is generated by restrictions of tautological classes for each $g\leq 9$. Moreover the fundamental class of its closure in $\mc R_g$ is tautological for each $g$. 
\end{corollary}
\begin{proof}
    The second assertion follows immediately by noticing that $\mc R_g^3$ is irreducible and that the locus of trigonal curves in $\mc M_g$ is tautological. Hence we need only prove the first part of the statement. The case $g=3$ was also already dealt with, so we may assume $4 \le g \le 9$.

    \vskip 0.5 em

    By Theorem \ref{thm: rec construction}, we have an isomorphism $\mc Re:\mc H\mc R_{3,g}\ra U\subseteq \mc H_{4,g-1}$ between $\mc H\mc R_{3,g}$ and the open of $\mc H_{4,g-1}$ parametrising $4:1$ covers that have an \'etale point in each one of its fibres. Lemma \ref{lemma: trigonal} implies that, provided that $U$ has tautological Chow ring, the same would be true for $\mc H\mc R_{3,g}$. In turn, by Lemma \ref{lem: tautology push hurwitz}, this would imply tautology of the Chow ring of $\mc R_{g}^3$. Thus we are only left to show that $\CH^\bullet(U)=\R^\bullet(U)$.

    \vskip 0.5 em
    
    With the notation of \cite{CanningLarsonLowDegHurw}, let $\Escr$ and $\Fscr$ be the rank $3$ and $2$ universal  CE bundles on $\mc P$. Notice that, for each $g=5,6$, we have that 
    \[
    U\subseteq \mc H_{4,g-1}':=\mc H_{4,g-1}\backslash \mathrm{Supp}\left(\R^1p'_*\left(\Fscr^\vee\otimes \mc Sym^2\Escr\right)\right).
    \]
    
    \vskip 0.5 em
    Indeed, since any cover in $U$ has at least one \'etale point, $U$ is contained in the locus of non--factoring covers of $\mc H_{4,g}$. In particular, by \cite[Proposition 5.6]{canning2024hurwitzTaut}, denoting by $\Sigma(\boldsymbol{e},\boldsymbol{f})$ the locus in $U$ where $\Escr$ has splitting type $\boldsymbol{e}$ and $\mc F$ has splitting type $\boldsymbol{f}$, we have that for $\Sigma(\boldsymbol{e},\boldsymbol{f})$ to be non--empty we need $e_1+e_2+e_3=f_1+f_2=g+3$, $2e_1\geq f_1$, $2e_2\geq f_2$ and $e_1+e_3\geq f_2$. Since, by Castelnuovo--Severi's inequality any hyperelliptic curve of genus $g>3$ has no complete $\mathfrak g^1_4$, for our choices of $g$ we also have $e_1>1$.
    
    \vskip 0.5 em
    
    For $g=5$ this allows only the following splitting type: $\boldsymbol{e}=(2,2,3)$, $\boldsymbol{f}=(3,4)$. Since $2e_1-f_2\geq -1$, this shows that $U=\Sigma((2,2,3),(3,4))$ lies in $\mc H'_{4,4}$. 
    
    \vskip 0.5 em

    If $g=6$, the above conditions allow the following splitting types.
    \begin{itemize}
        \item $\boldsymbol{e}=(2,3,3)$, $\boldsymbol{f}=(4,4)$;
        \item $\boldsymbol{e}=(2,3,3)$, $\boldsymbol{f}=(3,5)$;
        \item $\boldsymbol{e}=(2,2,4)$, $\boldsymbol{f}=(4,4)$.
    \end{itemize}
    Since in every case $2e_1-f_2\geq -1$, also in this case $U$ lies in $\mc H'_{4,5}$.
    
    \vskip 0.5 em

    In particular, these cases follow immediately from \cite[Lemma 5.3]{canning2024hurwitzTaut} which states that $\CH^\bullet(\mc H'_{4,g})$ is generated by restrictions of tautological classes.

    \vskip 0.5 em

    When $g=4$ or $g\geq 7$, we also need to take care of some loci that lie outside of $\mc H'_{4,g-1}$. 
    
    \vskip 0.5 em
    If $g=4$, the above conditions allow the following splitting types.
    \begin{itemize}
        \item $\boldsymbol{e}=(1,2,3)$, $\boldsymbol{f}=(2,4)$ codimension $1$;
        \item $\boldsymbol{e}=(2,2,2)$, $\boldsymbol{f}=(3,3)$;
        \item $\boldsymbol{e}=(2,2,2)$, $\boldsymbol{f}=(2,4)$.
    \end{itemize}
    The second two types lie in covers induced by the canonical linear system, therefore lying in $\mc H'_{4,g-1}$, so, by the previous arguments, we need only worry about the first one. Note that this locus does intersect our open $U$. Indeed, covers in $\Sigma((1,2,3),(2,4))$ are obtained by projecting away from any point $o\in |\omega_C|\cong \PP^2$. In particular, if $o$ does not lie in any of the $28$ bi--tangents, we get a point in $U$. Since, by \cite[Proposition 5.6]{canning2024hurwitzTaut}, this locus coincides with the one where $\mc E$ splits as $\mc O(1)\oplus \mc O(2)\oplus \mc O(3)$, which has expected codimension $1$, \cite[Lemma 3.7]{canning789} implies that its fundamental class is tautological. Since $2e_1=f_1$, \cite[Lemma 4.3]{canning789} also implies that every class supported there is tautological.

    \vskip 0.5 em

    If $g\geq 7$, the results follow from \cite[Proposition 4.4, Lemma 4.8, Lemma 4.9]{canning789}.  
\end{proof}

\begin{corollary}\label{cor: R4}
    The Chow ring of $\mc R_4$ is generated by tautological classes. In particular:
    \[
    \CH^\bullet(\mc R_4)\cong \frac{\QQ[\kappa_1]}{\langle\kappa_1^3\rangle}.
    \]
\end{corollary}
\begin{proof}
    By Corollary \ref{cor: hyp locus} we know that all components of the hyperelliptic locus in $\mc R_4$ are tautological and that, with rational coefficients, $\mc R\mc H_4$ is Chow free.
    At this point the result follows from Corollary \ref{cor: trigonal done}.
\end{proof}

\section{The Quintic Locus}\label{section: the quintic locus}

This section focuses on the locus $\Rcal\Qcal \subset \Rsix$ parametrising étale double covers of plane quintics. Let us recall some facts about them. The main reference is \cite{donagi1981prym}.

\vskip 0.5em
Let $[C, \eta]$ be a plane quintic together with a non--trivial half--period $\eta$. By adjunction we have that $\omega_C = \Ocal_C(2)$, hence lines in $\PP^2$ cut theta characteristics on $C$. According to the parity of twists by $\eta$ of these theta characteristics, we say that $\eta$ is \textit{even} or \textit{odd}. This splitting according to parity actually gives the connected components, $\mc R\mc Q^+$ and $\mc R\mc Q^-$ of $\mc R\mc Q$.

\subsection{$\mc R\mc Q^+$ has tautological Chow ring}\label{subsection: even double covers quintics}
Let $\mc M_5^4$ be the locus of non--trigonal curves of genus 5. By definition, any geometric point $C'$ of $\mc M_5^4$ has a canonical model that is the complete intersection of $3$ quadrics in $\PP^4$. Let $\Lambda\subseteq |\mc O_{\PP^4}(2)|$ be this net and let $C\subseteq \Lambda$ be the discriminant curve. By construction, $C$ is a plane curve of degree $5$. Now, since as noted in \cite[Remark 2.1]{donagi1981prym} $C$ is singular if and only if $JC'$ has vanishing theta null, asking for $C$ to be smooth is an open condition in $\mc M_5^4$. Notice now that, since for each plane spanned by a degree $4$ divisor $D$ of the base locus of a net of quadrics with smooth discriminant there is a unique quadric $Q_D$ in the net containing it, we have a morphism 
\[
\widetilde C:=W^1_4(C')\ra C\ |\ D\mapsto Q_D.
\]
Again by \cite[Remark 2.1]{donagi1981prym}, if we restrict to the open substack $U\subseteq \mc M_5^4$ of curves whose Jacobian have non--vanishing theta null, this morphism is an \'etale $2:1$ cover. It is also clear from \cite[Section II.3]{donagi1981prym} that $\widetilde C\ra C$ is a geometric point of $\mc R\mc Q^+$.

\vskip 0.5 em

The above construction gives a proper surjective morphism
\[
\alpha :U\subseteq \mc M_5^4 \ra \Rcal\Qcal^+\ |\ C'\mapsto \left[\widetilde C\ra C\right]=[\Theta_\sing\ra \Theta_\sing/(\pm1)].
\]
It follows immediatley from the definition of $\alpha$ that the universal quintic over $\Rcal\Qcal^+$ pulls back to the universal discriminant curve over $\GG(2, |\Ocal_{\PP^4}(2)|)$.

\begin{remark}
    In \cite{donagi1981prym} it is actually proven that $\alpha$ is an isomorphism. Since we will not need the full strength of the result we decided not to recall the inverse construction.
\end{remark}

Note also that, denoting by $\kappa$ the even theta characteristic of $C$, the universal quadratic form of the net $\Lambda$ induces a morphism
\[
\H^0(C',\omega_{C'})\otimes \mc O_{\PP^2}(-1)\ra \H^0(C',\omega_{C'})^\vee\otimes \mc O_{\PP^2},
\]
whose cokernel is $\mc O_{\PP^2}(1)_{|_C}\otimes \kappa$. Since, by definition, $\eta\cong \kappa\otimes\mc O_{\PP^2}(-1)_{|_C}$, taking global sections gives an identification of $\H^0(C',\omega_{C'})$ with $\H^0(C,\omega_C\otimes \eta)$.

\begin{proposition}\label{prop: chow of even prym quintics is tautological}
    The Chow ring of $\Rcal\Qcal^+$ is generated by restrictions of tautological classes.
\end{proposition}
\begin{proof}
    Let $\Ucal \subset \GG(2, |\Ocal_{\PP^4}(2)|)$ be the open locus parametrising nets of quadrics with smooth base locus and discriminant. The above discussion gives us a proper surjective morphism $\alpha:\left[\mc U/\PGL(5)\right]\ra \mc R\mc Q^+$. In particular, since with rational coefficients we may identify $\CH^\bullet(\left[\mc U/\PGL(5)\right])$ with $ \CH^\bullet(\left[\mc U/\SL(5)\right])$, by Theorem \ref{thm: vistoli thm chow groups of quotients} the Chow ring of $\mc R\mc Q^+$ is generated by the pushforwards under $\alpha$ of the Chern classes of the universal subbundle, $\mc S$, of $\GG(2,14)$ and the Chern classes of the universal rank $5$ vector bundle with trivial determinant, $\mc V$, over $\left[\GG(2,14)/\SL(5)\right]$. Note now that, if we prove that all these classes are pullbacks under $\alpha$ of tautological classes, the result follows.
    
    \vskip 0.5 em
    
    Now, let $f : \Dcal \ra \left[\mc U/\SL(5)\right]$ be the universal discriminant curve. Since, on a smooth plane quintic, $\H^0(C,\omega_C)\cong \Sym^2(\H^0(C,\mc O_{\PP^2}(1)_{|_C})$, pushing forward the exact sequence
    \[
    0\ra \mc O_{\PP\mc S_{|_\mc U}}(-\mc D+2)\ra \mc O_{\PP\mc S_{|_\mc U}}(2)\ra \mc O_{\mc D}(2)\ra 0,
    \]
    gives an isomorphism $f_*\omega_f\cong \mc Sym^2\mc S^\vee\otimes \det(\mc S)^\vee$. One then directly checks that the Chern classes of $\mc S$ are expressible as polynomials in the Chern classes of $f_*\omega_f$.

    \vskip 0.5 em

    Now, again by construction, denoting by $\Pscr$ the universal $2$--torsion line bundle on $\mc D$, we have that, over each geometric point $x$ of $\mc R\mc Q^+$, the fibres $f_*(\omega_f\otimes \Pscr)(x)$ and $\mc V(x)$ coincide. Up to passing to a finite gerbe, let $\mc L$ be a line bundle with $\mc L^{\otimes 5}\cong \det\left(f_*\left(\omega_f\otimes \Pscr\right)\right)$. The fibrewise isomorphism then gives us an isomorphism of vector bundles
    \[
    f_*\left(\omega_f\otimes \Pscr\right)\otimes\mc L^\vee \cong \mc V.
    \]
    It is then an immediate consequence of Grothendieck--Riemann--Roch that the Chern classes of $\mc V$ are also expressible as polynomials in the Chern classes of $f_*\omega_f$.
    
    \vskip 0.5 em
    
    Since, by construction, $f_*\omega_f$ is the pullback under $\alpha$ of the Hodge bundle of $\mc R\mc Q^+$, the theorem now follows.
\end{proof}

\subsection{$\mc R\mc Q^-$ has tautological Chow ring}

Recall that, in \cite[V]{donagi1981prym}, we have the following parametrisation of $\mc R\mc Q^-$. Let $X \subset \PP^4$ be a smooth cubic 3--fold and $\ell$ be a general line on $X$. Let $\pi : \widetilde X := \Bl_\ell(X) \ra \PP^2$ be the morphism resolving the projection away from $\ell$. Denoting by $L\leq \CC^5$ the subspace corresponding to $\ell$, $\widetilde X\subseteq \PP\left(L\otimes \mc O_{\PP^2}\oplus \mc O_{\PP^2}(-1)\right)\ra \PP^2$ is a divisor of bidegree $(2,1)$. Now, as noted for example in \cite[Section V.1.3.ii)]{donagi1981prym}, the locus, $Z_X$ of lines $\ell\subseteq X$ such that the the discriminant of the conic bundle is singular is closed. Let $U_X$ be its complement and assume $\ell\in U_X$. Define $C_\ell$ to be the discriminant of the conic bundle $\widetilde X\ra \PP^2$.

\vskip 0.5 em

Let $\widetilde C_\ell := F_1(\pi^{-1}(C_\ell)/C_\ell)$ be the Fano variety of lines in $\pi^{-1}(C_\ell)$ over $C_\ell$. That is to say the incidence correspondence
\[
\left\{(p,\ell)\in \GG\left(1,\PP\left(L\otimes \mc O_{C_\ell}\oplus \mc O_{\PP^2}(-1)_{|_{C_\ell}}\right)\right)\ |\ \ell\subseteq \pi^{-1}p\right\}.
\]
Since a double line would lie above a singular point of the discriminant, by our choice of $U_X$, the projection $\widetilde C_\ell\ra C_\ell$ is an \'etale double cover. By \cite[Section V.1.3.iv)]{donagi1981prym}, the theta characteristic induced by this cover is odd, thus giving us a geometric point of $\mc R\mc Q^-$. Since the above construction clearly works in families, denoting by $\mc X^\dagger:=\left\{(X,\ell)\ |\ X\in |\mc O_{\PP^4}(3)|,\ \ell\subseteq X\right\}$ and by $\mc U^\dagger$ the open subscheme $\left\{(X,\ell)\in \mc X^\dagger |\ X\ \text{smooth, }\ell\in U_X\right\}$ and by $\mc X$ and $\mc U$ their quotients by the obvious $\PGL(5)$ action, the above discussion defines a morphism 
\[
\mc D_S: \mc U\ra \mc R\mc Q^-.
\]

\vskip 0.5 em

Leveraging the construction in \cite[Section V.2]{donagi1981prym}, we may actually prove that it is an isomorphism. Let $(C,\eta)$ be a geometric point of $\mc R\mc Q^-$. Let $\kappa\sim p_1+\dots+p_5$ be the odd theta characteristic induced by $\eta$ and let $\ell\subseteq |\omega_C\otimes \eta|$ be the line spanned by $p_1,\dots,p_5$ under the Prym--canonical embedding. Note that $p_1+\dots+p_5$ is unique as so is the $\mathfrak g^2_5$ on a smooth plane quintic and $\eta$ is assumed to be non--trivial.

\vskip 0.5 em

\cite[Lemma V.2.2]{donagi1981prym} tells us that there exists a unique cubic $3$--fold (up to choosing a frame of $|\omega_C\otimes \eta|\cong \PP^4)$ containing $l$ whose pencil of polar quadrics $\{X_p\}_{p\in \ell}$ contains the image of $C$ for each $p\in \ell$. Note that, since by \cite[Proposition 2.3]{donagi1981prym}, applying the previous construction to $(X,\ell)$ would give back $\widetilde C\ra C$, $X$ must be smooth as, applying a reasoning similar to \cite[Proposition 1.2]{farkas2016Universal}, a singular point of $X$ would correspond to a singular point of $C$. At this point, since $\mc D_S$ is a separated morphism of smooth DM stacks over $\CC$, the claim follows from \cite[Lemma 6.2]{canning789}. 

\begin{proposition}\label{prop: chow of odd prym quintics is tautological}
    The Chow ring of $\Rcal\Qcal^-$ is generated by restrictions of tautological classes.
\end{proposition}
\begin{proof}
    Keeping the previous notation, denoting by $\mc Z\subseteq \mc X$ the complement of $\Ucal$, excision gives exactness of the following sequence:
    \[
    \CH_\bullet(\mc Z)\ra \CH_\bullet(\mc X)\ra \CH_\bullet(\mc U)\ra 0.
    \]
    We begin by finding generators for the Chow ring of $\mc U$ and we will then show that they are pullbacks under $\mc D_S$ of tautological classes on $\mc R\mc Q^-$.

    \vskip 0.5 em
    Let $\pi:\mc X^\dagger\ra \GG(1,4)\ |\ (X,\ell)\mapsto \ell$. By construction, the fibres of $\pi$ are given by the $\PP^{30}\cong \PP\H^0(\mc I_\ell(3))$. In particular, denoting by $\mc S\hookrightarrow \mc O_{\GG(1,4)}^{\oplus 5}$ the universal rank $2$--subbundle, $\pi$ realises $\mc X^\dagger$ as $\PP\left(\mc E\right)$, where $\mc E$ fits in the following exact sequence
    \[
    0\ra \mc E\ra \mc Sym^3(\mc O_{\GG(1,4)}^{\oplus 5})\ra \mc Sym^3(\mc S^\vee)\ra 0.
    \]
    Now, since with rational coefficients $\CH^\bullet(\mc X)\cong \CH^\bullet\left(\left[\mc X^\dagger/\SL(5)\right]\right)$, by Theorem \ref{thm: vistoli thm chow groups of quotients}, denoting by $\mc V$ the universal rank $5$ bundle over $\left[\mc X^\dagger/\SL(5)\right]$, the Chow ring of $\mc X$ is generated by (pullbacks of) $\left\{v_i:=c_i(\mc V)\right\}_{i=2}^5$, $\zeta:=c_1(\mc O_{\mc X^\dagger}(1))$ and $\left\{s_i:=c_i(\mc S)\right\}_{i=1,2}$.

    \vskip 0.5 em

    Note first that, since the locus of singular $3$--folds lies in the complement of $\mc U^\dagger$, the class $\zeta$ restricts to $0$ on $\mc U$. Indeed, the class in $\mc X^\dagger$ of the subvariety whose fibre over $\ell\in \GG(1,4)$ is given by singular $3$--folds containing $\ell$, is given by $80\zeta$. 

    \vskip 0.5 em

    We will now show that, when restricted to $\mc U$, all the other classes are pullbacks of tautological classes on $\mc R\mc Q^-$. Let $\psi$ be the composition $\psi:\mc R\mc Q^-\ra \mc X\ra \left[\GG(1,4)/\PGL(5)\right]$. By construction, denoting by $\mc P\ra \left[\GG(1,4)/\PGL(5)\right]$ the universal $\PP^4$-fibration, the pullback of $\mc P$ under $\psi$ has fibre over a geometric point $(C,\eta)$ equal to $|\omega_C\otimes \eta|$. In particular, up to passing to a $\mu_5$--gerbe over $\mc R\mc Q^-$, there is some line bundle $\mc L$ such that, denoting by $f:\mc C\ra \mc R\mc Q^-$ the universal family and by $\Pscr$ the universal $2$--torsion line bundle, we have that $\mc L^{\otimes 5}\cong \det\left(f_*\left(\omega_f\otimes \Pscr\right)\right)$ and
    \[
    c\left(\psi^*\mc V\right)=c\left(f_*\left(\omega_f\otimes \Pscr\right)^\vee\otimes \mc L\right).
    \]
    In particular, by Grothendieck--Riemann--Roch, this shows that the $v_i$ pull back to tautological classes.

    \vskip 0.5 em

    By construction the point of $\left[\GG(1,4)/\PGL(5)\right]$ corresponding to a geometric point $(C,\eta)$ of $\mc R\mc Q^-$ is the line spanned by the theta characteristic $\mc O_{\PP^2}(1)_{|_C}\otimes \eta$ under the Prym canonical embedding. Equivalently, denoting by $s$ a section spanning $\H^0\left(\mc O_{\PP^2}(1)_{|_C}\otimes \eta\right)$, the line is the projectivisation of the dual to the cokernel of the multiplication map
    \[
    s\cdot : \H^0\left(\omega_C\otimes \eta\otimes \left(\mc O_{\PP^2}(1)_{|_C}\otimes \eta\right)\right)\ra \H^0(\omega_C\otimes \eta).
    \]
    Thus, denoting by $\mc P'\ra \mc R\mc Q^-$ the universal $\PP^2$ fibration, by $\mc C\ra \mc P'$ the universal degree $5$ map and by $\mc A$ the pullback of $\mc O_{\mc P}(1)$, which again exists up to passing to a finite gerbe over $\mc R\mc Q^-$, we have that the pullback of $\mc S$ under $\psi$ is 
    \[
    \psi^*\mc S=\mc Q^\vee\otimes\mc L,
    \]
    where $\mc Q$ fits into the following exact sequence
    \[
    0\ra f_*\mc A\otimes f_*\left(\mc A\otimes \Pscr\right)\ra f_*\left(\omega_f\otimes \Pscr\right)\ra \mc Q\ra 0.
    \]
    In particular, since for plane quintics one has that $\Sym^2\H^0\left(\mc O_{\PP^2}(1)_{|_C}\right)\ra \H^0(\omega_C)$ is an isomorphism and we thus have an identification of $\mc Sym^2f_*\mc A$ with $f_*\omega_f$, by Grothendieck--Riemann--Roch the $s_i$--s are also tautological.
\end{proof}

\subsection{Tautology of the fundamental classes}

We are hence left to address the tautology of the components of $\Rcal\Qcal$.
\begin{proposition}\label{prop: tautology of the classes of quintic loci}
    The classes $[\Rcal\Qcal^\pm] \in \CH^\bullet(\Rcal_6)$ are tautological.
\end{proposition}
\begin{proof}
    Let $\mc S_6^2$ be the locus
    \[
    \mc S_6^2:= \{[X, L] \in \Scal_6^-\colon h^0(X, L) \ge 3\} \subset \Scal_6^-,
    \]
    and let $\mc S$ be the complement of the diagonal in $\Scal_6^-\times_{\Mcal_6} \Scal_6^-$. Assume now that $\left[\mc S_6^2\right]$ had tautological fundamental class. Working as in Corollary \ref{cor: hyp locus} this is then enough to get the desired result. Indeed, denoting by
    \[
    \varphi : \mc S \ra \Rsix\ |\ \varphi :[X, L_1, L_2] \mapsto [X, L_1\otimes L_2^{-1}]
    \]
    and by $\pi_i: \mc S\ra \Scal_6^-$ $i=1,2$ the two projections, push and pull shows that $\varphi_*\pi_1^*$ sends tautological classes to tautological classes. In turn this implies that $[\Rcal\Qcal^-] = \varphi_*(\pi_1^*[\mc S_6^2])$ is tautological. Since $\CH^\bullet(\mc M_6)$ is tautological, $[\Rcal\Qcal^-]+\left[\mc R\mc Q^+\right]\in \R^3(\mc R_6)$, tautology of $\left[\mc R\mc Q^+\right]$ also follows.
    
    \vskip 0.5 em
    
    We are thus left with showing tautology of $\left[\mc S_6^2\right]$. For this we will utilise the description given in \cite[Section 1]{harristheta}. Let $\mc S_{6;1}^-:=\mc S_6^-\times_{\mc M_6}\mc M_{6,1}$ and let $p:\mc C\ra \mc S_{6;1}^-$ be the universal family. Let $\Sigma\subseteq \mc C$ be the universal divisor and let $\Kscr$ be the universal theta characteristic on $\mc C$, which again exists up to passing to a $\mu_2$--gerbe. Define $\mc E:=f_*\left(\Kscr(11\Sigma)/\mc K(-11\Sigma)\right)$. As in \cite[Section 1]{harristheta}, taking residues, gives a relative quadratic form
    \[
    \mc E\otimes \mc E \ra \mc O_{\mc S_{6;1}^-}.
    \]
    Let now $\mc F_1:=f_*\left(\Kscr/\mc K(-11\Sigma)\right)$ and $\mc F_2$ be the image of $f_*\Kscr(11\Sigma)\ra \mc E$. $\mc F_1$ and $\mc F_2$ define $\mc Q$--isotropic subbundles of $\mc E$. Notice that, over each $x:=(C,p,\kappa)$, the intersection of the fibres $\mc F_1(x)\cap \mc F_2(x)$ is precisely $\H^0(C,\kappa)$. In particular, we may realise the preimage of $\mc S_6^2$ under the forgetful morphism $u:\mc S_{6;1}^-\ra\mc S_6^-$ as the locus where this intersection has rank at least $3$. Since since $\mc S_6^2\subset \Scal_6^-$ has codimension $3 = \binom{3}{2}$ (the expected one for such an orthogonal degeneracy locus) its class in $\mc S_{6;1}^-$ is given by \cite[Theorem 9.6]{orthogonalDeg} as a polynomial involving the Chern classesof $\mc F_1$ and $\mc F_2$. It is an immediate application of Grothendieck--Riemann--Roch to show that these are tautological in $\CH^\bullet\left(\mc S_{6;1}^-\right)$.

    \vskip 0.5 em

    The result now follows from the fact that, up to a non--zero rational multiple, $\left[\mc S_6^2\right]$ equals $u_*\left(u^*\left[\mc S_6^2\right]\psi_1\right)$ and $u$ preserves tautological classes.
\end{proof}

\section{The Partial Compactification of the Farkas--Verra Locus}{}\label{section: BN generla loc}

The purpose of this section is to extend the model from \cite{farkas2016Universal} and use that to show that the Chow ring of the complement, $\widetilde\Rcal_6(2,2)$, of the ramification divisor of the Prym map, $\widetilde{\Qcal}$, is generated by tautological classes. To give context to what will follow, let us recall their construction. Start with a plane sextic $\Gamma$ together with a non--split $2$--torsion point $\eta_\Gamma \in \Pic^0(\Gamma)[2]$ such that $h^0(\Gamma, \eta_\Gamma(1)) = 0$. By \cite[Theorem B]{beauville2000determinantal}, the minimal resolution of $\eta_\Gamma$ takes the form
\begin{align}\label{eq: res for eta Gamma}
0 \ra L_0^\vee(-6) \xrightarrow[]{M} L_0 \ra \eta_\Gamma \ra 0,
\end{align}
where $L_0 = \bigoplus_i \Ocal_{\PP^2}(d_i)$ and $M$ is symmetric. More precisely, one easily checks that the resolution of $\eta_\Gamma$ is
\begin{align}\label{eq: resolution eta in general}
0 \ra \Ocal_{\PP^2}(-4)^{\oplus 3}\oplus \Ocal_{\PP^2}(-3)^{\oplus m} \xrightarrow[]{M} \Ocal_{\PP^2}(-2)^{\oplus 3} \oplus \Ocal_{\PP^2}(-3)^{\oplus m} \ra \eta_\Gamma \ra 0,
\end{align}
where $m$ is the dimension of the space of linear syzygies amongst the $3$ quadratic generators. Equivalently, the dimension of:
\begin{align}\label{eq: key mult eta(2) times O(1) to eta(3)}
\Ker\left(\mu : \H^0(\Gamma, \eta_\Gamma(2)) \otimes \H^0(\PP^2, \Ocal_{\PP^2}(1)) \ra \H^0(\Gamma, \eta_\Gamma(3))\right).
\end{align}
Self--duality of $\eta_\Gamma$ then forces the matrix $M$ to be symmetrical, so that it is necessarily of the form
\[
M = \begin{pmatrix}
    A & B \\
    B^T & 0
\end{pmatrix}, \quad A \in \Mat_{3\times 3}\left(\H^0(\PP^2, \Ocal_{\PP^2}(2)\right), \, B \in \Mat_{3\times m}\left(\H^0(\PP^2, \Ocal_{\PP^2}(1))\right).
\]
An immediate consequence of \cite[Theorem B]{beauville2000determinantal} is that any resolution of the form (\ref{eq: res for eta Gamma}) induces a self--dual sheaf $\eta_\Gamma$ on a sextic $\Gamma$, thus implying that, for a general point of $\mc R_6$, the map $\mu$ is injective. A natural question to ask is which kind of $\mu$ still give rise to a geometric point of $\widetilde{\mc R}_6(2,2)$
\begin{lemma}\label{lem: m is 0 1}
    If $m = 2$, the self--dual sheaf $\eta_\Gamma$ is, modulo torsion, trivial on every component of the normalisation. For $m = 3$, the discriminant $\Gamma = \{\det M = 0\}$ is not reduced, and for $m \ge 4$, the determinant of $M$ vanishes identically.
\end{lemma}
\begin{proof}
    If $m \ge 4$, $\det M$ clearly vanishes identically, and if $m = 3$, then $\det M = (\det B)^2$, implying that $\Gamma$ is non--reeduced. Assume now that $m = 2$.

    \vskip 0.5em
    Let $\Delta^T = (\Delta_1, \Delta_2, \Delta_3)$ be the vector of signed minors of $B$, so that $B^T \Delta = 0$. Notice that the $\Delta_i$--s have no common factor, as otherwise the square of any such factor would divide $\det A = \Delta^T Q \Delta$, contradicting again the reducedness assumption.

    \vskip 0.5em
    Fix a basis $(s_i)_{i=1}^3$ of $\H^0(\Gamma, \eta_\Gamma(2))$ and let $s := (s_1, s_2, s_3)^T$. In particular, we have $B^T s = 0$. Let $P_{ij} := \beta(s_i, s_j) \in \H^0(\Gamma, \Ocal_\Gamma(4))$ which lift uniquely to quartics denoted by the same symbols $P_{ij} \in \H^0(\PP^2, \Ocal_{\PP^2}(4))$, and set $P := (P_{ij}) \in \Mat_{3\times 3}\left(\H^0(\Ocal_{\PP^2}(4))\right)$. It follows that $B^T P = 0$. Observe that the kernel of $B^T$ is generated over $\CC(x_0, x_1, x_2)$ by $\Delta$. Therefore, since the $\Delta_i$--s have no common factor, there exists a vector $u \in (\CC[x_0, x_1, x_2]_2)^3$ such that $P$ satisfies
    \[
    P = \Delta\cdot u^T.
    \]
    Symmetry implies that $\Delta_i u_j = \Delta_j u_i$ and, using again the fact that $\Delta_i$--s are coprime, there exists $c \in \CC^\times$ such that $u = c\cdot \Delta $, implying $ P = c\cdot \Delta\Delta^T$. Let $\Gamma_\alpha$ be a component of $\Gamma$, and notice that, since the $\Delta_i$--s are coprime, there exists $i_0$ such that $\Delta_{i_0}$ does not vanish identically on $\Gamma_\alpha$. There thus exists a rational section $\tau$ of $\eta_\Gamma$ such that $s_{i_0} = \Delta_{i_0} \tau$. This gives
    \[
    P_{i_0i_0} = \beta(s_{i_0}, s_{i_0}) = c\cdot\Delta_{i_0}^2 = \tau^2\cdot \Delta_{i_0}^2,
    \]
    which forces $\tau^2 = c$. We can now conclude the proof: the function field of the double cover $\widetilde\Gamma_\alpha / \Gamma_\alpha$ is given by $\CC(\widetilde\Gamma_\alpha) = \CC(\Gamma_\alpha)[\tau]/(\tau^2 - c)$, which is split.
\end{proof}

With this motivation in mind, we now describe the main objectives of this section. While the model in \cite{farkas2016Universal} is the natural way to study $\Rcal_6(2,2)$, several issue are still left to address if one wants to use it in order to study the Chow ring. Most transparently, we have to investigate the possibility of $\mu$ not being injective. As we will discuss in Subsection \ref{subsection: 2,2 and 1,1}, the model obtained for this locus bears some similarities to that of $\Rcal_5$ found in \cite{izadiContactConic}. For example, the role of their quartics in $\PP^3$ will now be taken by $((2,2),(1,1))$ complete intersections in $\PP^2\times\PP^2$.

\vskip 0.5em
Another challenge will be posed by the analysis of the singularity configurations and collisions for both the the Farkas--Verra model and the one we will use for $\dim \Ker(\mu) = 1$. This analysis has to be performed constantly keeping in mind properness of the appearing moduli maps, as this is essential for the purposes of understanding the Chow rings of the images in $\Rcal_6$. Underlying this analysis are Lemmas \ref{lem: sing dictionary P2 x P2} and \ref{lem: sing dict for ker mu = 1} providing clear dictionaries between the singularities of the $(2,2)$--divisor (respectively the K3--surface) in $\PP^2\times \PP^2$ and those of the sextic. The aim of the first part of the section is to provide a clear picture of the possible degenerations of the curves that our models are able to cover. Most remarkably, we show that any curve whose Prym variety is not special in the sense of Notation \ref{def: BN general locus} arises either through our extension of the Farkas--Verra model or through the extension of \cite{izadiContactConic} in Section \ref{section: tot tg conic locus}. The main perk of this discussion will be to show that, even when the singularities of the plane models become worse, the (strict transforms of the) $(2,2)$--threefold, respectively the K3 surface, will remain smooth.

\vskip 0.5em
Throughout this section, we assume all smooth genus $6$ curves to be non--hyperelliptic, non--trigonal, non--bielliptic, and not plane quintics.

\subsection{Some preliminaries}

We now briefly discuss some preliminaries on the partial compactification $\widetilde\Rcal_6^\BN \subset \widetilde\Rcal_6$ of the Brill--Noether general locus. The goal will be Corollary \ref{cor: del Pezzo model}. For now, we will denote by $\widetilde\Rcal_6^\BN$ the complement of the preimages under the Prym map of the following loci in $\Acal_5$: Torelli, Prym bi--elliptic abelian varieties, intermediate Jacobians of cubic threefolds, and the locus of decomposable abelian varieties. We will see as a consequence of the following lemma that we will need one further excision to have our model work.
\begin{lemma}\label{lem: prym graphs}
    Let $(C,\eta)$ be a geometric point of $\widetilde{\mc R}_6^\BN$. Then, if it lies in the boundary, it is a point of $\Delta_0^{\ram}$ lying in the locally closed boundary strata given by Prym curves with the dual Prym structure $\phi:\widetilde \Gamma\ra \Gamma$ ramified at every edge. Furthermore, denoting by $e_{i,j}$ the number of edges of $\Gamma$ between the vertices $v_i$ and $v_j$, the graph $\Gamma$ satisfies one of the following conditions.
    \begin{enumerate}[label=$\roman*)$]
        \item $\#V(\Gamma)=1$;
        \item $\#V(\Gamma)=2$, $g(v_1) = 3$, $g(v_2)=0$ and $e_{1,2}=4$;
        \item $\#V(\Gamma)=2$, $g(v_1) = 1$, $g(v_2)=0$ and $e_{1,2}=6$;
        \item $\#V(\Gamma) = 3$, $g(v_1) = 1$ and $g(v_i) = 0$ otherwise; $e_{12} = e_{13} = 3$, $e_{23} = 1$.
        \item $\#V(\Gamma)=3$, $g(v_i)=0$ for each $i$, $e_{1,2}=e_{2,3}=4$ and $e_{2,3}=0$;
        \item $\#V(\Gamma)=3$, $g(v_i)=0$ for each $i$, $e_{1,2}=4$ and $e_{1,3}=e_{2,3}=2$;
        \item $\#V(\Gamma)=4$, $g(v_i)=0$ for each $i$, $e_{1,j}=2$ for each $j>1$ and $e_{i,j}=1$ for each $1<i<j$;
        \item $\Gamma=K_5$.
    \end{enumerate}
    Moreover, if $(C,\eta)$ lies in a boundary stratum as in $ii)$, the component of algebraic genus $3$ cannot be hyperelliptic. Note that, for brevity, by $g(v_i)$ we mean the algebraic genus of the component corresponding to $v_i$, so self nodes do not appear in the edge counts.
\end{lemma}
\begin{proof}
    We first set some notation. Let $D = \st(C)$ and, for each component $D_i \subset D$, let $\gamma_i := p_a(D_i)$. For a subcurve $Y \subset C$, we denote by $\delta(Y) := \#\left(Y \cap \ol{D \setminus Y}\right)$. We also set $d_i := \sum_{j\ne i} e_{i, j}$, $E := \sum_{i < j} e_{i,j}$, and $n$ denotes the number of irreducible components of $C$. The proof proceeds by showing the following list of graph exclusions, given the excisions required in our tentative definition of $\widetilde{\mc R}_6^\BN$.
    
    \begin{enumerate}[label=$\alph*)$]
        \item $\sum_i \gamma_i + E - n + 1 = 6$, since the genus of $C$ is $6$.
        \item $d_i \equiv 0 \Mod{2}$.  This simply follows from the fact that all the nodes are nodes of ramification and, on each normalisation $D_i^\nu/D_i$, there exists an even number of branch points.
        \item $\delta(Y) \ge 4$ for all subcurves $Y \subset D$. Indeed, $\delta(Y)$ is even for the same reason as in $b)$. Moreover, if $\delta(Y) = 2$, \cite[Lemma 4.11]{Beauvilleallowable} forces the Prym variety to be decomposable. Stability implies that both components are positive dimensional.
        \item If $\#\left(Y\cap \ol{D \setminus Y}\right) = 4$, then $Y \cong \PP^1$ or $\ol{D \setminus Y} \cong \PP^1$. Indeed, let $\Ecal \subset \Acal_5$ be the closure of the locus of Prym--bielliptic curves, and set
        \[
        N_{5, 1} := \{[A, \Theta] \colon \dim \mathrm{Sing}(\Theta) \ge 1\}.
        \]
        By \cite[Theorem 4.1]{debarre1988abVarPrymSingTheta}, we have that $N_{5, 1} \setminus \left(\ol\Jcal_5\cup \Acal_5^{\mathrm{dec}}\right) = \Ecal$.
    \end{enumerate}
    Having proven these claims, the list above is a straightforward combinatorial check.
\end{proof}

The models that we will employ to compute the Chow ring will require the existence of $\mathfrak g^2_6$--s mapping each stable component of the curve birationally to a component of a plane sextic. The following lemma shows that we will need one further excision.
\begin{corollary}\label{cor: del Pezzo model}
   Let $(C,\eta)$ be a geometric point of $\widetilde{\mc R}_6^{\mathrm{BN}}$. Then, if it does not lie in the closure $\widetilde W\subseteq \widetilde{\mc R}^\BN_6$ of the locus of stable Prym curves $((C,p_1,p_2,p_3,p_4,\eta_1),(R,p))\in \mc R_{3,4}\times \mc R_{0,4}$ such that $p_1+p_2+p_3+p_4\sim K_C$, the canonical morphism realises $C$ as a divisor in $|-2K_S|$ on a del Pezzo surface $S$ of degree $5$.
\end{corollary}
\begin{proof}
    Note first that, as noted for example in \cite{muller}, the only cases requiring proof are $ii)$--$viii)$. Most will follow immediately by direct computations. As such, we decided to give the details of the proof only in $ii)$, to show why it is necessary to exclude the curves lying in $\widetilde W$, and $viii)$, to show what happens in the most degenerate case.

    \vskip 0.5em
    $ii)$ We will start by treating the generic points in this stratum. Write the curve $D$ as $C\cup_{\{p_i \sim r_i\}_{i=1}^4} R$, with $C$ smooth of genus $3$ and $R$ rational. Calling $A:=p_1+p_2+p_3+p_4$, by definition the canonical satisfies ${\omega_{D}}_{|_C}\cong \omega_C(A)$, while ${\omega_D}_{|_R}\cong \mc O_R(2)$. Let $\Pi\subseteq \PP^5$ be the plane containing the conic defined by $R$ and let $\pi:\PP^5\dashrightarrow\PP^2$ be the map defined by projecting away from $\Pi$. Now, since for degree reasons $\Pi.C=A$, the map $\pi$ sends $C$ to a canonical quartic. We now have $2$ cases. If no $3$ points of $A$ are collinear, one may map $R$ to a conic through the   $4$ points. The del Pezzo surface is then obtained by blowing up the $4$ unmarked singular points. If instead, up to relabelling, $p_1,p_2,p_3$ were collinear, let $p$ be the base point of $|K_C-p_1-p_2-p_3|$ and let $r$ be the image of $r_4$ under the map $R\ra \PP^2$ sending $r_i$ to $p_i$. Note that $p\neq p_4$ as otherwise $(D,\eta)$ would define a point of $\widetilde W$. Let $E$ be the line through $p_4$ and $r$. This splits the analysis into two more cases. Either $r=p$, and thus the sextic $\Gamma:=E\cup C\cup R$ has a triple point there, or $r\neq p$. In both cases we may blow--up $\PP^2$ at the $4$ residual points to obtain a del Pezzo surface of degree $5$. Note that, unlike in the previous case, this time the exceptional bridge connecting $p_4$ with $r_4$ will not be contracted by the plane model. Nevertheless, in all $3$ cases adjunction shows that the curve $D$ maps to a divisor of class $-2K_S$. Adjunction again shows that the image of $S$ under the anticanonical morphism contains the canonical model of $D$. When $C$ acquires some self nodes, the same argument works unchanged. 
    
    \vskip 0.5em
    
    $viii)$ Let $C = \cup_{i=1}^5 R_i$ with, for each $i\neq j$, the rational components $R_i$ and $R_j$ joined by identifying $r_{ij}\sim r_{ji}$. By definition, the canonical morphism maps $C$ to $5$ conics. Choose any one of them, say the one given by $R_5$, and let $\Pi$ be the plane containing it. Let $\pi:\PP^5\dashrightarrow \PP^2$ be the projection away from it. Since any two components meet in exactly $1$ point, $\pi$ maps $R_1\cup\dots\cup R_4$ to an arrangement of $4$ lines. Now if the $4$ points $p_{15},\dots, p_{45}$ are in general position, one may just map $R_5$ to a conic through the $4$ points and work exactly as in $ii)$ to find the del Pezzo surface. Similarly, if $3$ of the four points are collinear, we may just work as in $ii)$ to introduce a rational bridge allowing us to get a plane model. If the $4$ points are collinear, smoothing out the arrangement of $4$ lines shows that $(C,\eta)$ lies in the closure of $\widetilde W$.
\end{proof}

For the purpouses of computing the Chow ring of $\mc A_5$, this excision is not too dramatic. Indeed, we shall see in Lemma \ref{lem: Chow W} that its Chow ring is generated by the Hodge class.

\begin{notation}\label{def: BN general locus}
    In what follows, we will denote by $\mc A_5^0$ the complement in $\mc A_5$ of the closures of the following loci: jacobians, decomposable abelian varieties, interemediate jacobians of smooth cubic $3$--folds, Pryms of bi--elliptic curves and the image of the locus $\widetilde{W}$ defined in Corollary \ref{cor: del Pezzo model}. From now on, we will denote by $\widetilde{\mc R}_6^\BN$ the preimage in $\widetilde{\mc R}_6$ of $\mc A_5^0$.
\end{notation}
\begin{corollary}\label{cor: good plane models}
    There exists finite degree $5$ morphism $\mc X\ra \widetilde{\mc R}_6^{\mathrm{BN}}$ whose geometric points coincide with $\mathfrak g^2_6$ on geometric points of $\widetilde{\mc R}_6^{\mathrm{BN}}$ induced by one of the projections of the unique del Pezzo surface containing its canonical model.
\end{corollary}
\begin{proof}
    Note first that the Prym structure here only plays a role in establishing when certain quasi--stable curves are considered stable Prym curves. To get the desired statement, it is thus enough to prove it for the algebraic stack, $\mathfrak M_6^{\BN, \mathrm{qs}}$, of quasi--stable curves whose stable dual graphs match those of Lemma \ref{lem: prym graphs} and then base change to $\widetilde{\mc R}_6^{\mathrm{BN}}$.

    \vskip 0.5 em
    
    Let $C$ be any geometric point of $\mathfrak M_6^{\BN, \mathrm{qs}}$ and let $\phi_C:C\ra |\omega_C|$ be the canonical morphism. By construction, $\phi_C$ may only contract exceptional bridges. By Corollary \ref{cor: del Pezzo model}, there exists an anti--canonically embedded del Pezzo surface of degree five, $S_C\subseteq |\omega_C|$ whose minimal resolution contains (a partial stabilisation of) $C$ as a divisor in $|-2K_{S_C}|$. In particular, by projective normality, the canonical model of $C$ is a quadric section of $S_C$. One easily checks that $S_C$ is uniquely determined by $C$, see for example \cite[Section 4]{aproduSernesiSyz}. Following their reasoning, it is also clear that it works in families, giving a universal del Pezzo of degree $5$, 
    \[
    \begin{tikzcd}
        \mathscr S \arrow[dr,"s"] \arrow[r,hook,] & \PP \left(\mathfrak f_*\omega_{\mathfrak f}\right)^\vee \arrow[d, "p"] \\
        & \mathfrak M_6^{\BN, \mathrm{qs}}.
    \end{tikzcd}
    \]
    Their method gives that, exactly as in \cite{mukaig68}, denoting by $\mathfrak f:\mathfrak C\ra \mathfrak M_6^{\BN, \mathrm{qs}}$ the universal curve, we may realise $\Sscr$ as $\mc Gr(2,\mc V)\cap \PP\mc W \subseteq \PP\left(\bigwedge^2\mc V\right)$, where $\mc V:=p_*\left(\mc I_{\mathscr S/\PP \mathfrak f_*\omega_{\mathfrak f}^\vee}\right)$, while the bundle $\mc W:=\mathfrak f_*\omega_\mathfrak f\hookrightarrow \bigwedge^2\mc V$ is given by taking the linear span of $\Sscr$ under the relative Pl\"ucker embedding. Proceeding exactly as in \cite{mukaig68}, one then gets that $\mc Gr(2,\mc V^\vee)\cap \PP\mc W^\perp\ra \mathfrak M_6^{\BN,\mathrm{qs}}$ has the desired properties. Note that his argument for finiteness goes through unchanged as the singularities of the del Pezzo surface are the same.  
    \end{proof}

    \begin{remark}
        Since, by Corollary \ref{cor: good plane models}, any plane model of a geometric $(C, \eta) \in \widetilde\Rcal_6^\BN$ we are going to consider is given by contractions of $-2$ or $-1$--curves on a del Pezzo surface of degree $5$, it will at worst have points of multiplicity $3$. Furthermore, points of multiplicity $3$ can only arise as the result of the contraction of a $-2$--curve of the del Pezzo that is an exceptional component of the curve $C$. In particular, since any smoothing of $C$ in such a del Pezzo will be Gieseker--Petri special, as contracting the $-2$--curve will result in a tacnode of the plane model, no Gieseker--Petri general curve we are going to consider will have a plane model with a triple (or worse) point.
    \end{remark}

    \subsubsection{Beauville's results over DVR--s}

    Throughout this section and the next, the properness of several moduli maps will be crucial. The ones we will prove in the later parts of this section all rely on a simple extension of \cite[Theorem B]{beauville2000determinantal} to DVR--s. Recall that, over a DVR, $R$, a $R$--flat coherent sheaf $\Fcal$ on $\PP^n_R$ is \textit{arithmetically Cohen--Macaulay (ACM)} if:
    \begin{enumerate}[label=$\roman*)$]
        \item $\Fcal$ is Cohen--Macauley.
        \item $\H^i(\PP^n_R, \Fcal(j))= 0$ for $1 \le i \le r - 1$ and $j \in \ZZ$, and $\H^r(\PP^n_R, \Fcal(j))$ is $R$--torsion free for $j \in \ZZ$, where $r$ is the relative dimension of $\supp\, \Fcal$.
    \end{enumerate}
    \begin{lemma}\label{lem: beauville in families}
        Let $(R, \mfrak)$ be a DVR with residue field of characteristic different from $2$. Let $X \in |\Ocal_{\PP^n_R}(d)|$ be an integral hypersurface, flat over $R$, and $\Fcal$ be a torsion--free ACM sheaf on $X$ with an $\varepsilon$--symmetric ($\varepsilon \in \{-1, 1\}$) non--degenerate bilinear form $\Fcal \otimes \Fcal \ra \Ocal_X(d + t)$ ($t \in \ZZ$). Then there exists a resolution
        \begin{align}\label{eq: dixon resolution}
        0 \ra L_0^\vee(t) \xrightarrow[]{A} L_0 \ra \Fcal \ra 0
        \end{align}
        such that $A = \varepsilon A^T$ and $L_0 = \bigoplus_i \Ocal_{\PP^n_R}(d_i)$. Conversely, any torsion--free sheaf arising as above is ACM and admits an $\varepsilon$--symmetric bilinear form $\Fcal \otimes \Fcal \ra \Ocal_X(d + t)$.
    \end{lemma}
    \begin{proof}
        The proof of \cite[Theorem B]{beauville2000determinantal} carries over verbatim.
    \end{proof}

Let $\Ycal$ be the stack parametrising $(2,2)$--threefolds in $X$ having four possibly infinitely near singular points of type $A_1/A_2$. The following now holds:
\begin{lemma}
    Let $\Ycal_0 \subset \Ycal$ be the open substack parametrising those $(2,2)$--threefolds such that the discriminant curve for the first projection only has $(2,2)$--realisations, i.e. all sextic models satisfy $h^0(\Gamma, \eta_\Gamma(1)) = 0$ and $\mu$ is injective. The natural map $\Ycal_0 \ra \widetilde\Rcal_6^\BN \setminus (\Qcal \cup \widetilde\Rcal_6^1(2,2))$ is surjective on closed points.
\end{lemma}
\begin{proof}
    This follows immediately by combining Lemma \ref{lem: beauville in families} with the fact that, for example by projectivity of the coarse moduli space $\ol{R}_6$, any two points of $\widetilde{\mc R}_6$ are connected by an algebraic curve.
\end{proof}

\begin{remark}\label{lem: free the eta}
    Note also that, as an immediate consequence of the form of the resolution (\ref{eq: resolution eta in general}), we have that any self--dual sheaf $\eta_\Gamma$ on a plane sextic $\Gamma$ will be non--locally free at a point $p \in \Gamma$ if and only if the matrix $M$ giving the resolution has $\rk \, M \le 1$ in the case $\mu$ injective, and $\rk \, M \le 2$ in the case $\dim \Ker(\mu) = 1$.
\end{remark}
    
\subsection{The $(2,2)$ case}\label{subsection: 2,2 case}

This subsection will treat the case where the minimal resolution of $\eta_\Gamma$ is:
\begin{align}\label{eq: min res eta in (2,2) case}
0 \ra \Ocal_{\PP^2}(-4)^{\oplus 3} \xrightarrow[]{A} \Ocal_{\PP^2}(-2)^{\oplus 3} \ra \eta_\Gamma \ra 0,
\end{align}
where $A \in \Mat_{3\times3}\left(\H^0(\PP^2, \Ocal_{\PP^2}(2))\right)$ is a symmetric matrix in quadratic forms. Geometrically, if we set $Q = \{y^TA(x) y = 0\}$, then ${\pi_x}_{|_Q} : Q \ra \PP^2_x$ is a conic bundle with discriminant curve precisely $\Gamma$, the plane sextic we started with. The torsion--free sheaf $\eta_\Gamma$ is given by the relative Fano curve of lines over $\Gamma$ -- see \cite{farkas2016Universal}.

\subsubsection{Singularity dictionary}\label{subsubsec: sing dict in 2,2 case}
In our study of the Brill--Noether general locus in $\widetilde{\Rcal}_6$, one of the key steps is understanding the relationship between the singularities of $Q \in |\Ocal_X(2,2)|$  and those of the discriminant. We now record the necessary results in the case when $\mu$ is injective. Recall that this corresponds to conic bundle discriminants by (\ref{eq: min res eta in (2,2) case}).

\begin{lemma}\label{lem: Q is normal in 2,2 case}
    Let $Q = \{y^TA(x)y = 0\}$ be a $(2,2)$ divisor on $X$ and assume $Q$ did not have isolated singularities. Denote by $\Gamma = \disc\left({\pi_x}_{|_Q}\right)$. Then, either $\Gamma$ is not reduced, or there exists $a \in \PP^2_x$ such that $\{a\}\times \PP^2_y \subset \mathrm{Sing}(Q)$ and $\mult_a\Gamma \ge 3$.
\end{lemma}
\begin{proof}
    We claim that $\pi_x(\mathrm{Sing}(Q)) \subset \mathrm{Sing}(\Gamma)$. Indeed, if $p = (a, b) \in \mathrm{Sing}(Q)$, then $A(a) \cdot b = 0$ and $y^T(d_a A) y = 0$. If $\rk \, A(a) \le 1$, the adjugate matrix vanishes, and if $\rk \, A(a) = 2$, then $\mathrm{adj} \, A(a) = c\cdot yy^T$ for some $c \ne 0$. In either case,
    \[
    d_a(\det A) = \mathrm{tr}(\mathrm{adj}\, A(a)d_aA) = 0,
    \]
    proving the claim. This immediately implies, by generic smoothness, that if $\mathrm{Sing}(Q)$ contained a horisontal curve, $\Gamma$ would be non--reduced. 

    \vskip 0.5em
    Assume now that $\Gamma$ is reduced. Its singular locus
    is finite, so any irreducible curve
    $Z\subseteq\mathrm{Sing}(Q)$ is contained in a fibre
    $\{a\}\times\PP^2_y$. Since $Z\subseteq\PP(\ker A(a))$, necessarily $\rk A(a)\le1$. If $A(a)=0$, every entry of $A$ belongs to the maximal ideal $\mathfrak m_a$, so $\det A\in\mathfrak m_a^3$.

    \vskip 0.5em
    Suppose instead that $\rk A(a)=1$. Choose coordinates
    so that $A(a)=\mathrm{diag}(1,0,0)$ and write locally
    \[
        A=\begin{pmatrix}
            \alpha&\beta^T\\
            \beta&C
        \end{pmatrix},
        \qquad
        \alpha\in\mathcal O_{\PP^2_x,a}^{\times},
        \quad
        \beta\in\mathfrak m_a^{\oplus2}.
    \]
    Then $Z$ is the line $\{y_0=0\}$. For local coordinates
    $(u,v)$ centred at $a$, the singularity conditions imply
    that both quadratic forms $y^TA_u(a)y$ and $y^TA_v(a)y$
    vanish identically on this line. Consequently, every
    entry of $C$ lies in $\mathfrak m_a^2$. Therefore $\det A =\alpha\det\bigl(C-\alpha^{-1}\beta\beta^T\bigr)\in\mathfrak m_a^4$. In either case, $\mult_a\Gamma\ge3$, as required.
\end{proof}

\begin{lemma}\label{lem: Q has An sing}
    Let $Q = \{y^TA(x)y = 0\}$ be a $(2,2)$--divisor with isolated singularities. If $Q$ has a singular point $q$ which is not $A_n$, then either $\Gamma$ is non--reduced or $\pi_x(q)$ is a point of multiplicity at least $3$.
\end{lemma}
\begin{proof}
    Assume $\Gamma$ is reduced and let $a := \pi_x(q)$. Since $q$ is isolated, by the Splitting Lemma, the quadratic part of $Q$ of the local equation at $q$ has rank at most two.

    \vskip 0.5em
    Assume first $\rk \, A(a) = 2$. After a coordinate change, $Q$ is given formally around $\pi_x^{-1}(a)$ by
    \begin{align}\label{eq: eq for sing in FV case}
    z_0^2 + z_1^2 + h(u, v)z_2^2 = 0 \quad \text{at }q = (a, [0:0:1]).
    \end{align}
    Since $q\in \mathrm{Sing}(Q)$, we have that $h \in (u, v)^2$ and the previous rank bound on the quadratic part of $h$ gives $h \in (u, v)^3$. The discriminant is given by $h = 0$, whence $a$ is a point of multiplicity at least $3$ on $\Gamma$.

    \vskip 0.5em
    Assume now $\rk \, A(a) = 1$, where this time, formally, the local equation of $Q$ is
    \begin{align}\label{eq: loc eq for Q in rk 1 case over a}
    Q: \, z^2 + \alpha(u, v)s^2 + 2\beta(u,v)st + \gamma(u, v)t^2 = 0, \quad \alpha, \beta, \gamma \in (u, v).
    \end{align}
    The discriminant $\Gamma$ is then given by $\Gamma = V(\alpha\gamma - \beta^2)$. Since $q \in \mathrm{Sing}(Q)$, we have $\alpha \in (u, v)^2$. In the chart $s = 1$, the quadratic part of the equation of $Q$ is $z^2 + \alpha_2(u, v) + 2\beta_1(u, v)t = 0$, where the subscript $i$ stands for the degree $i$ part. If $\beta_1 \ne 0$, the quadratic form has rank $\ge 3$, a contradiction to the assumption on $q$. Therefore $\beta \in (u, v)^2$ giving
    \[
    \alpha\gamma - \beta^2 \in (u, v)^3,
    \]
    again obaining that $a$ is a point of multiplicity $\ge 3$ on $\Gamma$. Finally, if $A(a) = 0$, trivially $\det A \in (u, v)^3$.
\end{proof}

We are now ready to prove the singularity dictionary announced in the beginning of the section, in the conic bundle case.
\begin{lemma}\label{lem: sing dictionary P2 x P2}
Let $Q = \{y^T A(x) y = 0\}$ be a $(2, 2)$--divisor in $X$ and $\Gamma := \{\det\, A(x) = 0\}$ be reduced. Write $R_j = \{p_x \in \PP^2_x\colon \rk\, A(p_x) = j\}$ for $j = 0, 1$. The following hold:
    \begin{enumerate}[label=$\roman*)$]
        \item As sets, $\mathrm{Sing}(\Gamma) = \pi_x(\mathrm{Sing}(Q)) \cup R_1 \cup R_0$. Every point of $R_0$ has multiplicity at least $3$ on $\Gamma$.
        \item If $\rk \, A(p_x) = 2$ and $p_x \in \mathrm{Sing}(\Gamma)$, there exists a unique $p \in \pi_x^{-1}(p_x) \cap \mathrm{Sing}(Q)$. Moreover, $p_x$ is an $A_n$--singularity of $\Gamma$ if and only if $p$ is an $A_n$--singularity for $Q$.
        \item Suppose $p_x \in R_1$ and set $L := (Q_{p_x})_\mathrm{red}$. Then, $Q$ is smooth along $L$ if and only if $p_x$ is a node of $\Gamma$. If $L \nsubseteq \mathrm{Sing}(Q)$, the scheme $L \cap \mathrm{Sing}(Q)$ has length at most $2$. If $L \subset \mathrm{Sing}(Q)$, then $\mult_{p_x}\Gamma \ge 4$.
        \item If $p = (p_x, p_y) \in L \cap \mathrm{Sing}(Q)$ and $p_x \in R_1$, let $q_{2,p}$ denote the quadratic part of a local equation of $Q$. Then, $\mult_{p_x}\Gamma \ge 3$ if and only if $T_pL \subset \mathrm{rad}(q_{2, p})$, the radical of the quadratic form $q_{2, p}$. In particular, if $p$ is an $A_n$-singularity with $n\ge2$, then $\Gamma$ has multiplicity at least three at $p_x$ if and only if the tangent direction of $L$ at $p$ is the vertex of the projectivised tangent cone of $Q$ at $p$.
        \item If $\{p_1, p_2\} = \pi_x^{-1}(p_x) \cap Q$ are the singularities over $p_x$, such that $p_i$ is of type $A_{n_i}$, then $p_x$ is a singularity of $\Gamma$ of type $A_{n_1 + n_2 + 1}$.
        \item If $p = (p_x, p_y) \in \mathrm{Sing}(Q)$ is a $D$ or $E$--singularity, then $\mult_{p_x}\Gamma \ge 3$.
        \item Suppose $p_x \in R_1$ and $\mult_{p_x}\Gamma = 2$. After a formal change of coordinates and linear changes in the fibres preserving $\pi_x$, the equations are:
        \[
        Q : z^2 + v^rs^2 + 2ust + v^kt^2 = 0, \quad \Gamma: v^{r + k}- u^2 = 0, \, r, k \ge 1.
        \]
        In particular:
        \begin{enumerate}
            \item If $Q$ is smooth over $p_x$, then $\Gamma$ has an $A_1$--singularity at $p_x$.
            \item If $Q$ has one $A_n$--singularity over $p_x$, then $\Gamma$ has an $A_{n + 1}$--singularity at $p_x$.
            \item If $Q$ has two distinct singularities of type $A_{n_1}$ and $A_{n_2}$, then $\Gamma$ has a singularity of type $A_{n_1 + n_2 + 1}$.
        \end{enumerate}
    \end{enumerate}
\end{lemma}
\begin{proof}
    By the previous computation with the adjugate matrix and (\ref{eq: eq for sing in FV case}), $i)$ and $ii)$ follow.

    \vskip 0.5em
    We next tackle $iii)$. Since $\rk \, A(p_x) = 1$, take the local equation of $Q$ to be given by (\ref{eq: loc eq for Q in rk 1 case over a}). Restricting to $L =\{u = v = z = 0\} \cong \PP^1$ makes all the equations vanish, except for
    \begin{align}\label{eq: key pencil for pf}
    \begin{split}&\alpha_u(p_x)s^2+2\beta_u(p_x)st+\gamma_u(p_x)t^2,\\
    &\alpha_v(p_x)s^2+2\beta_v(p_x)st+\gamma_v(p_x)t^2.
    \end{split}
    \end{align}
    The common zero scheme has length at most $2$ unless both vanish identically. If they both vanish identically, then $\alpha, \beta, \gamma \in \mfrak_{p_x}^2$, giving $\Delta = \alpha\gamma - \beta^2 \in \mfrak_{p_x}^4$. For the smoothness part, let
    \[
    B_1(u, v) = \begin{pmatrix}
        \alpha_1 & \beta_1 \\
        \beta_1 & \gamma_1
    \end{pmatrix}, \quad \Delta_2 := \alpha\gamma_1 - \beta_1^2.
    \]
    We must show that $q_u, q_v$ have no common zero if and only if $\Delta_2$ has two distinct linear factors (i.e. $p_x$ is a node).

    \vskip 0.5em
    If $q_u, q_v$ have a common zero, we may assume it to be $[1:0]$ whence $\alpha_1 = 0$, giving $\Delta_2 = -\beta_1^2$. Thus $p_x$ is not a node. Conversely, if an element of the pencil (\ref{eq: key pencil for pf}) has a double root, let $S$ be the matrix representing the root. Write, after a coordinate change,
    \[
    S= \begin{pmatrix}
        1 & 0\\
        0 & 0
    \end{pmatrix}, \quad T = \begin{pmatrix}
        a & b\\
        b & c
    \end{pmatrix}.
    \]
    The discriminant of a member of the pencil is then $\det(S + \lambda T) = c\lambda + (ac - b^2)\lambda^2$, which has a repeated root at $\lambda = 0$ if and only if $c = 0$. Hence, the two quadratic forms represented by $S$ and $T$ both vanish at $[0:1]$.
    
    \vskip 0.5em
    For $iv)$, take $p_x = [0:1:0]$ in the chart $s = 1$. It follows that $\alpha_1 = 0$ and $\Delta_2 = -\beta_1^2$, $q_{2, p} = z^2 + \alpha_2(u, v) + 2\beta_1(u, v)t$. The generator of $T_pL$ is $\partial_t$, and clearly $\partial_t \in \mathrm{rad}(q_{2, p})$ if and only if $\beta_1 = 0$. On the other hand, $\mult_a\Gamma \ge 3 \iff \Delta_2 = 0 \iff \beta_1 = 0$, proving the equivalence. As for the last assertion, an $A_n$ singularity has the quadratic form of rank $3$ and one dimensional radical, with the vertex of the projectivised tangent cone given by the projectivisation of the radical.

    \vskip 0.5em
    Statement $v)$ will follow from $vii)$ and statement $vi)$ immediately follows from (\ref{eq: eq for sing in FV case}) and (\ref{eq: loc eq for Q in rk 1 case over a}).

    \vskip 0.5em
    Statement $vii)$ is a standard local coordinate change computation, starting from the local expression found in (\ref{eq: loc eq for Q in rk 1 case over a}).
\end{proof}

\subsubsection{Useful simplifications}\label{useful exclusions in 2,2 case}

We now set out to exclude the singularity configurations which yield genus $6$ Prym curves lying in excised loci.

\begin{remark}\label{rmk: reduce to three collin sing}
    Note that, if $\Gamma$ has an $A_3$ singularity, projection from that point is Petri special, and there exists a different $\gfrak^2_6$ on $C$ such that the plane model is a nodal sextic for which there exists $\ell \in (\PP^2)^\vee$ having $\deg(\ell \cap \mathrm{Sing}(\Gamma)) = 3$ (see \cite[Lemma 3.5]{castorGabi}).
\end{remark}

\begin{lemma}\label{lem: Justification second fibre II}
    Let $Q = \{y^TA(x)y = 0\}$ be a $(2,2)$--divisor in $X$, and assume that it has only $4$ double points as singularities and that the image of $\mathrm{Sing}(Q)$ under the second projection consists of exactly $4$ points. Then the image of $\mathrm{Sing}(Q)$ under the second projection still spans $\PP^2_y$.
\end{lemma}
\begin{proof}
    Let $S:=\mathrm{Sing}(Q)$ taken with the reduced scheme structure and assume by contradiction that the image under the second projection, $\pi_y$, of $S$ did not span $\PP^2$. Let $\ell\subseteq \PP^2$ be a line containing $\pi_y(S)$ and let $P:=\PP^2\times \ell$. Up to $\PGL(3)$, we may assume $\ell=V(y_0)$. Since the $4$ points project to a frame of $\PP^2$ and under the second projection no two of them coincide, they impose independent conditions on the $(1,1)$ forms of $P$ so that $h^0(P,\mc I_S(1,1))=2$. Furthermore, one easily checks that, choosing two independent such forms $f_1,f_2$, the scheme they define is a smooth curve $Z$ of genus $0$ and degree $2$. By construction, calling $\xi_i$ the hyperplane section of the $i$--th factor of $P$, the class of $Z$ is $\xi_1^2+2\xi_1\xi_2$. In particular $[Q\cap P]\cdot [Z]=6$. Since $Z$ contains $4$ singular points of $Q$, this implies that $Z\subseteq Q\cap P$. Calling $F$ the $(2,2)$ form on $\PP^2\times \PP^2$ such that $Q=V(F)$, we get 
    \[
    G:=F(x,0,y_1,y_2)=\alpha(x,y_1,y_2)f_1+\beta(x,y_1,y_2)f_2.
    \]
    The identity $d_sG=0$ for each $s\in S$ combined with smoothness of $Z$ then forces $\alpha$ and $\beta$ to also vanish on $S$. In turn, for degree reasons, this forces them to be linear combinations of $f_1$ and $f_2$. Writing $F$ as $G+y_0H$, this shows that $V(f_1,f_2,H,y_0)\subseteq S$. The result now follows by noting that the scheme on the left has degree $5$.
\end{proof}
\begin{lemma}\label{lem: exclude the case points in the same fibre of pi x}
    Let $Q \in |\Ocal_X(2,2)|$ be singular at $p_1 = (a, b_1)$ and $p_2 = (a, b_2)$ with $A_1$ singularity type at both of them. Assume that if $Q = \{y^T A(x) y = 0\} = \{x^T B(y) x = 0\}$, then $\rk \, B(b_1), \rk\, B(b_2) = 2$. Then, there exists a birational transformation $\Phi : X \dashrightarrow X$ such that $\Phi(p_2)$ is an $A_3$--singularity of $\Phi(Q)$.
\end{lemma}
\begin{proof}
    We construct $\Phi$ explicitly. We can assume $a = b_1 = [1:0:0]$ and $b_2 = [0:1:0]$. The fibre of $Q$ over $a$ is a double line, has $Q(a, y) = y_2^2$, up to scaling. Moreover, by assumption, we can also take $Q(x, b_1) = x_1 x_2$. In other words,
    \[
    Q(x, y) =x_1x_2y_0^2 + y_0(x_1L + x_2M) + R,
    \]
    where $L= r_1(x) y_1 + r_2(x)y_2$, $M = m_1(x)y_1 + m_2(x)y_2$ for some linear forms $r_i$ and $m_j$, $R = R(x;y_1, y_2)$ is quadratic in $x$ and $(y_1, y_2)$, and satisfies $R(a; y_1, y_2) = y_2^2$. The point now is to change the equation of the fibre, $y_2^2 = 0$, into $y_2^2 - L(a;y_1, y_2)M(a; y_1, y_2) = 0$, which consists of two lines. The birational transformation of interest is
    \begin{align}\label{eq: key birat trf}
    \Phi(x, y) = (x, [x_1y_0 + M(x; y_1, y_2): x_1y_1: x_1y_2]).
    \end{align}
    Let
    \[
    Q' := x_1x_2Y_0^2 + Y_0(x_1L - x_2M) + R - LM = Y^T A'(x) Y,
    \]
    and notice that $Q'(\Phi(x, y)) = x_1^2Q(x, y)$. Moreover, we compute that
    \[
    \nabla_YQ'(a, Y) = \begin{pmatrix}
        0 \\
        2A'(a)\cdot Y
    \end{pmatrix},
    \]
    and this is $0$ if and only if $Y_1 = Y_2 = 0$, forcing the singularity to be $(a, [1:0:0])$. We can now conclude by Lemma \ref{lem: sing dictionary P2 x P2} that $(q, [1:0:0])$ is an $A_3$, keeping in mind that the discriminant curve $\Gamma = \Zcal(\det\, A) = \Zcal(\det\, A')$ is unchanged.
\end{proof}
\begin{remark}\label{rmk: same prym under birat trf of P2 x P2}
    The birational transformation $\Phi$ induces a bijection between the lines of $Q$ and $Q'$ over $\Gamma$. As such, the Prym structures are also the same.
\end{remark}

\begin{lemma}\label{lem: Justification second fibre I}
    Let $p_i = (a_i, b) \in X$ for $i =1, 2$ and let $Q \in |\Ocal_X(2,2)|$ be a $(2,2)$--threefold nodal at $p_1$ and $p_2$, and $Q$ is nodal at two other general points $p_3, p_4$. Denote by $\Gamma = \disc\left(\pi_{x|_Q}\right)$ the discriminant curve. Assume that the Farkas--Verra construction yields a non--split double cover. Then $\Gamma$ possesses a different reflexive torsion--free sheaf $\eta_\Gamma'$ having $h^0(\Gamma, \eta_\Gamma'(1)) \ge 1$. Moreover, the induced Prym structures on the normalisation are the same.
\end{lemma}
\begin{proof}
    Up to $\PGL(3)$, we may assume that this point is $b =[1:0:0]$. Let $F:=y^TA(x)y$ where $A(x) = \left(a_{ij}(x)\right)_{i,j = 0}^2$. The fact that there are two singular points in the same fibre of the second projection implies that $a_{00}$ is a square. Now, if $a_{00}=0$, then we may define a section $\Gamma\ra Q\ |\ p\mapsto (p,[1:0:0])$. Since we are assuming the generic rank of $A$ to be $3$, at a general point of $x\in \Gamma$ we have $(a_{01},a_{1,0})(x)\neq \boldsymbol{0}$. In turn this implies that $(x,[1:0:0])$ is not a singular point of $Q_x$ for a general $x\in \Gamma$. In particular this gives us a section $\Gamma\ra \widetilde \Gamma$ which implies that $\widetilde C\ra C$ is a trivial cover, contrary to our assumptions. Up to $\PGL(3)$, we may hence assume that $a_{00}=x_0^2$. 

    \vskip 0.5 em

    Note now that, since $d_{p_i}F=0$ for each $i=1,2$, we have that $a_{01},a_{10}$ vanish at $b_1$ and $b_2$. In particular, after a linear change in the $y$--coordinates, we may assume $a_{13}=x_0\alpha$ for some linear form $\alpha$. With this notation we then have
    \[
    F=x_0^2y_0^2+2a_{01}y_0y_1+2\alpha x_0 y_0y_2+a_{11}y_1^2+2a_{12}y_1y_2+a_{22}y_2^2=
    \]
    \[
    = \left(x_0y_0+\frac{a_{01}}{x_0}y_1+\alpha y_2\right)^2+\left(a_{11}-\frac{a_{01}^2}{x_0^2}\right)y_1^2+2\left(a_{12}-\frac{\alpha a_{01}}{x_0}\right)y_1y_2+\left(a_{22}-\alpha^2\right)y_2^2.
    \]
    Let $a'_{11}:=\left(a_{11}-\frac{a_{01}^2}{x_0^2}\right)$, $a'_{12}=\left(a_{12}-\frac{\alpha a_{01}}{x_0}\right)$ and $a_{22}':=a_{22}-\alpha^2$. Over $D(x_0)\times \PP^2$ we may then change the $y$--variables so that $\det(A(x))=x_0^2\left(a_{11}'a_{22}'-{a'_{12}}^2\right)$. Setting $a_{22}'=0$ yields $\det(A(x))=-\left(x_0a_{12}'\right)^2$ which implies that $V(a_{22}')$ is a totally tangent conic to $C$. Note also that, over $D(x_0a'_{22})$, changing coordinates to $u:=x_0y_0+\frac{a_{01}}{x_0}y_1+\alpha y_2$, we get
    \[
    F_{|_\Gamma}=u^2+a'_{22}\left[y_2+\frac{a'_{12}}{a'_{22}}y_1\right]^2.
    \]
    In turn this implies that the cover $\widetilde \Gamma\ra \Gamma$ is given by the roots of $a'_{22}$, finishing the proof.
\end{proof}

\begin{remark}\label{rmk: key remark for exclusions of special config}
    The previous lemma is actually enough to exclude the possibility $\pi_y(p_1) = \pi_y(p_2)$ whenever the discriminant curve defines an allowable cover. Indeed, since any generic point of the locus where $\pi_y(p_1) = \pi_y(p_2)$ is mapped to the closed substack $\widetilde{\mc Q}\subseteq \widetilde{\mc R}_6$, the same will be true of any point satisfying that condition. This remark will carry over verbatim to the other exclusions achieved so far, namely Lemma \ref{lem: exclude the case points in the same fibre of pi x} and Lemma \ref{lem: Justification second fibre II}.
\end{remark}

\subsubsection{Gieseker--Petri general curves}\label{subsubsec: gp general curves in (2,2)}

Denote by $\Rcal_6^0(2,2)$ the open substack of $\widetilde\Rcal_6$ parametrising Prym curves whose every sextic plane model is given by the discriminant of a $(2,2)$--divisor. The purpose at hand is to show that all classes supported on $\Rcal^0_6(2,2)$ are tautological. We proceed with the proof in two steps:
\begin{enumerate}[label=$\roman*)$]
    \item Address Gieseker--Petri general Prym curves. In this situation, we allow the sextics to acquire more singularities which are all assumed to come from nodes of ramification. This locus is denoted by $\Rcal^0 \subset \Rcal_6^0(2,2)$.
    \item The Gieseker--Petri special locus: Since, for the purposes of the Chow ring $\Acal_5$, it is sufficient to treat smooth Gieseker--Petri special Prym curves, we assume throughout this analysis that the plane sextics have total $\delta$--invariant $4$. Let $\Rcal^1 \subset \Rcal_6^0(2,2)$ denote the corresponding closed substack.
\end{enumerate}

Let us proceed with step $i)$. Let $V\subseteq \left(\PP^2\right)^4$ be the open subscheme parametrising those $\underline y$ such that $y_i\neq y_j$ for each $i\neq j$ and the $y_i$--s span $\PP^2$.
Let $\left\{e_i\right\}_{i=1}^4$ be a (fixed!) projective basis and let for each $i=1,2,3,4$
\[
    \sigma_i:V\hookrightarrow \PP^2\times \PP^2_V\ |\ \underline{y}\mapsto (e_i,y_i).
\]
Denoting their images by $\Sigma_i$, let $\epsilon:S_V\ra \PP^2\times\PP^2_V:=X_V$ be the blow--up of $\PP^2\times \PP^2_V$ at $\Sigma_1,\dots,\Sigma_4$ and let $\mc L:=\left(\epsilon^*\mc O_{X_V}(2,2)\right)(-2E_1-\dots-2E_4)$, where the $E_i$--s denote the exceptional divisors. Denoting by $\pi:S_V\ra V$ the projection, we define $\mc X_V^{\dagger}\ra V$ to be $\PP\pi_*\mc L\ra V$.
Since $\pi$ is flat and proper, Cohomology and Base Change guarantees that $\pi_*\mc L$ is locally free of rank 16.
Define now $\mc U^\dagger_V\subseteq \mc X^\dagger_V$ to be the open subscheme parametrising smooth divisors in the linear system and let $\mc U$ and $\mc X$ be the quotients of $\mc U^\dagger_V$, resp. $\mc X^\dagger_V$, by the action of $\mathfrak S_4\times \PGL(3)$ on $V$.

\begin{lemma}\label{lem: computation chow for gp gen locus}
    Keeping the above notation, we have a surjective morphism
    \[   \QQ[h]/(h^2)\twoheadrightarrow\CH^\bullet\left(\mc U\right).
    \]
\end{lemma}
\begin{proof}
    As usual it will be sufficient to establish the theorem for the quotient $\mathscr U$  of $\mc U_V^\dagger$ by $\SL(3)$.

    \vskip 0.5 em
    Since, as noted in \cite{edidinGrahm}, $\CH^\bullet(\BSL(3))\cong \QQ[c_2,c_3]$. Denoting by $\mc V$ the universal rank $3$ bundle on $\BSL(3)$, we may identify $\left[\PP^2/\SL(3)\right]$ with $\PP\mc V$. The Equivariant Projective Bundle Theorem then readily gives
    \[  \CH^\bullet(\left[(\PP^2)^4/\SL(3)\right])\cong \frac{\QQ[h_1,h_2,h_3,h_4,c_2,c_3]}{(h_i^3+c_2h_i-c_3\ |\ i=1,2,3,4)}.
    \]
    Excising the diagonals introduces the relations $h_i^2+h_ih_j+h_j^2+c_2=0$, while excising the locus parametrising collinear points gives $\sum_{i<j}h_ih_j=c_2$. In particular we we need only $h_1,h_2,h_3$ and $h_4$ as generators.
    
    \vskip 0.5 em
    
    The Chow ring of the quotient by $\mathfrak S_4$ is then generated by the elementary symmetric symmetric polynomials in $h_1,h_2,h_3$ and $h_4$. Calling $h:=h_1+h_2+h_3+h_4$, one easily checks that the above relations are sufficient to express each elementary symmetric polynomial of degree $\geq 2$ using $h$ and that the above relations give $c_2=-3h^2$, $c_3\in \QQ\cdot h^3$. We thus have an epimorphism
    \[
    \QQ[h]\twoheadrightarrow \CH^\bullet\left(\left[\frac{V}{\mathfrak S_4\times \SL(3)}\right]\right).
    \]
    Note now that since $\pi_*\mc M$ is clearly $\mathfrak S_4\times \SL(3)$--invariant, it descends to a vector bundle $\mc E$ on $\left[{V}/{(\mathfrak S_4\times \SL(3))}\right]$ such that $\mc X=\PP\mc E$. The Equivariant Projective Bundle Theorem gives a surjective morphism $\QQ[\zeta,h]\twoheadrightarrow\CH^\bullet(\mc X)$ where $\zeta$ is the hyperplane section. 
    
    \vskip 0.5 em
    
    Let now $B:=\left[V/\SL(3)\right]$ and let $P:=\PP^2\times \PP\mc V$. Note that, by construction, the $4$ sections $V\hookrightarrow \PP^2\times \PP^2_V$ mapping $\underline y$ to $(e_i,y_i,\underline y)$ descend to give sections $\sigma_i:B\hookrightarrow P$. Define now $\epsilon:S_B\ra P$ to be the blow--up of $P$ at the images of these $4$ sections and let $\pi:S_B\ra B$ be the composition. Define $\mc E:=\pi_*\left(\epsilon^*\mc O(2,2)(-2E_1-\dots -2E_4)\right)$. By construction, $\mc X:=\PP\mc E$. Define now $\mc S:=S_B\times_B\mc X$ and let $\mc Q\hookrightarrow \mc S$ be the universal divisor over $\mc X$. By definition, $\mc Q$ is given by the vanishing locus of a section $s$ of $\mc L:=p_1^*\left(\epsilon^*\mc O(2,2)(-2E_1-\dots -2E_4)\right)\otimes p_2^*\mc O_{\mc X}(1)$.

    \vskip 0.5 em

    Consider now the relative jet sequence
    \[
    0\ra \Omega_{\mc S/\mc X}\otimes \mc L\ra J^1_{\mc S/\mc X}(\mc L)\ra \mc L\ra 0.
    \]
    By definition, the fibres over a geometric point $x\in \mc X$ of $\mc Spec(\mc Sym^\bullet(J^1_{\mc S/\mc X}(\mc L)^\vee))$ are given by $(u,s_x(u),\nabla_u(s_x))$. In particular, since by definition the fibres of $\mc Q$ over $\mc U$ are non--singular, over $\mc U$ we have a nowhere vanishing section of  $J^1_{\mc S/\mc X}(\mc L)$. In particular, we have an exact sequence of locally free sheaves
    \[
    0\ra \mc O_{\mc S_{\mc U}}\ra J^1_{\mc S/\mc X}(\mc L)_{|_\mc U}\ra \Fscr\ra 0.
    \]
    Thus, over $\mc U$, we have $c_5(J^1_{\mc S/\mc X}(\mc L))=0$. Therefore, denoting by $\zeta_1:=c_1(\mc O(1,0))$, in the Chow ring of $\mc U$ we have the following relations
    \[
    p_{2,*}\left(c_5\left(J^1_{\mc S/\mc X}(\mc L)\right)\right)=0, \qquad p_{2,*}\left(c_5\left(J^1_{\mc S/\mc X}(\mc L)\right)p_1^*\epsilon^*\zeta_1\right)=0.
    \]
    We will show that the two relations above allow us to prove that $h^2=0$. By definition each square in the following diagrams commutes
    \[
    \begin{tikzcd}
        \mc S \arrow[r,"p_2"] \arrow[d,"p_1"] \arrow[dr,phantom, "\square"] &  \mc X \arrow[d,"q"]\\
        S_B \arrow[r,"\pi"] \arrow[d,"\epsilon"] & B\\
        \PP^2\times \PP\mc V  \arrow[r,"\pi_1"] & \PP\mc V \arrow[u,"\pi_2"']
    \end{tikzcd}
    \qquad
    \begin{tikzcd}
        \PP\mc N_{\Sigma_i} \arrow[d,"g"] \arrow[r,hook,"j"] \arrow[dr,phantom, "\square"] & S_B \arrow[d,"\epsilon"]\\
        \Sigma_i \arrow[r,"\iota"] & \PP^2\times \PP\mc V.
    \end{tikzcd}
    \]
    Denoting by $\zeta$ the hyperplane class of $\mc X$ and by $\zeta_2:=c_1(\mc O_{\PP^2\times \PP\mc V}(0,1))$, we also have 
    \[
    c_1(\mc L)=2p_1^*\left[\epsilon^*\left(\zeta_1+\zeta_2\right)-\sum_{i=1}^4\left[E_i\right]\right]+p_2^*\zeta\ \text{ and }\
    c_5(J^1_{\mc S/\mc X}(\mc L))=\sum_{i=0}^4p_1^*c_i(\Omega_{S_B/B})c_1(\mc L)^{5-i}.
    \]
    In particular, using the above diagrams and denoting $\sum_{\ell=1}^4\left[E_\ell\right]$ by $e$, the first relation becomes
    
    \begin{equation}\label{relation1}
        \sum_{i=0}^4\sum_{j=0}^{5-i}\binom{5-i}{j}2^j\zeta^{5-i-j}q^*\pi_*\left[c_i(\Omega_{S_B/B})\sum_{k=0}^j(-1)^{j-k}\binom{j}{k}\epsilon^*(\zeta_1+\zeta_2)^ke^{j-k}\right]=0.
    \end{equation}
    Now, for dimension reasons, the only terms in the above sum that survive have indices $i+j\geq 4$. Thus we need only compute the following quantities
    \[
    n_i:=\sum_{i=0}^4\pi_*\left[c_i(\Omega_{S_B/B})\sum_{k=0}^{4-i}(-1)^{4-i-k}\binom{4-i}{k}\epsilon^*(\zeta_1+\zeta_2)^ke^{4-i-k}\right],
    \]
    \[ 
    b_i:=\sum_{i=0}^4\pi_*\left[c_i(\Omega_{S_B/B})\sum_{k=0}^{5-i}(-1)^{5-i-k}\binom{5-i}{k}\epsilon^*(\zeta_1+\zeta_2)^ke^{5-i-k}\right].
    \]
    \cite[Theorem 15.4]{fulton} now gives 
    \begin{equation}\label{kahler blow--up}
        c(\Omega_{S_B/B}^\vee)=\epsilon^*c(\Omega_{\PP^2\times \PP\mc V/B}^\vee)+j_*\left[\sum_{i=1}^4\frac{\alpha_i}{\xi_i}\right],
    \end{equation}
    where $\alpha_i:=\left[\sum_{j=0}^4g^*c_{4-j}(\mc N_{\Sigma_i/\PP^2\times \PP\mc V})\right]-(1-\xi_i)\sum_{j=0}^4(1+\xi_i)^jg^*c_{4-j}(\mc N_{\Sigma_i/\PP^2\times \PP\mc V})$ and $\xi_i$ is defined to be $c_1(\mc O_{\PP\mc N_{\Sigma_i/\PP^2\times \PP\mc V}}(1))$.

    \vskip 0.5 em
    
    Euler's formula gives $c(\Omega_{\PP^2\times \PP\mc V/B})=c(\mc V\otimes \mc O_{\PP\mc V}(-1))\left(1-\zeta_1\right)^3$. Using $c_3=c_2\zeta_2+\zeta_2^3$ we get
    \[
        c(\Omega_{S_B/B}^\vee)=\epsilon^*\left(1+3\zeta_2+c_2+3\zeta_2^2\right)\left(1+\zeta_1\right)^3+\sum_{i=1}^4j_*\left[\frac{\alpha_i}{\xi_i}\right],
    \]
    where $\zeta_2:=\epsilon^*p_2^*c_1(\mc O_{\PP\mc V}(1))$. Since $\mc N_{\Sigma_i/\PP^2\times \PP\mc V}\cong \sigma_i^*\Omega_{\PP^2\times \PP\mc V/B}^\vee\cong \mc O_B^{\oplus 2}\oplus \sigma_i^*\Omega_{\PP\mc V/B}$, we have that $c_j\left(\mc N_{\Sigma_i/\PP^2\times \PP\mc V}\right)=0$ for each $j>2$ and 
    \[
    j_*g^*c_j(\mc N_{\Sigma_i/\PP^2\times \PP\mc V})=\left[E_i\right]\epsilon^*\left((-1)^jc_j(\Omega_{\PP^2\times \PP\mc V/B})\right).
    \]
    Substituting these formulas into $(\ref{relation1})$ and using the fact that $\epsilon_*e^j=0$ for each $j\leq 3$, we get by direct computation that 
    \[
    (n_0, n_1, n_2, n_3, n_4) = (2,-6,16,-26,21)
    \]
    We also compute
    \[
    (b_0,b_1,b_2,b_3,b_4)=(-2,6,-6,2,0)h.
    \]
    The first relation thus becomes $77\zeta-8h = 0$.

    \vskip 0.5 em

    In precisely the same fashion, one computes that the second relation is 
    \[
    87\zeta^2-16c_2=\frac{87\cdot 64}{77^2}h^2+48h^2=\frac{290160}{5929}h^2,
    \]
    therefore giving the desired presentation of the Chow ring. 
\end{proof}

\begin{proposition}\label{prop: Ucal proper onto image}
    The morphism $\varphi : \Ucal \ra \Rcal^0$ is proper and surjective.
\end{proposition}
\begin{proof}
    Surjectivity follows by definition. As for properness, since both stacks are separated, we are left to prove only that $\Ucal\ra \Rcal^0$ is universally closed, and this we show using the Valuative Criterion. Let $R$ be a DVR with fraction field $K$, and consider the following diagram:
    \begin{align}\label{eq: diagram for proper over P6 gen}
    \begin{tikzcd}[ampersand replacement=\&]
	{\Spec(K)} \& \Ucal^{\mathrm{sm}} \\
	{\Spec(R)} \& {\Rcal^0,}
	\arrow[from=1-1, to=1-2]
	\arrow[from=1-1, to=2-1]
	\arrow[from=1-2, to=2-2]
	\arrow["h", from=2-1, to=2-2]
    \arrow["g", from=1-1, to=1-2]
    \end{tikzcd}
    \end{align}
    where $\Ucal^{\mathrm{sm}} \subset \Ucal$ is the dense open locus of total $\delta$--invariant $4$ curves. By \cite[Tag 0CQM]{stacks-project}, it suffices to check existence of lifts $\Spec(R) \ra \Ucal$ from the diagram above, since all stacks involved are separated. By \textit{fppf} descent of properness, we may assume that $R$ is complete and pass to any finite extension of $K$. The morphism $h$ corresponds to a family $f : (\Ccal_R, \widetilde\Ccal_R) \ra \Spec(R)$ with $\widetilde \Ccal_R/\Ccal_R$ allowable double cover such that by assumption all fibres are Gieseker--Petri general, and the generic fibre is smooth. The morphism $g$ corresponds to a $(2,2)$--hypersurface $Q_K \in |\Ocal_{X_K}(2,2)|$ which has exactly four $A_1/A_2$--singularities $p_1, \dots, p_4$. By Corollary \ref{cor: del Pezzo model} there exists a birational morphism $\nu_R : \Ccal_R \ra \PP^2_R$ such the following diagram is Cartesian:
    \[
    \begin{tikzcd}
	{\Ccal_K} & {\Gamma_K \subset \PP^2_K} \\
	{\Ccal_R} & {\Gamma_R\subset \PP^2_R}
	\arrow[from=1-1, to=1-2]
	\arrow[from=1-1, to=2-1]
	\arrow["\lrcorner"{anchor=center, pos=0.125}, draw=none, from=1-1, to=2-2]
	\arrow[from=1-2, to=2-2]
	\arrow[from=2-1, to=2-2]
    \end{tikzcd}
    \]
    Since the generic fibre of $\Ccal_R$ is smooth, it follows that $\Ccal_R$ is irreducible. By Lemma \ref{lem: beauville in families}, we obtain a $(2,2)$--threefold $Q_R \in |\Ocal_{X_R}(2,2)|$ which gives the lift for $h$. Indeed, if in the special fibre the splitting type in the resolution (\ref{eq: dixon resolution}) were different, by definition it would be a point of $\widetilde{\mc R}^1(2,2)$, which is excised from $\mc R^0$. This provides the existence of the desired extension $\Spec(R) \ra \Ucal$.
\end{proof}

\subsubsection{Gieseker--Petri special locus: generic case}\label{subsub: gp special in (2,2)}

Since for the purpose of studying the Chow ring of $\Acal_5$ we will only need to understand Gieseker--Petri special curves lying in the ramification divisor $\mc Q$, we are now free to assume that the total $\delta$--invariant of our plane sextics is $4$.

\vskip 0.5em
When it comes to the $(2,2)$ models, there are two possibilities to consider. For the first, fix $a_1 = [0:1:0], \, a_2 = [0:0:1]$, $a_3 = [0:1:1]$, and $a_4= [1:0:0]$, i.e. $a_1, a_2, a_3$ are collinear, and, in $\PP^2_y$, fix the points $b_1 = [1:0:0], \, b_2 = [0:1:0]$, $b_3 = [0:0:1]$, and $b_4= [1:1:1]$, i.e. $b_1, b_2, b_3, b_4$ are in linear general position, and set $p_i = (a_i, b_i)$. Let $\epsilon : \widehat X := \Bl_{\{p_i\}_{i=1}^4}(X) \ra X$ be the blow-up. Denote by $\Ucal^{\dagger,+} \subset |\epsilon^*\Ocal_{X}(2, 2)(-2E_1 - \dots - 2E_4)|$ the locus of smooth divisors and $\Ucal^+ := \Ucal^{\dagger, +}/\GG_m$, where $\GG_m$ acts by multiplication on the first coordinate of the first factor.

\vskip 0.5em
For the next possibility, we let $p_i' = (a_i, a_i)$ and let $\epsilon' : \widehat X' := \Bl_{\{p_i'\}_{i=1}^4}(X) \ra X$ be the blow--up. Let $\Ucal^{\dagger, -} \subset |\epsilon'^*\Ocal_X(2,2)(-2E_1' - \dots - 2E_4')|$ be the locus of smooth divisors. We denote by $\Ucal^- := \Ucal^{\dagger, -}/\GG_m \times \GG_m$, where each $\GG_m$ acts by multiplication on the first coordinate of the first and second factor respectively. Denote by $\Rcal^{0, \pm} \subset \Rcal_6$ the images of $\Ucal^\pm$ under the natural maps.
\begin{lemma}
    The morphisms $\Ucal^\pm \ra \Rcal^{0, \pm}$ are proper and surjective.
\end{lemma}
\begin{proof}
    The proof is identical to Lemma \ref{prop: Ucal proper onto image}.
\end{proof}

\begin{remark}
    Note that, for example by \cite[Theorem 0.4]{farkas2014singThetaDiv}, $\Rcal^{0,+}=\Rcal^{0,-}$. In what follows we will hence only need to work with $\mc U^-$.
\end{remark}

\vskip 0.5em
We next address the Chow rings of $\Ucal^-$. Compared to Lemma \ref{lem: computation chow for gp gen locus}, the proofs are now simpler since we have fully excised the boundary of the Gieseker--Petri locus.
\begin{proposition}\label{prop: chow ring of U -}
    There exist a surjections $\QQ[\lambda] \twoheadrightarrow \CH^\bullet(\Ucal^-)$.
\end{proposition}
\begin{proof}
    Let $\Tcal_1, \Tcal_2 \ra\B \GG_m^2$ be the tautological line bundles bundles corresponding to the 2 characters of $\GG_m^2$ and set $t_i := c_1(\Tcal_i)$. Let $\Delta$ denote the discriminant locus in $[\Xcal^\dagger/\GG_m^2]$, where  $\Xcal^\dagger := |\epsilon^*\Ocal_X(2,2)(-2E_1 - \dots - 2E_4)|$ and $\epsilon : \widehat X \ra X$ is the blow--up of $p_1, \dots, p_4$. Let $\zeta = c_1(\Ocal(1))$. The Projective Bundle Theorem and Equivariant Intersection Theory, together with excision, give a surjection $\QQ[\zeta, t_1, t_2] \twoheadrightarrow \CH^\bullet(\Ucal^-)$. Let $H \subset [\Xcal^\dagger/\GG_m^2]$ be the closed substack given by the condition $\{x_0 = y_0 = 0\} \subset \epsilon(Q)$.

    \vskip 0.5em
    We first claim that $\zeta$ maps to zero. Indeed, set $d := x_1y_2 - x_2y_1$, $S := \{x_0 = y_0 = 0\} \subset X$, and $D := \{d = 0\} \cap S$. Notice that, writing $F = y^T A(x) y$ and $Q = V(F)$ for a $(2,2)$--divisor with the prescribed singularities, by degree reasons, necessarily $F_{|_D} = 0$. The quotient $\frac{F}{d}_{|_S}$ is still singular at $3$ double points, whence $F_{|_S} = c_F \cdot d^2$ for some constant (on $S$) $c_F$. Write then
    \[
    F = c_Fd^2 + x_0f + y_0g + \left(\text{quadratic terms in $(x_0, y_0)$}\right),
    \]
    where $f$ and $g$ are independent of $x_0$ and $y_0$ respectively. Assume now $c_F = 0$, i.e. $S\subset V(F)$ so that this is the condition prescribing $H$. Straightforward computation shows that $V(f) \cap V(g) \cap S $ is a subset of $ \Sing(\epsilon(Q))$, and notice that $f_{|_S}$ and $g_{|_S}$ have bidegrees $(2,1)$ and $(1,2)$ respectively. Therefore, generically, $V(f) \cap V(g) \cap S$ consists of $5$ singularities of $Q$, giving the inclusion $H$ in the discriminant locus. Clearly $H$ is an irreducible divisor of class $\zeta$ as it is given by $c_F = 0$, and excision forces the relation $\zeta = 0$.
    
    \vskip 0.5em    
    Proceeding now as in Lemma \ref{lem: computation chow for gp gen locus}, we obtain the relation
    \[
    77\zeta-54(t_1+t_2) = 0 \quad\text{in $\CH^\bullet(\Ucal^-)$}.
    \]
    Moreover, the same adjunction argument as in the proof of Lemma \ref{lem: computation chow for gp gen locus} gives the equality $\lambda=
    18\zeta-13t_1-12t_2$. Putting these relations together concludes the surjectivity of the arrow $\QQ[\lambda] \ra \CH^\bullet(\Ucal^-)$.
\end{proof}

\subsubsection{Specialisations from $\Ucal^\pm$}\label{subsubsec: spec from U pm}

We next focus on allowable specialisations of $\Ucal^{-, \dagger}$ and $\Ucal^{+, \dagger}$. Below we give the exhaustive list of the higher singularity configurations to which $Q \in \Ucal^{-, \dagger}$ or $\Ucal^{+, \dagger}$ can specialise while retaining an allowed discriminant. We start with those of $\Ucal^{-, \dagger}$. Throughout the setup below, the standing assumption is that the discriminant curve with respect to $\pi_x$ has total $\delta$--invariant $4$.

\vskip 0.5em
\textit{Codimension 1}: We let $\Ucal^{1,\dagger, -}_1$ be the space of $(2,2)$--hypersurfaces where the singularities are prescribed by $p_i = (a_i, b_i)$ for $i = 2, 3, 4$ and $v = (v_x, v_y) \in T_{p_2}X$. We assume that $a_2, a_3, a_4$ and $b_2, b_3, b_4$ are collinear, and $v_x \notin \ol{a_1a_2}$ and $v_y \notin \ol{b_1b_2}$. We denote by $\Ucal^{2,\dagger, -}_1$ the locus where this time the singularities are given by $p_i = (a_i, b_i)$ for $i = 1, 2, 3$ and $v = (v_x, v_y) \in T_{p_3}X$. We assume that $a_1, a_2, a_3$ and $b_1, b_2, b_3$ are not collinear and $v_x \in T_{a_3}(\ol{a_2a_3})$ and $v_y \in T_{b_3}(\ol{b_2b_3})$.

\vskip 0.5em
\textit{Codimension 2}: We let $\Ucal^{1,\dagger, -}_2$ be the space of $(2,2)$--divisors where singularities are prescribed by $p_i = (a_i, b_i)$ for $i = 1, 3$, $v = (v_x, v_y) \in T_{p_1}X$ and $w = (w_x, w_y) \in T_{p_3}X$. We assume that $w_x \in T_{a_3}(\ol{a_1a_3})$ and $w_y \in T_{b_3}(\ol{b_1b_3})$, but $v_x \notin T_{a_1}(\ol{a_1a_3})$ and $v_y \notin T_{b_1}(\ol{b_1b_3})$. We also let $\Ucal^{2,\dagger, -}_2$ be the locus where the singularities are given by $(p_1,\gamma, p_2)$ with $p_i = (a_i, b_i)$ and $\gamma = (\gamma_x, \gamma_y)$ a quadratic jet at $p_1$. Moreover, we assume that the tangent vector $v = (v_x, v_y)$ satisfies $v_x \in T_{a_1}(\ol{a_1a_2})$ and $v_y \in T_{b_1}(\ol{b_1b_2})$, and that both $v_x$ and $v_y$ have contact of order $4$ at the tacnode. Finally, $\Ucal^{3, \dagger, -}_2$ denotes the locus where the singularities are prescribed by $(p_1, p_2)$ with $p_i = (a_i, b_i)$ and $\gamma = (\gamma_x, \gamma_y)$ a quadratic jet at $p_1$. Moreover, we assume that the tangent vector $v = (v_x, v_y)$ satisfies $v_x \notin T_{a_1}(\ol{a_1a_2})$ and $v_y \notin T_{b_1}(\ol{b_1b_2})$, and that both $v_x$ and $v_y$ have contact of order $6$ at the tacnode.

\vskip 0.5em
\textit{Codimension 3}: This last stratum is denoted by $\Ucal_3^{\dagger, -}$. Singularities are given by $(p_1, \gamma)$ where $p_1 = (a_1, b_1)$ and $\gamma = (\gamma_x, \gamma_y)$ is a cubic jet at $p_1$. Moreover, we assume that the tangent vector to the jet has contact of order $6$.

\vskip 0.5em
The specialisations for $\Ucal^+$ are obtained in a similar fashion, this time keeping in mind that the nodes are in linear general position under the second projection and three collinear under the first.

\vskip 0.5em
\textit{Codimension 1}: We let $\Ucal^{1,\dagger, +}_1$ be the space of $(2,2)$--divisors where the singularities are prescribed by $p_i = (a_i, b_i) \in X$ for $i = 1, 2, 3$ and $v = (v_x, v_y) \in T_{p_1}X$ such that $v_x \notin T_{a_1}(\ol{a_1a_2})$, $a_1, a_2, a_3$ are collinear, and $(b_1, b_2, b_3, v_x)$ are in linear general position. We also let $\Ucal^{2,\dagger, +}_1$ be the locus where this time the singularities are given by $p_i = (a_i, b_i) \in X$ for $i = 1, 2, 3$ and $v = (v_x, v_y) \in T_{p_1}X$ such that $v_x \in T_{a_1}(\ol{a_1a_2})$ and $(b_1, v_x, b_2, b_3)$ are in linear general position.

\vskip 0.5em
\textit{Codimension 2}: We let $\Ucal^{1,\dagger +}_2$ be the space of $(2,2)$--divisors where the singularities are prescribed by $(p_1, v, p_2, w)$ with $p_i = (a_i, b_i)$, $v = (v_x, v_y) \in T_{p_1}X$, and $w = (w_x, w_y) \in T_{p_2}X$. We assume that $v_x \in T_{a_1}(\ol{a_1a_2})$, $w_x \notin T_{a_2}(\ol{a_1a_2})$, and that $(b_1, v_y, b_2, w_y)$ are in linear general position. We also let $\Ucal^{2,\dagger, +}_2$ be variety parametrising singular $(2,2)$--threefolds such that the singularities are prescribed by $(p_1, \gamma, p_2)$ with $p_i = (a_i, b_i)$ and $\gamma = (\gamma_x, \gamma_y)$ a quadratic jet at $p_1$. Moreover, we assume that the tangent vector $v = (v_x, v_y)$ satisfies $v_x \in T_{a_1}(\ol{a_1a_2})$ and $(b_1, \gamma_y)$ are general, and that both $v_x$ and $v_y$ have contact of order $4$ at the tacnode. Finally, we denote by $\Ucal^{3,\dagger, +}_2$ the locus where the singularities are prescribed by $(p_1,\gamma, p_2)$ with $p_i = (a_i, b_i)$ and $\gamma = (\gamma_x, \gamma_y)$ a quadratic jet at $p_1$. Moreover, we assume that the tangent vector $v = (v_x, v_y)$ satisfies $v_x \notin T_{a_1}(\ol{a_1a_2})$ with contact of order $6$ at the tacnode.

\vskip 0.5em
\textit{Codimension 3}: This last locus is denoted by $\Ucal^{\dagger, +}_3$, and the singularities are given by $(p_1, \gamma)$ such that $p_1 = (a, b)$ and $\gamma = (\gamma_x, \gamma_y)$ is a cubic jet. The tangent vector to the jet has contact of order $6$ at $a_1$ and of order $4$ at $b_1$.

\vskip 0.5 em

\begin{notation}\label{not: Sij}
    In what follows, we will denote by $S_i^j$ the locus of curves $(C,A)$ such that $C$ is a smooth Brill--Noether general curve of genus $6$, $A$ is a Giesker--Petri special pencil and, denoting by $\Gamma$ the image of $C$ under the complete linear series $|\omega_C\otimes A^\vee|$, the singularity profile of $\Gamma$ is the one prescribed in $\mc U_i^j$.
\end{notation}

\begin{remark}
    By construction, all the maps that we construct factor through the forgetful map $u_j^i:S_i^j\ra \mc R_6$, which is finite onto its image. In what follows whenever we say, take a plane model satisfying this property, one should think that we are working over $S_i^j$ and then forgetting the pencil at the end.
\end{remark}

The type of collisions that give rise to each stratum are recorded in the table below. The notation $[ij]$, respectively $[ijk]$ and $[ijkl]$ stands for the collision of the nodes $p_i, p_j$, respecifely $p_i, p_j, p_k$ and $p_i, p_j, p_k, p_l$.

\begin{table}[htbp]
\centering
\begin{tabular}{@{}ccll@{}}
\toprule
Stratum & Codimension & Nodal collision & Generic singularities \\
\midrule
$\Ucal^{1,\dagger,\pm}_1$ & $1$
  & $[12]\mid3\mid4$ & $A_3+2A_1$ \\
$\Ucal^{2,\dagger,\pm}_1$ & $1$
  & $1\mid2\mid[34]$ & $A_3+2A_1$ \\
$\Ucal^{1,\dagger,\pm}_2$ & $2$
  & $[12]\mid[34]$ & $2A_3$ \\
$\Ucal^{2,\dagger,\pm}_2$ & $2$
  & $[123]\mid4$ & $A_5+A_1$ \\
$\Ucal^{3,\dagger,\pm}_2$ & $2$
  & $1\mid[234]$ & $A_5+A_1$ \\
$\Ucal^{\dagger,\pm}_3$ & $3$
  & $[1234]$ & $A_7$ \\
\bottomrule
\end{tabular}
\vskip 0.5em
\caption{Collisions of the four prescribed nodes.}
\label{tab:nodal-clusters}
\end{table}

\begin{lemma}\label{lem: U + and U - have the same image}
    The images of all $\Ucal^{i,\dagger, +}_j$ and $\Ucal^{i,\dagger, -}_j$ (respectively $\Ucal^{+, \dagger}$ and $\Ucal^{-, \dagger}$) in $\Rcal_6$ are the same.
\end{lemma}
\begin{proof}
By irreducibility, it suffices to show that the generic point of the image of $\Ucal^{i,\dagger, +}_j$ is inside the image of $\Ucal_j^{i,\dagger, -}$ and vice versa. We will provide the proof for two pairs: $(\Ucal^{\dagger, +},\Ucal^{\dagger, -})$ and $(\Ucal_2^{3,\dagger, +}, \Ucal_2^{3,\dagger, -})$. All the other cases are dealt with in a similar fashion.

\vskip 0.5em
Let us start with $(\Ucal^{\dagger, +}, \Ucal^{\dagger, -})$. The key point is that one can use again the birational transformation $\Phi$ from (\ref{eq: key birat trf}), given $Q$ nodal at $p_i = (a_i, a_i)$ with $a_1 = [0:1:0]$, $a_2 = [0:0:1]$, $a_3 = [0:0:1]$ and $a_4 = [1:0:0]$. Direct computation shows that the points $\pi_y(\Phi_Q(p_i))$ are in linear general position. As in the proof o Lemma \ref{lem: exclude the case points in the same fibre of pi x}, the resulting points in $\widetilde\Rcal_6$ is the same.

\vskip 0.5em
As for $(\Ucal_2^{3, +}, \Ucal_2^{3, -})$, choose coordinates as follows:
\[
p_1=(e_0,e_0),\qquad p_2=(e_1,e_1),\qquad
\gamma(t)=([1:0:t],[1:0:t])\pmod{t^3},
\]
where $p_1$ is the $A_5$-point. For a general member, we can further normalize the rank--two conic at $b_2$ to $F(x,e_1)=x_0(x_0+x_2)$. Write
\[
F=x_0(x_0+x_2)y_1^2
+y_1\bigl(x_0L+(x_0+x_2)M\bigr)+R,
\]
with $L,M$ of bidegree $(1,1)$, involving only $y_0,y_2$, and $R$ independent of $y_1$.

\vskip 0.5em
The three successive double--point conditions at $p_1$ give $F_{y_1}\bigl(\gamma(t)\bigr)=\delta t^3$. Consequently, $L(\gamma(t))+(1+t)M(\gamma(t))=\delta t^3$. Since both restricted forms have degree at most two, comparison of the cubic coefficient yields
\begin{align}\label{eq: eval M at gamma}
M(\gamma(t))=m_0+m_1t+\delta t^2.
\end{align}
Crucially, $\delta\neq0$. To see this, put $D=x_0y_2-x_2y_0$. The same imposed conditions give
\[
{F}_{|_{x_1=0}}
=cD^2+y_1\bigl((a x_0+b x_2)D+\delta x_2^2y_2\bigr)
+x_0(x_0+x_2)y_1^2.
\]
Writing $F=y^TA(x)y$, direct computation gives $\det A(x)_{|_{x_1=0}}
=-\frac{c\delta^2}{4}x_2^6$. Thus $\delta=0$ would force the first discriminant to contain the line $x_1=0$, contrary to its integrality.

\vskip 0.5em
Now apply the transformation from Lemma \ref{lem: exclude the case points in the same fibre of pi x}, up to a slight coordinate change:
\[
\Phi(x,y)=
\bigl(x,[x_0y_0:x_0y_1+M(x;y_0,y_2):x_0y_2]\bigr).
\]
It is an isomorphism near $p_1$, so the $A_5$ singularity is preserved. By (\ref{eq: eval M at gamma}), its projected quadratic jet becomes $[1:m_0+m_1t+\delta t^2:t]\pmod{t^3}$. After the projective coordinate change given by $U_0=Y_0, $ $ U_1=Y_1-m_0Y_0-m_1Y_2, $ and $ U_2=Y_2,$ this is
\[
\gamma'_y(t)=[1:\delta t^2:t]\pmod{t^3},\qquad \delta\neq0.
\]
On the open locus where the second projection still has rank two at this point, its discriminant therefore has an $A_5$ with two branches
\[
u=\delta v^2+O(v^3),
\qquad u=U_1/U_0,\quad v=U_2/U_0.
\]
The tangent line is $u=0$, and each branch meets it with multiplicity two. Hence the intersection multiplicity is $I_{b'_1}(\Gamma'_y,T_{b'_1}\Gamma'_y)=2+2=4$. The $x$-discriminant stays unchanged, so its contact remains six; the generic conic and its associated Prym cover are also preserved.
\end{proof}

To simplify notation, we henceforth let $\Ucal^{i, \dagger}_j := \Ucal^{i, \dagger, -}_j$. All the loci $\Ucal_j^{i, \dagger}$ are complements of discriminant divisors in suitable linear systems of blow--ups of $X = \PP^2_x \times \PP^2_y$. Consider for example $\Ucal_2^{1, \dagger}$ and fix $(p_1, v, p_2, w) \in \PP(\Tcal_X) \times \PP(\Tcal_X)$ in the required configuration. Let $\epsilon_1 : X_1:= \Bl_{p_1, p_2}X \ra X$ be the blow up and $E_1, E_2$ the exceptional divisors. The data $(p_1, v, p_2, w)$ corresponds to two points $(\hat p_1, \hat p_2) \in E_1 \times E_2$, and let $\epsilon_2 : X_2 := \Bl_{\hat p_1, \hat p_2}(X_1) \ra X_1$ be the second blow--up, having exceptional divisors $F_1$ and $F_2$. Set $\epsilon := \epsilon_1 \circ \epsilon_2$. Then, $\Ucal_2^{1, \dagger}$ is the complement of the discriminant locus in $|\epsilon^*\Ocal_X(2,2)(-2\epsilon^*E_1 - 2\epsilon^*E_2-2F_1 - 2F_2)|$.

\vskip 0.5em
Let $J_m := \Aut(\CC[t]/(t^m))$. We let $K_j^i \subset \PGL(3) \times \PGL(3)$ be the stabiliser of the singularity data defining $\Ucal^{i, \dagger}_j$. Concretely, if we denote by $G_j^{i} \subset \PGL(3)$ the stabiliser subgroup under either projection, then $K_j^{i} = G_j^{i} \times_{\prod J_{m_i}} G_j^{i}$. Denote by $\Ucal^{i}_j = [\Ucal^{i, \dagger}_j/K_j^{i}]$.

\vskip 0.5em
For concreteness, we write down exactly the subgroups $G_j^{i}$. By convention, $ t_i \in \GG_m$ and $*_i \in \GG_a$. Up to linear change of coordinates, the representations of the stabilisers on each factor look as follows. In codimension 1:
\begin{align*}
    &G^{1}_1 \cong \GG_a\rtimes \GG_m , \quad [w_0 :w_1:w_2] \mapsto [t_1w_0 + *_1w_2: t_1w_1: w_2], \\
    &G_1^{2} \cong  \GG_m\times \GG_m, \quad [w_0: w_1: x_2] \mapsto [t_1w_0: t_2w_1: w_2]. \\
\end{align*}
\noindent In codimension 2:
\begin{align*}
    &G^{1}_2 \cong \GG_a \rtimes \GG_m^2, \quad [w_0:w_1:w_2] \mapsto [t_1w_0: t_2w_1 + *_1w_2: w_2], \\
    &G^{2}_2 \cong \GG_a^2 \rtimes \GG_m, \quad [w_0:w_1:w_2] \mapsto [t^2w_0 + *_1w_2: tw_1 + *_2 w_2: w_2],\\
    &G^3_2 \cong \GG_m^2,\quad [w_0:w_1:w_2]\mapsto [t_1w_0: t_2w_1: w_2].
\end{align*}
Finally, in codimension 3:
\begin{align*}
    G_{3} \cong U_3 \rtimes \GG_m, \quad [w_0:w_1:w_2]\mapsto [t^3w_0+t^2*_1 w_1+*_2 w_2:t^2w_1+*_3 w_2:w_2].
\end{align*}
where $U_3$ is the group of upper unitriangular matrices. From this, we derive the following description of the groups $K_j^i$:
\begin{align}\label{eq: groups K i j}
\begin{split}
    &K_1^1 \cong \mathbb G_a^2\rtimes\mathbb G_m, \quad K^2_1 \cong \GG_m^3, \quad K^1_2 \cong \mathbb G_a^2\rtimes\mathbb G_m^2,  \\
    &K^2_2 \cong \mathbb G_a^3\rtimes\mathbb G_m , \quad K_2^3 \cong \GG_a \rtimes \GG_m^3,\quad K_3 \cong (U_3\times\mathbb G_a)\rtimes\mathbb G_m.
\end{split}
\end{align}

The next steps forward are now standard.
\begin{lemma}
    Let $\Ucal^i_j \ra \Rcal_6$ be the natural morphism. For each of the strata $\Ucal^{i}_j$, denote $\Rcal^i_j \subset \Rcal_6$ be the image under this map. The morphism $\Ucal^{i}_j \ra \Rcal^i_j$ is proper.
\end{lemma}
\begin{proof}
    The same proof as for Proposition \ref{prop: Ucal proper onto image} goes through in all the cases.
\end{proof}

Similarly, the Chow rings of $\Ucal^i_j$ are also generated by tautological classes.
\begin{proposition}\label{prop: chow and proper for U i j in 2,2 case}
    For each of the strata $\Ucal^{i}_j$, there exists a surjection $\QQ[\lambda] \twoheadrightarrow \CH^\bullet(\Ucal^{i}_j)$
\end{proposition}

\begin{proof}
    We take under consideration the stack $\Ucal^{3}_2$ in which case the singularities are of the type $A_5/A_6 + A_1/A_2$, and the tangent vector has contact of order $6$. The remaining cases are treated in an almost identical way.

    \vskip 0.5em
    Fix $p_1 = (a_i, a_i)\in X$ for $i = 1, 2$ where $a_1 = [0:1:0]$ and $a_2 = [1:0:0]$, and $\gamma = (\gamma_x, \gamma_y)$ be the quadratic jet. Since the tangent $\ell_x = \{x_0 = 0\}$ is assumed to have contact of order $6$, we may take $\gamma_x(t) = \gamma_y(t) = [0:1 : t]$. Notice that $\gamma$ lies on $S = \{x_0 = y_0 = 0\}$ and, in fact, on the diagonal $D := \{x_1y_2 - x_2y_1 = 0\} \subset S$, which also appeared in the proof of Proposition \ref{prop: chow ring of U -}. Denote, as in that case, $d := x_1y_2 - x_2y_1$. Let $V_x, V_y \ra \Ucal^3_2$ the rank $3$ vector bundles corresponding to the two factors.
    
\vskip 0.5em
Let $X_3 \ra X_2 \ra X_1 \ra X_0 := X$ be the successive blow--up on the centres corresponding to the jet $\gamma$, and $\epsilon : X_3 \ra X$ be the composition. More precisely, let $\epsilon_1 : X_1 \ra X$ be the blow--up of $p_1$ and $p_2$ having exceptional divisors $E_{11}$ and $E_2$. Let $\epsilon_2 : X_2 \ra X_1$ be the blow--up of $D_1 \cap E_{11}$ where $D_1 \subset X_1$ is the strict transform of $D$, and let $E_{12}$ be the exceptional divisor. Finally, let $\epsilon_3 : X_3 \ra X_2$ be the blow--up of $D_2 \cap E_{12}$ where $D_2 \subset X_2$ is the strict transform of $D_1$, and denote by $E_{13}$ the exceptional divisor of $\epsilon_3$. We set $\epsilon := \epsilon_1 \circ \epsilon_2 \circ \epsilon_3$. The scheme $\Ucal^{3, \dagger}_2$ is the complement of the discriminant locus $\Delta$ inside the linear system $|\epsilon^*\Ocal_X(2,2)(-2\widehat E_{11} - 4\widehat E_{12} - 6E_{13} - 2\widehat E_2)|$.

\vskip 0.5em
By \cite{edidinGrahm} we only need to focus on the characters of the torus part of $K^3_2 \cong \GG_a\rtimes \GG_m^3$. The action of the torus of $K^3_2$ is given by $\mathrm{diag}(1, \sigma_x, \sigma_x\rho)$ and $\mathrm{diag}(1, \sigma_y, \sigma_y\rho)$, where the common factor $\rho$ appears as the actions on $\frac{x_2}{x_1}$ and $\frac{y_2}{y_1}$ induce the same reparametrisation of $\gamma$. Let $s_x, s_y, r$ denote the first Chern classes of the characters $\sigma_x, \sigma_y, \rho$ respectively. Write $\Hcal = \Ocal(1)$ and $\zeta := c_1(\Hcal)$. The Projective Bundle Formula and excision give $\QQ[\zeta, s_x, s_y, r] \twoheadrightarrow \CH^\bullet(\Ucal^3_2)$.

\vskip 0.5em
The proof proceeds now similarly Proposition \ref{prop: chow ring of U -}. On $S:= \ell_x \times \ell_y = \{x_0 = y_0 = 0\}$, writing $F_{|_S} = c_F d^2$ as in that proof, the condition $c_F \ne 0$ gives the relation $\zeta = 2(s_x + s_y + r)$. The first discriminant equation is a section of $\Ocal_{\PP(V_x)}(6) \otimes \Hcal^{\otimes 3} \otimes (\det V_y)^{-2}$. The contact six condition implies that its restriction is a non--zero multiple of $x_2^6$ and, similarly, the second discriminant restricts to a non-zero multiple of $y_2^6$ on $\ell_y$, as otherwise $\Gamma_y$ would have four collinear, some infinitely near, singularities, which cannot happen by Lemma \ref{lem: Justification second fibre II}. These give
\[
3\zeta - 6(s_x + r) - 2(2s_y + 4) = 0, \quad 3\zeta - 6(s_y + 4) - 2(2s_x + r) = 0.
\]
These imply, together with the relation for $\zeta$, that $s_x = s_y = r$. Finally, adjunction gives $\lambda = 36 r$, implying that all the generators are multiples of $\lambda$.
\end{proof}

\subsubsection{The classes of the strata}\label{lem: strata classes (2,2) case}

We are left with but one task: to show the tautology of the strata. Denote by $\ol \Ucal^\pm$ the natural compactifications of $\Ucal$ and $\Ucal^-$ which parametrise singular $(2,2)$--threefolds in $X$ having exactly $4$, possibly infinitely near nodal singularities. We assume the nodes satisfy all the exclusions from \ref{useful exclusions in 2,2 case} so that we obtain a proper surjective morphism $\varphi :\ol\Ucal^\pm \ra \Rcal^0_6(2,2)$.

\begin{lemma}\label{lem: taut of closure of U i j}
    We have that $\varphi_*\left[\ol\Ucal^{i, \pm}_j\right]$ are tautological for all $i$ and $j$.
\end{lemma}
\begin{proof}
    By Lemma \ref{lem: U + and U - have the same image}, ther exists $c \in \QQ$ such that $\varphi_*\left[\ol\Ucal^{i, +}_j\right] = c \cdot \varphi_*\left[\ol\Ucal^{i, -}_j\right]$ which implies that, $\varphi_*\left[\ol\Ucal^{i, +}_j\right]$ is pulled back from $\Mcal_6$, giving tautology by \cite{vakil2015chowRingM6}.
\end{proof}

The subsection has now arrived to its desired conclusion, using Excision, Proposition \ref{prop: chow ring of U -}, Lemma \ref{lem: taut of closure of U i j}, and Proposition \ref{prop: chow ring of U -}, as well as the preparatory lemmas from \ref{useful exclusions in 2,2 case} on allowable configurations of the singularities of the $(2,2)$--threefolds, we have reached the desired conclusion on the Chow ring of the locus $\Rcal_6^0(2,2)$.
\begin{theorem}\label{thm: chow for R0 in R0(2,2)}
    The Chow ring of the open $\Rcal_6^0(2,2) \subset \Rcal_6(2,2)$ is generated by tautological classes.
\end{theorem}

\subsection{The $(2,2) \cap (1,1)$ case}\label{subsection: 2,2 and 1,1}

We next move on to study the divisor $\Rcal^1_6(2,2) \subset \Rcal_6(2,2)$. Recall that, by definition, it  parametrises Prym curves which admit a plane sextic model $[\Gamma, \eta_\Gamma]$ for which the minimal resolution of $\eta_\Gamma$ takes the form
\[
0 \ra \Ocal_{\PP^2}(-4)^{\oplus 3} \oplus\Ocal_{\PP^2}(-3) \xrightarrow[]{M} \Ocal_{\PP^2}(-2)^{\oplus 3} \oplus\Ocal_{\PP^2}(-3) \ra \eta_\Gamma \ra 0,
\]
where $M$ is a symmetric matrix,
\begin{align}\label{eq: matrix form in (2,2) (1,1) case}
M = \begin{pmatrix}
    A & \ell \\
    \ell^T & 0
\end{pmatrix}, \quad A\in \Mat_{3\times 3}\left(\H^0(\PP^2, \Ocal_{\PP^2}(2))\right), \, \ell \in \Mat_{3\times 1}\left(\H^0(\PP^2, \Ocal_{\PP^2}(1))\right).
\end{align}
The plane sextic is recovered from $\Gamma = \{\det M(x) = 0\}$. Let $Q := \{y^TA(x)y = 0\}$ and $L := \{y^T\ell(x) = 0\}$, and set $S := Q \cap L$, so that $\Gamma = \disc\left({\pi_x}_{|_S}\right)$. The task of this section will be to carry out the analogous program of Subsection \ref{subsection: 2,2 case}, where the $K3$ surface $S$ will take the role of the conic bundle from before.

\subsubsection{Singularity dictionary}

We next set out to study the singularities of the $K3$ surface $S$ and how they relate to the discriminant. Since the proofs are very similar to those in \ref{subsubsec: sing dict in 2,2 case}, we omit them. First, the corresponding result on normality.
\begin{lemma}
    Let $S = Q \cap L$ where $Q = \{y^TA(x)y = 0\}$ and $L = \{y^T \ell(x) = 0\}$, under the smoothness assumption on $L$. Set $\Gamma := \disc\left({\pi_x}_{|_S}\right)$. If $S$ is not normal, then either $\Gamma$ is non--reduced, or there exists $a \in \PP^2_x$ such that $\left({\pi_x}_{|_L}\right)^{-1}(a) \subset \mathrm{Sing}(S)$ and $\mult_a\Gamma \ge 4$.
\end{lemma}

The next Lemma is the exact analogue of Lemma \ref{lem: Q has An sing}.
\begin{lemma}
    Keeping the notation of the previous lemma, if $p\in \mathrm{Sing}(S)$ is not a Du Val singularity, then either $\Gamma$ is non--reduced, or has multiplicity at least $3$ at $\pi_x(p)$.
\end{lemma} 

The Lemma below is the precise counterpart of Lemma \ref{lem: sing dictionary P2 x P2}.

\begin{lemma}\label{lem: sing dict for ker mu = 1}
    Let $S = Q \cap L$ be the complete intersection of a $(2, 2)$--divisor $Q = \{y^TA(x)y = 0\}$ and a smooth $(1,1)$--divisor $L = 
    \{y^T\ell(x) = 0\}$ on $X$. Set $\Gamma := \{\det M = 0\}$, where
    \[
    M = \begin{pmatrix}
        A & \ell \\
        \ell^T & 0
    \end{pmatrix},
    \]
    which we assume to be reduced. Let $Z = \{p_x \in \PP^2_x\colon \rk \, M(p_x) = 2\}$. The following hold:
    \begin{enumerate}[label=$\roman*)$]
        \item The rank of $M$ is at least $2$ everywhere, and $\mathrm{Sing}(\Gamma) = \pi_x(\mathrm{Sing}(S)) \cup Z$ as sets.
        \item If $\rk \, M(p_x) = 3$ and $p_x \in \mathrm{Sing}(\Gamma)$, the fibre over $p_x$ in $S$ consists of a unique singular point of $S$. Moreover, $p_x$ is an $A_n$--singularity for $\Gamma$ if and only if $p$ is an $A_n$--singularity for $S$.
        \item If $p_x \in Z$, the fibre in $S$ is the entire line $F_{p_x} := \left({\pi_x}_{|_L}\right)^{-1}(p_x) \cong \PP^1$. The surface $S$ is smooth along $F_{p_x}$ if and only if $p_x$ is a node of $\Gamma$. If $F_{p_x} \nsubseteq \mathrm{Sing}(S)$, the scheme $F_{p_x} \cap \mathrm{Sing}(S)$ has length at most $2$. If $F_{p_x} \subset \mathrm{Sing}(S)$, then $\mult_{p_x}\Gamma \ge 4$.
        \item For $p_x \in Z$ and $p \in F_{p_x} \cap \mathrm{Sing}(S)$, let $q_{2, p}$ be the quadratic part of the local equation of $S \subset L$. Then $\mult_{p_x}\Gamma \ge 3$ if and only if $T_pF_{p_x} \subset \mathrm{rad}(q_{2,p})$. In particular, at an $A_n$ singularity of $S$ with $n \ge 2$, this implies that the fibre direction is the intersection of the two planes of the tangent cone to $S$ at $p$.
        \item If $p = (p_x, p_y) \in \mathrm{Sing}(S)$ is a $D$ or $E$--singularity, then $\mult_{p_x}\Gamma \ge 3$. 
        \item If $p_x \in Z$ and $\mult_{p_x}\Gamma = 2$, there exist formal base coordinates $u, v$ and fibre coordinates $[s:t]$ such that
        \[
        S: v^rs^2 + 2ust + v^kt^2, \quad \Gamma: u^2 - v^{r + k} = 0, \, r, k \ge 1.
        \]
        In particular:
        \begin{enumerate}
            \item If $S$ is smooth over $p_x$ then $\Gamma$ has a simple node at $p_x$.
            \item If $S$ has exactly one $A_n$--singularity over $p_x$ then $\Gamma$ has one $A_{n + 1}$ at $p_x$.
            \item If $S$ has two $A_{n_1}$ and $A_{n_2}$ singularities over $p_x$, then $\Gamma$ has an $A_{n_1 + n_2 + 1}$ singularity at $p_x$.
        \end{enumerate}
    \end{enumerate}
\end{lemma}

\subsubsection{Useful simplifications}

Similarly to the $(2,2)$ case, we now give results meant to help us discard degenerate positions of the $4$ nodes. To not burden the text unnecessarily, we omit the proofs.

\begin{lemma}\label{lem: simplifications for 2,2 1,1 case}
    Let $M$ be given by (\ref{eq: matrix form in (2,2) (1,1) case}), $S := \{y^TA(x) y) = 0, \, y^T\ell(x) = 0\}$, $L := \{y^T\ell(x) = 0\}$. Denote by $\Gamma = \{\det M = 0\}$ and $\eta_\Gamma := \mathrm{coker}(M)$. Assume that $S$ has $A_n$--singularities at the points $p_i = (a_i, b_i)$, $i = 1, \dots, 4$.
    \begin{enumerate}[label=$\roman*)$]
        \item If $L$ is singular, necessarily $L$ has exactly one isolated singularity, and there exists another rank $1$ torsion--free sheaf $\eta_\Gamma'$, constructed explicitly, such that $h^0(\Gamma, \eta_\Gamma'(1)) \ge 1$ and the induced Prym structures of $\eta_\Gamma$ and $\eta_\Gamma'$ on the normalisation are the same.
        \item Assume $L$ is smooth. If $2$ points lie in the same fibre of the second projection, or the $4$ projections under $\pi_y$ are collinear, there exists a different torsion--free sheaf $\eta_\Gamma'$ on $\Gamma$, constructed explicitly, such $h^0(\Gamma, \eta_\Gamma'(1))\geq 1$. Moreover, the corresponding points in $\widetilde\Rcal_6$ are the same.
    \end{enumerate}
\end{lemma}
\begin{proof}
    We only prove $i)$. Not first that $L$ is irreducible, as otherwise the surface is not normal. Since $L$ is singular, up to a linear change of coordinates, we may assume $\ell = (x_0, x_1, 0)$ and set
    \[
    d_2=q_{22},\qquad
    d_3=yq_{02}-xq_{12},\qquad
    d_4=y^2q_{00}-2xyq_{01}+x^2q_{11}.
    \]
    so that $\Gamma = V(d_2d_4-d_3^2)$ and $q_{22}$ is clearly a totally tangent conic. Let $\eta_\Gamma'$ be the corresponding Prym structure. We claim that, if $\eta_C$ is the pullback of $\eta_\Gamma$ to the partial normalisation $\nu : C \ra \Gamma$ at the singularities which are not nodes of ramification, then $\nu^*\eta_\Gamma' = \eta_C$.

    \vskip 0.5em
    Let $(s_0, s_1, s_2)$ be a basis for $\H^0(\Gamma, \eta_\Gamma(2))$ the rational section $\sigma := \frac{s_0}{y} = -\frac{s_1}{x}$ of $\eta_\Gamma(1)$. If $\beta : \eta_\Gamma \otimes \eta_\Gamma \ra \Ocal_\Gamma$ is the non--degenerate pairing, direct computation shows $\beta(s_0, s_0) = -y^2 d_2$, whence $\beta(\sigma, \sigma) = -d_2$. On the normalisation $C$, we thus obtain $\sigma^2 = -\nu^*d_2$, as rational sections of $\eta_C \otimes L$.
    \end{proof}

We next treat the possibility that $2$ nodes lie in the same fibre of $\pi_x$.
\begin{lemma}\label{lem: transform to get 3 collin under pi y}
    Let $S = Q \cap L$ for $L \in |\Ocal_X(1,1)|$ smooth and $Q \in |\Ocal_L(2,2)|$, and assume $S$ has four nodes $p_i = (a_i, b_i)$. Assume $a_1 = a_2$, $a_2, a_3, a_4$ 
    and $b_2, b_3, b_4$ are not collinear. There exists a birational transformation $\Phi : X \dashrightarrow X$ such that the strict transform of $S$ is still nodal, and the discriminant of the strict transform $S'$ of $S$ has exactly $4$ nodes, three of which are collinear under both projections. Moreover, the Prym curves are preserved. 
\end{lemma}
\begin{proof}
    Choose coordinate such that $p_2=(e_0,e_0),\, p_3=(e_1,e_1),\, p_4=(e_2,e_2)$, and use the transformation
    \[
    \Phi : (x, y) \mapsto \left([x_1x_2:x_0x_2:x_0x_1],[x_1x_2y_0:x_0x_2y_1:x_0x_1y_2]\right).
    \]
    The strict transform of $\Gamma$ has $4$ nodes. Three arise from the contraction of the lines $\ol{a_1a_3}$, $\ol{a_1a_4}$, and $\ol{a_3a_4}$. The fourth one comes from the remaining infinitely near point to $a = a_1 = a_2$. One easily sees that the poins $b_i$ become collinear.

    \vskip 0.5em
    We next check that the Prym structures are prserved on the normalisation. Work on the torus $x_i \ne 0$ for all $i$ and write $x_i = \frac{1}{X_i}$. Write the matrix giving the determinantal presentation for $\Gamma$ as
    \[
    M(x) = \begin{pmatrix}
        A(x) & \ell(x) \\
        \ell(x)^T & 0
    \end{pmatrix}, \quad \text{ and set }B:= \mathrm{diag}(X_1X_2, X_0X_2, X_0X_1).
    \]
    The transformed matrix is then
    \[
    M'(X) = B^TM(x) B.
    \]
    Notice now that the cokernel of $M$ is a line over the field $K(\Gamma)$ so that the double cover is locally given by $K(\Gamma)[z]/(z^2 - v^T\mathrm{adj}(M)v)$. Observe that
    \[
    (B^Tv)^T \mathrm{adj}(M')(B^Tv) = \det(B)^2 v^T \mathrm{adj}(M) v,
    \]
    so the quadratic extensions are the same since $\det(B)^2$ is a of course a square in $K(\Gamma)^\times$.
\end{proof}

\begin{lemma}\label{lem: necessary 3 collin points under pi y}
    Let $S = Q \cap L$ for $Q \in |\Ocal_X(2,2)|$ and $L \in |\Ocal_X(1,1)|$ smooth, and suppose $S$ is nodal precisely at $p_i = (a_i, b_i)$ for $i = 1, \dots, 4$. Assume $a_1 = a_2$ and $a_2, a_3, a_4$ are collinear, distinct. Then, necessarily three of the points $b_1, \dots, b_4$ are collinear.
\end{lemma}
\begin{proof}
Put $a := a_1 = a_2$ and let $\ell_x \subset \PP^2_x$ Set $D=\left({\pi_x}_{|_L}\right)^{-1}(\ell_x).$ Since $L$ is a smooth $(1,1)$-divisor, the second projection identifies
\[
\rho:={\pi_y}_{|_D}:D\cong\operatorname{Bl}_{b_*}\mathbb P_y^2
\longrightarrow\mathbb P_y^2.
\]
where $b_* \in \PP^2_y$ is the unique point such that $\ell_x \times \{b_*\} \subset L$. Let $h=\rho^*\mathcal O_{\mathbb P^2}(1)$, and let $e$ be the class of the exceptional curve. The ruling fibres have class $f=h-e$, and
\[
\mathcal O_D(1,0)=\mathcal O_D(f),
\qquad
\mathcal O_D(0,1)=\mathcal O_D(h).
\]
Consequently, the effective divisor $B=S|_D$ satisfies $B\sim 2f+2h=4h-2e$. Let $F=({\pi_x}_{|_L})^{-1}(a)$. The restriction of the equation of $S$ to $F\cong\mathbb P^1$ has degree two and vanishes to order at least two at both $p_1,p_2$. Hence it vanishes identically so that  $F\subset B$, $ F\sim h-e$. If $b_3=b_*$ or $b_4=b_*$, the conclusion already follows: $b_1,b_2,b_*$ lie on the line $\rho(F)$. We may therefore assume $b_3,b_4\ne b_*$. Since $a_3\ne a_4$, the line $m:=\ol{b_3b_4}$ does not pass through $b_*$.

\vskip 0.5em
Consider the residual divisor
\[
R:=B-F\sim3h-e.
\]
Because $p_3,p_4\notin F$, it has multiplicity at least two at both points. Its image in $\PP^2_y$ is therefore a cubic with double points at $b_3,b_4$. Bézout forces this cubic to contain $m$. Thus the strict transform
\[
T=\rho^{-1}(m)\sim h
\]
is a component of $R$. We claim that the unique point $\{P\}=F\cap T$ is $p_1$ or $p_2$, which would finish the proof.

\vskip 0.5em
If $F$ is not a component of $R$, the singularity of $B=F+R$ at $p_1,p_2$ forces both points to belong to $R$. But $R\cdot F=(3h-e)(h-e)=2$, whence $R\cap F=p_1+p_2$, and $P$ must be one of them. It remains to exclude the possibility that $F\subset R$ and $P\notin\{p_1,p_2\}$. In this case, $B-2F\sim2h$. Its image in $\PP^2_y$ is a conic with double points at $b_3,b_4$, so it is the double line $2m$. Therefore
\[
B=2F+2T.
\]
Since $B$ contains $T$ twice, the differential of the defining equation of $S$, along $T$, vanishes in directions tangent to $D$. Its remaining normal derivative is a section
\[
\sigma\in
\H^0\!\left(T,\mathcal O_L(2,2)(-D)_{|_T}\right) = \H^0\!\left(T,\mathcal O_L(1,2)_{|_T}\right)
\cong \H^0(\mathbb P^1,\mathcal O(3)),
\]
because $T$ has bidegree $(1,1)$. Its zeros are exactly the singular points of $S$ on $T$. Moreover, since $S$ has isolated singularities which are all nodes, $\sigma$ is non--zero and all its zeros are simple.

\vskip 0.5em
Thus $T$ contains three singular points of $S$. It already contains $p_3,p_4$, and by assumption contains neither $p_1$ nor $p_2$. This would give a fifth singular point, a contradiction.
\end{proof}

Alas, the possibility of two singularities of $S$ lying in the same fibre of $\pi_x$ persists. Nonetheless, the following exclusion holds.
\begin{lemma}\label{lem: no three points in the same fibre on S}
    Suppose $S = L \cap Q$ is a complete intersection of a smooth $L \in |\Ocal(1,1)|$ and arbitrary $Q \in |\Ocal(2,2)|$. If $S$ possesses three singularities sharing the first coordinate, $a$, then $F_a := \left({\pi_x}_{|_L}\right)^{-1}(a) \subset \mathrm{Sing}(S)$.
\end{lemma}
\begin{proof}
    The proof is just a metter of direct computations.
\end{proof}

\subsubsection{The Chow rings of the strata in $\Rcal^1_6(2,2)$}\label{subsection: image of (2,2) cap (1,1) locus in R6}

We can now embark on the main task of the section: the study of the Chow ring of $\Rcal^1_6(2,2)$. As before, we begin by studying the Gieseker--Petri general locus. In particular, no two nodes of the surface $S = Q\cap L$ lie in the same fibre of $\pi_x$, no three are collinear under the first projection and all the singularities of $S$ are of type $A_1/A_2$. Fix $a_1, \dots, a_4 \in \PP^2_x$ general and $b_1, b_2, b_3 \in \PP^2_y$ also general. Let $\Xcal$ be the parameter space of complete intersection surfaces $(S = Q \cap L, b_4)$ where $b_4 \in \PP^2_y$ is different from any of other $b_i$--s, and $S$ is nodal at $p_i = (a_i, b_i)$. Denote by $\Kcal \subset \Rcal_6^1(2,2)$ the Gieseker--Petri general locus.
\begin{lemma}\label{prop: X i j taut}
    The map $\Xcal \ra \Kcal$ is proper and surjective. Moreover, there exists a surjection $\QQ[h]/(h^2) \twoheadrightarrow \CH^\bullet(\Xcal)$.
\end{lemma}
\begin{proof}
    The proof proceeds identically to Lemma \ref{lem: computation chow for gp gen locus}.
\end{proof}

We next address the Gieseker--Petri special locus. Generically, we describe the possibilities for the singularities of $S$, according to the given singularity profile for the base curve. The following fact is well known.
\begin{lemma}
    Let $[C, A]$ be a Gieseker--Petri special curve of genus $6$ having plane model in $|\omega_C\otimes A^\vee|$ with singularity profile $A_3/A_4 + A_3/A_4$ with a tangent direction to one of the two points in the direction of the other. Then $C$ admits a different Gieseker--Petri special $\gfrak^1_4$ whose residual $\mathfrak g^2_6$ maps $C$ to a curve with an $A_5$ or $A_6$ singularity having tangent multiplicity $6$.
\end{lemma}
Since having a tangent with multiplicity $6$ is a closed condition, we will not loose properness by only considering the stratum where the singularity profile of the plane model is, generically, $A_5+A_1$.

\vskip 0.5em
The table below contains the strata we will use for singular complete intersection surfaces $S = Q \cap L$ for $Q \in |\Ocal_X(2,2)|$ and smooth $L \in|\Ocal_X(1,1)|$. As was the case with the $\Ucal^i_j$--s, we maintain the assumption that the discriminant $\disc\left({\pi_x}_{|_S}\right)$ is a plane sextic of total $\delta$--invariant $4$.

\vskip 0.5em
\begin{center}
\small
\setlength{\tabcolsep}{3pt}
\renewcommand{\arraystretch}{1.15}
\begin{tabular}{@{}llllcc@{}}
\hline
\textbf{Profile of \(\Gamma\)} &
\textbf{At \(a\)} &
\textbf{Surface over \(a\)} &
\textbf{Stratum} &
\textbf{Degrees} &
\textbf{Image} \\
\hline
\((A_3/A_4)+2(A_1/A_2)\) & Away from \(\ell\) &
  One \(A_3/A_4\) & \(\mathcal{X}^{1,\dagger,-}_1\) & $(1, 3)$ & $X^{1, -}_1$ \\
  & & & \(\mathcal{X}^{1,\dagger, +}_1\) & $(2,2)$ & $X_1^{1, +}$ \\
 & & Two \(A_1/A_2\) & \(\mathcal{T}^{1,\dagger, -}_1\) & $(1, 2)$ & $T^{1, -}_1$\\
 & Along \(\ell\) &
  One \(A_3/A_4\) & \(\mathcal{X}^{2,\dagger,-}_1\) & $(1,3)$ & $X_1^{2, -}$ \\
  & & & \(\mathcal{X}^{1,\dagger, +}_1\) & $(2,2)$ & $X_1^{1, +}$ \\
 & & Two \(A_1/A_2\) & \(\mathcal{T}^{2,\dagger, -}_1\) & $(0, 2)$ & $T^{2, -}_1$ \\
 & & & \(\mathcal{T}^{2,\dagger, +}_1\) & $(1,1)$ & $T^{2, +}_1$\\
\hline
\((A_5/A_6)+(A_1/A_2)\) & Contact \(4\) &
  One \(A_5/A_6\) & \(\mathcal{X}^{1,\dagger,-}_2\) &
  \((1,3)\) & \(X^{1,-}_2\) \\
 & & & \(\Xcal^{1,\dagger,+}_2\) &
  \((2,2)\) & \(X_1^{2,+}\) \\
 & & \(A_3/A_4\) and \(A_1/A_2\) & \(\mathcal{T}^{1,\dagger, +}_2\) &
  \((1,1)\) & \(X^{1,-}_2\) \\
 & & & \(\mathcal{T}^{1,\dagger,-}_2\) &
  \((0,2)\) & \(T^{1,-}_2\) \\
 & Contact \(6\) & One \(A_5/A_6\) & \(\mathcal{X}^{2,\dagger, -}_2\) & $(1, 3)$ & $X^{2, -}_2$\\
 & & & \(\mathcal{X}^{2,\dagger, +}_2\) & $(2,2)$& $X_2^{2, +}$\\
 & & \(A_3/A_4\) and \(A_1/A_2\) & \(\mathcal{T}^{2,\dagger, +}_2\) & $(1,1)$ & $T^{2, +}_2$\\
 & & & \(\mathcal{T}^{2,\dagger, -}_2\) & $(0, 2)$ & $T^{2, -}_2$\\
\hline
\(A_7/A_8\) & Contact $6$ & One \(A_7/A_8\) & \(\mathcal{X}^{1,\dagger,-}_3\) &
  \((1,3)\) & \(X^{1,-}_3\) \\
 & & & \(\Xcal^{1,\dagger,+}_3\) &
  \((2,2)\) & \(X_3^{1,+}\) \\
 & & \(A_5/A_6\) and \(A_1/A_2\) & \(\mathcal{T}^{1,\dagger, +}_3\) &
  \((1,1)\) & \(T^{1, +}_3\) \\
 & & & \(\mathcal{T}^{1,\dagger,-}_3\) &
  \((0,2)\) & \(T^{1,-}_3\) \\
 & & Two \(A_3/A_4\) & \(\mathcal{T}^{2,\dagger,-}_3\) &
  \((0,1)\) & \(T^{2,-}_3\) \\
\hline
\end{tabular}
\end{center}
\vskip 0.5em
\noindent The splitting into further strata showing in the table is done in the following steps:
\begin{enumerate}[label=$\roman*)$]
    \item The singularity profile of the plane curve $\Gamma$.
    \item Tangent vector at the higher singularity on $\Gamma$: either in the direction of the line $\ell$ containing the given length $3$ cluster, or away from it.
    \item Singularity profile for $S$, emphasising the singularities lying over $a$. The rest are in one to one correspondence with the singularities of $\Gamma$.
    \item Finally, the section degrees. More precisely, let $S = Q \cap L$ be as above and $a \in \PP^2_x$ be the singularity over which multiple singularities of $S$ lie. Set $F_\ell := \left({\pi_x}_{|_L}\right)^{-1}(a)$ and $S_\ell := \left({\pi_x}_{|_L}\right)^{-1}(\ell) \cong \FF_1$. Then, $S\cap F_\ell = D_1 + D_2 + mF_a$. The section degrees are $d_i := H_y\cdot D_i$ where $H_y \in |\Ocal_S(0, 1)|$.
\end{enumerate}

\vskip 0.5em
The following Lemma is crucial for the purpose of showing that the cycles $X^{i, \pm}_j$ and $T^{k, \pm}_k$ are tautological.
\begin{lemma}\label{lemma: the miracle on 34th street}
    The reduced closures of the images in $\Rcal_6$ of the following pairs are the same: $(\Xcal_1^{1, \dagger, -}, \Tcal^{1, \dagger, -}_1)$, $(\Xcal_1^{2, \dagger, -}, \Tcal_1^{2, \dagger, +})$, $(\Xcal_2^{1, \dagger, +},\Tcal_2^{1, \dagger})$, $(\Xcal_3^{1, \dagger, -}, \Tcal_3^{1, \dagger, +})$, and $(\Tcal_3^{1, \dagger, -}, \Tcal_3^{2, \dagger,-})$.
\end{lemma}
\begin{proof}
    We start with the first pair. Let $\ell = \{r = 0\}$ be the line such that $\Gamma_{|_\ell} = 4a + 2o$ where we set $a := a_1 = a_2$ and $o$ is the other $A_1/A_2$--singularity of $\Gamma$. Choose coordinates so that $L = \{x_0y_0 + x_1y_1 + ry_2 = 0\}$ and $\sigma = \{r = y_2 = 0\} \subset L$ is the lift of $\ell$ inside $L$. Work on the chart $x_0 = 1$ and use coordinates $(u, v) = (y_1, y_2)$ in $\PP^2_y$, so that
    \[
    (y_0, y_1, y_2) = (-x_1u - rv, u, v).
    \]
    Since $\sigma \subset S$, we can write the $(2,2)$--form as
    \[
    q = r\alpha u^2 + 2\beta uv + \gamma v^2.
    \]
    We claim that $\alpha_{|_\ell}$ and $\beta_{|_\ell}$ are both proportional. Indeed, notice that $\det q_{|_\ell} = -\beta^2$ so $\mathrm{div}(\beta) = 2a + 0$. In the cofibral case, differentiating $\det q$ we obtain
    \[
    \partial_r \det(q)_{|_\ell} = \alpha \gamma_{|_\ell} - 2\beta\partial_r\beta_{|_\ell}.
    \]
    Since $\gamma$ is non--zero at $2a + o$, this implies that $\alpha_{|_\ell}$ vanishes at $2a + o$. All in all, $\alpha_{|_\ell}$ and $\beta_{|_\ell}$ must be proportional, i.e. there exists $k \in \CC^\times$ such that $2\beta_{|_\ell} + k\alpha_{|_\ell} =0$.

    \vskip 0.5em
    Make the coordinate change
    \[
    (y_0, y_1, y_2) = (rz_0 - kx_1z_2, rz_1 + kx_0z_2, rz_2),
    \]
    so that the equation of $L$ becomes $r(x_0z_0 + x_1z_1 + rz_2) = 0$. Keep the identity on the $x$--plane. In the local fibre coordinates $u = rU + kV$, $v = rV$, we get that the strict transoform of $q$ is
    \[
    q' = r\alpha U^2 + 2('\beta + k\alpha) UV + \left(\gamma + \frac{2k\beta + k^2\alpha}{r}\right) V^2.
    \]
    Notice that, in the last coefficient, when restricting to $\ell$, we obtain a regular function since $k\alpha_{|_\ell} + 2\beta_{|_\ell} = 0$.

    \vskip 0.5em
    We next check what happens to the $4\times 4$ matrix. In the case when $S$ has an $A_5$--singularity in the fibre, i.e. the projection from $S$ onto $\PP^2_x$ is finite, we have
    \[
    M_{\mathrm{fin}} = \begin{pmatrix}
        r^2 g & b \\
        b & c
    \end{pmatrix} \mapsto M' := \begin{pmatrix}
        g & b \\
        b & r^2c
    \end{pmatrix}
    \]
    In a formal neighbourhood of the plane $A_5$, the two branches of the curve are given by
    \[
    r_{\pm}(t) = \lambda t^2 + \lambda_{\pm}t^3 + O(t^4), \quad \lambda \ne 0, \lambda_+ \ne \lambda_-.
    \]
    Write $b = dr + et^2 + o(t^3)$, with $e \ne 0$ and let $c_0 := c(a)$. Note that $c_0\neq 0$ as the projection is finite. Giving weights $(2,1)$ on $(r, t)$, the weight $4$ part of $b^2 - r^2 gc$ is given by $(dr + et^2)^2 - g(a)c_0r^2$. The two branch expansions imply that $(dr + et^2)^2 - g(a)c_0r^2$ is a non--zero multiple of $(r - \lambda t^2)^2$. Comparing coefficients gives $g(a) = 0$, $d \ne 0$, and $\lambda = -\frac{e}{d}$. As such, the binary form given by $g$ vanishes on the fibre over $a$.

    \vskip 0.5em
    On this fibre, the derivative in the $t$--direction vanishes, and the derivative in the $r$--direction is $hU^2 - 2dUV$, and has two simple roots which are the two singularities. Proceeding as, for example, in Lemma \ref{lem: transform to get 3 collin under pi y}, we see that the Prym structures are the same on the normalisation.

    \vskip 0.5em
    The other pairs are treated similarly.
\end{proof}

Denote by $G_i^{j, \pm}$ and $H_l^{k, \pm}$ the stabilisers of the jet data of $\Xcal^{i, \dagger}_j$ and $\Tcal^{k, \dagger}_l$, respectively, and set $\Xcal^{j, \pm}_i := \Xcal^{j, \dagger,\pm}_i/G^{j, \pm}_i$ and $\Tcal^{k, \pm}_l = \Tcal^{k, \dagger, \pm}_l/H^{k, \pm}_l$.
\begin{lemma}\label{lem: X ij and T ij have taut chow}
    The morphisms $\varphi_l^{k, \pm} : \Tcal_l^{k, \pm} \ra T^{k, \pm}_l$, $\psi^{i, \pm}_j : \Xcal^{i, \pm}_j \ra X^i_j$ are proper and surjective. Moreover, there exists a surjections $\QQ[\lambda] \twoheadrightarrow \CH^\bullet(\Tcal^{i, \pm}_j)$ and $\QQ[\lambda] \twoheadrightarrow \CH^\bullet(\Xcal^{k, \pm}_l)$.
\end{lemma}
\begin{proof}
    The same type of argument as in Proposition \ref{prop: Ucal proper onto image} and Lemma \ref{lem: computation chow for gp gen locus} applies in this case as well.
\end{proof}

\subsubsection{The Fundamental Classes of the Strata in $\Rcal_6^1(1,1)$}
We come now to the tallest task of this section, that is to say, computing the fundamental classes of these loci. The main difficulty compared to the previous case comes from the fact that for a fixed plane model, there are two components of $\mc R_6^1(2,2)$ in $\mc R_6$. Before we begin, let us fix some notation.

\vskip 0.5 em

Throughout, we will denote by $\mc R$ the complement in $\mc R_6^\BN$ of the locus $\mc Q$ parametrising Prym curves $(C,\eta)$ admitting a birational sextic plane model $\nu:C\ra \Gamma\subseteq \PP^2$ with $\eta=\nu^*\eta_\Gamma$ for some self--dual $\eta_\Gamma$ such that $h^0(\Gamma,\eta_\Gamma(1))>0$. We will also denote by $Y\subseteq \mc R$ the locus in $\mc R$ parametrising Gieseker--Petri special Prym curves in $\mc R^1_6(2,2)$. As we remarked at the beginning of this section, the natural space to study these curves is the stack parametrising the curves together with the plane model. Equivalently, since our curves are assumed to be Brill--Noether general, the base change of the Hurwitz stack $\mc H:=\mc H_{4,6}\times_{\mc M_6}\mc R$. 

\vskip 0.5 em

Let $\mc M\subseteq \mc M_6$ be the image of $\mc R$ and let $\mc G\subseteq \mc M$ be the Gieseker--Petri special locus. Let $\mc H\mc G$ be the stack parametrising tuples $(C,A)$ such that $C\in \mc G$, while $A$ is a Gieseker--Petri special pencil on $C$. Define $HY$ to be its base change to $Y$ and let $\mc R\mc G$ be its base change to $\mc R$.

\vskip 0.5 em

Note now that, as we have previously remarked, since our model actually depends not only on the map to the plane but also on the chosen self dual sheaf on the sextic, the natural space to study $Y$ is the finite cover $\mc H_\Gamma$ parametrising $(C,\eta,A,\eta_\Gamma, \eta_\Gamma\hookrightarrow\nu_*\eta)$ where $(C,\eta,A)\in \mc H$, $\nu:C\ra \Gamma\subseteq \PP^2$ is the map induced by $|\omega_C\otimes A^\vee|$, $\eta_\Gamma$ is a self dual sheaf on $\Gamma$ such that, denoting by $S$ the conductor divisor on $C$, we have an injective morphism $\iota: \nu_*\left(\eta(-S)\right)\hookrightarrow \eta_\Gamma\hookrightarrow\nu_*\eta$ making the following diagram commute
\begin{equation}\label{diag: diagram}
   \begin{tikzcd}
    \eta_\Gamma\otimes \eta_\Gamma \arrow[d,hook,"\iota\otimes \iota"] \arrow[r,] & \mc O_\Gamma \arrow[d,hook]\\
    \nu_*\left(\eta\right)\otimes \nu_*\left(\eta\right) \arrow[r,] & \nu_*\mc O_C.
\end{tikzcd} 
\end{equation}

Note that, for any such $\eta_\Gamma$ we have an induced isomorphism $\nu^*\eta_\Gamma/\mathrm{torsion}\cong \eta$.

\vskip 0.5em

Let now $HZ\subseteq \mc H_\Gamma$ be the space parametrising $(C,\eta,A,\eta_\Gamma)$ such that $A$ is Giesker--Petri special and the minimal resolution of $\eta_\Gamma$ is given by
\[
\begin{tikzcd}
    0 \arrow[r,] &[-1.5 em] \mc O(-4)^{\oplus 3}\oplus \mc O(-3) \arrow[r,]& \mc O(-2)^{\oplus 3}\oplus \mc O(-3) \arrow[r,]& \eta_\Gamma \arrow[r,]&[-1.5 em] 0
\end{tikzcd}
\]
Having such a resolution is equivalent to the existence of a linear syzygy between the $3$ quadric generators of $\eta_\Gamma$. Consider now the commutative diagram
\begin{equation*}
    \begin{tikzcd}
    \mc C_\Gamma \arrow[dr,"f_\Gamma"'] \arrow[r, "\nu"] & \mathfrak C_\Gamma \arrow[d,"\mathfrak f_\Gamma"] \arrow[r,hook] & \mc P_\Gamma \arrow[dl, "\pi_\Gamma"]\\
    & \mc H_\Gamma, &
\end{tikzcd}
\end{equation*}
where $f_\Gamma$ is the universal curve and, calling $\Ascr_\Gamma$ the universal degree $4$ pencil, $\nu$ is the map induced by $\omega_{f_\Gamma}\otimes \Ascr_\Gamma^\vee$. Denoting by $\Pscr_\Gamma$ the universal $2$--torsion sheaf on $\mc C_\Gamma$ and by $\Jscr_\Gamma$ the universal self dual sheaf on $\mathfrak C_\Gamma$, we may easily cut the preimage $H^1$ of $\mc R^1_6(2,2)$ in $\mc H_\Gamma$ as the locus where the following map fails to have maximal rank
\[
    \mu: \Wscr_1\otimes\Wscr_2:= \mathfrak f_{\Gamma,*}\left(\mc O_{\mathfrak C_\Gamma}(1)\right)\otimes\mathfrak f_{\Gamma,*}\left(\Jscr_\Gamma(2)\right) \ra \mathfrak f_{\Gamma,*}\left(\Jscr_\Gamma(3)\right)=:\Escr.
\]
The fact that $\Wscr_i$ and $\Escr$ are locally free of rank $3$ follows immediately from Cohomology and Base Change. Porteus' formula then gives $m\in \ZZ_+$ such that, denoting by $HZ^\pm$ the preimages of the two components of $Y$,
\[
m\left[H^1\right]=c_1(\Escr)-3\left(c_1\left(\Wscr_1\right)+c_1(\Wscr_2)\right) .
\]

In particular, it is an immediate consequence of the Theorem of Grothendiek--Riemann--Roch and the tautology of $\CH^\bullet(\mc M_6)$ that, once we will have shown that the fundamental classes of all the strata contained in either $Y^+$ or $Y^-$ are tautological, the same will be true for the other one. 
Keeping the above notation, we then have the following.
\begin{lemma}\label{lem: the bad lemma}
    Let $\phi:\mc H\mc G_\Gamma\ra \mc H\mc G$ be the stack parametrising $(C,\eta,A,\eta_\Gamma)$ such that $A$ is Gieseker--Petri special. Then, denoting by $u:\mc H\mc G_\Gamma\ra \mc R$ the forgetful morphism, we have that the morphism
    \[
    \tau: \CH^\bullet(\mc H\mc G)\ra \CH^\bullet(\mc R)\ |\ \gamma\mapsto u_*\left(\left(\phi^*\gamma\right)_{|_{HZ^-}}\right)
    \]
    is $0$.
\end{lemma}
\begin{proof}
    Although technically involved, the idea of the proof is rather simple. We will use the fact that the coordinates on the second copy of $\PP^2$ are given by a basis of sections of $\H^0(\Gamma,\eta_\Gamma(2))$ to translate the condition on the $3$ singularities of the $((2,2),(1,1))$ complete intersection $S_\Gamma$ into fixing the descent to the partial normalisation of the discriminant sextic $\Gamma$ at the three collinear singularities. Calling $Z$ the conductor scheme of these singularities, we will then show that, pulling back $\det(\mu)$ to the stack parametrising descent data at $Z$ will give a stack that maps finitely onto exclusively the component we have denoted with a ``$-$". We will then use this presentation to explicitly compute the pushforward and show that its class is $0$. Push and pull will then give the desired result. The main contribution of Chat GPT 6.2 Sol to this proof was the suggestion of using the maps $\chi_j$ and $ev$ in (\ref{eq: chij}), (\ref{eq: ev}). This was crucial in establishing the formula that then allowed us to prove the vanishing of the fundamental class.
    
    \vskip 0.5 em

    Let now $(C,\eta,A)$ be a geometric point of $\mc R\mc G$ and let $H:=\omega_C\otimes A^\vee$. Let $Z_C$ denote the conductor scheme of $\mathrm{Sing}(\Gamma)$, let $J$ be the ideal sheaf defining it and let $T$ be the subscheme of $\Gamma$ it defines. Recall that $J$ is the conductor of the normalisation map, so it also an ideal of $\mc O_\Gamma$. Let now $\ell\subseteq \PP^2$ be the line containing a subscheme of length $3$ of $T$ and let $Z$ be its intersection with $T$. Recall that, since $A$ is a Gieseker--Petri special pencil and $\Gamma$ is induced by $\omega_C\otimes A^\vee$ this line always exists, see for example \cite{castorGabi}. Let now $g_\Gamma$ be a sextic form defining $\Gamma$ and let $w_3$ be the cubic on $\ell$ such that ${g_\Gamma}_{|_\ell}=w_3^2$. Note that, choosing any lift $w'_3\in \H^0(\Gamma,\mc O_\Gamma(3))=\H^0(\PP^2,\mc O(3))$ of $w_3$ and denoting by $\nu_0:\Gamma_0\ra \Gamma$ the partial normalisation of $\Gamma$ at $Z$, dividing $w'_3$ by the equation of $\ell$ gives us a section $v_3\in \H^0(\Gamma_0,\mc O_{\Gamma_0}(2))$. In particular, since the $7$--dimensional space $\H^0(C,H^{\otimes 2})$ is spanned by $\H^0(\Gamma,\mc O_\Gamma(2))=\H^0(\PP^2,\mc O(2))$ and this section, the pullback map $\H^0(\Gamma_0,\mc O_{\Gamma_0}(2))\ra \H^0(C,H^{\otimes 2})$ is an isomorphism. 

    \vskip 0.5 em

    Note now that we may characterise whether $(C,\eta,A,\eta_\Gamma,\iota)$ lies above a point of $Y^-$ by studying whether a specific section of a line bundle of $C$ descends to $\Gamma_0$. More precisely, we have the following. First, since we are excising the locus where $h^0(\Gamma,\eta_\Gamma(1))>0$, by \cite{farkas2014singThetaDiv} we cannot have $\eta$ be induced by a totally tangent conic of $\Gamma$. In particular, combining this with Riemann--Roch, gives $h^0(C,H\otimes \eta)=1$. Let now $Z_4$ be the conductor subscheme of $\nu':C\ra \Gamma_0$. Since $\Gamma_0$ may only have a node or a cusp as its unique singular point (i.e. the image $a_4^0$ of $Z_4$), there exist only $2$ self dual sheaves $\eta_{\Gamma_0}$ whose self dual morphism is compatible with the $2$--torsion of $\eta$ in the sense of (\ref{diag: diagram}). Indeed, even when $\Gamma_0$ has a cusp at $a_4^0$, we still have a choice of descent given by the two isotropic lines $\CC$ and $\epsilon\cdot \CC$ inside $\CC[\epsilon]/(\epsilon^2)$. Note also that the sheaf on $\Gamma_0$ will be non--locally free precisely when we make this second choice. 

    \vskip 0.5 em
    
    Excising $\mc Q$ means that $h^0(C,\eta\otimes A)=0$ so that, taking cohomology of the exact sequence
    \[
    0\ra \mc O_C(1)\otimes \eta(-Z_4)\cong A\otimes \eta\ra \mc O_C(1)\otimes \eta\ra \eta_{|_{Z_4}}\ra 0
    \]
    gives that the unique section $s\in\H^0(C,\mc O_C(1)\otimes \eta)$ does not vanish on $Z_4$. Since by the above discussion $\H^0(C,H^{\otimes 2})\cong \H^0(\Gamma_0, \mc O_{\Gamma_0}(2))$, the section $s^2$ descends. We must then have, by the usual normalisation exact sequence, that $s^2_{|_{Z_4}}$ is constant. In turn this gives a unique choice of $\eta_{\Gamma_0}$ for which the pullback map
    \[
    0\ra\H^0(\Gamma_0,\eta_{\Gamma_0}(1))\hookrightarrow \H^0(C,\eta(1))=s\cdot \CC
    \]
    is an isomorphism. 
    
    \vskip 0.5 em

    Choosing now one of the $8$ possible descent data on $\eta_{\Gamma_0}$ gives us a geometric point $(C,\eta,A,\eta_\Gamma,\iota)$ of $\mc H_\Gamma$. Now, choosing coordinates on $\PP^2$ such that $\ell=V(x_2)$ and calling $\sigma_0$ the unique section descending from $s$, since $Z$ is contained in $\ell$, the section $\sigma_0\cdot \nu_0^*x_2$ descends to a section $\sigma$ of $\H^0(\Gamma, \eta_\Gamma(2))$ vanishing on $Z$. By construction, this then gives a line in $\PP^2_y$ containing the image of a length $3$ subscheme of the singular locus of the subvariety of $\PP^2\times \PP^2$ defined by the syzygies of the minimal resolution of $\eta_\Gamma$. In particular, any such $\eta_\Gamma$ whose quadratic generators had linear syzygies would map to the component $Y^-$.

    \vskip 0.5 em

    More precisely, let $\varrho:\mc X\ra \mc R\mc G$ be the degree $48$ cover defined as follows. For each geometric point $(C,\eta,A)$ of $\mc R\mc G$, let, with the previous notation, $n_0:Z_0\ra Z$ be the $2:1$ cover induced by $\nu_0$, let $N_0:=n_{0,*}\left({\eta_{\Gamma_0}}_{|_{Z_0}}\right)$  and $J:=\left(n_{0,*}\mc O_{Z_0}\right)/\mc O_Z$. Note that, while at the level of geometric points this is nothing but $\mc O_Z$, this definition of $J$ will be the one that works in families.
    Self duality of $\eta_{\Gamma_0}$ gives a binary form $q_0:N_0\otimes N_0\ra J$. Choosing now orderings of the roots of $w_3$, with multiplicities, gives us a degree $6$ cover $Z(\mathfrak S_3)\ra Z$. In turn choosing for each one of them $q_0$--isotropic lines gives us a $2^3:1$ cover $X\ra Z(\mathfrak S_3)$. We define $\mc X\ra \mc R\mc G$ as the $48:1$--cover defined by parametrising these choices.
    
    \vskip 0.5 em

    The previous discussion then also gives us a finite cover $\phi_\mc X:\mc X\ra \mc H_\Gamma$ given by associating to a given descent data on $Z_0$ the corresponding sheaf $\eta_\Gamma$. Pulling back the map
    \begin{equation}\label{eq: mu}
    \mu:\Wscr_1\otimes\Escr_2:= \mathfrak f_{\Gamma,*}\left(\mc O_{\mathfrak C_\Gamma}(1)\right)\otimes\mathfrak f_{\Gamma,*}\left(\Jscr_\Gamma(2)\right) \ra \mathfrak f_{\Gamma,*}\left(\Jscr_\Gamma(3)\right)=:\Escr_3,
    \end{equation}
    we define $\mc Y\subseteq \mc X$ as the substack given by the vanishing of $\phi_\mc X^*\det(\mu)$.

    \begin{claim}\label{claim: the bad claim}
        Forgetting the ordering of the roots of $Z$ induces a finite map $\mc Y_{red}\ra HZ^-$. 
    \end{claim}
    \begin{proof}[Proof of \textbf{Claim}]
        Note first that, by the above discussion, this clearly holds when we base change to the open in $\mc R\mc G$ parametrising those $(C,\eta,A)$ such that $\omega_C\otimes A^\vee$ maps $C$ to a nodal $\Gamma$. Indeed, since in this case $Z$ is reduced, $\mc X\ra \mc R\mc G$ restricts to a finite \'etale map. Moreover, by construction, the selected decent data on $Z$ gives us a line through $b_1,b_2,b_3$. Conversely, if $(C,\eta,A,\eta_\Gamma,\iota)$ is a geometric point of $HZ^-$, choosing $\sigma\in \H^0(\Gamma, \eta_\Gamma(2))$ corresponding to a line through $b_1,b_2, b_3$, dividing by the equation defining the line $\ell$ gives a section $\sigma_0\in \H^0(\Gamma_0,\eta_{\Gamma_0}(1))$. Pulling it back then yields a section $s$ which descends to $\sigma_0$. Choosing any ordering of the glueing data on the conductor over $Z$ then gives a preimage of $(C,\eta,A,\eta_\Gamma,\iota)$ in $\mc X$. Since the quadrics in the resolution of $\eta_\Gamma$ have a linear syzygy, the above discussion shows that they must all be points of $\mc Y$.  

        \vskip 0.5 em

        Note now that, since the map $\mc X\ra \mc R\mc G$ is quasi--finite also when $Z$ is non--reduced, as we have finitely many descent choices at each branch, there cannot be components of $\mc Y$ mapping to the locus in $\mc R\mc G$ where the plane model has worse than nodal singularities. Indeed, since it is given by the vanishing of a determinant, the dimension of each one of its components is at least $\dim(\mc X)-1\geq 13$. In particular, this would force a component of $HY$ of dimension at least $13$ whose generic point is non--nodal. This is impossible by our previous characterisation of each stratum of $HY$. 
    \end{proof}
    
    The remaining task is thus to compute the pushforward through $\varrho$ of the class of $\mc Y$, equivalently, computing
    \begin{equation}\label{eq: THE tasque}
        \varrho_*\phi_\mc X^*\left(c_1(\Escr_3)-3\left(c_1(\Escr_2)+c_1(\Wscr_1)\right)\right).
    \end{equation}
    The main idea will be to use the relative versions of the various normalisation exact sequences to show that each term appearing in (\ref{eq: THE tasque}) is a multiple of the pullback of $\lambda$. 
    Before we begin, we fix some notation. The universal diagram that will accompany us throughout is the following:
    
    \begin{equation}\label{diag: diagram 2}
        \begin{tikzcd}
    \mc C \arrow[ddr,"f"'] \arrow[r, "\nu'"] \arrow[dr, "\nu"] & \mathfrak C_0 \arrow[d, "\nu_0"] & \\ & \mathfrak C \arrow[d,"\mathfrak f"] \arrow[r,hook] & \mc P \arrow[dl, "\pi"]\\
    & \mc R\mc G, &
    \end{tikzcd}
    \end{equation}
    with $\mathfrak f_0:=\mathfrak f\circ \nu_0$.
    In what follows, if any of the objects in (\ref{diag: diagram 2}) acquires an index decoration, it will denote the base change to the decoration of the corresponding object. 

    \vskip 0.5 em

    Let $\Ascr$ be the universal pencil on $\mc C$ and let $\Hscr$ be the residual net. Denote as usual by $\Pscr$ the universal $2$--torsion sheaf, $\mc S:=f_*\left(\Hscr\otimes \Pscr\right)$ and, calling $\mathfrak L$ the universal line in $\mc P$ containing $\mc Z$, define $\mc L$, $\mc M$, $\mc W$ to be the line bundles on $\mc R\mc G$ such that $\mathfrak L$, $\mathfrak C$ and the universal $w_3$ define sections of $\pi^*\mc L(1)$, $\pi^*\mc M(6)$ and $\pi^*_{|_\mathfrak L}\mc W(3)$.
    Denoting by $f_4:\mc Z_4\ra \mc R\mc G$ the universal conductor scheme of $\mathfrak C_0$ in $\mc C$, we will denote by $\mc S_4:=f_{4,*}\left(\Hscr\otimes \Pscr\right)_{|_{\mc Z_4}}$, by $\Hscr_4:=a_4^*\mc O_\mc P(1)$ and, for each $j=2,3$, by $\mc Q_{4,j}^\eta$, $\mc Q_{4,j}$ the cokernels of the following exact sequences
    \[
    0\ra \mc S\otimes \Hscr_4^{\otimes j-1}\ra f_{4,*}\left(\Pscr_{|_{\mc Z_4}}(j)\right)
    \]
    \[
        0\ra \Hscr_4\ra f_{4,*}\Hscr_{|_{\mc Z_4}}^{\otimes j}.
    \]
    Denoting by $\Jscr_0$ the universal self dual sheaf on $\mathfrak C_0$, we have inclusions $\Jscr_0(j)\hookrightarrow\nu'_*\Pscr(j)$. Pulling these back to $\mc X$, our choice of $\eta_{\Gamma_0}$ then translates to, after pushing forward, the exactness of 
    \[
        \begin{tikzcd}
            0 \arrow[r,] &[-1.5 em] \mathfrak f_{0,\mc X,*}\left(\Jscr_{0,\mc X}(j)\right)\arrow[r,]&[-1 em] f_{\mc X,*}\Pscr_{\mc X}(j)\arrow[r,]&[-1 em] \mc Q_{4,j}^\eta\arrow[r,]&[-1 em] \R^1\mathfrak f_{0,\mc X,*}\left(\Jscr_{0,\mc X}(j)\right)\arrow[r,] &[-1.5em] 0,
        \end{tikzcd}
    \]
    for each $j=2,3$. Similarly, pulling back to $\mc X$ the inclusions $\Jscr(j)\hookrightarrow \Jscr_0(j)$, there exists a locally free sheaf $\mc Q_j$ such that, for each $j$, the following sequence is exact:
    \[
        \begin{tikzcd}
            0 \arrow[r,] &[-1.5 em] \mathfrak f_{\mc X,*}\left(\Jscr_{\mc X}(j)\right)\arrow[r,]&[-1 em] \mathfrak f_{0,\mc X,*}\Jscr_{0,\mc X}(j)\arrow[r,]&[-1 em] \mc Q_{j} \arrow[r,]&[-1 em] \R^1\mathfrak f_{\mc X,*}\left(\Jscr_{\mc X}(j)\right)\arrow[r,] &[-1 em] \R^1\mathfrak f_{0,\mc X,*}\left(\Jscr_{0,\mc X}(j)\right)\arrow[r,] &[-1.5em] 0.
        \end{tikzcd}
    \]
    Indeed, on each geometric point $(C,\eta,A, Z^\pm)\in \mc X$, a section of $\eta_{\Gamma_0}(j)$ descends to a section of $\eta_\Gamma(j)$ if and only if its restriction to $Z_0$, viewed as a section of $N_0$, lies in the submodule specified by the chosen descent data $Z^\pm$. Concretely, for a nodal $\Gamma$, this corresponds to asking that, calling $s_{i,j}$ the value of $s\in \H^0(\Gamma_0,\eta_{\Gamma_0}(j))$ at the $j$--th point over $a_i$ and denoting by $\beta_{i}$ the glueing signs fixed by $Z^\pm$, for each $i$, $s_{i,1}-\beta_{i}s_{1,2}=0$. When $\Gamma$ is allowed arbitrary double point singularities, this corresponds to, choosing the $q_0$--isotropic splitting $N_{0,+}\oplus N_{0,-}$ determined by $Z^\pm$ and denoting by $I_{+}$, $I_-$ the ideals of each subscheme of $Z$ determined by the the glueing sign of $Z^\pm$, asking for $s_{|_{Z_0}}$ to be a section of $N(j):=N_{0,+}(j)\cdot I_{-}\oplus N_{0,-}(j)\cdot I_{+}$.
    Working in families, $\mc Q_j$ will be given by pushing forward to $\mc X$ the cokernel of the following exact sequence
    \[
    \begin{tikzcd}
            0 \arrow[r,] &[-1.5 em] \mc N(j)\arrow[r,]& \mc N_0(j)\arrow[r,]& \mc Q({j}) \arrow[r,]&[-1.5em] 0.
        \end{tikzcd}
    \]

    Note now that, since $\eta_{\Gamma_0}$ is non--trivial and, by construction, $\omega_{\Gamma_0}\cong \mc O_{\Gamma_0}(2)$, for each $j=2,3$ we also have $\R^1f_{0,\mc X,*}\Jscr(j)=0$. Moreover, since we are excising $\mc Q$, the same is true for $\R^1f_{\mc X,*}\Jscr(j)=0$ as $\H^0(\Gamma,\eta_\Gamma(j))=0$ for each $j=0,1$ and $\omega_\Gamma=\mc O_\Gamma(3)$. The two previous exact sequences translate to the following equality in $K_0(\mc X)$
    \[
    \mathfrak f_{\mc X,*}\left[\Jscr_{\mc X}(j)\right]=\left[f_{\mc X,*}\Pscr_\mc X(j)\right]-\left[\mc Q_{4,j}^\eta\right]-\left[\mc Q_j\right].
    \]
    Since $\Pscr$ is $2$ torsion, by Grothendieck--Riemann--Roch, we have that
    \[
    c_1\left(f_{\mc X,*}\left(\Pscr_\mc X(j)\right)\right)=\varrho^*c_1\left(f_{*}\left(\Pscr(j)\right)\right)=\varrho^*\ch_1\left(f_!\Pscr(j)\right)=\varrho^*\ch_1\left(f_!\Hscr^{\otimes j}\right)=\varrho^*c_1\left(f_*\Hscr^{\otimes j}\right).
    \]
    Similarly, we may repeat the above reasoning to get that, for each $j=1,2$
    \[
        \begin{tikzcd}
            0 \arrow[r,] &[-1.5 em] \mathfrak f_{0,\mc X,*}\left(\mc O_{\mathfrak C_{0,\mc X}}(j)\right)\arrow[r,]&[-1 em] f_{\mc X,*}\Hscr_{\mc X}^{\otimes j}\arrow[r,]&[-1 em] \mc Q_{4,j} \arrow[r,]&[-1 em] \R^1\mathfrak f_{0,\mc X,*}\left(\mc O_{\mathfrak C_{0,\mc X}}(j)\right)\arrow[r,]&[-1 em] \R^1\mathfrak f_{\mc X,*}\left(\Hscr^{\otimes j}\right)\arrow[r,] &[-1.5em] 0,
        \end{tikzcd}
    \]
    \[
        \begin{tikzcd}
            0 \arrow[r,] &[-1.5 em] \mathfrak f_{\mc X,*}\left(\mc O_{\mathfrak C}(j)\right)\arrow[r,]&[-1 em] \mathfrak f_{0,\mc X,*}\left(\mc O_{\mathfrak C_{0}}(j)\right)\arrow[r,]&[-1 em] \mc J_{j} \arrow[r,]&[-1 em] \R^1\mathfrak f_{\mc X,*}\left(\mc O_{\mathfrak C}(j)\right)\arrow[r,] &[-1 em] \R^1\mathfrak f_{0,\mc X,*}\left(\mc O_{\mathfrak C_{0}}(j)\right)\arrow[r,] &[-1.5em] 0,
        \end{tikzcd}
    \]
    where $\mc J_j$ is nothing but the pushforward to $\mc X$ of the twist by $j$ of the relative conductor quotient $\mc J$. Since by definition, $\H^0(\Gamma,\mc O_{\Gamma}{(1)})=\H^0(\Gamma_0,\mc O_{\Gamma_0}(1))=\H^0(C,H)$, the pullback maps  $\mathfrak f_{0,\mc X,*}\left(\mc O_{\mathfrak C_{0,\mc X}}(1)\right)\ra f_{\mc X,*}\Hscr_{\mc X}$ and $\mathfrak f_{\mc X,*}\left(\mc O_{\mathfrak C_{0,\mc X}}(1)\right)\ra f_{0,\mc X,*}\mc O_{\mathfrak C_{0,\mc X}}(1)$ are actually isomorphisms so that the two exact sequences give
    \[
        \left[\mathfrak f_{\mc X,*}\mc O_{\mathfrak C_\mc X}(1)\right]=\varrho^*f_*\Hscr.
    \]
    We may now also use the two exact sequences above to find expressions for $\left[\mc Q_{4,j}\right]$ and $\left[\mc J_j\right]$. Indeed, using the fact that, by relative Serre Duality, 
    \[
    \R^1\mathfrak f_{\mc X,*}\left(\mc O_{\mathfrak C}(1)\right)=\mathfrak f_{\mc X,*}\left(\mc O_{\mathfrak C}(2)\right)^\vee\otimes \varrho^*\left(\det(f_*\Hscr)\otimes \mc W^{\otimes 2}\right)^\vee,
    \]
    \[
    \R^1\mathfrak f_{\mc X,0,*}\left(\mc O_{\mathfrak C_0}(1)\right)=\mathfrak f_{\mc X,0,*}\left(\mc O_{\mathfrak C_0}(1)\right)^\vee\otimes \varrho^*\left(\det(f_*\Hscr)\otimes \mc W^{\otimes 2}\otimes \mc L^\vee\right)^\vee,
    \]
    and that, by our previous remarks,
    $\mathfrak f_{\mc X,*}\mc O_{\mathfrak C_\mc X}(2)\cong \varrho^*\mc Sym^2f_*\Hscr$,
    we get that
    \[
        \left[\mc Q_{4,1}\right]=\varrho^*\left(\left[\left(f_*\Hscr\right)^\vee\otimes \left(\det(f_*\Hscr)\otimes \mc W^{\otimes 2}\otimes \mc L^\vee\right)^\vee\right]-\left[\left(f_*\Ascr\right)^\vee\right]\right), 
    \]
    \[
        \left[\mc J_1\right]=\varrho^*\left(\left[\left(\mc Sym^2f_*\Hscr\right)^\vee\otimes \det(f_*\Hscr)^\vee\otimes \mc W^{\otimes -2}\right]-\left[\left(f_*\Hscr\right)^\vee\otimes \left(\det(f_*\Hscr)\otimes \mc W^{\otimes 2}\otimes \mc L^\vee\right)^\vee\right]\right).
    \]
    To translate the class of $\mc Y$ into something we can easily show to be tautological, we are only left with understanding how to express the first Chern class of the bundles $\mc Q_{4,j}^\eta$ and $\mc Q_j$ in terms of Chern classes of pushforwards of universal bundles on $\mc C$.

    \vskip 0.5 em

    Let now $\tau:\mc X\ra \mc X$ be the involution reversing the glueing signs (resp. in the case of cusps replacing scalars with tangents) and, calling $\mathfrak f_Z:\mc Z_\mc X\ra \mc X$ the restriction to the universal $Z$ of $\mathfrak f_\mc X:\mathfrak C\ra \mc X$, consider the map
    \begin{equation}\label{eq: chij}
        \chi_j:\mathfrak f_{Z,*}\mc N_{0,\mc X}(j)\ra \Qscr_j\oplus \tau^*\Qscr_j.
    \end{equation}
    By construction, the substack defined by the vanishing of $\det(\chi_j)$ is supported over the locus parametrising those ordered lifts of roots of $w_3$ where two tuples with opposite sign have collided. In particular, denoting by $\Delta_{i,k}^{opp}$ the substack of $\mc X$ parametrising the locus of collisions when the $i$--th point and the $k$--th point have opposite signs, we have that, since each collision is counted twice, 
    \[
    \left[V(\det(\chi_j))\right]=2\sum_{i<k}\left[\Delta_{i,k}^{opp}\right]
    \]
    Similarly, if one considers the evaluation map
    \begin{equation}\label{eq: ev}
        ev:\mathfrak f_{Z,*}\mc O_{\mc Z_\mc X}\ra \mc O_\mc X^{\oplus 3},
    \end{equation}
    we get $\varrho_*\left[V(\det(ev))\right]=\varrho_*\sum_{i<j}\left[\Delta_{i,j}\right]$, where $\Delta_{i,j}\subseteq \mc X$ parametrises collisions of the roots at indices $i,j$. Since $\varrho\circ \tau_i=\varrho$ for each $\tau_i:\mc X\ra \mc X$ flipping the glueing at the $i$--th root, we have 
    \[
    2\varrho_*\sum_{i<j}\left[\Delta_{i,j}^{opp}\right]=\sum_{i<j}\varrho_*\left(\left[\Delta_{i,j}^{opp}\right]+\tau_i^*\left[\Delta_{i,j}^{opp}\right]\right)=\varrho_*\sum_{i<j}\left[\Delta_{i,j}\right].
    \]
    Since both are degeneracy loci of the expected dimension, as when $Z$ is reduced the two maps have maximal rank, their fundamental classes are given by Portues' formula. Pushing them forward the above equality translates to
    \[
    2\varrho_*c_1(\Qscr_j)=\varrho_*\left(c_1(\mathfrak f_{Z,*}\mc N_{0,\mc X}(j))-c_1(\mathfrak f_{Z,*}\mc O_{\mc Z_\mc X})\right).
    \]

    Note also that, the perfect pairing $\mc N_0\otimes \mc N_0\ra \mc J$ gives, with rational coefficients that
    \[
        c_1(\mc N_0(j))=2c_1(\mc J(j))-c_1(\mc J).
    \]
    Grothendiek--Riemann--Roch then gives that, since $\mathfrak f_{Z,*}\mc J(j)=\varrho^*\mc J_j$ and $\deg(\varrho)=48$,
    \[
        \varrho_*c_1(\Qscr_j)=48 c_1(\mc J_j)-24c_1(\mc J_0).
    \]
    As for $\mc Q_{4,j}^\eta$, using the defining exact sequences
    \[
    0\ra \mc S_{4,j}\ra f_{4,*}\Pscr_{|_{\mc Z_{4}}}(j)\ra \mc Q_{4,j}^\eta\ra 0, \qquad 
    0\ra \Hscr_4^{\otimes j}\ra f_{4,*}\Hscr^{\otimes j}_{|_{\mc Z_{4}}}\ra \mc Q_{4,j}\ra 0,
    \]
    together with the fact that, by definition, the difference of the Chern classes of the line bundles $\mc Q_{4,j}^\eta$ and $\mc Q_{4,j}^0$ is independent of $j$, we get
    \[
       c_1(\mc Q_{4,j}^\eta)=c_1(\mc Q_{4,j})+c_1(\Hscr_4)-c_1(\mc S). 
    \]
    Indeed, this follows as before by combining Grothendieck--Riemann--Roch with the fact that $\Pscr$ is $2$--torsion. Combining all the formulas we have proven so far with \textbf{Claim} \ref{claim: the bad claim}, we thus get that, up to a positive rational multiple, the class of $HZ^-$ in $\mc R\mc G$ is given by
    \[
    \alpha_3-3\alpha_2-3h+2q_{4,1}+3k-2s+3j_2-j_3-j_0,
    \]
    where $\alpha_i:=c_1(f_*\Hscr^{\otimes j})$, $q_{4,1}:=c_1(\mc Q_{4,1})$ and $j_i:=c_1(\mc J_i)$. 
    The fact that $\mc J$ is invertible gives, by Grothendieck--Riemann--Roch that
    \[
    j_i=j_1+(j-1)c_1(\mathfrak f_{Z,*}\mc O_{\mc Z}(1)).
    \]
    In turn this implies that $3j_2-j_3-j_0=j_1+2c_1(\mathfrak f_{Z,*}\mc O_{\mc Z}(1))$. Using the fact that $\mc Z$ is defined in $\mathfrak L$ by the vanishing of the universal $w_3$ and using the previous expression for $j_1$, we get
    \[
    3j_2-j_3-j_0=-4w+3l,
    \]
    where $l:=c_1(\mc L)$ and $w:=c_1(\mc W)$. In turn, using the previous formula for $\mc Q_{4,j}$ gives us $\beta\in \QQ_+$ such that
    \[
        \beta\left[HZ^-\right]=\alpha_3-3\alpha_2-11h-16w+9l+2\theta+3k-2s,
    \]
    where $\theta:=c_1(f_*\Ascr)$. Now, Grothendieck--Riemann--Roch on $f$ gives that $\alpha_3-3\alpha_2=\lambda-3s$. Moreover, again by construction, $2s=l-w$. Indeed, fibrewise, we have that $f_*\Hscr^{\otimes 2}/\mc Sym^2f_*\Hscr$ is given by the section of $\H^0(C, H^2)/\mathrm{Sym}^2(\H^0(C,H))$ obtained by choosing a lift of $w_3$ and dividing by the equation defining $\ell$. In particular, we may identify it with $\mc W^\vee\otimes \mc L$. By definition now squaring sections gives a morphism of line bundles $\mc S^{\otimes 2}\ra \mc W^\vee\otimes \mc L$. This cannot be $0$ as otherwise $\Gamma$ would have $\eta$ induced by a totally tangent conic to $\Gamma$. These identities then give us:
    \[
        \beta\left[HZ^-\right]=\lambda-h-w.
    \]
    Note now though that, since the class of the contact conic divisor is a multiple of $\lambda$, if we prove that $h+w$ is also a multiple of $\lambda$, this will imply that $\left[HZ^-\right]=0$, concluding the proof by push and pull.

    \vskip 0.5 em

    Note first that, by adjunction, we have that,
    \[
    \omega_{\mathfrak f}=\mc O_{\mathfrak C}(3)\otimes \mathfrak f^*\left(\det(f_*\Hscr)\otimes \mc M\right).
    \]
    In turn, denoting by $\mc I$ the relative conductor ideal of $\nu:\mc C\ra \mathfrak C$, we have that
    \[
    f_*\omega_f\cong \mathfrak f_*\left(\mc I(3)\right)\otimes \det(f_*\Hscr)\otimes \mc M.
    \]
    Fibrewise, this is just saying that canonical forms on $C$ are given by cubics on $\Gamma$ vanishing at the singular points (counted with the correct multiplicities) of $\Gamma$. Since $\Gamma$ is a sextic, cubics on $\Gamma$ coincide with cubics on $\PP^2$ so that we may identify those cubics on $\Gamma$ with cubics on $\PP^2$ (in families $\mc P$) vanishing at the singular locus of $\Gamma$. In particular, all of them vanish at $Z$ so that, their restrictions to $\ell$ give us a surjective morphism
    \[
    f_*\omega_f\ra \mc W^\vee\otimes \det(f_*\Hscr)\otimes \mc M\ra 0.
    \]
    By definition, its kernel will be, fibrewise, the $5$--dimensional space of quadratic forms that vanish at $a_4$. However, since by assumption $\Ascr$ is the pencil induced by projection away from $a_4$, by \cite[The Base Point Free Pencil Trick]{ACGH}
    \[
    0\ra \det(f_*\Ascr)\otimes f_*\left(\omega_f\otimes \Ascr^{\otimes -2}\right) \ra f_*\Ascr\otimes f_*\Hscr \ra f_*\omega_f\ra \mc W^\vee\otimes \det(f_*\Hscr)\otimes \mc M\ra 0.
    \]
    Since, by Grothendieck--Riemann--Roch, $s=h+\theta$, taking Chern classes we obtain
    \[
    c_1(\mc W^\vee\otimes \mc V\otimes \mc M)=h+w=\lambda-h-w,
    \]
    as, by definition, $c_1(\mc M)=c_1(\mc W^{\otimes 2})$.
    With rational coefficients we thus get the desired result.
 \end{proof}

An immediate consequence of Lemma \ref{lem: the bad lemma} is the following. Let $Y_i^{j,-}$ be the stratum in $\mc R_6^1(2,2)$ defined as the image of the locus of $(C,\eta,A)$ having plane model under $|\omega_C\otimes A^\vee|$ with the singularity profile prescribed in the definition of $S_i^j$. We have checked in Lemma \ref{lemma: the miracle on 34th street} that $Y_i^{j,-}$ splits into two components according to whether the surface shares the singularity profile or two singular points are contracted. The only exception to this being $Y_3^-$ where the component where the surface also has, generically, an $A_7$ has the same image as one of the ones where the surface has an $A_5$ and an $A_1$ on the same fibre. In any case however we have that $Y_i^{j,-}$ splits into two components $X_i^{j,-}$, image of the locus where the surface shares the singularity type of the plane curve, and $T_i^{j,-}$. In particular, by Lemma \ref{lem: the bad lemma} there exist some $m_1,m_2>0$ such that 
\[
m_1\left[X_i^{j,-}\right]+m_2\left[T_i^{j,-}\right]=0\in \CH^\bullet(\mc R_6(2,2)).
\]
To prove tautology, modulo classes supported in $\mc Q$, of all the fundamental classes of the components of the $Y_i^{j,-}$, we are thus only left with addressing the tautology of either the $X_i^{j,-}$ or the $T_i^{j,-}$. The ideas we used to prove Lemma \ref{lem: the bad lemma} can be easily used to show tautology of the first ones. Indeed, as we checked in Remark \ref{lem: free the eta}, this coincides with the locus where the descent $\eta_\Gamma$ is locally free. Calling $\mc R\mc G_i^j$ the locus parametrising $(C,\eta,A)$ such that $(C,\eta)$ is a Brill--Noether general Prym curve not lying in $\mc Q$ and $A$ is a Gieseker--Petri special pencil such that the image curve $\Gamma$ under the complete linear series $\omega_C\otimes A^\vee$ has singularity profile as in $S_i^j$, we may then use the same exact techniques as in Lemma \ref{lem: the bad lemma} to define a finite cover $\mc X_i^j\ra \mc R\mc G_i^j$ such that the degeneracy locus of the pullback of the map $\mu$ in (\ref{eq: mu}) maps to the component $X_i^{j,-}$. One may then carry out the same exact computations to show:
\begin{lemma}
    For each $i,j$, the fundamental class $\left[X_i^{j,-}\right]=0\in \CH^{i+2}(\mc R_6(2,2))$. 
\end{lemma}
\begin{proof}
    We will only prove it for $i=1$, $j=2$, the other ones being completely analogous. Throughout we will use the same notation as in Lemma \ref{lem: the bad lemma}.

    \vskip 0.5 em

    Recall first that, by definition, in this case the curve $\Gamma$ will generically have a tacnode with tangent direction collinear with a node and one other node off this line, so that, this time, $Z$ will be given, in $\ell$, by $2a_1+a_3$. Up until the defintion of $\mc X$, we may proceed exactly as in Lemma \ref{lem: the bad lemma}. Now, to define $\mc X_1^2$. As in Lemma \ref{lem: the bad lemma}, to give some intuition of why we are making the choiches we are, we first give the generic fibrewise picture. At the node, both choices of $q_0$ isotropic lines give a descent that is locally free, so at $a_3$ we choose both glueings. At $a_1$, the completed local ring is $R:=\CC[[t]]\oplus t^2v\CC[[t]]$ with $v^2=1$, so that the completed normalisation is $\widetilde{R}=\CC[[t]]\oplus v\CC[[t]]$. Now, if $s$ is a rational section of $\eta_{\Gamma_0}$ and $s_1,s_2\in \widetilde R/I_{2a_1^++2a_1^-}\cong \CC[t]/(t^2)\oplus v\cdot \CC[t]/(t^2)$ are its values at the two points $a_1^+,a_1^-$ over $a_1$, writing the two as $\lambda_{i,1}+t\lambda_{i,2}+v\left(\lambda_{i,1}'+t\lambda_{i,2}'\right)$, the pairing $q_0$ sends them to $s_1s_2$ $mod$ $R/I\cong \CC[t]/(t^2)$. In particular, the $q_0$--isotropic $\CC[t]/(t^2)$ submodules giving the allowed glueings are $\CC[t]/(t^2)$, $v\cdot \CC[t]/(t^2)$, which correspond to choosing the same sign at the two infinitely near points, and $t\CC[t]/(t^2)\oplus vt\cdot \CC[t]/(t^2)$, which corresponds to choosing opposite signs. In particular, only the first two choices give a locally free descent $\eta_\Gamma$. Repeating this reasoning in families then gives the desired $4:1$ cover $\varrho:\mc X_1^2\ra \mc R\mc G_1^2$.

    \vskip 0.5 em

    We may then pullback $\mu$ and define $\mc Y_1^2$ as the locus where it fails to have maximal rank. Our geometric analysis of the strata then allows us to show, working as in \textbf{Claim} \ref{claim: the bad claim}, that forgetting the glueing data maps $\mc Y_1^2$ finitely onto $X_1^{2,-}$. We are thus only left with proving the vanishing of the pushforward. Keeping the notation from Lemma \ref{lem: the bad lemma}, the only thing we need to change is the evaluation map in (\ref{eq: ev}) which, denoting by $\mc D$ the universal $2a_1$ and by $\mc Z_3$ the universal $a_3$, has to be replaced with
    \[
    ev:\mathfrak f_{\mc Z,*}\mc O_\mc Z\ra \mathfrak f_{\mc D,*}\mc O_{\mc D}\oplus \mathfrak f_{3,*}\mc O_{\mc Z_3}. 
    \]
    Fibrewise, choosing coordinates centred at $a_1$, this is  just sending $f\mapsto (f(0),f'(0),f(a_3))$. In particular, this time the loci where $\chi_j$ and $ev$ fail to have maximal rank are given by $4\Delta_{1,3}^{opp}$ and $2\Delta_{1,3}$ respectively. Proceeding as in Lemma \ref{lem: the bad lemma} then gives the following relation
    \[
        \varrho_*\left(c_1(\Qscr_j)\right)=2\left(c_1(\mathfrak f_{\mc Z,*}\mc N_0(j))-c_1(\mathfrak f_{\mc Z,*}\mc O_\mc Z)+c_1(\mathfrak f_{\mc D,*}\mc O_{\mc D})+c_1(\mathfrak f_{3,*}\mc O_{\mc Z_3})\right).
    \]
    Since $\mc Z_3$ is a section, $c_1(\mathfrak f_{3,*}\mc O_{\mc Z_3})=0$. Denoting by $\epsilon_1:=c_1(\mathfrak f_{\mc D,*}\mc O_{\mc D})$, modulo $\epsilon$, we get the same relation as in Lemma \ref{lem: the bad lemma}. Following the exact same lines as in the lemma, we then have the desired vanishing modulo $\epsilon_1$. Since this is pulled back from $\mc R\mc G_1^2$, as it only depends on the plane model, its pushforward to $\mc R_6(2,2)$ will be the restriction of a tautological class in degree $3$. This is however $0$ by the presentation of the tautological ring given in Theorem \ref{thm: MAIN thm} as we are excising the trigonal locus.
\end{proof}

Similarly, if in the proof of Lemma \ref{lem: the bad lemma}, we choose the descend $\eta_{\Gamma_0}$ for which the section of $\eta\otimes \mc O_C(1)$ does not descend, we can repeat the same proof to show the vanishing of the fundamental classes of the $X_i^{j,+}$. Combining this with Theorem \ref{thm: chow for R0 in R0(2,2)} and Lemma \ref{lem: X ij and T ij have taut chow} we have reached the desired conclusion of the section.
\begin{theorem}\label{thm: R6 0 has taut Chow}
    Let $\Rcal_6(2,2) \subset\Rcal_6^\BN$ denote the complement of the totally tangent conic locus $\Qcal$. The Chow ring of $\Rcal_6(2,2)$ is tautological. 
\end{theorem}

\section{The Ramification Divisor of the Prym Map}\label{section: tot tg conic locus}
 
We move now to the second to last stratum we will have to consider, that is to  say, keeping the notation we have established in the Introduction, $\mc Q^\BN$, the intersection of $\mc R_6^\BN$ with the ramification divisor $\widetilde{\mc Q}$ of the Prym map $\mc P:\widetilde{\mc R}_6\ra \mc A_5$. Recall that $\widetilde{\mc R}_6$ denotes the compactification of $\mc R_6$ given by Beauville's allowable covers, see \cite{Beauvilleallowable}.
Since the methods we will use to achieve tautology of the Chow ring of $\mc Q^\BN$ will also be used in a later work to compute the Chow ring of $\mc A_5$, we will prove the results already for the partial compactification $\widetilde{\mc Q}^\BN$ parametrising those stable Prym curves whose Pryms do not lie in $\mc A_5^3$, cf. Section \ref{section: BN generla loc}.

\vskip 0.5 em

For the convenience of the reader, we briefly recall the model we are going to use to achieve our goal. For a more detailed exposition, see the original \cite{izadiContactConic}. Let $Q\subseteq \PP^3$ be a quartic surface and let $q_1$ be a singular point of $Q$. Up to a projective linear transformation, one may assume that $q_1=[1:0:0:0]$ so that, if $f_Q$ is the polynomial defining $Q$, the vanishing of $d_{q_1}f_Q$ will force the existence of $u_i(x_1,x_2,x_3)\in \H^0(\PP^2,\mc O_{\PP^2}(i))$ such that 
\[
f_Q=u_2x_0^2+u_3x_0+u_4.
\]
Now resolving the projection away from $q_1$ gives a morphism $\pi:Q_1:=\Bl_{q_1}Q\ra \PP^2$. Taking its Stein factorisation $Q_1\ra S\ra \PP^2$, induces a finite morphism $f:S\ra \PP^2$. By construction, $f$ fails to be surjective if and only if $Q$ is a cone with vertex $q_1$ and it is an isomorphism if and only if $q_1$ is a triple point of $Q$. In all other cases, $f$ is then a $2:1$ cover. In the frame for $\PP^3$ (and thus for $\PP^2$) that we chose above, $f$ is branched along a curve $\Gamma$ whose defining equation is $u_3^2-4u_2u_4$. As remarked in \cite{izadiContactConic}, $\Gamma$ always comes equipped with a totally tangent conic, $A:=V(u_2)$, which is the image under $\pi$ of the exceptional divisor. 

\vskip 0.5 em

In \cite{izadiContactConic} it was shown that, when $Q$ is a general nodal quartic singular at exactly $6$ points in general position, one could recover from $\Gamma$ and $A$ a general Prym curve of genus $5$. Their methods clearly hint at the fact that, by using $5$--nodal quartics instead, one should be able to give a unirational parametrisation of $\Qcal$. Since we are interested in computing the Chow ring, the question we aim to answer in this section is whether this map can be made proper and, in the affirmative case, which degenerations of this model we need to allow.

\vskip 0.5 em

Note first that, since the model at hand is tailored to curves that admit birational $\mathfrak g^2_6$--s, we should exclude all those allowable covers lying in the closure of the plane quintic, bi--elliptic and trigonal locus. Similarly, we should exclude all those allowable covers whose Prym is a decomposable abelian variety. One easily checks that, using the same notation as Lemma \ref{lem: prym graphs}, this only leaves points that lie in boundary strata indexed by the following Prym structures.
\begin{enumerate}[label=$\roman*)$]
    \item $\#V(\Gamma)=1$;
    \item $\#V(\Gamma)=2$, $g(v_2)=0$ and $e_{1,2}=4$;
    \item $\#V(\Gamma)=2$, $g(v_2)=0$ and $e_{1,2}=6$;
    \item $\#V(\Gamma)=3$, $g(v_2)=g(v_3)=0$, $e_{1,2}=e_{1,3}=3$ and $e_{2,3}=1$;
    \item $\#V(\Gamma)=3$, $g(v_i)=0$ for each $i$, $e_{1,2}=e_{2,3}=4$ and $e_{1,3}=0$;
\end{enumerate}
\begin{remark}
    Note that not all the types we allowed in Lemma \ref{lem: prym graphs} appear here. This is due to the fact that there the Prym map is easily seen to be unramified, see \cite{donagiPrymmap}.
\end{remark}
Moreover, since we are trying to understand these curves by their plane models, again as in Section \ref{section: BN generla loc} it will be convenient to work with the stack $\mc X$ defined in Corollary \ref{cor: good plane models}. The main objective of this first part of the section will be to understand which quartic surfaces give rise to geometric points of $\mc X$.

\vskip 0.5em

Since a hypersurface can fail to be normal if and only if it is singular along a divisor, the following lemma, which is the analogue of Lemmas \ref{lem: Q is normal in 2,2 case},  will show that no quartic giving rise to an allowable plane model can fail to be normal.
\begin{lemma}\label{lemma: Izadi's model: normality}
    Let $Q\subseteq \PP^3$ be a quartic hypersurface with a double point at $q_1\in \PP^3$ and let $Q_1$ be the blow--up of $Q$ at $q_1$. Let $\pi:Q_1\ra \PP^2$ be the morphism induced by resolving the projection from $q_1$ and call $\Gamma$ the branch locus of $\pi$. 
    Then, if there exists a curve $D\subseteq \mathrm{Sing}(Q)$, either $\Gamma$ is not reduced, or $D$ is a line through $q_1$ and its image is (at least) a quadruple point of $\Gamma$.
\end{lemma}
\begin{proof}
    The above form for $Q$ and $\Gamma$ imply that any singular point of $Q_1$ will map to a singular point of $\Gamma$, see also Lemma \ref{lemma: Izadi's model: singularities}.\ref{item: sing totally tanegnt model}. Thus, if $D$ is not a line passing through $q_1$, its image will then be a singular component of $\Gamma$.

    \vskip 0.5 em

    Assume now that $Q$ contained a line through $q_1$ in its singular locus. Up to a change of coordinates in $\PP^2$, we may assume $\ell=V(x_1,x_2)$. Let $p=[0:0:1]$ be its image under the projection. The fact that $Q$ is singular at $[0:0:0:1]$ then forces $u_3$ to vanish at $p$ and $u_4$ to vanish with order at least $2$ at $p$. The fact that $Q$ is singular at $[t:0:0:1]$ for arbitrary $t\in \CC$ then also forces $u_2$ and $u_3$ to vanish at $p$ with order at least $2$. In particular, we immediately get that $p$ is (at least) a quadruple point of $\Gamma$.
\end{proof}

Our constraints will also show that any singularity of $Q$ must be Du Val.
\begin{lemma}\label{lemma: Izadi's model: quartic}
    Keeping the notation of Lemma \ref{lemma: Izadi's model: normality}, assume that $Q$ is normal with $\mathrm{Sing}(Q)$ supported over $\{q_1,\dots,q_j\}$. 
    Then if any of the $q_i$ is not a Du Val singularity, either $\Gamma$ is not reduced or it has a point of multiplicity $3$ with the same tangent to each branch or it has a point of multiplicity at least $4$.
\end{lemma}
\begin{proof}
    Assume first that $q_1$ is not Du Val. Then the tangent cone of $Q$ at $q_1$ is not reduced, so that, by \cite{izadiContactConic}, we may choose coordinates on $\PP^3$ such that $Q$ is given by the vanishing locus of 
    \[
    f_Q:=x_1^2x_0^2+u_3x_0+u_4,
    \]
    where the $u_i$--s are homogeneous of degree $i$ in $x_1,x_2,x_3$ and $q_1=[1:0:0:0]$. Now, again as in \cite{izadiContactConic}, with these coordinates $\Gamma$ is given by the vanishing locus of
    \[
    g_\Gamma:=u_3^2-4x_1^2u_4.
    \]
    In particular for $\Gamma$ to be reduced, we need $u_3\notin (x_1)$. Now though, since the tangent cone of $Q$ at $q_1$ is $x_1^2$ and $q_1$ is not Du Val, we must have that $u_3(0,x_2,x_3)$ is a cube. Again, up to a linear change of coordiantes, we can assume it is $x_2^3$. This in turn implies that, blowing up $Q$ at $q_1$ there exists a unique singular point $q'_1$ of $Q_1$ in $E_1$. Note also that, since $q_1$ is not Du Val, it cannot be resolved by a sequence of blow--ups at isolated double points. In particular, $q'_1$ must also be non--Du Val. Choose coordinates $(xz,yz,z),(x,y)$ of $\Bl_{q_1}\PP^3$ centred around $q_1'$. With respect to these coordinates, $Q_1$ is given by the vanishing of
    \[
    f_1:=x^2+zu_3(x,y,1)+z^2u_4(x,y,1).
    \]
    Again $q'_1$ non--Du Val implies that the rank of the quadratic part of $f_1$ must be $1$ around $(0,0,0),(0,0)$. Writing 
    \[
    u_3(x,y,1)=\lambda_0x+\lambda_1xy+\lambda_2x^2+(x,y)^3, \qquad u_4(x,y,1)=\mu_0+\mu_1x+\mu_2y+(x,y)^2,
    \]
    this implies that $x^2+\lambda_0xz+\mu_0z^2$ is a square, which in turn requires $\mu_0=\frac{\lambda_0^2}{4}$. This rank $1$ condition also requires that the cubic part of $f_{1}(-\frac{\lambda_0}{2}z,y,z)$ be a cube. This in turn implies that $\mu_2=\frac{\lambda_1\lambda_0}{2}$.
    One then easily checks that this implies that the quadratic part of $g_\Gamma$ at $[0:0:1]$ vanishes and that its cubic part is a multiple of $x_1^3$. 

    \vskip 0.5 em

    Assume now $q_1$ Du Val and let $q_s$ be a non Du Val singular point of $Q$. Again we may choose coordinates such that $Q$ is given by the vanishing locus of $f_Q$ as above, $q_1=[1:0:0:0]$ and $q_s=[0:0:0:1]$. The fact that $q_s$ is not Du Val again requires the quadratic part of $f_Q(x_0,x_1,x_2,1)$ to have rank at most $1$. If it has rank $0$, then $\Gamma$ is forced to have at least a quadruple point at $p_s$.
    
    Assume now that the rank is $1$. If $u_2$ vanishes at $p_s$, while  $u_3$ and $u_4$ are forced to vanish at $p_s$ with order at least $2$. Again, up to a linear change of coordinates, we may assume $u_4(x_1,x_2,1)=x_1^2+(x_1,x_2)^3$ so that, working as above, the cubic part of $g_\Gamma$ is $v_1x_1^2$, where $v_1$ is the linear part of $u_2$. Now, if $v_1(0,y,1)\neq 0$, the local form of $f_Q$ at $q_s$ would give a singularity of type $D$, which is Du Val. 

    \vskip 0.5em
    Finally, if $u_2$ did not vanish at $p_s$, in a formal neighbourhood of $q_s$, $f_Q$ would be given by
    \[
    \left(\sqrt{u_2(x,y,1)}x_0+\frac{u_3(x,y,1)}{2\sqrt{u_2(x,y,1)}}\right)^2+\frac{g_\Gamma(x,y,1)}{4u_2(x,y,1)}.
    \]
    Asking for this to lie in $\mathfrak m_{q_s}^2$ forces $g_\Gamma(x,y,1)\in \mathfrak m_{p_s}^3$. Moreover, since $q_s$ is not Du Val, this has to be either $0$ or a cube, giving us the desired result.
\end{proof}

The goal of this third lemma is then to analyse exactly how the singularities of $Q$ translate to singularities of the discriminant curve $\Gamma$.
\begin{lemma}\label{lemma: Izadi's model: singularities}
    Keeping the notation of Lemma \ref{lemma: Izadi's model: quartic}, assume that $Q$ has only Du Val singularities. Then, calling $P_1:=\pi(E_1\cap \mathrm{Sing}(Q_1))$, $p_i:=\pi(q_i)$, we have the following.
    \begin{enumerate}[label=$\roman*)$]
        \item\label{item: sing totally tanegnt model} $
        \mathrm{Sing}(\Gamma)=P_1\cup\{p_2,\dots,p_j\}\cup \left\{r_i\right\}_{i\in I}$,
        where the $r_i$--s are the images under $\pi$ of the lines through $q_1$ that are contained in $Q$ and whose strict transforms do not pass through any singularity of $Q_1$;
        \item\label{item: totally tanegnt embedding at ram nodes} with the above notation, the $r_i$--s are all simple nodes;
        \item\label{item: totally tgt no D E at proj} if $q_1$ is a $D$ or $E$ singularity, then $\pi(E_1)=:A$ is a double line.
    \end{enumerate}
    From now on we shall assume that $Q$ has a singularity of type $A_d$ at $q_1$ and, if $d\geq 2$, we will denote by $\ell\subseteq \PP^3$ the line whose tangent direction is contained in the singular locus of the tangent cone of $Q$ at $q_1$.
    \begin{enumerate}[label=$\roman*)$, start=4]
        \item\label{item: totally tgt bad sing at proj}  $\ell$ cannot contain two distinct singular points other than $q_1$ as otherwise $\ell\subseteq \mathrm{Sing}(Q)$. The same holds if $\ell$ contains $3$ (or more) singular points, possibly infinitely near with vanishing quadratic jet; 
        \item\label{item: totally tgt bad Ad at proj} if $\ell\subseteq Q$ and it contains a singular point $q_s$ of type $A_n$, then the singularity of $\Gamma$ at $\pi(\ell)$ will have $\delta$--invariant at least $\lfloor\frac{d+n}{2}\rfloor$;
        \item\label{item: totally tgt no E} if any of the $q_s$--s with $s>1$ is a singularity of type $E$, then $\Gamma$ will have a triple point at its image with the same tangent to each branch;
        \item\label{item: tot tgt what bad at sing at proj 2} if $q_1$ is an $A_d$ singularity with $d\geq 4$ and, calling $\ell$ the intersection of the two planes of the tangent cone at $q_1$, the tangent direction of the strict transform of $\ell$ in $Q_1$ lies in the intersection of the two planes in the tangent cone of $\ell\cap E_1$, then $\Gamma$ will have a triple point at its image;
        \item\label{item: tot tgt what goes bad 1} if $q_s$ is an $A_d$ singularity with $d\geq 2$ and, calling $\ell$ the intersection of the two planes of the tangent cone at $q_s$, $q_1\in \ell$ then $\Gamma$ will have a triple point at $p_s$;
        \item\label{item: tot tgt what goes bad 2} if $q_s$ is an $A_d$ singularity with $d\geq 2$ and there exists a plane $H\subseteq \PP^3$ containing $q_1,q_s$ such that $H\cap Q$ has an $A_n$ singularity with $n\geq 3$ and tangent direction in $\ol{q_1q_s}$, then $\Gamma$ will have a triple point at $p_s$.
        \item\label{item: tot tgt what goes bad 3} in both \ref{item: tot tgt what goes bad 1} and \ref{item: tot tgt what goes bad 2}, $q_s$ is the unique singularity of $Q_1$ lying in the strict transform of the line $\ol{q_1,q_2}$.
        \item\label{item: totally tgt Ad at proj} if $d\geq 2$, then $\Xi:=\pi(E_1)$ will be singular and, calling $\ell$ the line of $\PP^3$ defined by its singular point, if $\ell\not\subseteq Q$, if $d\geq 3$ $\pi(\ell)$ will be an $A_{d-2}$ singularity of $\Gamma$, if $d=2$ it will not lie in $\Gamma$;
        \item\label{item: totally tgt what goes bad but we cannot exclude} if $q_s$ is an $A_n$ singularity of $Q$, then $p_s$ is an $A_{n}$ singularity of $\Gamma$ if and only if the line $\ol{q_1q_s}$ is not contained in $Q$ and no other singularities lie in $\ol{q_1q_s}$;
        \item\label{item: totally tgt what goes bad but we cannot exclude 1} if $q_1$ is an $A_d$ singularity, $q_s$ is an $A_n$ singularity of $Q$ that does not satisfy \ref{item: tot tgt what goes bad 1}, the line $\ol{q_1q_s}$ is contained in $Q$ then $p_i$ will be an $A_{n+1}$ singularity if and only if $\ol{q_1q_s}$ is not contained in the singular locus of the tangent cone at $q_1$;
        \item\label{item: totally tgt what goes bad but we cannot exclude 2} if $q_1$ is an $A_d$ singularity with $d\geq 2$, $q_s$ is an $A_n$ singularity of $Q$ that does not satisfy \ref{item: tot tgt what goes bad 1}, the line $\ol{q_1q_s}$ is the common line to the two planes in the tangent cone of $Q$ at $q_1$, does not satisfy \ref{item: tot tgt what bad at sing at proj 2} and contains no other singularities, then $p_i$ will be an $A_{d+n-1}$ singularity;
        \item\label{item: totally tgt what goes bad but we cannot exclude 3} if $q_1$ is an $A_1$ singularity and there exist singular points $q_s,q_t$ that do not satisfy \ref{item: tot tgt what goes bad 1}, are of type $A_{n_s}$ and $A_{n_t}$ respectively and the line $\ol{q_1q_s}$ contains $q_t$, then $p_{s}=p_{t}$ will be an $A_{1+n_s+n_t}$ singularity;
        \item\label{item: totally tgt what goes bad but we cannot exclude 4} Choosing $q_1,q_s,q_t$ as in \ref{item: totally tgt what goes bad but we cannot exclude 3}, $\ol{q_1q_s}$ cannot contain any other singularities.
    \end{enumerate}
\end{lemma}
\begin{proof}
    This is mainly a matter of ordinary local computations. 

    \begin{enumerate}[label=$\roman*)$]
        \item Assume first that $q\in E_1$ were to be a singular point of $Q_1$. Then the tangent cone of $Q$ at $q_1$ must be reducible. If it is reduced, then it is given by the union of $2$ planes and $q$ must correspond to the intersection of their projectivisation $\PP TC_{q_1}Q\subseteq \PP T_{q_1}\PP^3$. As in \cite{izadiContactConic}, we may choose coordinates on $\PP^3$ such that $Q$ is given by the zero locus of 
        \[
        f_Q:=u_2x_0^2+u_3x_0+u_4,
        \]
        where $u_i$ is a form of degree $i$ in the variables $x_1,\dots, x_3$, $q_1=[1:0:0:0]$ and $u_2=x_1x_2$. Choosing now local coordinates $(\mu z,\nu z,z),(\mu,\nu)$ on $\Bl_{q_1}\PP^3\subseteq \PP^3\times \PP^2$ centred around $q$, we have that $Q_1$ is given by 
        \[
        \mu\nu+zu_3(\mu,\nu,1)+z^2u_4(\mu,\nu,1)=0.
        \]
        Asking for $q$ to be a singular point is then equivalent to asking $u_3(0,0,1)d_0z=0$, which then implies that $u_3(0,0,1)=0$.
        Let now $p:=[0:0:1]\in \PP^2$. Since, as in \cite{izadiContactConic}, in these coordinates $\Gamma$ is the vanishing locus of $g_{\Gamma}:=u_3^2-4u_2u_4$, the above computations show that $p\in \Gamma$ and $d_pg_{\Gamma}=0$. $D$ and $E$ singularities are dealt with in a similar fashion, the only difference being that the tangent cone there will not be reduced. We omit the proof, because, as we shall see in \ref{item: totally tgt no D E at proj}, for our porpouses those cases are not interesting.
        
        Assume now for $q_s$ to be one of the singular points of $Q$ with $s>1$. Again we may choose coordinates on $\PP^3$ such that $Q$ is given by the zero locus of $f_Q$ as above, $q_1=[1:0:0:0]$ and $q_s\in V(x_0)$. With respect to these coordinates, the curve $\Gamma$ is given by the vanishing locus of $u_3^2-4u_2u_4$. Now since $q_s$ is a singular point of $Q$ we have that
        \[
        d_{q_s}f_Q=u_3(p_s)d_{0}x_0+d_{p_s}u_4=0,
        \]
        which then implies that $u_3(p_s)=0$ and that $d_{p_s}u_4=0$.
        Now $p_s\in Q$ implies that $u_4(p_s)=0$ so $p_s\in \Gamma$. Now the above equalities show that
        \[
        d_{p_s}\left(u_3^2-4u_2u_4\right)=u_3(p_s)d_{p_s}u_3-4\left(u_4(p_s)d_{p_s}u_2+u_2(p_s)d_{p_s}u_4\right)=0.
        \]
        Similarly, if $q\in Q$ were to be any other point of $Q$, we may repeat the previous reasoning to show that, if $p:=\pi(q)\in \Gamma$ satisfies $d_{p}\left(u_3^2-4u_2u_4\right)=0$, we must have either $u_2(p)=0$, in which case the line $\ol{q_1q}$ would be fully contained in $Q$ or $d_pu_4=0$, in which case $d_qf_{Q}=0$ and thus $q=q_i$ for some $i$.
        \item By the proof of \ref{item: sing totally tanegnt model}, we may choose coordinates $x_0,\dots, x_3$ on $\PP^3$ such that $Q$ is the vanishing locus of $f_Q:=u_2x_0^2+u_3x_0+u_4$, $q_1=[1:0:0:0]$ and $q:=[0:r_i]\in Q$. With these coordinates, $u_s(r_k)=0$ for each $s=2,3,4$ and $d_{r_i}u_4\neq 0$. Note also that, since we are assuming that $r_i\neq p_s$ for each $s$, $r_i\notin P_1$, we have that $Q_1$ is non--singular along the strict transform of the line $\ol{q_1q}$. In particular, for each $t\in \PP^1_\CC$,
        \[
        t^2d_{r_i}u_2+td_{r_i}u_3+d_{r_i}u_4\neq 0,
        \]
        which in turn implies that $u_2$ also vanishes simply at $r_i$. If $u_3$ also vanishes simply at $r_i$, we may immediately conclude. Assume now that this was not the case and choose \'etale local coordinates $x=u_2,y$ centred around $r_i$. In this coordinates, $u_4=ax+by+\mathfrak m_{\boldsymbol{0}}^2$ with $a,b$ not both $0$ and $u_3\in \mathfrak m_{\boldsymbol{0}}^2$. The above condition for the differential then translates to $b\neq 0$. So, up to refining the \'etale neighbourhood, we may choose $u_4=y$. Since in these coordinates the quadratic part of $u_3^2-4u_2u_4$ is $-4xy$, we are done.
       \item By \cite[Corollary 2.3]{izadiContactConic}, $\pi(E_1)$ is given by the zero locus of $u_2$. As we saw in \ref{item: sing totally tanegnt model}, if $q_1$ were to be a $D$ or $E$ singularity, $u_2$ would be a square, giving the desired conclusion;
        \item The second hypothesis is equivalent to the point becoming infinitely near in the direction of $\ell$. Since being singular along a line is a closed condition, we will only need to check it when the extra singularities, $q_s,q_t$ are distinct and different from $q_1$. Again choose a frame on $\PP^3$ such that $Q$ is given by the zero locus of $f_Q$ as above, $q_1=[1:0:0:0]$, $\ell=V(x_1,x_2)$, $q_s=[0:0:0:1]$ and $q_t=[1:0:0:1]$. Let now $q=[t_0:0:0:t_1]\in \ell$, $p:=[0:0:1]$. Since $Q$ has degree $4$, by Bezout's theorem, $q\in Q$. In particular, as we saw in \ref{item: sing totally tanegnt model}, $u_2(p)=u_3(p)=u_4(p)=0$. Now though, again by \ref{item: sing totally tanegnt model}, $d_{q_s}f_Q=0$ implies that $d_{p}u_4=0$, while $d_{q_t}f_Q=0$ implies that $d_{p}u_3=0$ so that $d_qf_Q=0$.
        \item Choose a frame for $\PP^3$ such that $Q$ is given by the zero locus of $f_Q$ as above, $u_2=x_1x_2$, $q_1=[1:0:0:0]$ and $q_s=[0:0:0:1]$. Let $p_s:=[0:0:1]$. Note that $d_{p_s}u_3\neq 0$ as, otherwise, as we saw in \ref{item: sing totally tanegnt model} $\ell\subseteq \mathrm{Sing}(Q)$. Note also that, by \cite{izadiContactConic}, since $Q$ is singular at $q_S$, $u_4\in (x_1,x_2)^2$.

        Locally, i.e. in a formal neighbourhood of $\ell$, we may view the projection as the structure map
        \[
        \Proj\left(\CC[[x,y]][x_0,x_3]\right)\ra \Spec\left(\CC[[x,y]]\right),
        \]
        where the grading of $\CC[[x,y]][x_0,x_3]$ is given by the degree as a polynomial in $x_0,x_3$.
        Since the $\delta$ invariant is preserved by passing to formal neighbourhoods, we may do our computations in this setting. In this formal neighbourhood of $\ell$, as we saw for example in \ref{item: sing totally tanegnt model}, the surface $Q_1$ is given by the vanishing of
        \[
        \hat f:=xyx_0^2+u_3(x,y,1)x_0x_3+u_4(x,y,1)x_3^2.
        \]
        For simplicity, write now $t=\frac{x_0}{x_3}$ and $s=t^{-1}$.
        The fact that $d_{p_s}u_3\neq 0$ implies that, up to rescaling $x$ by a unit of $\CC[[x,y]]$, $Q$ is given by $\alpha(x,y)t^2+xt+\beta(x,y)=0$ with $\alpha,\beta\in \mathfrak m_{\boldsymbol 0}^2$. Up to translating $x,t$ by a power series in $y$, we may assume $\beta(x,y)=\gamma(y)+x^2\delta(x,y)$. Since at $(0,0)$, when considered as an element of $\CC((x,y))[t]$, $\alpha(x,y)t^2+xt+\delta(x,y)$ has non--$0$ differential, by the implicit function theorem we may translate $t$ by a power series in $x,y$ such that, in the new variables, we have
        \begin{equation}\label{eq: local expression of f without changinng the directions}
            \hat f=\alpha'(x,y)t^2+xt+\gamma'(y),\qquad \alpha',\gamma'\in \mathfrak m_{\boldsymbol 0}^2.
        \end{equation}
        In particular, translating $x$ by $\alpha't$, we obtain $xt+\gamma'(y)=f$. Since $Q$ has an $A_n$ singularity at $q_s$, $\gamma'\in \mathfrak m_0^{n+1}$. Now since, up to the last change of coordinates, we never mixed $x$ and $t$, setting $s=t^{-1}$, we get
        \[
        \hat f=\gamma'(y)s^2+xs+\alpha',\qquad  \gamma'\in \mathfrak m_0^{n+1}, \alpha'\in \mathfrak m_{(x,y)}^2.
        \]
        Repeating the above reasoning then gives a change of coordinates where $\alpha'$ depends only on $y$ and lies in $\mathfrak m_{0}^{d-1}$. Note that this does not change $\gamma'$ as the changes will only affect $x$ and $s$. Since, in all our coordinate changes, we never changed $x,y$ by using something depending on $t$ or $s$, we could have followed all our transformations in these coordinates to keep our map as the structure morphism 
        \[
        \Proj\left(\CC[[x,y]][x_0,x_3]\right)\ra \Spec\left(\CC[[x,y]]\right).
        \]
        In particular, in these coordinates the discriminant curve has equation $x^2-4\alpha'(y)\gamma'(y)$, thus proving the desired result.
        \item this is done exactly as in Lemma \ref{lemma: Izadi's model: quartic}.
        \item we will prove it by showing that again in this case we would have a triple point at $p:=\pi(\ell)$. Choose coordinates $(xz, yz, z),(x,y)$ centred on $\ell$ (here we identify the exceptional divisor with $\PP T_{q_1}\PP^3$ so that $\ell$ defines a point in it) of the blow--up of $\PP^3$ at $q_1$ so that $Q_1$ is given by the vanishing of
        \[
        f:=xy+ zu_3(x,y,1)+z^2u_4(x,y,1).
        \]
        Now the tangent cone at $\ell=(0,0,0),(0,0)$ is, by definition, given by the quadratic part of $f$ and its singular locus is the strict transform of $\ell$ if and only if this quadratic part is $xy$. In particular, $u_3$ cannot vanish simply at $(0,0,1)$. Similarly, $u_4$ has to vanish at $(0,0,1)$. Now using the fact that $\Gamma$ is the vanishing locus of $u_3^2-4x_1x_2u_4$, this implies that $\Gamma$ has a triple (or worse) point at $p$.
        \item Again choose coordinates on $\PP^3$ such that $Q$ is the vanishing locus of $f_Q$ as above, $q_1=[1:0:0:0]$ and $q_s=[0:0:0:1]$. The fact that the singular locus of the tangent cone at $q_s$ passes through $q_1$ implies that the quadratic part of $f_Q(x_0,x_1,x_2,1)$ is $x_1x_2$. In particular, this says that $u_2(0,0,1)=0$ and that $u_3,u_4$ vanish with order at least $2$ at $[0:0:1]$. One then immediately checks that $\Gamma$ will have at least a triple point at $p_s$.
        \item This follows immediately from \ref{item: tot tgt what goes bad 1}. Indeed, the two are equivalent. We decided to include this because, while the first one is the correct algebraic condition, this one gives the cleaner geometric picture we will use in the future.
        \item working as in \ref{item: totally tgt bad sing at proj} one checks that the whole line would be singular.
    \end{enumerate}
    The other points are either easier versions of \ref{item: totally tgt bad Ad at proj} or are proven similarly to \ref{item: totally tgt bad sing at proj}.
\end{proof}

\begin{remark}
    We will see in Lemma \ref{lem: the allowed cases tot tgt} what happens when $Q$ has $D$ singularities away from the point of projection. In principle we could have done it here, but, unlike $E$ or non--Du Val singularities, the reason why the discriminant curve cannot define a geometric point of $\widetilde{Q}^\BN$ will become clear only after we have understood exactly how the $2$ torsion sheaf $\eta$ appears. As such, we postpone the proof to Lemma \ref{lem: the allowed cases tot tgt}.
\end{remark}

Keeping the notation of Lemma \ref{lemma: Izadi's model: singularities}, assume that $Q$ has only $A_n$ singularities and choose $d$ such that $q_1$ is an $A_d$ singularity and let $q_2,\dots, q_j,q_1'$ be the singular points of $Q_1$, where $q_1'$ is the $A_{d-2}$ singularity of $Q_1$ above $q_1$. Assume moreover that, for each $i$, at most one $q_k$ lies in the line $\ol{q_1,q_i}$. Let $p_i:=\pi(q_i)$, $p_1:=\pi(q'_1)$ and assume that each $q_i$ is an $A_{d_i}$ singularity of $Q$. We will denote by $\nu:C\ra \Gamma$ the curve obtained by blowing up $p_i$ $\lfloor\frac{d_i+1}{2}\rfloor$--times and $p_1$ $\lfloor\frac{d-1}{2}\rfloor$--times.
\begin{remark}
    Note that, if more than one $q_i$, $q'_1$ lies in the preimage of $p_i$, one should blow--up $\Gamma$ at $p_i$ a number of times equal to the sum of the delta invariants.
\end{remark}
\begin{remark}
    By definition, whenever $\Gamma$ has a triple point, after the last blow--up, we contract any exceptional bridge lying over the point. Recall that, by Lemma \ref{lemma: Izadi's model: singularities}, $\Gamma$ may have a triple point only if \ref{item: tot tgt what goes bad 1} happens. In that case, since $Q$ is normal, no other singular point may be contained in $\ell$.
\end{remark}

With the above conventions on $C$, the following lemma characterises which Prym structures can arise through this model.
\begin{lemma}\label{lemma: Izadi's model: totally tangent conic}
    Keeping the above notation, we have that:
    \begin{enumerate}[label=$\roman*)$]
        \item\label{item: totally tangent how to get eta no component} if $\Xi:=\pi(E_1)$ does not share a component with $\Gamma$, there exists a degree $6$ effective Weil divisor, $D$, on $C$ such that $2D=\nu^*\Xi\in |\mc O_C(2)|$;
        \item\label{item: totally tangent how to get eta yes component} if $\Xi:=\pi(E_1)$ and $\Gamma$ have common components, there again exists a degree $6$ effective Weil divisor, $D$, on $C$ such that $2D=\nu^*\Xi\in |\mc O_C(2)|$;
        \item\label{item: totally tangent how to get eta}the above construction works in families to give a morphism
        \[
        \Qscr\ra \widetilde{Q}^\BN,
        \]
        where $\Qscr$ is the quotient stack parametrising quartic surfaces of $\PP^3$ singular at $5$ possibly infinitely near ordered double points $q_1,\dots, q_5$ of type $A_{n_i}$, with $n_i\leq 2$ for each $i$.
    \end{enumerate}
\end{lemma}
\begin{proof}
    Again this will be a matter of local computations. Note first that, as a consequence of Lemma \ref{lemma: Izadi's model: singularities}, the curve $C$ will be nodal and its nodes are in bijection with the lines through $q_1$ that are fully contained in $Q$ and such that either the image is a triple point or, calling $S\subseteq \{q_1',q_2,\dots, q_j\}$ the subset of (distinct!) singular points of $Q_1$ contained in the strict transform of this line and assuming that each $q\in S$ is an $A_{n_q}$ singularity, for each $q\in S$, $n_{q}$ is even.
    
    \begin{enumerate}[label=$\roman*)$]
        \item By assumption, $\Xi$ has even order at each smooth point of $\Gamma$. Moreover, by the above remark on the singularities of $C$, the conic $\Xi$ will pass through any point of $\Gamma$ that is the image of a singular point of $C$. Let $\nu':C'\ra C$ be the normalisation of $C$ and let $S$ be the reduced inverse image of its singular locus. Note also that, calling $\sigma_2$ the pullback of $u_2$ to $C'$, $\sigma_2$ vanishes with odd degree at each one of the points of $S$. 
        
        \vskip 0.5 em
        
        Indeed, let $p=[0:0:1]$ be the image in $\Gamma$ of a singular point of $C$ and choose a for $\PP^3$ such that $q_1=[1:0:0:0]$ and
        \[
        f_Q=u_2x_0^2+u_3x_0+u_4,\qquad g_\Gamma=u_3^2-4u_2u_4.
        \]
        If $p$ is a double point, one may do this by working locally as in Lemma \ref{lemma: Izadi's model: singularities}.\ref{item: totally tgt bad Ad at proj}. Assume now that $p$ is a triple point. Then, by Lemma \ref{lemma: Izadi's model: singularities}, there exists a unique singular point $q_s$ of $Q_1$ of type $A_n$, $n\geq 2$ having the line determined by $p$ as the intersection of the two planes in its tangent cone. choosing a formal neighbourhood of $p$, we may rewrite the projection in a formal neighbourhood of the line as 
        \[
        \Proj\left(\CC[[x,y]][t_0,t_1]\right)\ra \Spec\left(\CC[[x,y]]\right).
        \]
        In these coordinates, $Q$ is given by the vanishing of $\alpha(x,y)t_0^2+\beta(x,y)t_0t_1+\gamma(x,y)t_1^2$, while $\Gamma$ by that of $\beta^2-4\alpha\gamma$. Note that, without loss of generality, we may assume $q_s$ is at $[1:0]$. Indeed, if the singularity does not lie on the exceptional divisor, we may just exchange the role of $\alpha$ and $\gamma$. Since their product is a square they will have the same parity.
        This choice forces $\alpha,\beta\in \mathfrak m_p^2$, $\gamma\in \mathfrak m_p$ so that, denoting by $\alpha_2$ the quadratic part of $\alpha$ and by $\gamma_1$ the linear part of $\gamma$, locally around $p$, $\Gamma$ is given by
        \[
        \alpha_2\gamma_1=0 \quad  mod\ \mathfrak m_p^4.
        \]
        Note also that, since we are assuming $Q$ normal and $q_s$ of type $A_n$, $\gamma_1\neq 0$, while $\alpha_2$ has rank $2$. Now, if $\alpha_2\notin (\gamma_1)$, at the two branches of $\alpha$ the order of contact will be odd. Similarly, since the total order must be even, even if $\gamma_1$ coincided with one of the two branches of $\alpha$, at the other branch the contact would be odd, forcing odd contact with both branches of $\alpha$. Since these determine the two intersection points of the exceptional bridge we contract to obtain $C$, we are done.

        \vskip 0.5 em

        The above discussion then implies that $\mathrm{div}(\sigma_2)+S$ will be divisible by $2$ so that $D':=\frac{\mathrm{div}(\sigma_2)+S}{2}$ is an integral divisor containing $S$. Let $\mc I_D:=\nu'_*\mc O(-D')$. Since $S\subseteq D'$, this defines an ideal subsheaf of $\mc O_C$. One asily checks that, by definition, $\nu^*\Xi=2D$ so that, since $\Xi$ is not a double line, $\eta:=\mc O_C(1)(-D)$ is a non--trivial torsion free sheaf with $\eta^{\otimes 2}=\mc O_C(-S)$.
        \item writing $\Gamma$ as the vanishing locus of $u_3^2-4u_2u_4$, we immediately get that on a common component, both $u_2$ and $u_3$ vanish identically. Choose now a linear form $\ell$ such that $h_\ell:=u_2\ell^2+u_3\ell+u_4$ does not vanish identically on any component of $\Gamma$. Note that, on a branch of $\Gamma$ where $u_2\neq 0$, $h_\ell$ and $u_2$ have the same parity, indeed, by definition, $u_2h_\ell$ is a square. Moreover, on a common component of $\Gamma$ and $\Xi$, $h_\ell=u_4$. We may thus repeat the reasoning in \ref{item: totally tangent how to get eta no component} to $h_\ell$ to find a divisor $D_\ell$ such that $2D_\ell=\nu^*V(h_\ell)$, calling $\eta:=\mc O_C(2)(-D_\ell)$ one has $\eta^{\otimes 2}\cong \mc O_C(-S)$. One easily checks that, up to an isomorphism, $\eta$ is independent on the choice of $\ell$ and that, using the equation defining $\Gamma$, outside of a common component, $\eta$ coincides with the one we defined in \ref{item: totally tangent how to get eta no component}. 
        \item This follows immediately from the fact that, even when $u_2$ and $\Gamma$ do not share a component one may repeat the second construction. Indeed, since both stacks are smooth algebraic stacks over the big \textit{fppf} site, we need only prove this for families over local affine schemes $S=\mathrm{Spec}(A)$. Now let $Q_S\ra S$ be a family of quartic surfaces as above and choose $\ell_0\subseteq \PP^2_{S_0}$ general enough so that at every fibre $V(h_{\ell_0})$ and $\Gamma_0$ do not share a component. By upper semicontinuity, any lift $\ell\subseteq \PP^2_S$ will produce a quartic form $h_\ell$ whose vanishing locus does not share a component with $\Gamma_S$ on any fibre. Now working exactly as in \ref{item: totally tangent how to get eta yes component} gives the desired result.
    \end{enumerate}
\end{proof}

Combining Lemma \ref{lemma: Izadi's model: normality}, Lemma \ref{lemma: Izadi's model: quartic}, Lemma \ref{lemma: Izadi's model: singularities} and Lemma \ref{lemma: Izadi's model: totally tangent conic}, we may now give a full characterisation of the domain of definition of the map to $\widetilde {\mc R}_6$ defined by the construction in \cite{izadiContactConic}, i.e. the one that allowed us to define the map in Lemma \ref{lemma: Izadi's model: totally tangent conic}.\ref{item: totally tangent how to get eta}.
The main objective of this lemma will be to show that, if $(C,\eta)$ is a geometric point of $\widetilde{\mc Q}^\BN$, then any plane model defined as in Corollary \ref{cor: good plane models}, will give rise to a quartic as in Lemma \ref{lemma: Izadi's model: totally tangent conic}.
\begin{lemma}\label{lem: the allowed cases tot tgt}
    Let $(C,\eta)$ be a geometric point $\widetilde{\mc Q}^\BN$ and let $C\ra \Gamma\subseteq \PP^2$ be an allowed $\mathfrak g^2_6$ in the sense of Corollary \ref{cor: good plane models}. Then $\eta$ is induced by a totally tangent conic $\Xi\subseteq \PP^2$. Furthermore, calling $Q\subseteq \PP^3$ the quartic surface defined by $\Gamma$ and $\Xi$, $Q$ has at most $A_d$ singularities, all of them obtained from $5$ possibly infinitely near double points of type $A_{n_i}$, $n_i\leq 2$ for each $i$.
\end{lemma}
\begin{proof}
    Note that, thanks to our previous Lemmas, once we will have proven that $\eta$ is induced by a totally tangent conic in the sense of Lemma \ref{lemma: Izadi's model: totally tangent conic}, the only thing left to prove is that $Q$ cannot have singularities of type different from $A_n$ at any one of the $q_2,\dots,q_j$.

    \vskip 0.5 em
    
    Let $\mc U\subseteq \widetilde{\mc Q}^\BN$ be the open parametrising smooth Gieseker--Petri general Prym curves. Now, for example since the coarse moduli space $\ol R_6$ is projective, for each geometric point $x\in \widetilde{\mc Q}^\BN$ there exists a DVR $R$ and a map $g:Spec(R)\ra \widetilde{\mc Q}^\BN$ mapping the closed point to $x$ and the generic point to the generic point of a curve in $\mc U$. Let $C_R\ra Spec(R)$ be the family of Prym curves induced by $g$ through the $2$--Yoned Lemma, let $K$ be the function field of $Spec(R)$ and let $\phi:C_K\ra \Gamma_K\subseteq \PP^2_K$ be the $\mathfrak g^2_6$ on the generic fibre giving $\eta$ as $\phi^*\mc O(1)(-D)$ where $D$ is the half--contact divisor of a totally tangent conic $\Xi_K=V(u_{2,K})$. Now, by Corollary \ref{cor: good plane models}, there exists a unique $\phi_R:C_R\ra \Gamma_R\subseteq \PP^2_R$ mapping the special fibre birationally and having $\phi_K$ as its base change to $Spec(K)$. Let now $\Xi_R$ be the closure in $\PP^2_R$ of $\Xi_K$. By upper semicontinuity we have that $\Xi_0$ is a totally tangent conic to $\Gamma_0$. Note also that, since the construction in Lemma \ref{lemma: Izadi's model: totally tangent conic}.\ref{item: totally tangent how to get eta} allows us to associate to any such pair $(\Gamma_R,\Xi_R)$ an $R$--point, $(C'_R,\eta'_R)$, of the smooth stack $\overline{\mc R}_6\cup \overline{\mc M}_6$, $\Xi_0$ is necessarily reduced. Indeed, if not, a double line would force a the cover to be trivial at each smooth point of $C_0$. Smoothness of the stack forces the induced $\eta'_0$ to be non--trivial. In particular, it would make $(C_0,\eta'_0)$ into a Wirtiger cover. Since $\overline{\Rcal}_g$ is separated and $(C_R,\eta_R)$, $(C'_R,\eta'_R)$ agree over $Spec(K)$, we necessarily have equality. In particular, since we are excising the locus of curves whose Prym is a Jacobian, we get a contradiction.
    
    \vskip 0.5 em
    
    Now, since $\Xi_R$ is totally tangent to $\Gamma_R$, choosing a degree $2$ homogenous polynomial $u_{2,R}$ in $R[x_1,x_2,x_3]$ such that $\Xi_R=V(u_{2,R})$, there exist degree $3$ and $4$ polynomials $u_{3,R}$, $u_{4,R}$ such that $\Gamma_R=V(u_{3,R}^2-4u_{2,R}u_{4,R})$. Let now $Q_R:=V(u_{2,R}x_0^2+u_{3,R}x_0+u_{4,R})\subseteq \PP^3_R$. By construction, $u_{2,R}$ is the tangent cone over $R$ of $Q_R$ at the section $q_1$ defined by $[1:0:0:0]$. In particular, $Q_0$ cannot have a singularity of type different from $A_d$ at $q_1$. To avoid unnecessarily making the proof more convoluted, we only prove the case where $\Gamma$ and $\Xi$ do not share a component in the special fibre. If they do, we may just replace $u_2$ with the $h_\ell$ we defined in Lemma \ref{lemma: Izadi's model: totally tangent conic}.\ref{item: totally tangent how to get eta yes component} and proceed exactly the same way.

    \vskip 0.5 em

    Let now $p_2,p_3,p_4,p_5:\Spec(R)\ra \PP^2_R$ be the $4$ sections normalised by $\phi_R$ and let 
    \[
    C_R\hookrightarrow S_R=\Bl_{p_2,p_3,p_4,p_5}\PP^2\ra \PP^2_R
    \]
    be the factorisation of the $\mathfrak g^2_6$. By definition, each fibre of $C_R$ is nodal and has class in $-2K_S$. In particular, any triple point singularity of $\Gamma_0$ must come from contracting an exceptional curve, $E$, that is a component of $C_0$. Since the class of $C$ is $-2K_S$ and $\#E\cap \ol{C\backslash E}=2$, we must have $\left[E\right]^2=-2$. This in particular shows that at the triple point we must have at least $2$ distinct tangent directions. Lemma \ref{lemma: Izadi's model: singularities} then immediately implies that $Q$ may only have $D$ or $A$ type singularities. 

    \vskip 0.5 em

    Assume now that $q_{2,0}=[0:0:0:1]$ is of type $D_k$ and write $Q_0$ as the vanishing locus of:
    \[
    f_0:=u_2x_0^2+u_3x_0+u_4.
    \]
    $q_2$ of type $D$ requires $f_0(x_0,x_1,x_2,1)$ to have quadratic part of rank $1$. Write the quadratic part of $f_0(x_0,x_1,x_2,1)$ as $\ell^2$ for some $\ell(x_0,x_1,x_2)$ of degree $1$. Again $q_2$ of type $D$ requires the cubic part of ${f_0}_{|_{\ell=0}}$ to be, up to passing to a formal neighbourhood, $z(y^2+z^2)$ if $k=4$ or $y^2z$ if $k\geq 5$. Working as in \ref{lemma: Izadi's model: quartic}, if $u_2(x,y,1)\neq 0$, we may rewrite
    \[
    f_0(x_0,x_1,x_2,1)=u_2(x,y,1)\left(x_0+\frac{u_3(x,y,1)}{2u_2(x,y,1)}\right)^2-\frac{g_\Gamma(x,y,1)}{4u_2(x,y,1)}.
    \]
    One then checks that, since $u_2$ is a unit at $p_2$, $\eta$ is locally free at each of the nodes of $C$ over $p_2$, which would then make the induced cover unramified there.

    \vskip 0.5 em

    If instead $u_2(x,y,1)=0$, then the above conditions force $u_3,u_4\in \mathfrak m_{p_2}^2$. Since $p_2$ is not a quadruple point, $u_2\notin \mathfrak m_{p_2}^2$ and $u_4\notin \mathfrak m_{p_2}^4$. In a formal neighbourhood of $p_2$ we may hence write
    \[
    g_\Gamma=v_1\ell^2\quad mod \ \mathfrak m_{p_2}^4,
    \]
    where $v_1$ denotes the linear part of $u_2$ at $p_2$. Since the triple point must have at least two distinct tangent directions, $v_1\notin (\ell)$. In particular, calling $\delta$ the branch of $C$ with $V(v_1)$ as tangent, $\mathrm{ord}_\delta(u_4)=2$. In particular then the order of tangency of $v_1$ is even, thus showing that the cover induced by $\eta$ is unramified at $\delta$. Since this is the unique branch with tangent $V(v_1)$, the cover should be ramified there, giving the desired contradiction.
\end{proof}

The second part of this section will be devoted to using Lemma \ref{lem: the allowed cases tot tgt} to define proper surjective morphisms onto a stratification of $\widetilde{\mc Q}^\BN$ in terms of the singularity profile of the plane curve to explicitly compute their Chow rings. We will denote by $\widetilde{\mc Q}^1$ the complement in $\widetilde{\mc Q}^\BN$ of the pullback, $\mc U$, to $\widetilde{\mc R}_6$ of the Gieseker--Petri special locus and by $\widetilde{\mc Q}^2$ the intersection $\widetilde{\mc Q}^\BN\cap \mc U$.

\vskip 0.5 em

\subsection{The Chow Ring of $\widetilde{\mc Q}^1$}\label{subsection: R16}
Fix $q_1,\dots , q_4\in \PP^3$ in general position, let $\ell\subseteq \PP^3$ be a line passing through $q_1$ not passing through $q_2,q_3, q_4$. Let $H\cong \GG_m$ be the subgroup of $\PGL(4)$ fixing $\ell,q_1,\dots, q_4$ and let $\mc Z^\dagger:=\{Z\in \mc Hilb^2(\ell)\ |\ q_1\in Z\}$. Let $b':X'\ra \PP^3_{\mc Z^\dagger}$ be the blow--up at $q_1,\dots, q_4$, 
let $Z:{\mc Z^\dagger}\ra \PP^3_{\mc Z^\dagger}$ be the section determined by the universal family of ${\mc Z^\dagger}$ and let $q_5: {\mc Z^\dagger}\ra  X'$ be the section determined by the residual point of $Z$ (i.e. the direction of $\ell$ if $Z$ is non--reduced, or the second point of $Z$ when it is reduced), define $b:X\ra X'\ra \PP^3$ to be the composition of $b'$ with the blow--up of $X'$ at $q_5$ and let $E_2,\dots, E_5$ be the (preimages in $X$ of the) exceptional divisors over the corresponding $q_i$ and let $E_1$ be the preimage of $E_1$ under the blow--up of $X'$ at $q_5$.
Let $\mc X^\dagger:=|\epsilon^*\mc O_{\PP^3_{\mc Z^\dagger}}(4)(-2E_1-\dots-2E_5)|$ and $\mc V^\dagger$ be the locus parametrising smooth divisors. Under $b$, any $Q'\in \mc V^\dagger$, corresponds to a quartic surface $Q$ with exactly $5$ double points, at most one of which infinitely near to $q_1$, all at worst $A_2$. As we discussed at the beginning of this section, projecting away from $q_1$ gives a rational degree $2$ map $Q\dashrightarrow \PP^2$ realising the finite morphism $f:S\ra \PP^2$ appearing in the Stein factorisation of $\pi:Q_1:=\Bl_{q_1}Q\ra \PP^2$ as a ramified double cover of $\PP^2$. Let $\Gamma\in|\mc O_{\PP^2_{\mc Z^\dagger}}(6)|$ be the relative branch divisor and let $\nu:C\ra \Gamma$ be the blow--up of $\Gamma$ at the images of $E_1\cap \mathrm{Sing}(Q_1),q_2,\dots, q_4$ and $Z_{\mathrm{red}}\backslash \{q_1\}$ under $\pi$.

\begin{remark}
    Note that independently of whether $Z$ is reduced or not, we will always be blowing up $\Gamma$ four times. Indeed, as we saw in Lemma \ref{lemma: Izadi's model: singularities}, $Q_1$ may be singular at a point of $Q_1$ only if $Z$ is not reduced. Moreover, the fact that $q_1,\dots, q_5$ are in general position, forbids that any two $q_i$ get mapped to the same point of $\PP^2$.
\end{remark}

Let now $A\subseteq \PP^2$ be the image of ${E_1}$ under $\pi$ and let $D\geq 0$ be the effective divisors constructed in the proof of Lemma \ref{lemma: Izadi's model: totally tangent conic}.\ref{item: totally tangent how to get eta}. 

\begin{lemma}\label{lem: construction totally tanent conic generic}
    The above construction gives rise to a generically finite morphism 
    \[
    \mc V:=\left[\mc V^\dagger/H\times \mathfrak S_3\right]\ra \widetilde{\mc R}_6^1,
    \]
    where the action of $\mathfrak S_3$ is induced by identifying it as the subgroup of $\mathfrak S_5$ fixing $1$ and $5$.
\end{lemma}
\begin{proof}
    This follows immediately from the definition of $\mc V^\dagger$, that of $\widetilde{\mc R}_6^1$ and Lemma \ref{lem: the allowed cases tot tgt}.
\end{proof}

The main feature of the map we defined in Lemma \ref{lem: construction totally tanent conic generic} is actually proper. So, since we are working with rational coefficients, we may use $\mc V$ to understand the Chow ring of $\widetilde{\mc R}_6^1$.
\begin{lemma}\label{lem: properness, first stratum}
    The map $\mc V\ra\widetilde{\mc R}_6^1$ is proper and surjective.
\end{lemma}
\begin{proof}
    Since both stacks are separated, the only thing we need to prove is that the morphism is universally closed. The proof will proceed in a manner similar to Lemma \ref{prop: Ucal proper onto image}. Let $R$ be a DVR with fraction field $K$. By \textit{fppf} descent of properness, we may assume that $R$ is complete and pass to any finite extension of $K$. Consider now a commutative diagram
    \[
    \begin{tikzcd}
        Spec(K) \arrow[d,] \arrow[r,"g"] & \mc V \arrow[d,]\\
        Spec(R) \arrow[r,"f"] & \widetilde{\mc R}_6^1.
    \end{tikzcd}
    \]

    By the $2$--Yoneda Lemma, the morphism $f$ corresponds to a family, $f_R:\widetilde C_R\ra C_R$, of allowable covers whose Prym lies outside of $\mc A_5^2$, while $g$ corresponds to a degree $4$ divisor in $\PP^3_K$ with exactly $5$ double point singularities: $q_1,\{q_2,q_3,q_4\},q_5$ all at worst $A_2$, with the possibility of $q_5$ being infinitely near to $q_1$ and $\ol{q_1q_5},\{q_2,q_3,q_4\}$ in general position. Calling $\Gamma_K$ the branch locus of the double cover $\pi: \Bl_{q_1}Q_K\ra \PP^2_K$ given by projecting away from $q_1$ and by $\widetilde C_K\ra C_K$ the double cover obtained by blowing up the $4$ double points of $\Gamma_K$ that come from $q_2, \dots, q_5$ and the rank $1$ torsion free sheaf $\eta_K= \nu^*\mc O_{\Gamma_K}(1)(-D_K)$, where $D_K$ is the degree $6$ Weil divisor on $\Gamma_K$ such that $\pi(E_1).\Gamma_K = 2D_K$. 
    
    \vskip 0.5 em

    Note that, due to our previous remark on $K$, we may assume that all of the $q_i$--s, all of the points in the support of $D_K$ and all singular points of $\Gamma_K$ are $K$--rational.
    
    \vskip 0.5 em
    
    Commutativity of the diagram implies that the following diagram is Cartesian:
    \[
    \begin{tikzcd}
        \widetilde C_K \arrow[r,hook] \arrow[d,] \arrow[dr,phantom,"\square"] & \widetilde C_R \arrow[d,] \\
        C_K \arrow[r,hook] \arrow[d,] \arrow[dr,phantom,"\square"] & C_R \arrow[d,] \\
        \Spec(K) \arrow[r,hook] & \Spec(R).
    \end{tikzcd}
    \]
    As in Proposition \ref{prop: Ucal proper onto image}, our characterisation in Corollary \ref{cor: del Pezzo model} of curves that lie in the boundary of $\widetilde\Rcal^1_6$ tells us that there exists a birational morphism of degree 6, $\nu_R :C_R \ra \Gamma_R \subset \PP^2_R$ making the following diagram Cartesian:
    \[
    \begin{tikzcd}
        C_K \arrow[r,"\nu_K"] \arrow[d,] \arrow[dr,phantom,"\square"] & \Gamma_K \subset \PP^2_K \arrow[d,] \\
        C_R \arrow[r,"\nu_R"] & \Gamma_R\subset\PP^2_R.
    \end{tikzcd}
    \]
    By the definition of $\Acal_5^2$, $\Gamma_0$ is a plane sextic with no three collinear nodes, no singularity worse then $A_3$, with singularities worse than $A_2$ only appearing at points where the embedding $C_0\hookrightarrow S_0$ to a del Pezzo surface of degree $5$ maps a node of ramification to a contracted curve. 
    
    \vskip 0.5em
    Denoting by $A_R \subset \PP^2_R$ the closure of $A_K := \pi(E_1)$, by upper semicontinuity we have that $A_0$ is a totally tangent conic to $\Gamma_0$. Note also that, since the construction in Lemma \ref{lemma: Izadi's model: totally tangent conic}.\ref{item: totally tangent how to get eta} allows us to associate to any such pair $(\Gamma_R,A_R)$ an $R$--point, $(C'_R,\eta'_R)$, of the smooth stack $\overline{\mc R}_6\cup \overline{\mc M}_6$, $A_0$ is necessarily reduced. Since $\overline{\Rcal}_g$ is separated and $(C_R,\eta_R)$, $(C'_R,\eta'_R)$ agree over $Spec(K)$, we necessarily have equality. By \cite{izadiContactConic}, the pair $(\Gamma_R, A_R)$ gives rise to a family of quartic surfaces $Q_R \subset\PP^3_R$ with generic fibre $Q_K$. Our remark on the singularity of $\Gamma_0$ together with Lemma \ref{lemma: Izadi's model: singularities} then show that $Q_R$ corresponds to an $R$--point $h:Spec(R)\ra \mc V$ making the following diagram commutative.
    \[
    \begin{tikzcd}
        \Spec(K) \arrow[d,] \arrow[r,"g"] & \mc V \arrow[d,]\\
        \Spec(R) \arrow[r,"f"] \arrow[ur, "h"] & \widetilde{\mc R}_6^1.
    \end{tikzcd}
    \]
    
\end{proof}

We are thus only left with computing the Chow ring of $\mc V$ and then understanding the pushforward of its generators. We begin with a lemma that will make the computations much easier.
\begin{lemma}\label{lem: reduction of Chow R61}
    Keeping the above notation, choose coordinates on $\PP^3$ so that $q_1=[1:0:0:0],\dots, q_4=[0:0:0:1]$ and $\ell=V(x_1-x_2,x_1-x_3)$. Consider the action 
    \[
    \rho: \mu_2\times |\mc O_{\PP^3}(4)|\dashrightarrow |\mc O_{\PP^3}(4)|\ |\ V(F)\mapsto V\left(x_0^2x_1^2x_2^2x_3^2F\left(x_0^{-1},\dots, x_3^{-1}\right)\right).
    \]
    Calling $\rho':\mu_2\times \mc V\ra \mc V$ the action induced by $\rho$, the morphism $\mc V\ra \widetilde{\mc R}_6^1$ factors through the finite surjective map $\mc V\ra \left[\mc V/\mu_2\right]$.
\end{lemma}
\begin{proof}
    First we prove that $\rho$ actually defines an action on $\mc V$. Note that, since it anti--commutes with the action of $H$, we need only show that it induces an action on $\mc V^\dagger$. This is equivalent to showing that, for each $Z\in \mc Z^\dagger$ and each $Q\in \mc V^\dagger_{Z}$, calling $\iota:\PP^3\dashrightarrow\PP^3$ the cubic Cremona transformation, we have $\rho(-1,Q)\in \mc V^\dagger_{\iota(Z)}$. This is just a metter of computations similar to Lemma \ref{lemma: Izadi's model: singularities}. Similarly, once checks that $\rho{'}$ preserves both the discriminant curve and the totally tangent conic.
\end{proof}

Notice that, since it factors a proper map through a finite surjective morphism, the map $\mc V':=\left[\mc V/\mu_2\right]\ra \widetilde{\mc R}_6^1$ is also proper. We may thus reduce ourselves to computing the Chow ring of $\mc V'$.
\begin{lemma}\label{lemma: R16 generated by lambda1}
    With the above notation, we have a surjective morphism $\QQ[\lambda_1]\twoheadrightarrow \CH^\bullet(\mc V')$, mapping the generator to the pullback to $\mc V$ of the class $\lambda_1\in \CH^1(\mc A_5)$.
\end{lemma}
\begin{proof}
    We will do this by first computing the Chow ring of $\mc V$ and then taking its $\mu_2$--invariant part.
    
    \vskip 0.5 em
    
    Note first that, by definition, we have an isomorphism $\mc Z^\dagger \cong \mathbb P^1$. In particular, since asking for a quartic surface to be singular at $5$ possibly infinitely near double points, no $3$ of which collinear and no $5$ of which coplanar imposes independent linear conditions on $|\mc O_{\PP^3}(4)|$, by the Theorem of Cohomology and Base Change, calling $g:X\ra \PP^1$ the structure morphism, $\mc E:=g_*\left(b^*\mc O_{\PP^3_{\PP^1}}(4)(-2E_1-\dots-2E_5)\right)$ is locally free of rank $15$. By definition, $\mc X^\dagger\cong \PP\mc E$ so that, calling $\zeta$ the hyperplane section of $\PP\mc E$ and $h$ that of $\PP^1$, we have
    \[
    \CH^\bullet(\mc X^\dagger)\cong \QQ[\zeta,h]/\left(h^2,\sum_i c_i(\mc E)\zeta^{15-i}\right).
    \]
    In particular, calling $t$ the pullback to $\mc V$ of the first Chern class of the universal line bundle on $BH$, by Theorem \ref{thm: vistoli thm chow groups of quotients} we have a surjective morphism:
    \[
    \QQ[t,\zeta,h]\twoheadrightarrow\CH^\bullet(\mc V).
    \]
    Working as in Lemma \ref{lem: computation chow for gp gen locus}, we get that the class of the discriminant divisor is given by
    \[
    58\zeta-8h-4t,
    \]
    so that, by Excision, the Chow ring of $\mc V$ is only generated by $t$ and $h$. 
    
    \vskip 0.5 em
    
    Note now that, with the choice of coordinates of Lemma \ref{lem: reduction of Chow R61}, $H$ acts by rescaling $x_0$, so that, calling $T_0$ the divisor in $\mc V$ parametrising those $Q$--s that have singular blow--up at $q_1$, we have $\left[T_0\right]=h+t$. Similarly, the locus $\left[T_\infty\right]$ where $q_5\in \langle q_2,q_3,q_4\rangle=V(x_0)$ has class $h$. In particular they generate the Chow ring of $\mc V$. This also shows, by definition of the action of $\mu_2$ on $\mc V$, that the $\mu_2$--invariant part of $\CH^\bullet(\mc V)$ is generated by their sum. The relation provided by the discriminant then gives
    \[
    4\left(\left[T_0\right]+\left[T_\infty\right]\right)=4t+8h=58\zeta.
    \]
    In particular, we are only left with showing that the hyperplane section of $\mc X$ restricted to $\mc V$ is a multiple of the pullback of $\lambda_1$.

    \vskip 0.5 em

    Note first that, by adjunction, one immediately gets that $\zeta$ is proportional to the pullback of $\lambda$ from $\mc R_6$. Indeed, let $f:\mc C\ra \mc V$ be the universal curve and let $\mathfrak f: \mathfrak C\ra \mc V$ be the universal discriminant curve. By construction, we have the following commutative diagram
    \[
    \begin{tikzcd}
        \mc C \arrow[r, hook, "\iota"] \arrow[d, "\nu"] & \mc S:=\Bl_{p_2,\dots,p_5}\PP^2_{\mc V} \arrow[d,"\epsilon"]\\
        \mathfrak C \arrow[r, hook, "j"] \arrow[d, "\mathfrak f"] & \PP^2_{\mc V} \arrow[d, "\pi"]\\
        \mc V \arrow[r, equals ] & \mc V,
    \end{tikzcd}
    \]
    with $\mathfrak f\circ \nu = f$. By construction, we then have that, calling $\xi$ the hyperplane class of $\PP^2$ and denoting by $e$ the class of the exceptional divisors, we have
    \[
    \omega_f\cong \iota^*\left(\mc O(-3\xi+e)(\mc C)\right).
    \]
    Now, since as we saw above, choosen coordinates for $\PP^3$ such that $Q$ is defined as the vanishing locus of $f_Q=u_2x_0^2+u_3x_0+u_4$, the discriminant curve is defined by $g_\Gamma=u_3^2-4u_2u_4$, which is thus quadratic in the coefficients of $f_Q$, $\mc C$ defines a relative divisor of class $6\xi-2e+2\zeta$.\\
    In turn this gives
    \[
    \omega_f\cong \iota^*\mc O(3\xi-e)\otimes f^*\mc O(2\zeta). 
    \]
    Pushing forward by $f$ then shows, by push and pull, that
    \[
    \lambda = c_1\left(\mc O(2\zeta)\otimes \pi_*\epsilon_*\left(\epsilon^*\mc O(3\xi)(-e)\otimes \iota_*\mc O_\mc C\right)\right).
    \]
    The exact sequence
    \[
    0\ra \mc O(-3\xi+e)\otimes \epsilon^*\pi^*\mc O(-2\zeta)\ra \mc O(3\xi-e)\ra \mc O_\mc C(3\xi-e)\ra 0,
    \]
    combined with the fact that both $\H^0$ and $\H^1$ of $\epsilon^*\mc O_{\PP^2}(-3)(E_2+\dots+E_5)$ vanish, imply that, by the Theorem of Cohomology and Base Change, 
    \[
    \pi_*\epsilon_*\left(\epsilon^*\mc O(3\xi)(-e)\otimes \iota_*\mc O_\mc C\right)\cong \pi_*\epsilon_*\left(\epsilon^*\mc O(3\xi)(-e)\right).
    \]
    Now, since $H$ acts trivially on $\PP^2$, and passing through $4$ points in general position imposes independent conditions on the $10$ dimensional space of cubic forms in $3$ variables, this last bundle is a trivial bundle of rank $6$, thus showing that $12\zeta=\lambda$.

    \vskip 0.5 em

    Note now that, for example by \cite[Theorem 5]{grushManni}, we have that the pullback of $\lambda_1$ is given by $\lambda-\frac{1}{4}\left[R\right]$, where $R$ is the divisor in $\mc V$ given by those quartics whose discriminant curve has singularities away from $p_2,\dots, p_5$. Note that this coincides with the pullback of $\delta_0^{ram}$ due to Lemma \ref{lemma: Izadi's model: totally tangent conic}.$ii)$. Again working as in Lemma \ref{lem: computation chow for gp gen locus} gives 
    \[
    \left[R\right]=47\zeta\neq 4\cdot 12\zeta.
    \]
    The result now follows.
\end{proof}

\subsection{$\widetilde{\mc Q}^2$: The ramification--anti--ramification strata}
Unlike the two previous strata, this locus will no longer be irreducible and, similarly to what happened in Section \ref{section: BN generla loc}, it will require the full strength of Lemma \ref{lemma: Izadi's model: singularities} to analyse the further stratifications in terms of the singularity type of the plane models. Unlike what happened in Lemma \ref{lemma: R16 generated by lambda1}, the Chow rings of these strata will not be generated by the pullback of $\lambda$. This should be expected as, since we are excising the trigonal locus, in this codimension the tautological ring is $0$. The last part of this section will then be devoted to not only proving that the fundamental classes of all these strata are tautological, but that so are the pushforwards to ${\mc R}_6^\BN$ of these extra generators.

\vskip 0.5 em

Recall first that, for example by \cite[Lemma 3.5]{castorGabi}, any geometric point of $\widetilde{\mc Q}^2$, corresponding to a smooth Prym curve has a birational degree $6$ morphism $C\ra \Gamma\subseteq \PP^2$ such that there exists a line $\ell$ such that $\deg(\mathrm{Sing}(\Gamma))\cap \ell)=3$. In what follows we will use this fact, and the fact that it holds true also for the points of the boundary we are interested in, to give concrete parametrisation of the strata of $\widetilde{\mc Q}^2$ in terms of the arrangement of singularities on quartic surfaces.

\vskip 0.5 em

Let $\overline Y_1$ be the substack of $\widetilde\Qcal^{2}$ parametrising stable Prym curves that have a plane model with $3$ collinear double point singularities and at least an $A_3$--singularity. Define $Y_0:=\widetilde{\mc Q}^2\backslash \overline Y_1$. Keeping the notation as in \ref{not: Sij}, define $Y_i^j$ to be the locus of curves in $\overline Y_1$ whose plane models have singularities as prescribed in $S_i^j$. By construction, we have the following diagram:
\[
\begin{tikzcd}
    \widetilde{\mc Q}^2=\overline Y_0 & \arrow[l, hook] \overline Y_1^1 & \arrow[l, hook] \arrow[dl, hook]\overline Y_2^1 & \\
    & \arrow[ul, hook]
    \overline Y_1^2 & \arrow[ul, hook, crossing over] \arrow[l, hook] \overline Y_2^2 & \arrow[ul, hook] \arrow[l, hook]  Y_3
\end{tikzcd}
\]

\subsubsection{$Y_0$: The generic stratum of Gieseker--Petri special Prym curves} Lemma \ref{lemma: Izadi's model: singularities} allows to explicitly characterise the components of each $Y_i^j$ in terms of their quartic models. Indeed, by construction, if we want the discriminant curve to have $3$ collinear (possibly infinitely near) double points, we need $3$ marked double points of the quartic $Q$ to be coplanar with the node of projection. Now, since $5$ points, $4$ coplanar and $3$ of which collinear only impose $19$ independent conditions on the space of quartic surfaces, we get the following candidates for the components of $Y_0$.

\vskip 0.5 em

Fix a plane $\Pi:=V(x_3)\subseteq \PP^3$, $q_1=[1:0:0:0],q_2=[0:1:0:0],q_3=[0:0:1:0]$, a line $\ell_1=V(x_1-x_2,x_3)$ and a line $\ell_2=V(x_1,x_2)$. One checks that, the subgroup of $\PGL(4)$ which fixes this configuration is 
\[
H_0^+:=\left\{
\left(
\begin{matrix}
    \lambda_1 & 0 & 0 & *\\
    0 & 1 & 0 & 0\\
    0 & 0 & 1 & 0\\
    0 & 0 & 0 & \lambda_2
\end{matrix}
\right)
\ |\ (\lambda_1,\lambda_2)\in \GG_m\times \GG_m,\ *\in \GG_a\right\}\cong \GG_a\rtimes \GG_m^2.
\] 
Define now \[
\mc Z^\dagger:=\left\{(Z_1,Z_2)\in \mc Hilb^2(\ell_1)\times \mc Hilb^2(\ell_2)\ |\ q_1\in Z_1, q_1\in Z_2\right\}\cong \PP^1\times \PP^1,
\]
and let $\mc W^\dagger\cong \left(\mathbb A^1\times \PP^1\right)\backslash\{(0,0)\}$ be the open subscheme of $\mc Z^\dagger$ parametrising those $(Z_1,Z_2)$ such that $Z_1\cap \ol{q_2q_3}=\emptyset$ and $\mathrm{Supp}(Z_1\cup Z_2)\neq \{q_1\}$. Call $b':X'\ra \PP^3_{\mc W^\dagger}$ the blow--up at the $q_1,q_2,q_3$ and let $q_4,q_5:\mc W^\dagger\ra X'$ be the sections determined by the residual points of $Z_1$ and $Z_2$ respectively (cf. Subsection \ref{subsection: R16}). Let $b:X\ra X'\ra \PP^3_{\mc W^\dagger}$ be the composition with the blow--up of $X'$ at $q_4,q_5$, let $E_1,E_2,E_3$ be the preimages of the exceptional divisors and let $E_4,E_5$ be the exceptional divisors of $X'\ra X$. Finally, define
\[
\mc U_0^{+,\dagger}\subseteq |b^*\mc O_{\PP^3}(4)(-2E_1-\dots-2E_5)|
\]
to be the open subscheme parametrising smooth divisors and define $\mc U_0^+:=\left[\mc U_0^{+,\dagger}/H\times \mathfrak S_2\right]$, where $\mathfrak S_2$ acts by permuting $q_2,q_3$. Proceeding as in the previous section, we have the following. 
\begin{lemma}
    The procedure described in Lemma \ref{lem: the allowed cases tot tgt} defines a proper generically finite morphism $\mc U_0^+\ra Y_0$.
\end{lemma}
\begin{proof}
    The proof works exactly as the one of Lemma \ref{lem: properness, first stratum}.
\end{proof}

Fix now $\Pi:=V(x_3)\subseteq \PP^3$, $q_1=[1:0:0:0],q_2=[0:1:0:0],q_3=[0:0:1:0]$, $q_4=[0:1:1:0]$ and a line $\ell=V(x_1,x_2)$. One checks that, the subgroup of $\PGL(4)$ which fixes this configuration is again 
\[
H_0^-:=\left\{
\left(
\begin{matrix}
    \lambda_1 & 0 & 0 & *\\
    0 & 1 & 0 & 0\\
    0 & 0 & 1 & 0\\
    0 & 0 & 0 & \lambda_2
\end{matrix}
\right)
\ |\ (\lambda_1,\lambda_2)\in \GG_m\times \GG_m,\ *\in \GG_a\right\}\cong \GG_a\rtimes \GG_m^2.
\] 
Define now $\mc Z^\dagger:=\left\{Z\in \mc Hilb^2(\ell)\ |\ q_1\in Z\right\}\cong \PP^1$ and let $b':X'\ra \PP^3_{\mc W^\dagger}$ the blow--up at the $q_1,q_2,q_3,q_4$. Let $q_5:\mc Z^\dagger\ra X'$ be the section determined by the residual point of $Z$ and let $b:X\ra X'\ra \PP^3_{\mc W^\dagger}$ be the composition with the blow--up of $X'$ at $q_4,q_5$. Calling $E_1$, $E_2$, $E_3$, $E_4$ the preimages of the exceptional divisors and $E_5$ the exceptional divisor of $X'\ra X$, define
\[
\mc U_0^{-,\dagger}\subseteq |b^*\mc O_{\PP^3}(4)(-2E_1-\dots-2E_5)|
\]
to be the open subscheme parametrising smooth divisors and define $\mc U_0^-:=\left[\mc U_0^{-,\dagger}/H\times \mathfrak S_3\right]$, where $\mathfrak S_3$ acts by permuting $q_2,q_3,q_4$. Proceeding as in the previous section, we have the following. 
\begin{lemma}
    The procedure described in Lemma \ref{lem: the allowed cases tot tgt}, defines a proper generically finite morphism $\mc U_0^-\ra Y_0$.
\end{lemma}
\begin{proof}
    The proof works exactly as the one of Lemma \ref{lem: properness, first stratum}.
\end{proof}

\begin{notation}
    Keeping the above notation, we will denote by $Y_0^+$ and by $Y_0^-$ the images in $Y_0$ of $\mc U_0^+$ and $\mc U_0^-$ respectively.
\end{notation}

$Y_0^+$ and $Y_0^-$ are the components of $Y_0$. Indeed, while in principle, one should also allow for $2$ singularities to become collinear with the point of projection, the following lemma shows that the map to $\ol{Y_0}$ has image in $Y_1$. Later we will see that its image is also the same as that of the boundary stratum of $\mc U_0^-$ where we have two of the collinear points become infinitely near, thus allowing us to not worry about these loci at all.   
\begin{lemma}\label{lem: no collinear ty}
    Fix $\Pi:=V(x_3)\subseteq \PP^3$, $q_1=[1:0:0:0],q_2=[0:1:0:0]$ and let $\ell_1:=V(x_2,x_3), \ell_2:=V(x_1,x_3), \ell_3:=V(x_1,x_2)$. Let $H$ be the subgroup of $\PGL(4)$ fixing this configuration and define 
    \[
    \mc Z^\dagger:=\left\{(Z_1,Z_2,Z_3)\in \mc \Hcal ilb^2(\ell_1)\times \Hcal ilb^2(\ell_2)\times \Hcal ilb^2(\ell_3)\ |\ q_1\in Z_i\ \po\ i\right\}\cong \PP^1\times \PP^1\times \PP^1,
    \]
    Let $\mc W^\dagger$ be the open subscheme of $\mc Z^\dagger$ parametrising those $(Z_1,Z_2,Z_2)$ such that $q_2\notin Z_1$ and $\mathrm{Supp}(Z_i\cup Z_j)\neq \{q_1\}$ for each $i\neq j$. Proceed now as for $\mc U_0^+$ to define $\mc U_0^{coll,\dagger}$ and let $\mc U_0^{coll}$ to be the quotient by $H$.

    Then the construction described in Lemma \ref{lem: the allowed cases tot tgt}, maps the generic point of $\mc U_0^{coll}$ to $Y_1$.
\end{lemma}
\begin{proof}
    Direct computation using Lemma \ref{lemma: Izadi's model: singularities} shows that the discriminant curve of a general point has an $A_3$ singularity with tangent direction collinear with one other marked singularity.
\end{proof}

To compute generators for the Chow ring of $Y_0$, we are thus only left with computing the Chow rings of $\mc U_0^\pm$.
\begin{lemma}\label{lem: Y0+ Chow}
    Keeping the above notation, we have a surjective morphism
    \[
    \QQ\left[\lambda_1, h\right]/(h,\lambda_1)^2\twoheadrightarrow\CH^\bullet(Y_0^+),
    \]
    where $\lambda_1$ is the pullback from $\mc A_5$ of the Hodge class and $h$ is the pushforward of the class parametrising non--reduced $Z_1$.
\end{lemma}
\begin{proof}
    The proof will follow exactly the same lines as the one of Lemma \ref{lemma: R16 generated by lambda1}, the only, crucial, difference being that this time we were unable to find symmetries that would allow for $\lambda$ and $\delta_0^{ram}$ to be proportional.

    \vskip 0.5 em

    Note first that, since asking for a quartic to be singular at $Z_1,Z_2,q_2,q_3,q_4$ as in the definition of $\mc U_0^{+,\dagger}$ impose independent conditions on the space of quartic surfaces, by the Theorem of Cohomology and Base Change, denoting by $g:X\ra \mc W^\dagger$ the structure morphism, $\mc E:=g_*\left(b^*\mc O(4)(-2E_1-\dots-2E_5)\right)$ is locally free of rank $15$. In particular, since $H$ is a subgroup of the group of triangular matrices, as for example in \cite[Proposition 2.1]{edidingrahmReimannRoch}, calling $\zeta$ the hyperplane class of $\PP\mc E\cong \mc X^\dagger$, $h$ the hyperplane class of $\PP^1_{\mathbb A^1}\backslash (0,0)\cong \mc W^\dagger$ and $t_1,t_2$ the pullbacks to $\mc X$ of the first Chern classes of the the universal line bundles on $\B\GG_m^2$, we have a surjective morphism
    \[
    \QQ[\zeta,h,t_1,t_2]\twoheadrightarrow \CH^\bullet(\mc X).
    \]
    Again, since in the definition of $\mc U$ we are excising the discriminant locus, by looking at the first Jet discriminants, we obtain the relation 
    \[
    58\zeta-8h-54t_1-70t_2=0.
    \]
    Our definition of $\mc U_0^{\dagger,+}$ actually allows us to also excise one further locus. Indeed, let $Q$ be a geometric point of $\mc U_0^{\dagger,+}$ defined by the vanishing of some polynomial $f_Q$. ${f_Q}_{|_\Pi}$ is then a quartic curve with at least $4$ double points. It is hence given by the product of two (possibly reducible) conics. In particular, calling $\epsilon:P\ra P'\ra \Pi\times \mc W^\dagger$ the composition of the blow--up at the sections determined by $q_1,q_2,q_3$ and of the blow--up at the residual point of $Z_1$, ${f_Q}_{|_\Pi}$ defines a geometric point of $S^2F^\dagger:=\mc Spec\left(\mc Sym^\bullet\left(\mc Sym^2\mc F^\dagger\right)\right)$, where $\mc F^\dagger:=p_{2,*}\left(\epsilon_*\left(\epsilon^*\mc O_\Pi(2)(-E_1-\dots-E_4)\right)\right)$.
    Note that the fact that $\mc F^\dagger$ is a vector bundle trivially follows from our hypothesis on $Z_1,q_2,q_3$ and the Theorem of Cohomology and Base Change. 

    \vskip 0.5 em

    Now if ${f_Q}_{|_\Pi}$ was non--reduced, $Q$ would be singular at two extra points in that component. Indeed, writing $f_Q=u_2x_0^2+u_3x_0+u_4$, this condition is equivalent to asking that 
    \[
    u_2(x_1,x_2,0)x_0^2+u_3(x_1,x_2,0)x_0+u_4(x_1,x_2,0)=v_2^2(x_1,x_2,x_3)
    \]
    for some degree $2$ form $v_2$. Now, by Bezout's theorem, $\deg(V(u_3),V(v_2))=6$ so, independently of whether the two meet properly or not, there will always be at least two extra points of intersection. Now though, by the above equation, at any such $q$ we then have $d_{q}f_Q=0$, contradicting the definition of $\mc U_0^{+,\dagger}$. Note: if the they were to coincide with the $q_i$, one repeats the previous reasoning on the strict transform of $Q$ in the blow--up of $\PP^3$ at that point.

    \vskip 0.5 em

    Notice now that, in our chosen coordinates, any such $v_2=x_0 v_1(x_1,x_2)+v'_2(x_1,x_2)$ so that, since by definition the maximal torus of $H$ acts by rescaling $x_0$ and $x_3$ respectively, calling $\mc F$ the bundle induced by $\mc F^\dagger$ on $\mc X_0^+$, $c_1(\mc F)=-t_1$. Moreover, choosing a basis of sections $\sigma_1,\sigma_2$ for $\mc F^\dagger$, there exists some $\alpha,\beta,\gamma\in \H^0(\mc O_{\mc W^\dagger})$ such that
    \[
    {f_Q}_{|_\Pi}=\alpha \sigma_1^2+2\beta\sigma_1\sigma_2+\gamma\sigma_2^2. 
    \]
    In particular, asking for this to be a square defines a divisor in $|\det(\mc F)\otimes \mc O_{\mc X_0^+}(2)|$, whose class then gives the relation
    \[
        2\zeta=2t_1.
    \]
    In particular, we have that the Chow ring needs only $h$ and $t_2$ as generators. Now working exactly as in Lemma \ref{lemma: R16 generated by lambda1}, one gets that, by adjunction
    \[
    \lambda= 12(\zeta-t_1)-13t_2=-13t_2,
    \]
    while the first jet gives some $\alpha\in \ZZ_+$ such that
    \[
    \delta_0^{ram}= 94(\zeta-t_1)-102t_2.
    \]
    In turn this implies that $\lambda$ and $\delta_0^{ram}$ are proportional, so that $\lambda$ is also proportional to the pullback of $\lambda_1$. This gives the surjective morphism
    \[
    \QQ[\lambda_1,h]\twoheadrightarrow \CH^\bullet(Y_0^+).
    \]
    The missing quadratic relations are obtained by asking that the tangent cone at $q_1$ be reduced in case $Z_1$ or $Z_2$ is non--reduced. Indeed, those give $t_1(\zeta-2t_1-t_2)=0$ and $(h+t_2)(\zeta-2t_1)=0$. Now using $\zeta=t_1$, $t_2=-\frac{\lambda}{13}$, $t_1=2h+\frac{35}{26}\lambda$ and the projective bundle relation $h^2+(t_1+t_2)h+t_1t_2=0$, we get the desired result.
\end{proof}

Similarly for $Y_0^-$ we have the following.
\begin{lemma}\label{lem: Y0- Chow}
    Keeping the above notation, we have a surjective morphism
    \[
    \QQ\left[\lambda, \delta_0^{ram}, h\right]/(h,\lambda,\delta_0^{ram})^2\twoheadrightarrow\CH^\bullet(Y_0^-),
    \]
    where $\lambda_1$ is the pullback from $\mc A_5$ of the Hodge class and $h$ is the pushforward of the class parametrising non--reduced $Z$.
\end{lemma}
\begin{proof}
    Working exactly as in Lemma \ref{lem: Y0+ Chow}, we get a surjective morphism 
    \[
    \QQ[\zeta, h_\infty, t_1,t_2]\twoheadrightarrow \CH^\bullet(\mc U_0^-),
    \]
    where $h_\infty$ is the hyperplane class of $\mc Z^\dagger$ and $t_1,t_2$ are the Chern classes of the universal line bundles on $B\GG_m^2$ pulled back to $\mc U_0^-$. By construction, the locus where $Z$ is not reduced has class $h:=h_\infty+t_2$.

    \vskip 0.5 em
    
    Since we are excising the discriminant locus, proceeding as in Lemma \ref{lem: computation chow for gp gen locus} gives the relation $58\zeta-62(t_1+t_2)-8h=0$. As in Lemma \ref{lem: Y0+ Chow} we may also use the required smoothness of the quartic surface to get one further relation. Indeed, writing the polynomial defining it as
    \[
    f_Q=u_2x_0^2+u_3x_0+u_4,
    \]
    restricting it to $\Pi$ again gives a polynomial of degree $4$ with at least $4$ double points, $3$ of which contained in the line $V(x_0,x_3)$. In particular, this forces
    \[
    {f_Q}_{|_\Pi}=u_2(x_1,x_2,0)x_0^2+u_3(x_1,x_2,0)x_0+u_4(x_1,x_2,0)=x_0g(x_0,x_1,x_2),
    \]
    where $g$ is a cubic polynomial that is singular at $q_1$. In particular, $u_4\in (x_3)$. Now if $u_3$ were to also vanish at $V(x_3)$, we would then have the line $V(x_3)$ as a component of the discriminant curve $\Gamma$. The partial normalisation of a general such discriminant curve has two components: a trigonal curve of genus $5$ and an exceptional bridge attached to the curve in such a way that the degree $3$ cover does not descend to the nodal curve obtained by contracting the bridge. In particular, calling $R_1$ this locus, $R_1$ is a component of the preimage of ${\Delta_0^{ram}}_{|_{Y_0^-}}$. Indeed, since $g(q_i)=0$ for each $i=2,3,4$ is equivalent to asking $u_3(q_i)=0$ for each $i=2,3,4$ which forces $u_3(x_1,x_2,0)=a\cdot x_1x_2(x_2-x_1)$, denoting by $a_{i,j,k,s}$ the coefficient of $f_Q$ at the monomial $x_0^ix_1^jx_2^kx_3^s$, any quartic in $\mc X_0^{+,\dagger}$ already satisfies $a_{1,2,1,0}=a_{1,1,2,0}$. Asking for $u_2\in (x_3)$ is then equivalent to asking $a_{1,2,1,0}=0$, which in turn proves that $R_1$ is a prime divisor. Since the maximal torus of $H$ acts by rescaling $x_0$ and $x_3$, we also have
    \[
    \zeta-t_1=\left[R_1\right].
    \]
    
    Another relation, this time in codimension $2$ that follows from asking that the quartic be smooth away from $q_1,\dots, q_5$ is: 
    \[
    (\zeta-t_1)(\zeta-t_2)=0.
    \]
    Indeed, let $\ell_2:=V(x_3,x_0)$ and let $q\in \ell_2$. With our choice of coordinates, writing $u_4$ as $x_3v_3(x_1,x_2,x_3)$, we have
    \[
    d_qf_Q=u_3(q_1,q_2,0)d_qx_0+v_3(q_1,q_2,0)d_qx_3.
    \]
    In particular, if $q\neq q_2,q_3,q_4$, this can only be $0$ if $u_3\in (x_3)$ and $v_3(q_1,q_2,0)=0$. The singularity of $f_Q$ at $q_2,q_3,q_4$, forces these to be $3$ roots of the degree $3$ polynomial $v_3$. In particular again we would need $v_3\in (x_3)$. Since this locus is obtained by asking $a_{1,2,1,0}=a_{0,2,1,1}=0$, reasoning as above we obtain the desired relation. 
    
    \vskip 0.5 em

    The result now follows by applying the method explained in Lemma \ref{lemma: R16 generated by lambda1}. Since this time we will also have to keep track of the class $[R_1]$, we believe it is worth giving the details of the proof.
    
    \vskip 0.5 em
    
    Let $f:\mc C\ra \mc U_0^-$ be the universal curve and let $\mathfrak f: \mathfrak C\ra \mc U_0^-$ be the universal discriminant curve. By construction, we have the following commutative diagram
    \[
    \begin{tikzcd}
        \mc C \arrow[r, hook, "\iota"] \arrow[d, "\nu"] & \mc S:=\Bl_{p_2,\dots,p_5}\PP^2_{\mc U_0^-} \arrow[d,"\epsilon"]\\
        \mathfrak C \arrow[r, hook, "j"] \arrow[d, "\mathfrak f"] & \PP^2_{\mc U_0^-} \arrow[d, "\pi"]\\
        \mc U_0^- \arrow[r, equals ] & \mc U_0^-,
    \end{tikzcd}
    \]
    with $\mathfrak f\circ \nu = f$. As noted in Lemma \ref{lemma: R16 generated by lambda1},
    \[
    \mc C\in |b^*\mc O_{\PP^2_{\mc U_0^{-}}}(6)(-2E_2-\dots-2E_5)\otimes h^*\mc O_{\mc U_0^{-}}(2)|.
    \]
    Let $\xi$ be the hyperplane class of $\PP^2_{\mc U_0^{-,\dagger}}$ and let $e:=\sum\left[E_i\right]$.
    Since $H$ acts on the $\PP^2$ by rescaling only $x_3$, we get by adjunction that 
    \[
    \omega_f\cong \iota^*\mc O\left(3\xi-e+\epsilon^*\pi^*\left(2\zeta-2t_1-t_2\right)\right).
    \]
    Pushing forward by $f$ we get, by push and pull, that
    \[
    \lambda = c_1\left(\mc O(2R_1-t_2)\otimes \pi_*\left(\mc O(3\xi-e)\otimes \iota_*\mc O_\mc C\right)\right).
    \]
    Cohomology and Base Change gives us that $\pi_*\left(\mc O(3\xi-e)\otimes \iota_*\mc O_\mc C\right)\cong \pi_*\mc O(3\xi-e)$ as both $\H^0$ and $\H^1$ of $b^*\mc O_{\PP^2}(-3)(E_2+\dots+E_5)$ vanish. Note now that, a cubic in $\PP^2$ passes through each of the $p_i$ if and only if it lies in the span of $x_2x_1(x_2-x_1), x_3\cdot (x_2,x_1)_2, x_3^2\cdot (x_2,x_1)$. In particular, since $H$ acts only by rescaling $x_3$, we obtain $c_1(\pi_*\mc O(3\xi-e))=-7t_2$. Since $\pi_*\mc O(3\xi-e)$ has rank $6$, we then get
    \[
    \lambda = 12\left[R_1\right]-13 t_2.
    \]

    Now the sextic first jet gives the relationsome $\alpha\in \ZZ_+$ such that
    \[
    \alpha\delta_0^{ram}=94(\zeta-t_1)-102t_2=94\left[R_1\right]-102t_2.
    \]
    Putting all the codimension $1$ relations together, they give generation by $\lambda, h$ and $\delta_0^{ram}$. 

    \vskip 0.5 em

    As before, we may obtain the following degree $2$ relations by asking for the tanegnt cone at $q_1$ to be reduced and via the projective bundle relations:
    \[
    h(\zeta-2t_1)=0;\qquad h(h+t_1-t_2)=0.
    \]
    Finally, working as in Lemma \ref{lem: computation chow for gp gen locus}, we may get the $3$ remaining codimension $2$ relations by multiplying the top Chern class of the bundle of first jets by $\left[E_2\right]$ (equivalently $\left[E_3\right]$ or $\left[E_4\right]$), $\left[E_5\right]$ and $\left[E_1\right]-\left[E_5\right]$. In this order they give
    \[
    \begin{array}{c}
         (4\lambda-\delta_0^{ram})(5180\lambda-1295\delta_0^{ram}-304h)=0;  \\
         (236\lambda-61\delta_0^{ram})(228\lambda-59\delta_0^{ram})=0;\\
         (4\lambda-\delta_0^{ram})(72\lambda-19\delta_0^{ram}+2h)=0.
    \end{array}
    \]
    It is a matter of simple linear algebra to show that these $6$ relations are all independent, giving the desired result.
\end{proof}

\begin{remark}
    Note that in both cases, when we restrict to the open given by intersecting with $\mc R_6$, the Chow rings are generated just by $h$ as in both cases $\lambda$ will be expressible only in terms of boundary classes.
\end{remark}

\subsubsection{The higher codimension strata} What we did to compute the Chow rings of $Y_0^\pm$ may be repeated almost \textit{verbatim} to find the generators for the Chow ring of the higher codimensional strata.
We begin with the constructions of the analogues of $\mc U_0^\pm$. 

\begin{notation}
    For each $i,j$, we will denote by $Y_i^{j,\pm}$ the intersection of $Y_i^j$ with $\ol{Y_0}^\pm$. 
\end{notation}

Fix a plane $\Pi=V(x_3)\subseteq \PP^3$, lines $\ell_1=V(x_1,x_3), \ell_2=V(x_2,x_3), \ell_3=V(x_1,x_2)$ and a point $q_1=[1:0:0:0]$. Let now $\mc Z^\dagger:=\left\{(Z_1,Z_2,Z_3)\in \mc Hilb^2(\ell_1)\times\mc Hilb^2(\ell_2)\times\mc Hilb^2(\ell_3)\ |\ q_1\in Z_i\ \po\ i \right\}$ and define $\mc W^\dagger$ to be the open given by $\mathrm{Supp}(Z_i\cup Z_j)\neq q_1$ for each $i\neq j$. Consider now $b':X':=\Bl_{q_1}\PP^3_{\mc W^\dagger}\ra \mc W^\dagger$ and let $q_2,q_3,q_5:\mc W^\dagger\ra X'$ be the sections determined by the residual points of $Z_1,Z_2,Z_3$ respectively. Let $\widetilde \ell_1\subseteq \widetilde \Pi$ be strict transforms of $\ell_1$ and $\Pi$ and let $\mc Z_1^\dagger:={\PP q_2^*\mc T_{\widetilde \Pi/\mc W^\dagger}}\backslash \PP q_2^*\mc T_{\widetilde \ell_1/\mc W^\dagger}$. Define now $\mc W_1^\dagger$ to be the open subscheme of $\mc Z_1^\dagger$ given by those tangent directions at $q_2$ that differ from $T_{q_2}E_1$ and $T_{q_2}{\ol{q_2,q_3}}$. 

\begin{remark}
    Note that $\mc W_1^\dagger$ is \textbf{not} a $\GG_m$--bundle over all of $\mc W^\dagger$. Indeed, over the locus where $Z_2$ is not reduced $T_{q_2}{\ol{q_2,q_3}}=T_{q_2}\widetilde \ell_1$, so we get an $\AA^1$ fibre. This fact will be the reason why once again we will have to allow one extra generator for the Chow ring. 
\end{remark}

Let now $H_1^{2,+}\leq \PGL(4)$ be the subgroup fixing $q_1$, $\ell_1,\ell_2,\ell_3$. One easily checks that
\[
H_1^{2,+}:=\left\{
\left(
\begin{matrix}
    \lambda_1 & *_1 & *_2 & *_3\\
    0 & 1 & 0 & 0\\
    0 & 0 & \lambda_2 & 0\\
    0 & 0 & 0 & \lambda_3
\end{matrix}
\right)
\ |\ (\lambda_1,\lambda_2,\lambda_3)\in \GG_m^3,\ (*_1,*_2,*_3)\in \GG_a^3\right\}\cong \GG_a^3\rtimes \GG_m^3.
\] 
Let now $q_4:\mc W_1^\dagger\ra X'':=\Bl_{q_2,q_3,q_5}\left(\Bl_{q_1}\PP^3_{\mc W_1^\dagger}\right)$ be the section determined by the tangent vector. Using the usual notation for the $E_i$ and calling $b:X:=\Bl_{q_4}X''\ra \mc \PP^3_{W_1^\dagger}$ the composition of all the blow--up maps, we define $\mc X_1^{2,+,\dagger}:=|b^*\mc O(4)(-2E_1-\dots-2E_5)|$. We will denote by $\mc U_1^{2,+,\dagger}$ the open subscheme parametrising families of smooth divisors.

\vskip 0.5 em

Fix a plane $\Pi=V(x_3)\subseteq \PP^3$, lines $\ell_1=V(x_1,x_3), \ell_2=V(x_2,x_3)$ and $q_1=[1:0:0:0],$ $ q_4=[1:1:1:0]$. Let now $\mc Z^\dagger:=\left\{(Z_1,Z_2)\in \mc Hilb^2(\ell_1)\times\mc Hilb^2(\ell_2)\ |\ q_1\in Z_i\ \po\ i \right\}$ and define $\mc W^\dagger$ to be the open given by $\mathrm{Supp}(Z_1\cup Z_2)\neq q_1$ and $\mathrm{Supp}(Z_1\cup Z_2\cup q_4)\not\subseteq  q_1\cup \ell$ for any line $q_4\in \ell$. Consider now $b':X':=\Bl_{q_1,q_4}\PP^3_{\mc W^\dagger}\ra \mc W^\dagger$ and let $q_2,q_3:\mc W^\dagger\ra X'$ be the sections determined by the residual points of $Z_1,Z_2$ respectively. Let $\widetilde \ell_1\subseteq \widetilde \Pi$ be strict transforms of $\ell_1$ and $\Pi$ and let $\mc Z_1^\dagger:={\PP q_2^*\mc T_{X'/\mc W^\dagger}}\backslash \PP q_2^*\mc T_{\widetilde \Pi/\mc W^\dagger}$. Define now $\mc W_1^\dagger$ to be the open subscheme of $\mc Z_1^\dagger$ given by those tangent directions at $q_2$ that differ from $T_{q_2}E_1$. One easily checks that the subgroup of $\PGL(4)$, $H_1^{1,+}$ preserving $\Pi,\ell_1,\ell_2,q_1,q_4$ is
\[
H_1^{1,+}:=\left\{
\left(
\begin{matrix}
    \lambda_1 & *_1 & 1-\lambda_1-\lambda_2 & *_2\\
    0 & 1 & 0 & *_3\\
    0 & 0 & 1 & *_4\\
    0 & 0 & 0 & \lambda_2
\end{matrix}
\right)
\ |\ (\lambda_1,\lambda_2)\in \GG_m^2,\ (*_1,*_2,*_3,*_4)\in \GG_a^4\right\}\cong \GG_a^4\rtimes \GG_m^2.
\] 

\begin{remark}
    Note that we could have forgone the extra parameters given by $\mc W_1^\dagger$ by choosing a section $q_5:\mc W^\dagger\ra \mc W^\dagger_1$. We decided to avoid that as it would have made the definition of the action more cumbersome.
\end{remark}

Working as for $\mc U_1^{2,+,\dagger}$ we can then define $\mc X_1^{1,+,\dagger}:=|b^*\mc O(4)(-2_1-\dots-2E_5)|$ and $\mc U_1^{1,+,\dagger}$ as the open subscheme parametrising families of smooth divisors.
\begin{lemma}\label{lem: properness Y_1^+}
    The above constructions determine proper surjective morphisms
    \[
        \mc U_1^{1,+}:=\left[\mc U_1^{1,+,\dagger}/H_1^{1,+}\right]\ra Y_1^{1,+}.
    \]
    \[
        \mc U_1^{2,+}:=\left[\mc U_1^{2,+,\dagger}/H_1^{2,+}\right]\ra Y_1^{2,+}.
    \]
\end{lemma}
\begin{proof}
    This follows exactly the same lines as Lemma \ref{lem: properness, first stratum}.
\end{proof}

We move now to the  more delicate question of computing their Chow rings.
\begin{lemma}\label{lem: Y1+}
    With the above notation, we have surjective morphisms
    \[
    \QQ[\lambda, h]/(\lambda, h)^2\twoheadrightarrow \CH^\bullet(Y_1^{1,+}),
    \]
    where $h$ is the class of the divisor of those Prym curves whose plane model has totally tangent conic reducible and having vertex on the singularity off the line containing $3$ collinear double points and
    \[
    \QQ[\lambda, h]/(\lambda, h)^2\twoheadrightarrow \CH^\bullet(Y_1^{2,+}),
    \]
    with $h$ as above.
\end{lemma}
\begin{proof}
    We will first compute the Chow rings of $\mc U_1^{1,+}$ and $\mc U_{1}^{2,+}$. Then, as for $Y_0^+$, we will show that the maps to the $Y_1^{i,+}$ factor through a finite quotient which will reduce the number of generators we will need to consider. We will only give the details for the harder stratum, $Y_1^{2,+}$, the other one being similar.

    \vskip 0.5 em

     As usual, calling $h_1,h_2,h_3$ the hyperplane sections of $\ell_1,\ell_2,\ell_3$, $\zeta$ the hyperplane section of $\mc X_1^{1,\dagger}$ and $t_1,t_2,t_3$ the torus character classes, we have a surjective morphism
    \[
    \QQ[h_1,h_2,h_3,\zeta,t_1,t_2,t_3]\twoheadrightarrow \CH^\bullet(\mc U_1^{2,+}).
    \]
    Our hypothesis on $\mc W_1^{\dagger}$ immediately supply the relation $h_ih_j=0$, given by $\mathrm{Supp}(Z_i\cup Z_j)\neq q_1$ for each $i\neq j$. Now the first jet relation this time gives
    \[
    58\zeta-62t_1-54t_2-62t_3-16h_1-8h_2-8h_3=0.
    \]
    Again asking for the quartic to have no extra singularities gives one further relation. As usual, write $f_Q=u_2x_0^2+u_3x_0+u_4$ for the polynomial defining it. As in Lemma \ref{lem: Y0+ Chow}, asking for ${f_{Q}}_{|_\Pi}$ to not be a square, gives the relation
    \[
    2\zeta-4t_1-2t_2-4h_1-4h_2=0,
    \]
    while asking for the two quadrics to be tangent at $q_2$ with direction distinct from $\ol{q_2q_3}$ gives 
    \[
    t_1+2h_1+h_2=0.
    \]
    Now asking for the tangent cone of the quartic at $q_1$ to be reduced imposes the following degree $2$ relations
    \[
    h_1(\zeta-2t_1-t_3)=h_2(\zeta-2t_1-t_2-t_3)=h_3(\zeta-2t_1-t_2)=0.
    \]
    Finally, asking that the tangent direction at $q_2$ is not in the direction of the strict transform of the line $\ol{q_1,q_2}$ gives the relation
    \[
    2(\zeta-t_1)-4t_2-2t_3=0.
    \]
    Indeed, this is equivalent to asking that the tangent cone of the discriminant sextic at $p_2$ is not $0$, which in turn asks for the coefficient of $4u_2u_4-u_3^2$ multiplying $x_2^4x_3^2$ to be non zero. Working as in Lemma \ref{lem: Y0- Chow} gives the desired class for this locus.

    \vskip 0.5 em
    Now adjunction on the sextic model gives us
    \[
    \lambda=12(\zeta-t_1)-11t_2-13t_3.
    \]
    while the first jet computation gives us
    \[
    \delta_0^{ram}=94(\zeta-t_1)-86t_2-102t_3.
    \]
    Putting everything together, we get a surjective morphism
    \[              \QQ[\lambda,h_2,h_3]/\left(\lambda,h_2,h_3\right)^2\twoheadrightarrow \CH^\bullet(\mc U_1^{2,+}).
    \]
    Notice now that the same action of $\mu_2$ defined in Lemma \ref{lem: Y0+ Chow} can be defined on $\mc U_1^{2,+}$ giving $\lambda$ and $h_2+h_3$ as invariant generators. Since again the map to $Y_1^{2,+}$ factors through this finite quotient, the statement follows.

    \vskip 1 em

    The same exact method of proof, which in turn was the same as the one of Lemma \ref{lem: Y0+ Chow}, works for $\mc U_1^{1,+}$.
\end{proof}

Similarly for $Y_1^{2,-}$ and $Y_1^{1,-}$ we have the following.
Fix a plane $\Pi=V(x_3)\subseteq \PP^3$, a line $\ell=V(x_1,x_2)$, points $q_1=[1:0:0:0]$, $q_2=[0:1:0:0]$, $q_3=[0:0:1:0]$ and a tangent direction $[0:1+\epsilon:\epsilon:0]\in T_{q_2}\PP^3$. Let now $H_1^{2,-}\leq \PGL(4)$ be the subgroup fixing $q_1$, $\ell_1,\ell_2,\ell_3$. One easily check that
\[
H_1^{2,-}:=\left\{
\left(
\begin{matrix}
    \lambda_1 & 0 & 0 & *\\
    0 & 1 & 0 & 0\\
    0 & 0 & \lambda_2 & 0\\
    0 & 0 & 0 & \lambda_3
\end{matrix}
\right)
\ |\ (\lambda_1,\lambda_2,\lambda_3)\in \GG_m^3,\ *\in \GG_a\right\}\cong \GG_a\rtimes \GG_m^3.
\] 
One may now define $\mc Z^\dagger$ as for $\mc U_0^-$ and, with the obvious changes to account for the fact that $q_4$ is now infinitely near to $q_2$, define $\mc X_1^{2,-,\dagger}:=|b^*\mc O(4)(-2E_1-\dots-2E_5)|$ and $\mc U_1^{2,-,\dagger}$ to be the open subscheme parametrising families of smooth divisors.
\begin{lemma}
    The above construction determines a proper surjective morphism
    \[
        \mc U_1^{2,-}:=\left[\mc U_1^{2,-,\dagger}/H_1^{2,-}\right]\ra Y_1^{2,-}.
    \]
\end{lemma}
\begin{proof}
    This follows exactly the same lines as Lemma \ref{lem: properness, first stratum}.
\end{proof}

As the following lemma illustrates, to properly dominate these loci, we will only need to define the correct analogues of $\mc U_0^\pm$. 
\begin{lemma}\label{lem: cremona spiel to get rid of coll points}
    Keeping the previous notation, calling $Y_0^{coll}$ the image in $\ol Y_1$ of the stack $\mc U_0^{coll}$ defined in Lemma \ref{lem: no collinear ty}, we have $Y_1^{2,-}=Y^{coll}_0$, when taken with the reduced substack structure.
\end{lemma}
\begin{proof}
    Since, by construction, both loci are irreducible, we need only show equality of their generic geometric point.

    \vskip 0.5 em

    Let $(C,\eta)$ be a geometric point of $Y^{coll}_0$. By assumption, we then have that there exists a quartic surface $Q\subseteq \PP^3$ with precisely $5$ singularities $q_1,\dots,q_5$ all at most $A_2$ with $q_1,q_2,q_3$ collinear, $q_4$ lying in the tangent plane to $Q$ at a smooth point of the line $\ol{q_1q_2}$ and such that, calling $\Gamma$ the branch locus of the projection away from $q_1$ and denoting by $A\subseteq \PP^2$ the conic that is image under  $\pi:\Bl_{q_1}Q\ra \PP^2$ of the exceptional divisor, we have that $(C,\eta)$ is induced by $(\Gamma,A)$. 
    We will show that there exists a birational transformation of $\PP^3$ that will map $Q$ to a point of $\mc U_1^{1,-}$ having as image in $\mc R_6$ the Prym curve $(C,\eta)$.

    \vskip 0.5 em

    First, choose coordinates on $\PP^3$ so that the line is $V(x_3,x_2)$, the plane is $V(x_3)$ and the points are $q_1=[1:0:0:0]$, $q_2=[0:1:0:0]$, $q_3=[1:1:0:0]$, $q_4=[0:0:1:0]$ and $q_5=[0:0:0:1]$. With such coordinates, we have that $Q$ is given by the vanishing locus of 
    \[
    f_Q=u_2x_0^2+u_3x_0+u_4,
    \]
    where the $u_i$--s are forms of degree $i$ in $x_1,x_2,x_3$. The curve $\Gamma$ will in turn be given by the vanishing of $4u_2u_4-u_3^2$.
    Our hypothesis on $Q$ then force $f_Q(x_0,x_1,x_2,0)= \mu_1x_2^2x_0^2+\mu_2\left(x_2^2x_1\right)x_0+\mu_3\left(x_1^2x_2^2\right)$ for some $[\mu_1:\mu_2,\mu_3]\in\PP^2$. 

    \vskip 0.5 em

    Consider now the Cremona transformation
    \[
    \phi_2: \PP^2\dashrightarrow \PP^2\ |\ [x_1,x_2,x_3]\mapsto [x_2x_3:x_1x_3:x_1x_2].
    \]
    Under $\phi_2$, $\Gamma$ becomes the vanishing locus, $\Gamma'$ of $4v_2v_4-v_3^2$, where 
    \[
    v_i:=\frac{u_i(x_2x_3,x_1x_3,x_1x_2)}{\left(x_1x_2x_3\right)^{4-i}}.
    \]
    One easily checks that $\Gamma'$ is singular at $[1:0:0]$, $[0:1:0]$ and $[0:0:1]$. 
    Let now $Q'$ be the vanishing locus of $f'_Q:=v_2x_0^2+v_3x_0+v_4$. One checks that $Q'$ is singular at exactly $4$ points: $q'_1:=[1:0:0:0]$, an $A_1$ singularity, $q'_2=[0:0:0:1]$, an $A_3$ with tangent direction along $V(x_1,x_0)$, $q'_3=[0:0:1:0]$ and $q_4=[0:1:0:0]$ both $A_1$ singularities. In particular it defines a point of $\mc U_1^{2,-}$.
    
    \vskip 0.5 em
    
    Finally, note that $\eta$ is left unchanged by the construction. Indeed, choosen $D\geq 0$ such that $2D=div_C(u_2)$, by definition $\eta$ is given by $\mc O_{C}(1)(-D)$. By construction we have that ${{\phi_2}_{|_C}}^*\mc O_{C}(1)=\mc O_C(2)(-B)$, where $B$ is the base locus in $C$ of the Cremona transformation. Since $\Gamma$ is singular precisely at the base locus of $\phi_2$, $B$ is given precisely by the inverse images of the singular locus of $\Gamma$. Denoting now by $2E:=div_C(u_4)$, $F:=div_C(u_3)$, the fcat that $\Gamma$ is defined by the vanishing of $4u_2u_4-u_3^2$ gives: $E=F-D$. Now, since by definition, $div_C(v_2)=2(E-B)$ we have:
    \[
    {{\phi_2^*}_{|_C}}\eta\cong \Ocal_C(2)(-B-E+B)=\Ocal_C(2)(D-F)\cong \Ocal_C(D)(-1):=\eta^\vee.
    \]
    Since $\eta$ is $2$--torsion, we have the desired result.
    \end{proof}

\vskip 0.5 em

As for the Chow ring, working almost exactly as in Lemma \ref{lem: Y0- Chow}, we get the following.
\begin{lemma}
    With the above notation, we have surjective morphisms
    \[
    \QQ[\lambda, \delta_0^{ram},h]/(\lambda,\delta_0^{ram}, h)^2\twoheadrightarrow \CH^\bullet(Y_1^{2,-}),
    \]
    where $h$ is the class of the divisor of those Prym curves whose plane model has totally tangent conic reducible and having vertex on the singularity off the line containing $3$ collinear double points.
\end{lemma}

All the other strata are dealt with analogously. As a matter of fact, most will be made easier due to the fact that more singularities are fixed in place. To avoid unnecessary repetition, we decided to provide a proof of the strata $Y_2^{1,+}$ and $Y_3^-$ so that the reader may be convinced that our proofs actually carry over to strata where the curve is more special.

\vskip 0.5 em
Fix a plane $\Pi=V(x_3)\subseteq \PP^3$, lines $\ell_1=V(x_2,x_3)$, $\ell_2=V(x_1,x_3)$ and let ${q_1=[1:0:0:0]}$. Let now $\mc W^\dagger_0:=\left\{(Z_1,Z_2)\in \mc Hilb^2(\ell_1)\times \mc Hilb^2(\ell_2)\ |\ \mathrm{Supp}(Z_1\cup Z_2)\neq q_1,\ q_1\in Z_1,Z_2\right\}$, define $b_1:X_1:=\Bl_{q_1}\PP^3_{\mc W^\dagger_0}\ra \PP^3_{\mc W^\dagger_0}$ to be the blow--up at $q_1$ and let $q_2,q_3:\mc W^\dagger\ra X_1$ be the sections determined by the residual points of $Z_1,Z_2$. Let $\widetilde{\ell}_1\subseteq \widetilde \Pi$ be the strict transforms of $\ell_1$ and $\Pi$. Define $\mc Z_1^\dagger:=\PP q_2^*\mc T_{\widetilde \Pi/\mc W^\dagger_0}\backslash \PP q_2^*\mc T_{\widetilde \ell_1/\mc W^\dagger_0}$ and let $\mc W_1^\dagger$ be the open subscheme parametrising those tangent directions at $q_2$ that do not lie in $T_{q_2}E_1$ or $T_{q_2}\ol{q_1,q_3}$. Finally, let $b_2:X_2\ra X_1\times_{\mc W^\dagger_0}\mc W_1^\dagger$ be the blow--up at $q_2,q_3$ of $X_1$ and let $q_4:\mc W_1^\dagger\ra X_2$ be the section determined by the tangent direction at $q_2$. Consider now $\mc Z_2^\dagger:=\PP q_4^*\mc T_{X_2/\mc W^\dagger_1}\backslash \PP q_4^*\mc T_{\widetilde \Pi/\mc W^\dagger_1}$ and let $\mc W_2^\dagger$ be the open subscheme parametrising tangent direction at $q_4$ that do not lie in $T_{q_4}E_2$. Let $\mc W^\dagger$ be the relative hyperplane parametrising those tangents of slope $1$ and let $b_3:X_3\ra X_2\times_{\mc W_1^\dagger}\mc W^\dagger$ be the blow--up of $X_2$ at $q_4$, $q_5:\mc W^\dagger\ra X_3$ be the section determine by the tangent direction at $q_4$ and let $b:X\ra X_3\ra \mc W^\dagger$ be the composition of the blow--up at $q_5$ with the structure morphism of $X_3$. Let now $H_2^{1,+}\leq \PGL(4)$ be the subgroup fixing this configuration. One easily checks that
\[
H_2^{1,+}:=\left\{
\left(
\begin{matrix}
    \lambda_1 & *_1 & *_2 & *_3\\
    0 & 1 & 0 & *_4\\
    0 & 0 & \lambda_2 & *_5\\
    0 & 0 & 0 & \lambda_2^2
\end{matrix}
\right)
\ |\ (\lambda_1,\lambda_2)\in \GG_m\times \GG_m,\ *_i\in \GG_a\right\}\cong \GG_a^5\rtimes \GG_m^2.
\]

\vskip 0.5 em

Define now $\mc U_2^{1, +, \dagger}$ as the open subscheme of $|b^*\mc O_{\PP^3_{\mc W_2^\dagger}}(4)(-2E_1-2E_2-2E_3-2E_4-2E_5)|$ parametrising smooth divisors and let $\mc U_2^{1,+}:=\left[\mc U_2^{1,+,\dagger}/H_2^{1,+}\right]$.
Again, the argument provided in Lemma \ref{lem: properness, first stratum} works with minimal modifications to show the following.
\begin{lemma}
    Keeping the above notation, the morphism $\mc U_2^{1,+}\ra Y_2^+$ is a proper surjective morphism onto a component of $Y_2^1$.
\end{lemma}

As for the Chow ring, we will once again employ the techniques used in Lemma \ref{lem: Y0+ Chow}.
\begin{lemma}\label{lem: Y2+ Chow}
    With the above notation, we have surjective morphisms
    \[
    \QQ[\lambda_1,h]/(\lambda_1, h)^2\twoheadrightarrow \CH^\bullet(Y_2^{1,+}),
    \]
    where $h$ is the class of the divisor of those Prym curves whose plane model has a totally tangent reducible conic and having vertex on the $A_5/A_6$ singularity.
\end{lemma}
\begin{proof}
    We will first compute the Chow ring of $\mc U_2^{1,+}$. Calling $h_1,h_2$ the hyperplane sections of $\ell_1,\ell_2$, calling $\zeta$ the hyperplane section of the space of quartics and $t_1,t_2$ the universal character classes, our description gives a surjective morphism
    \[
    \QQ[h_1,h_2,\zeta,t_1,t_2]\twoheadrightarrow \CH^\bullet(\mc U_2^{1,+}).
    \]
    First note that the imposing in the definition of $\mc W_1^\dagger$ that the tangent direction at $q_2$ be different from $T_{q_2}E_1$ and $T_{q_2}\ol{q_2,q_3}$, gives 
    \[
    t_1-t_2+2h_1+h_2=0.
    \]
    The first jet relation given by requiring that the quartic be smooth gives
    \[
        58\zeta-62t_1-194t_2-24h_1-8h_2=0.
    \]
    Writing a quartic as $V(f_Q)$, with $f_Q=u_2x_0^2+u_3x_0+u_4$ asking for ${f_{Q}}_{|_\Pi}$ to not be a square yields
    \[
    \zeta-t_1-2t_2=0.
    \]
    Finally, using adjunction, one gets 
    \[
    \lambda= 12(\zeta-t_1)-42t_2=-18t_2.
    \]
    The first jet relation on the blow--up of the discriminant sextic at the marked singularities then gives $\alpha\in \ZZ_+$ such that
    \[
    \alpha \delta_0^{ram}= 94(\zeta-t_1)-330t_2\neq 4\lambda,
    \]
    proving that $\lambda_1$ is proportional to $\lambda$. Putting all the relations together gives the claimed generators.

    \vskip 0.5 em

    To see that everything vanishes in degree $\geq 2$, one again uses the fact that $Z_1,Z_2$ are not allowed to be simultaneously non--reduced, that the tangent cone at $q_1$ is required to be reduced and the projective bundle relation.
\end{proof}

Finally, for the most degenerate stratum, fix a plane $\Pi:=V(x_3)$, a line $\ell:=V(x_2,x_3)$, points $q_1=[1:0:0:0],$ $q_2=[0:1:0:0]$, a tangent direction $q_3:=[0:1+\epsilon:\epsilon:0]$ and a cubic jet at $q_2$, $q_5:=[0:1+\epsilon:\epsilon:\epsilon^3]$. Let $b:X\ra X_2\ra X_1\ra \PP^3$ be the composition of the blow--up of $\PP^3$ at $q_1,q_2$, the blow--up of $X_1$ at the point induced by $q_3$, the blow--up of $X_2$ at the point determined by the strict transform of the line in the direction of $q_3$ and the blow--up of $X_3$ at the point determined by $q_5$. Let $H_3^-$ be the subgroup of $\PGL(4)$ fixing the $p_i$--s. One easily checks that
\[
H_3^-:=\left\{
\left(
\begin{matrix}
    \lambda_1 & 0 & 0 & 0\\
    0 & 1 & *_1 & *_2\\
    0 & 0 & \lambda_2 & *_3\\
    0 & 0 & 0 & \lambda_2^3
\end{matrix}
\right)
\ |\ (\lambda_1,\lambda_2)\in \GG_m\times \GG_m,\ *_i\in \GG_a\right\}\cong \GG_a^3\rtimes \GG_m^2.
\]
Let $\mc U_3^-:=\left[\mc U_3^{-,\dagger}/H_3^-\right]$, where $\mc U_3^{-,\dagger}$ denotes the open subscheme of $|b^*\mc O_{\PP^3}(4)(-2E_1-\dots-2E_5)|$ parametrising smooth divisors.

\begin{lemma}\label{lem: Y3- Chow}
    The above construction gives a proper surjetive morphism $\mc U_3^-\ra Y_3^-$. Moreover, denoting by $\lambda_1$ the pullback to $Y_3^{-}$ of the Hodge class from $\mc A_5$, we have a surjective morphism
    \[
    \QQ[\lambda_1]\twoheadrightarrow \CH^\bullet(Y_3^{-}).
    \]
\end{lemma}
\begin{proof}
    The first part is proven exactly as in Lemma \ref{lem: properness, first stratum}.

    \vskip 0.5 em

    As for the statement on the Chow ring, calling $t_1,t_2$ the character classes and $\zeta$ the hyperplane class of the space of quartics, we have a surjective morphism
    \[
    \QQ[\zeta,t_1,t_2]\twoheadrightarrow \CH^\bullet(\mc U_3^-).
    \]
    The first jet relation given by requiring that the quartic be smooth gives
    \[
        58\zeta-62t_1-264t_2-32h=0.
    \]
    As in Lemma \ref{lem: Y1+}, asking for the tangent cone at $p_2$ of the sextic to be non--$0$ gives the relation
    \[
    2\zeta-3t_1-3t_2=0.
    \]
    To see that $\lambda$ and $\lambda_1$ are proportional to $t_2$, one again combines adjunction with the relation given by the first jets of the sextic. 
\end{proof}
\begin{remark}
    One could actually prove as before that $\lambda^2_1=0$. We decided to omit the proof as it will not be needed in the future.
\end{remark}
The methods developed so far have the following corollary.
\begin{corollary}\label{cor: all the Chows codim 2}
    Keeping the previous notation, one gets.
    \[
    \begin{array}{cc}
        \QQ[\lambda_1,\delta_0^{ram},h]/(\lambda_1,\delta_0^{ram},h)^2\twoheadrightarrow\CH(Y_1^{2,-}) & \QQ[\lambda_1,\delta_0^{ram},h]/(\lambda_1,\delta_0^{ram},h)^2\twoheadrightarrow\CH(Y_2^{1,-}) \\
        \QQ[\lambda_1,\delta_0^{ram},h]/(\lambda_1,\delta_0^{ram},h)^2\twoheadrightarrow\CH(Y_2^{2,-}) & \QQ[\lambda_1,h]/(\lambda_1,h)^2\twoheadrightarrow\CH(Y_2^{1,+}) \hskip 4.75 em
    \end{array}
    \]
    \[
        \hskip 2 em \QQ[\lambda_1]\twoheadrightarrow\CH(Y_3^{+}).
    \]
\end{corollary}
\begin{proof}
    See Lemmas \ref{lem: Y1+}, \ref{lem: Y2+ Chow} and \ref{lem: Y3- Chow}.
\end{proof}

\subsection{Computing the Pushforward of the Generators}\label{subsection: generators Q}
Combining all the results of this and the previous section, to prove that $\mc R_6^{\mathrm{BN}}$ has Chow ring generated by restrictions of tautological classes, we are only left with showing that the fundamental classes of all the $Y_i^{j,\pm}$ are tautological and that, for each $i,j$, the pushforward of the classes we have denoted by $h$ are tautological. Since we were unable to find natural extensions of the methods we use to prove tautology of their restrictions to $\mc R_6$, from this point forward we will excise the boundary of $\widetilde{\mc R}_6^{\mathrm{BN}}$. To avoid unnecessarily cumbersome notation, we will denote by the same symbols the restrictions to $\mc R_6^{\mathrm{BN}}$ of the loci we considered in the previous subsections.

\vskip 0.5 em

This will prove to be the most challenging and at the same time most interesting part of the section. We begin by introducing the protagonists of this last chapter.

\vskip 0.5 em

\subsubsection{The $h$--classes} 
Recall first that, for each $i,j$, the geometric points of $Y_i^j$ are Prym curves of genus $6$ that have a plane model, $\Gamma$ such that:
\begin{enumerate}[label=$\roman*)$]
    \item there exists  a line, $\ell\subseteq \PP^2$ such that $\ell\cap \mathrm{Sing}(\Gamma)=\{p_2,p_3,p_4\}$ with $p_2,p_3,p_4$ possibly infinitely near double points of $\Gamma$;
    \item $\eta$ is induced by a totally tangent conic $\Xi$.
\end{enumerate}
Now, for each $i,j$, the class $h$ is defined to be the pushforward from $\mc U_i^{j,\pm}$ of the locus where $q_5$ becomes infinitely near to $q_1$. By Lemma \ref{lemma: Izadi's model: totally tangent conic}, this corresponds to asking that, calling $p_5$ the double point of $\Gamma$ that lies outside of $\ell$, the totally tangent conic $\Xi$ is reducible and has vertex equal to $p_5$. We will denote these loci by $Z_i^{j,\pm}(h)$.

\begin{lemma}\label{lem: indebendence Z(h) of +-}
    For each $i,j$ we have that $Z_i^{j,+}(h)=Z_i^{j,-}(h)$.
\end{lemma}
\begin{proof}
    We will show it only for $i=0$, the other cases being analogous.
    \vskip 0.5 em
    Let $(C,\eta)$ be a Prym curve in the image of $Y_0^+$ and consider $(Q,q_1,\dots, q_5)\in \mc U_0^+$, a geometric point in its preimage. Assume moreover that $q_1$ and $q_5$ are infinitely near. Let $\mc O_C(1)$ be the line bundle giving rise to the $\mathfrak g^2_6$ whose image is the branch locus, $\Gamma$, of the $2:1$ cover induced by projecting $Q$ away from $q_1$ and let $A:=\mc O_C(1)(-E_5.C)$ be the Gieseker--Petri special pencil. Since $q_1,q_5$ are infinitely near, by Lemma \ref{lemma: Izadi's model: singularities}, the contact conic defining $\eta$ is reducible and has vertex at the image, $p_5$ of $q_5$. Now choose coordinates on $\PP^3$ so that 
       \[
       f_Q=u_2x_0^2+u_3x_0+u_4,
       \]
       \[
       g_\Gamma=u_3^2-4u_2u_4
       \]
       $q_1=[1:0:0:0],q_2=[0:1:0:0],q_3=[0:0:1:0],q_4=[1:1:1:0]$, $p_5=[0:0:1]$ and $u_2=\ell_1\ell_2$, with $\ell_1,\ell_2\in (x_1,x_2)$. The fact that $\Gamma=V(g_\Gamma)$ tells us that there exist quadratic forms $v_2,w_2$ such that $u_3=\ell_1v_2+\ell_2w_2$. Let now 
       \[
       u_2^-:=u_2,\ u_3^-:=\ell_1v_2-\ell_2w_2,\ u_4^-:=\frac{\left(u_3^{-}\right)^2-g_\Gamma}{4u_2}
       \]
       and define $Q^-:=V(u_2^-x_0^2+u_3^-x_0+u_4^-)$, $L(x_1,x_2):=\frac{u_3^-(x_1,x_2,0)-r(x_1,x_2)}{2u_2(x_1,x_2,0)}$ with $r^2(x_1,x_2)$ equal to $g_\Gamma(x_1,x_2,0)$. The tangent cone of $Q^-$ at $q_1$ is still equal to $u_2$ so that $q_1,q_5$ are still infinitely near double points of $Q^-$. Projection away from $q_1$, then gives rise to the same Prym curve. Looking at the differential however one immediately sees that
       \[
       d_qf_{Q^-}:=(u_2^-x_0^2+u_3^-x_0+u_4^-)=0
       \]
       for each $q\in V(x_3,x_0+L(x_1,x_2))$ projecting down to $q_2,q_3,q_4$. In particular $(C,\eta)$ also lies in the image of $Y_0^-$. To see the converse, one may repeat this construction to an element in the image of $Y_0^-$ having $q_1$ infinitely near to $q_5$ to see that you land in $Y_0^+$.
\end{proof}

Thanks to Lemma \ref{lem: indebendence Z(h) of +-}, we need only consider one of the two components. For convenience we will choose $+$, but the proofs work without change in the other case. Since the two are the same, when talking about $Z_i^j(h)$ we will drop the $\pm$ decoration.

\vskip 0.5 em

Although technically non--trivial, the strategy for the proof of the lemma proving tautology, up to fundamental classes of deeper strata, is extremely simple. It is essentially based on the following observation. Let $(C,\eta,A)$ be a Brill--Noether general Prym curve of genus $6$ with a degree $4$ pencil $A$. Assume that the residual net $\omega_C\otimes A^\vee$ gives a plane presentation of $C$ as described in the definition of $Z_0(h)$. Then $A$ must be Gieseker--Petri special and there exist two effective degree $2$ divisors $D_1,D_2$ such that $\eta\cong \mc O(D_1-D_2)$, $2D_1\in |A|$. Conversely, one checks that a tuple $(C,\eta,D_1,D_2,A)$ satisfying the previous conditions gives a geometric point of $Z_0(h)$. Since in \cite{ciliberto2020PrymCanNotEmbedding} it is shown that the locus of Prym curves having $\eta\cong \Ocal(D_1-D_2)$ with $D_1,D_2\geq 0$ of degree $2$ has codimension $2$ inside $\mc R_6$ and the Gieseker--Petri special locus is a divisor, the following lemma essentially reduces to showing that these two loci have nice determinantal descriptions in terms of tautological vector bundles.
\begin{lemma}\label{lem: push h0}
    Keeping the above notation, up to the fundamental classes of the closures of $Y_1^{j,\pm}$, $j=1,2$, the fundamental class of $Z_0(h)$ is tautological in $\R^3(\mc R_6^{\mathrm{BN}})$.
\end{lemma}
\begin{proof}
    Since we need only prove tautology up to the fundamental classes of $Y_1^{j,\pm}$, we will just prove that its class is a restriction of a tautological class to $\mc U:=\mc R_6^{\mathrm{BN}}\backslash \ol{Y}_1$.

    \vskip 0.5 em
    
    Calling $\mc C^2\ra \mc U$ the second symmetric power of the universal curve, let $p:\mc X:=\mc C^2\times_\mc U\mc C^2\ra \mc U$ and let $\Pscr$ denote the universal $2$ torsion line bundle on the universal family $f:\Cscr\ra \mc X$. Let $\Delta_1,\Delta_2$ be the two universal degree $2$ divisors and consider the exact sequence
    \[
    0\ra \omega_f\otimes \Pscr(\Delta_2-\Delta_1)\ra \omega_f\otimes \Pscr(\Delta_2)\ra \left(\omega_f\otimes \Pscr(\Delta_2)\right)_{|_{\Delta_1}}\ra 0.
    \]
    Pushing forward this exact sequence, we get, by Cohomology and Base--Change, a morphism of vector bundles of ranks $7$ and $2$ respectively:
    \[
    ev:\Escr:=f_*\omega_f\otimes \Pscr(\Delta_2)\ra \Fscr:=f_*\left(\omega_f\otimes \Pscr(\Delta_2)\right)_{|_{\Delta_1}},
    \]
    whose kernel is, fibrewise equal to $\H^0(C,\omega_C\otimes \eta(D_2-D_1))$. Let $\mc Z$ be the locus where $f$ fails to have maximal rank. By construction, the geometric points of $\mc Z$ are tuples $(C,\eta,D_1,D_2)$ such that $h^0(C,\omega_C\otimes \eta(D_2-D_1))=6$, equivalently, such that $\eta\cong \mc O(D_1-D_2)$. Since the forgetful morphism to $\mc U$ maps finitely onto a $13$ dimensional space, $\mc Z$ has the expected dimension.

    \vskip 0.5 em

    Now on $\mc Z$ we have an obvious morphism 
    \[
    \phi:\mc Z\ra \mc H:=\mc H_{4,6}\times_{\mc M_6}\mc U\ |\ (C,\eta,D_1,D_2)\mapsto (C,\mc O(2D_1)).
    \]
    Let $\mc Z_0(h)$ be the pullback of the Gieseker--Petri special locus. As we remarked above, the forgetful morpshism $\mc Z_0(h)\ra \mc U$ maps $\mc Z_0(h)$ finitely onto $Z_0(h)$. In particular, up to a positive rational number, the class of the latter can be computed as the pushforward of the former. Since all bundles involved in the definition of $\mc Z$ clearly have Chern classes pushing forward to tautological classes and, on $\mc Z$, $\mc Z_0(h)$ is defined by the first Chern class of some line bundle, the idea that will allow us to conclude will be to show that this line bundle is actually, up to passing to some finite gerbe, the restriction of a line bundle on $\mc X$ whose Chern class is immediately seen to push forward to a tautological class. This will be done as follows.

    \vskip 0.5 em

    Note first that, denoting by $f_\mc H:\mc C_\mc H\ra \mc H$ the universal family and by $\Ascr$ the universal pencil on $\mc C_\mc H$, the Gieseker--Petri special locus is cut by asking that the evaluation morphism
    \[
    f_{\mc H,*}\left(\omega_{f_\mc H}\otimes \Ascr^\vee\right)\otimes f_{\mc H,*}\Ascr\ra f_{\mc H,*}\omega_{f_\mc H},
    \]
    does not have maximal rank. Since this locus obviously has the expected dimension, by Porteus' Formula its class is given by 
    \[
    c_1\left(\det\left(f_{\mc H,*}\omega_{f_\mc H}\right)\right)-c_1\left(\det\left(f_{\mc H,*}\left(\omega_{f_\mc H}\otimes \Ascr^\vee\right)\otimes f_{\mc H,*}\Ascr\right)\right).
    \]
    Now though, since the following diagram is Cartesian
    \[
    \begin{tikzcd}
        \mc C_\mc Z \arrow[d,"f_\mc Z"'] \arrow[r,"\phi_\mc C"] & \mc C_\mc H \arrow[d,"f_\mc H"]\\
        \mc Z \arrow[r,"\phi"] & \mc H,
    \end{tikzcd}
    \]
    by definition, $\phi_\mc C^*\Ascr=\mc O(2\Delta_1)_{|_{\mc C_\mc Z}}$, $\phi_\mc C^* \omega_{f_\mc H}={\omega_f}_{|_{\mc C_\mc Z}}$ and by relative duality $f_{\mc H,*}\left(\omega_{f_\mc H}\otimes \Ascr^\vee\right)$ is isomorphic to $\left(\R^1f_{\mc H,*}\mc A\right)^\vee$, we have
    \[
    \left[\mc Z_0\right]_\mc Z=\lambda_{|_\mc Z}-2\ch_1\left(f_!\mc O_\Cscr(2\Delta_1)\right)_{|_\mc Z}-c_1\left(\det(f_{\mc Z,*}\mc O(2\Delta_1)\right).
    \]
    In particular, as an immediate consequence of Grothendieck--Riemann--Roch, we are only left with computing the psuhforward of $c_1\left(\det(f_{\mc Z,*}\mc O(2\Delta_1)\right)$. We will do so by showing that it is the restriction to $\mc Z$ of the first Chern class of a line bundle on $\mc X$.

    \vskip 0.5 em

     Since over $\mc Z$, $\Pscr(\Delta_1-\Delta_2)$ is fibrewise trivial, there exists some $\mc L\in \Pic(\mc Z)$ such that $\Pscr(\Delta_1-\Delta_2)\cong f_\mc Z^*\mc L$. Squaring both sides gives us
     \[
     \phi_\mc C^*\Ascr\cong \mc O(2\Delta_2)\otimes f^*_\mc Z\mc L^{\otimes 2}.
     \]
     In turn this gives us a splitting $f_{\mc Z,*}\mc O(2\Delta_1)\cong \mc O\oplus \mc L^{\otimes 2}$ so that $\det\left(f_{\mc Z,*}\mc O(2\Delta_1)\right)=\mc L^{\otimes 2}$. Using relative duality, we also get that, in $K_0(\mc Z)$,
     \[
     \left(f_! \Pscr(\Delta_1-\Delta_2)\right)_{|\mc Z}=\left(\det\left(f_*\omega_f\right)\otimes \mc L^{\otimes -5}\right)_{|\mc Z}.
     \]
     In particular, we also get
     \[
     c_1(\mc L)=\frac{1}{5}\left(\lambda-\ch_1\left(f_!\Pscr(\Delta_1-\Delta_2)\right)\right)_{|\mc Z}.
     \]
     At this point the result follows from Grothendieck--Riemann--Roch.
\end{proof}

The same strategy will be applyied to the other strata, with the added difficulty of translating the singularity profile of the plane model into some controllable degeneracy loci. To do so we will make use of the results of \cite{CEdegree4}. In particular, we will show how to translate the singularities of the curve into some conditions on a quadric section of the scroll containing $C$. This also gave us the idea of how to handle one of the components of the bi--elliptic locus.
\begin{corollary}\label{cor: all h push to 0}
    The same holds true, up to the fundamental classes of the $Y_{i+1}^{j,\pm}$ for the cycle $h$ defined in the closure of each $Y_i^{j,\pm}$.
\end{corollary}
\begin{proof}
    As in Lemma \ref{lem: push h0}, thanks to Lemma \ref{lem: indebendence Z(h) of +-}, we will only do so for the $+$--s.
    
    \vskip 0.5 em
    
    Again as in the lemma, let $\mc C^2\ra \mc R_6^{\mathrm{BN}}\backslash \ol{Y}_{i+1}=:\mc U$ be the second symmetric power of the universal curve and let $p:\mc X:=\mc C^2\times_{\mc U}\mc C^2\ra \mc U$. Let also $\mc Z\subseteq \mc X$, $\phi:\mc Z\ra \mc H:=\mc H_{4,6}\times_{\mc M_6}\mc U$ be the omonimous object we defined in Lemma \ref{lem: push h0}.

    \vskip 0.5 em

    Note now that, for a Brill Noether general curve of genus $6$, most of the data on the singularity type of its plane model is understandable in terms of the Casnati--Ekedahl resolution associated to the pencil residual to the $\mathfrak g^2_6$. Indeed, let $(C,A)$ be a geometric point of $\mc H$ and let $\iota:C\hookrightarrow |\omega_C|$ be the canonical embedding. Let $\mc E$ be the Tschirnhausen bundle, i.e. calling $a:C\ra \PP^1$ the morphism given by $A$,
    \[
    0\ra \mc O_{\PP^1}\ra a_*\mc O_C\ra \mc E^\vee\ra 0.
    \]
    By \cite{CEdegree4}, we have a commutative diagram
    \[
    \begin{tikzcd}
        C \arrow[r,hook," j"] \arrow[dr,"a"] & \PP\mc E^\vee \arrow[r,] \arrow[d,"\pi"] & {|\omega_C|}\\
        & \PP^1 & 
    \end{tikzcd}
    \]
    with $j^*\mc O(1)=\omega_a$.
    Consider now the resolution of $C$ in $\PP\mc E^\vee$:
    \[
    0\ra \pi^*\det(\mc E)(-4)\ra \pi^*\mc F(-2)\ra \mc O\ra \mc O_C\ra 0.
    \]
    One easily checks that, since it is the bundle of relative quadrics, $\mc F$ is a vector bundle of rank $2$ and degree $9$. Now, since $C$ is not a plane quintic, $\omega_C(-A)$ is base point free. In particular, each fibre of $a$ is cut in the plane it spans in $|\omega_C|$ by quadrics. In particular, since by relative duality $\omega_a=\omega_C\otimes a^*\omega_{\PP^1}^\vee$, we have that $\mc F\otimes \omega_{\PP^1}^{\otimes 2}$ must be globally generated. In particular, the splitting type of $\mc F$ must be $\mc O(5)\oplus \mc O(4)$. The $\mc O(5)$ summand gives a distinguished quadric $Q\in \Hom(\mc O(5),\mc Sym^2\mc E)$. One easily checks that, by adjucntion, under the morphism $\PP\mc E^\vee\ra |\omega_C|$ this relative quadric has image the anti--canonically embedded degree $5$ del Pezzo surface described in \cite{mukaig68}. Now, since $C\hookrightarrow Q$ is a divisor of class $-2K_Q$, the singularity profile of the plane model, $\Gamma$, of $C$ under $\omega_C\otimes A^\vee$ imposes some conditions on the negative curves of $Q$. Indeed, consider the restriction $\pi_Q:Q\ra \PP^1$ of $\pi$ to $Q$. This realises $Q$ as the conic bundle over $\PP^1$ given by resolving the projection away from the singularity of $\Gamma$ giving $A$.
    
    \vskip 0.5 em

    Assume now that $C\in X_i^j$. Then there exists a Gieseker Petri special pencil $A$ such that, calling $\phi:C\ra \Gamma\subseteq \PP^2$ the map induced by $\omega_C\otimes A^\vee$, it corresponds to projecting $C$ away from the point, $p_5$, that is not collinear with any other two singularities of $\Gamma$. Blowing up the singular points of $\Gamma$ and then contracting any $-2$ curves that get contracted by the projection then gives the conic bundle $Q\ra \PP^1$. Note now that, viewing $Q$ as a symmetric morphism $\mc E^\vee\ra \mc E(-5)$, taking determinants shows that this conic bundle has exactly $3$ singular fibres. Since these must contain the fibres over the images of the singularities of $S_Q$, if $C\in X_1^j$, this must have a double root, while if $C\in X_2^j$, it must have a triple one. Note also that the converse holds true so that, working in families we have the following.
    
    \vskip 0.5 em
    
    Let $\pi:\mc P\ra \mc H$ be the universal $\PP^1$ bundle and let $\Escr,\Fscr$ be the universal CE bundles on $\mc P$. Since $\Fscr$ has constant splitting type $\mc O(5)\oplus \mc O(4)$, we have a universal symmetric morphism $\Qscr: \Escr^\vee\ra \Escr\otimes \pi^*\left(\pi_*\left(\Fscr(-5)\right)\right)^\vee(-5)$. Taking its determinant gives a section of 
    \[
    \det(\Escr)^{\otimes 2}\otimes \pi^*\left(\pi_*\Fscr(-5)\right)^{\otimes -3}(-15).
    \]
    Since $\det(\Escr)$ has relative degree $9$, by Cohomology and Base Change there exists a line bundle, $\mc L:=\pi_*\left(\det(\Escr)(-9)\right)$, such that $\det(\Escr)\cong \pi^*\mc L(9)$. In particular, 
    \[
    \det(\Qscr)\in \H^0(\mc P, \pi^*\mc L'(3)),
    \]
    where $\mc L':=\mc L^{\otimes 2}\otimes \pi_*\Fscr(-5)^{\otimes -3}$.
    Denoting by $\mathfrak D$ and $\mathfrak T$ the loci where $A$ is Gieseker--Petri special and $\det(Q)$ has a double or triple root respectively, calling $\phi:\mc Z\ra \mc H$ the morphism sending a tuple $(C,\eta,D_1,D_2)$ to $(C,\mc O(2D_1))$, the above discussion shows that $\phi^{-1}(\mathfrak D)$ and $\phi^{-1}(\mathfrak T)$ map under the forgetful morphism $\mc Z\ra \mc U$ to the loci $Z_1^1(h)\cup Z_1^2(h)$ and $Z_2^1(h)\cup Z_2^2(h)$. Our discussion of the $\mc U_i^{j,\pm}$ shows that these are divisors in $Y_1^{1,+}\cup Y_1^{2,+}$, of dimension $12$, and $Y_2^{1,+}\cup Y_2^{2,+}$, of dimension $11$. Since $\mc Z$ has dimension $13$, while $\mathfrak D$ and $\mathfrak T$ have codimension $2$ and $3$ respectively, calling $u:\mc C^2\times_{\mc U}\mc C^2\ra \mc U$, we have that, up to some $\alpha,\beta,\gamma,\varrho\in \QQ_+$,
    \[
    \alpha j_{1,*}^{1,\pm}+\beta j_{1,*}^{2,\pm}h=u_*\left(j_{\mc Z,*}\phi^*\mathfrak D\right), \qquad \gamma j_{2,*}^{1,\pm}h+ \varrho j_{2,*}^{2,\pm}h=u_*\left(j_{\mc Z,*} \phi^*\mathfrak T\right).
    \]
    For the classes of $\mathfrak D$ and $\mathfrak T$, note first that, the loci where $\det(\Qscr)$ has a double (resp. triple) root intersect transversely the Gieseker--Petri special locus. To compute their class we may just intersect the two. Now asking for $\det(\Qscr)$ to have a double root, is equivalent to asking that the family of divisors of $\PP^1$ it defines be fibrewise not smooth. We may hence again compute its class as the pushforward to $\mc H$ of the top Chern class of the bundle of first jets of $\pi^*\mc L'(3)$. Now, by definition, this sits in an exact sequence
    \[
    \begin{tikzcd}
    0 \arrow[r,] &[-1.5 em] \pi^*\mc L'(3)\otimes \omega_\pi \arrow[r,] & J^1_\pi\pi^*\mc L'(3)  \arrow[r,] &  \pi^*\mc L'(3) \arrow[r,] &[-1.5 em] 0, 
    \end{tikzcd}
    \]
    so that, denoting by $s:=c_1(\mc L')$, $\mc V$ the pullback to $\mc H$ of the universal rank $2$ vector bundle on $\BSL(2)$, by $c_2$ its second Chern class and by $z:=c_1(\mc O_{\mc P}(1))$, using the fact that $\mc P=\PP\mc V^\vee$, we have
    \[
    \left[\mathfrak D\right]=\pi_*\left(3z^2+4z\pi^*s+\pi^*s^2\right)\cdot \left(e-w\right) = 4s\cdot\left(e-w\right),
    \]
    where $e:=c_1(\pi_*\Escr(-9)),\ w:=c_1(\pi_*\Escr(-3))$. Now similarly a triple root coincides with the locus where the quadratic jets also vanish, so, repeating the above reasoning, one gets
    \[
    \left[\mathfrak T\right]=3(s^2+c_2)\cdot\left(e-w\right).
    \]
    As in Lemma \ref{lem: push h0}, these classes are actually restrictions of Chern classes of vector bundles on $\mc X$.

    \begin{claim*}
        Keeping the previous notation, let $\mc L_5:=\pi_*\left(\Fscr(-5)\right)$, $\mc W_3:=\det(\pi_*\left(\Escr(-3)\right))$, $\phi^*\mc V$, $\mc L_9:=\pi_*\left(\det(\Escr)(-9)\right)$, $\mc L_4:=\pi_*\left(\Escr(-4)\right)$ and $\mc N_4:=\R^1\pi_*\left(\Escr(-4)\right)$. Then, calling $T$ the $\QQ$--subalgebra of $\CH^\bullet(\mc C^2\times_\mc U\mc C^2)$ generated by their Chern classes and the fundamental class of $\mc Z$, defining $p:\mc X\ra \mc U$ the projection, $p_*T\subseteq \R^\bullet(\mc U)$.
    \end{claim*}
    \begin{proof}
        To fix notation, consider the following Cartesian diagram
        \[
        \begin{tikzcd}
            \Cscr \arrow[dd,bend right=30,"f"'] \arrow[d, "\alpha_\mc C"] \arrow[r,"\phi_{\mc C}"] & \mc C_{\mc H} \arrow[d, "\alpha"'] \arrow[dd,bend left=30,"f_\mc H"]\\
            \mc P_\mc C \arrow[d,"\pi_{\mc C}"] \arrow[r,"\phi_{\mc P}"]& \mc P \arrow[d, "\pi"'] \\
            \mc Z \arrow[r,"\phi"] & \mc H,
        \end{tikzcd}
        \]
        where $\mc P_{\mc C}:=\PP f_*\mc O(2\Delta_1)$. The main challenge of this lemma will be to translate pushforwads to $\mc Z$ of bundles that depend on $\phi_{\mc P}^*\Escr$, $\phi_{\mc P}^*\Fscr$, which only exist in the locus $\mc Z$ where $f_*\mc O(2\Delta_1)$ has rank $2$, into restrictions of bundles that are defined in the whole $\mc X$.

        \vskip 0.5 em

        We start with $\mc W_3:=\det(\pi_*\left(\Escr(-3)\right))$. By definition, over $\mc Z$, $\phi_\mc C^*\Escr$ fits in the following exact sequence
        \[
            \begin{tikzcd}
            0 \arrow[r,] &[-1.5 em] \phi^*_\mc C\Escr \arrow[r,] &  \alpha_{\mc C,*}\omega_{\alpha_\mc C} \arrow[r,] &  \mc O_{\mc P_\mc C}\arrow[r,] &[-1.5 em] 0, 
            \end{tikzcd}
        \]
        with $\omega_{\alpha_\mc C}\cong \omega_f\otimes \alpha_\mc C^*\mc O(2)$. Twisting by $-3$ and pushing forward and identifying $\alpha_\mc C^*\mc O(1)$ with $\left(\mc O(2\Delta_1)\otimes f^*\mc L^\vee\right)_{|_{\Cscr_\mc Z}}$, with, using the notation of Lemma \ref{lem: push h0}, $\det(f_*\mc O(2\Delta_1)_{|_{\Cscr_\mc Z}})=\mc L^{\otimes 2}$,
        \[
            \begin{tikzcd}
            0 \arrow[r,] &[-1.5 em] \phi^*\pi_*\Escr(-3) \arrow[r,"\sim"] &  f_*\left(\omega_{f}(-2\Delta_1)\right)\otimes \mc L \arrow[r,] &[-1.5 em] 0. 
            \end{tikzcd}
        \]
        We thus get an isomorphism $\det\left(f_*\left(\omega_{f}(-2\Delta_1)_{|_{\Cscr_\mc Z}}\right)\otimes \mc L\right)\cong \phi^*\mc W_3$. Mirroring the proof of Lemma \ref{lem: push h0} then gives the desired result.
        Note also that, by the above discussion, we have that
        \[
            \phi^*\mc V\cong \left(\mc L^\vee\oplus \mc L\right),
        \]
        so that its classes are also handled as in Lemma \ref{lem: push h0}.
        The fact that $\mc N_4$, $\mc L_4$ and $\mc L_9$ have similar presentations, follows trivially from the above discussion. We are hence left with treating $\mc L_5$. Recall that, by \cite{CEdegree4}, the following sequence is exact
        \[
            \begin{tikzcd}
            0 \arrow[r,] &[-1.5 em] \Fscr(-5) \arrow[r,] &  \left(\mc Sym^2\Escr\right)(-5)  \arrow[r,] & \alpha_*\left(\omega_\alpha^{\otimes 2}\right)(-5) \arrow[r,] &[-1.5 em] 0. 
            \end{tikzcd}
        \]
        Pulling it back and pushing it forward, we then get
        \[
            \begin{tikzcd}
            0 \arrow[r,] &[-1.5 em] \phi^*\left(\pi_*\Fscr(-5)\right) \arrow[r,] &  \phi^*\pi_*\left(\left(\mc Sym^2\Escr\right)(-5)\right)  \arrow[r,] & f_*\left(\omega_f^{\otimes 2}(-2\Delta_1)\right)\otimes \mc L \arrow[r,] &[-1.5 em] 0. 
            \end{tikzcd}
        \]
        In particular, we get that
        \[
        \phi^*c_1(\mc L_5)=\phi^*c_1\left(\pi_*\left(\left(\mc Sym^2\Escr\right)(-5)\right)\right)-\phi^*c_1(f_*\left(\omega_f^{\otimes 2}(-2\Delta_1)\right)\otimes \mc L).
        \]
        Since $\omega_C^{\otimes 2}(-D)$ is always non--special independently of the degree $4$ divisor $D$, $f_*\left(\omega_f^{\otimes 2}(-2\Delta_1)\right)$ is a vector bundle also outside of $\mc Z$.
        We have thus reduced to computing $\pi_{\mc C,*}\phi_\mc P^*\mc Sym^2\Escr(-5)$.
        Calling $\mc R_0:=f_*\left(\omega_f(-2\Delta_1)\right)\otimes \mc L$, taking second symmetric powers of the exact sequence
        \[
            \begin{tikzcd}
            0 \arrow[r,] &[-1.5 em] \pi_\mc C^*\mc R_0(1) \arrow[r,] &  \pi_\mc C^*f_*\omega_f(2)  \arrow[r,] & \phi_\mc P^*\Escr \arrow[r,] &[-1.5 em] 0, 
            \end{tikzcd}
        \]
        given by evaluating canonical forms on each tetragonal fibre, then gives exactness of
        \[
        \begin{tikzcd}
            0 \arrow[r,] &[-1.5 em] \pi_\mc C^*\left(\bigwedge^2\mc R_0\right)(2) \arrow[r,] &  \pi_\mc C^*\left(f_*\omega_f\otimes \mc R_0\right)(3) \arrow[r,] &  \mc Sym^2\left(\pi_\mc C^*f_*\omega_f\right)(4)  \arrow[r,] & \mc Sym^2\phi_\mc P^*\Escr \arrow[r,] &[-1.5 em] 0. 
            \end{tikzcd}
        \]
        Twisting down by $5$ and pushing forward then gives
        \[
            \begin{tikzcd}
            0 \arrow[r,] &[-1.5 em]   \bigwedge^2\mc R_0\otimes \phi^*\mc V^\vee  \arrow[r,] & f_*\omega_f\otimes \mc R_0  \arrow[r,] & \phi^*\left(\pi_*\mc Sym^2\Escr(-5)\right) \arrow[r,] &[-1.5 em] 0. 
            \end{tikzcd}
        \]
        Since, by the above discussion, all of the terms appearing in the sequence save for the kernel are pulled back from $\mc X$, we get the desired result by taking determinants. Tautology of the pushforward to $\mc R_6$ of polynomials in these classes is then an immediate consequence of Grothendieck--Riemann--Roch.
    \end{proof}

    \vskip 0.5 em

    Note now that, by the above discussion, to prove the theorem for $i=1$, $j=1,2$, we need only do so for $i=1,\ j=2$. Recall that, by definition, the geometric points of $Y_1^1$ have a plane model $\Gamma$ with two $A_1/A_2$ singularities collinear with an $A_3/A_4$ singularity, which will therefore have tangent direction off the line, $\ell$. In particular, since the Gieseker--Petri special pencil is obtained by projecting away from the $A_3/A_4$ singularity, keeping the previous notation, the conic bundle $Q\ra \PP^1$ is forced to have a rank $2$ fibre at the double root of $\det(Q)$, which will be given by the two exceptional divisors given by blowing up $\PP^2$ at the $A_1/A_2$ singularities. Note now that, since our curves are assumed to be Brill--Noether general, asking for them to be Gieseker--Petri special is equivalent to asking for their scrollar invariants (equivalently the splitting type of $\mc E$) to be $(2,3,4)$. Now, fixing coordinates $t_0,t_1$ on $\PP^1$ and relative coordinates $X_0,X_1,X_2$, as in \cite{canning2024hurwitzTaut}, $Q$ will be given by
    \[
    2u_0X_0X_1+u_1X_1^2+2v_1X_0X_2+2u_2X_1X_2+u_3X_2^2,
    \]
    with $u_i,v_i$ homogeneous polynomials of degree $i$ in the variables $t_0,t_1$. In these coordinates, the exceptional divisor at the node of projection is the section $V(X_2,X_1)$. Now, calling $[l_0:l_1]$ the direction of $\ell$, asking for $Q_{|_{[l_0:l_1]}}$ to be singular at $[1:0:0]$ forces $2u_0(l_0,l_1)=0$. Since $\deg(u_0)=0$, this implies that $u_0=0$. Note that this automatically forces the discriminant to have a double root as $\det(Q)=v_1^2u_1$. Note conversely that, following the reasoning in reverse, any smooth Brill--Noether general curve of genus $6$ having a Gieseker--Petri special degree $4$ pencil, $A$, having $u_0=0$ will have the plane model given by $\omega_C\otimes A^\vee$ have singularities arranged in the fashion described above. 

    \vskip 0.5em
    Since asking that $u_0=0$ is equivalent to asking that the summand $\mc O(-2)\ra\mc O(3)(-5)$ of the map induced by $Q$ is $0$, we may easily compute the class of this locus inside the Gieseker--Petri special sublocus of $\mc H$. Indeed, in families, this is just asking for
    \[
    \pi^*\pi_*\left(\Escr^\vee(2)\right)(-2)\ra \pi^*\pi_*(\Escr/\Escr_4(-3))(-2)
    \]
    to be $0$. Equivalently, since it is a map of line bundles, for the first Chern class of the determinant to vanish. Thanks to the \textbf{Claim}, we then have tautology of the fundamental classses of $Z_1^1(h)$ and $Z_1^2(h)$.

    \vskip 0.5 em

    The only stratum we have left to consider is $Z_2^{1}(h)$. Since this locus is a specialisation of $Z_1^{1}(h)$, we again have $u_0=0$, so that, keeping the above notation, the determinant of the conic bundle will be given by $u_1v_1^2$. Now, by definition, this must have a triple root in the direction of the line containing $3$ double points of $\Gamma$. In particular, we must require that $u_1$ and $v_1$ are proportional. Again we can phrase this as the vanish of the pushforward of the top Chern class of a bundle of first jets by rephrasing this as $V(u_1v_1)$ not smooth. Working as above this gives 
    \[
    j_{2,*}^{2,\pm}h=u_*\left(j_{\mc Z_0(h),*}\left(\phi^*\left((e-k-\tau)(e+w-2k-2\tau)\right)\right)\right),
    \]
    where $k:=c_1(\mc L_5)$, $\tau:=c_1(\mc L_4)$.
    \textbf{Claim} then gives us the desired result.
\end{proof}

\subsubsection{The fundamental classes}
We are now left with the tallest task of this section. Computing the fundamental classes of the $Y_i^{j,\pm}$. Unlike the $h$--classes, these will actually require some work as they define legitimately different loci in $\mc R_6$. Before we begin with the proof, it will be convenient to explicitly compute the Chow ring of the locus $\mc G^\BN$ of Giesker Petri special curves in $\mc M_6^\BN$.

\begin{proposition}\label{lem: GP special Chow}
    Let $\mc H\mc G^\BN$ be the stack parametrising $(C,A)$ such that $C$ is a Brill--Noether general smooth curve of genus $6$ and $A$ is a Gieseker--Petri special degree $4$ pencil. Calling $\theta:=c_1(f_*\Ascr)$ where $f:\mc C\ra \mc H\mc G^\BN$  is the universal curve and $\Ascr$ is the universal pencil, we have a surjective morphism
    \[
    \CH^\bullet(\mc M_6^\BN)[\theta]\twoheadrightarrow \CH^\bullet(\mc H\mc G^\BN).
    \]
\end{proposition}
\begin{proof}
    The proof will essentially be a consequence of Mukai's model in \cite{mukaig68}, which we now recall. For more details on this description see also \cite{vakil2015chowRingM6}.

    \vskip 0.5 em

     Let $\mc V$ be the universal rank $5$ bundle on $BSL(5)$ and let $\mc Y$ be the open in $Gr_{BSL(5)}\left(4,\bigwedge^2\mc V^\vee\right)$ parametrising, up to $\SL(5)$, those $3$--planes $W\subseteq \PP^9$ such that $Gr(2,5)\cap W^\perp$ is a surface, $S_W$. Let now $s:\Sscr\ra \mc Y$ be the universal surface and let $\mc Q$ be the universal quotient bundle on $Gr_{\mc Y}(2,\mc V)$. Let $\mc U$ be the open substack of $\PP s_*\left(\det(\mc Q)^{\otimes 2}_{|_{\Sscr}}\right)$ parametrising those quadrics on $S_W$ whose zero loci define a smooth Brill--Noether general curve of genus $6$. \cite[Theorem 5.2]{mukaig68}, or more explicitly \cite{vakil2015chowRingM6}, tells us that $\mc U\ra \mc M_6^\BN$ is a $\mu_5$--banded gerbe. Let now $\mc W$ be the pullback to $\mc U$ of the universal subbundle of $Gr_{BSL(5)}\left(4,\bigwedge^2\mc V^\vee\right)$ and denote again by $\mc V$ the pullback to $\mc U$ of the universal bundle of $BSL(5)$ so that we have an exact sequence of locally free sheaves
        \[
        0\ra \mc W \ra \bigwedge^2 \mc V^\vee\ra \Escr\ra 0.
        \]
        Consider now the following commutative diagram
        \[
        \begin{tikzcd}
            \mc C \arrow[r,hook, "\iota"] \arrow[dr,"f"'] & \Sscr \arrow[d,"s"] \arrow[r,hook] & \PP\mc W^\perp \arrow[dl,]\\
            & \mc U, &
        \end{tikzcd}
        \]
        where $\Sscr$ is the pullback to $\mc U$ of the universal surface and $\mc C$ is the universal curve.
        By \cite[Theorem 5.1]{mukaig68}, denoting by $\mc H\mc U$ the substack of $Gr_{\mc U}(2,\mc V^\vee)$ parametrising those rank $2$ subbundles $H$ such that $\det(H)=\bigwedge^2 H\hookrightarrow\mc W$, the morphism $\mc H\mc U\ra \mc H_{4,6}\times_{\mc M_6}\mc M_6^\BN$ is a $\mu_5$--banded gerbe. Note also that, almost by definition, denoting by $\mc A$ the universal rank $2$ bundle on $\mc H\mc U$ and keeping the previous notationn for the pullbacks of $\mc W$ and $\mc V$, the locus where the morphism
        \[
        \mc W/\det(\mc A)\ra \bigwedge^2 \left(\mc V^\vee/\mc A\right)
        \]
        does not have maximal rank is a $\mu_5$--banded gerbe over $\mc H\mc G^\BN$. Fibrewise, this is just a consequnce of Mukai's model. Indeed, on each geometric point, denoting by $C$ the curve it induces and by $A$ the pencil on $C$, we may identify $\mc V^\vee$ with $\H^0(C,E_C)$, where $E_C$ is the rank $2$ Mukai bundle, while $\mc V^\vee/\mc A$ and $\mc A$ coincide with $\H^0(C,\omega_C\otimes A^\vee)$ and $\H^0(C,A)$. Using the identification of $\det(E_C)$ with $\omega_C$, the Petri map becomes
        \[
        \H^0(C,A)\otimes \H^0(C,\omega_C\otimes A^\vee)\ra \bigwedge^2 \H^0(C,E_C)/W \ |\ s_1\otimes s_2\mapsto s_1\wedge s_2',
        \]
        where $s_2'$ is any lift of $s_2$. This does not depend on the lift as, changing it would change the result by an element of $\det(\H^0(C,A))=H^0(C,A)\wedge \H^0(C,A)\leq W$. We may thus identify the kernel of the Petri map with $
        \left(W\cap \H^0(C,A)\wedge \H^0(C,E_C)\right)/\det(\H^0(C,A)).
        $. Working in families, this identifies the cokernel of the Petri map with $\bigwedge^2\mc V^\vee/\left(\mc W+\mc A\wedge \mc V^\vee\right)$, which is exactly the cokernel of the previous map, showing that the two degeneracy loci are the same.
        In particular, for the purposes of computing Chow rings, we may treat them as the same object. To avoid unnecessary notation, we will from now on use the same symbol for the gerbe and the space.

        \vskip 0.5 em

        The marked Gieseker--Petri special pencil then gives us a section of the universal surface $\sigma:\mc H\mc G^\BN\ra \Sscr$ which, fibrewise, lands in the singular locus. Since, $\Sscr\hookrightarrow Gr_{\mc U}(2,\mc V)$, this section gives a rank $2$ subbundle $\mc F_1\hookrightarrow \mc V$. Note now that, since for each $x\in \mc H\mc G^\BN$, the fibre $S_x$ of $\Sscr$ has, by assumption, an $A_n$ singularity at $\sigma(x)$, 
        \[
        \dim(T_{\sigma(x)}S_x)=3.
        \]
        By construction, $S_x$ is given by intersecting the codimension $4$ subspace $W_x^\perp$ with $Gr(2,V_x)$, the $4$ equations defining $S_x\subseteq Gr(2,V_x)$ must have Jacobian rank $3$ at $\sigma(x)$. Calling $F_1$ the fibre of $\mc F_1$ over $x$ and identifying $T_{\sigma(x)}Gr(2,V_x)$ with $\Hom(F_1,V/F_1)$, this then translates to the existence of a (unique) line $\ell_x\subseteq W$ such that each $\omega\in \ell_x$ vanishes over $F_1\wedge V_x\subseteq \bigwedge^2V_x$. Concretely, $\ell_x=W\cap \bigwedge^2F_1^\perp$.

        \vskip 0.5 em

        Let now $\omega\in \ell_x$ be a non zero vector. Viewing it as an alternating form, we get a morphism $\omega:V_x\ra V_x^\vee$ vanishing over $F_1$ and having rank $2$. Let $F_2:=\Ker(\omega)$. This construction clearly works in families to give a flag $\mc F_1\subseteq \mc F_2$, which in turn, denoting by $\mc X_{BSL(5)}$ the quotient by $\SL(5)$ of the variety parametrising flags $F_1\subseteq F_2\subseteq V$ with $\dim(F_1)=2$, $\dim(F_2)=3$, gives us a morphism
        \[
        \mc H\mc G^\BN\ra \mc X_{\BSL(5)}.
        \]
        \hskip - 0 em Note now that, the only conditions we require on $W$ is that $\ell\subseteq W\subseteq \Ker\left(\bigwedge^2V^\vee\ra \left(\bigwedge^2F_1\right)^\vee\right)$, so that, forgetting the quadric cutting the curve, we may factor that morphism as
        \[
            \mc H\mc G^\BN\ra \mc Z\subseteq \mc Gr\left(3,\Ker\left(\bigwedge^2\mc V^\vee\ra \det(\mc F_1)^\vee\right)/\ell\right)\ra \mc X_{\BSL(5)},
        \]
        where $\mc Z$ is open dense. Since the first map is just given by forgetting the quadric giving the curve, this realises $\mc H\mc G^\BN$ as an open in a projective bundle over $\mc Z$. Since we are excising the locus of quadrics giving rise to a singular curve, the pullback map $\CH^\bullet(\mc Z)\ra \CH^\bullet(\mc H\mc G^\BN)$ is an isomorphism. 
        Since the Chern classes of $\mc W$ and $\mc V$ are pulled back from $\mc M_6^\BN$ and, by definition, the first Chern class of the universal $\ell$ is expressible in terms of the Chern classes of $\mc F_1$, $\mc F_2$ and $\mc W$, the formulas for the Chow ring of a flag variety then give us a surjective morphism
        \[
        \CH^\bullet(\mc M_6^{\BN})[\phi_{i,j}\ |\ i\leq 2,\ j\leq \rk(\mc F_i)-\rk(\mc F_{i-1})]\ra \CH^\bullet(\mc H\mc G^\BN),
        \]
        where $\phi_{i,j}:=c_j(\mc F_i/\mc F_{i-1})$ for each $i\leq 2$, $j\leq \rk(\mc F_i)-\rk(\mc F_{i-1})$. Let $\theta':=c_1(\mc A)$. The above discussion shows that $\phi_{1,1}+\phi_{2,1}=\theta'$. Note also that, since on $\mc U$ each fibre of $\Sscr$ has discrete singular locus, the following sequence is exact
        \[
        0\ra \mc K\ra \mc W\ra \mc F_1^\vee\otimes \left(\mc F_2/\mc F_1\right)^\vee\ra 0.
        \]
        Moreover, again by construction, denoting $c_i(\mc W)$ by $w_i$, we have $c(\mc K)=(1+\theta')\cdot (1+w_1+\phi_{2,1})$ so that:
        \[
        \phi_{1,2}=w_2+\phi_{1,1}^2+(2\phi_{1,1}+w_1)\cdot \phi_{2,1}+2\phi_{2,1}^2.
        \]
        Thus $\phi_{1,2}$ is redundant as a generator. Since the quadric defining $\mc C$ must be non--zero at each point of $\sigma$, we then also get $\phi_{1,1}$ proportional to a class pulled back from $\mc U$. In particular, since by definition, $\theta'$ coincides, up to classes pulled back from $\mc U$, with the pullback of $\theta$, the above surjective morphism translates to surjectivity of the desired morphism.
\end{proof}

We are now ready to prove the last result of this section.
\begin{theorem}\label{thm: ramification divisor R6}
    Keeping the previous notation, $\CH^\bullet(\Rcal_6^\BN)$ is tautological.
\end{theorem}
\begin{proof}
    The previous lemmas imply that we need only worry about showing that the fundamental classes of each of the $Y_j^{i,\pm}$ are tautological.

    \vskip 0.5 em

    Let $\mc G\subseteq \mc M_6$ denote the locus of curves that possess a Gieseker--Petri special $\mathfrak g^1_4$ and consider the forgetful morphisms
    \[
    u^\pm:Y^\pm\ra \mc G.
    \]
    Using the notation of \ref{not: Sij}, when taken with their reduced structures, $Y_i^{j,\pm}=Y^\pm\cap (u^{\pm})^{-1}S_i^j$ and 
    \[
    \mathrm{codim}\left(Y_i^{j,\pm},Y^\pm\right)=\mathrm{codim}\left(S_i^j,\mc G\right),
    \]
    there exists some $\mu_{i,j,\pm}\in\QQ_{>0}$ such that $\left[Y_i^{j,\pm}\right]=\mu_{i,j,\pm}u^{\pm,*}\left[S_i^j\right]$. Note also that, by Lemma \ref{lem: cremona spiel to get rid of coll points}, calling $j:\mc Q\cap\mc U\hookrightarrow \mc R_6^2$ and $u:\mc Q\cap \mc U\ra \mc G$ the forgetful morphism, we have:
    \[
    \frac{1}{\mu_{i,j,+}}\left[Y_i^{j,+}\right]+\frac{1}{\mu_{i,j,-}}\left[Y_i^{j,-}\right]=j_*\left(u^*\left[S_{i}^j\right]\right).
    \]

    Since, by \cite{farkas2014singThetaDiv}, $\left[\mc Q\cap \mc U\right]\in \CH^1\left(\mc U\right)$ is just a multiple of the restriction of $\lambda$ to $\mc U$, by push and pull we immediately obtain tautology of $\frac{1}{\mu_{i,j,+}}\left[Y_i^{j,+}\right]+\frac{1}{\mu_{i,j,-}}\left[Y_i^{j,-}\right]\in \CH^\bullet(\mc R_6^2)$.

    \vskip 0.5 em

    In particular, since $\mu_{i,j,-}\neq 0$ for each $i,j$, denoting by $j_{-}:Y^-\hookrightarrow \mc R_6^2$, we are only left we proving tautology of each
    \[
    j_{-,*}u^{-,*}\left[S_i^j\right].
    \]

    Let $\mc M_6^\BN$ be the image of $\mc R_6^\BN$ under the forgetful morphism and let $\beta:\mc H_{4,6}\ra \mc M_6^\BN$ be the Hurwitz stack parametrising degree $4$ covers of $\PP^1$ from a smooth curve of genus $6$ in $\mc M_6^\BN$. Let $\mc H\mc G\subseteq \mc H_{4,6}$ be the locus of Gieseker--Petri special pencils and let $\beta:\mc H\mc G\ra \mc G$ be the morphism forgetting the cover. Let now $\beta':\mc R\mc G:=\mc H\mc G\times_{\mc M_6^\BN}\mc R_6^\BN\ra \mc R_6^\BN$ and let $\beta':\mc HY^-:=Y^-\times_{\mc R_6^\BN}\mc R\mc G\ra Y^-$ be its base change to $Y^-$. Denote by $\alpha$ the composition of $\beta'$ with the inclusion $\alpha_0:Y^-\hookrightarrow \mc R_6^\BN$ and by $u:\mc R\mc G\ra \mc H\mc G$ the morphism forgetting the $2$--torsion point. The proof of the lemma relies on the following fact.

    \vskip 0.5 em

    \hskip -1 em\textbf{Claim:} \textit{Keeping the above notation, let 
    \[
    \tau: \CH^\bullet(\mc H\mc G)\ra \CH^\bullet(\mc R_6^\BN)\ |\ \gamma\mapsto \alpha_*\left[\left(u^*\gamma\right)_{|_{\mc HY^-}}\right].
    \]
    Then for each $i>0$, $\gamma\in \CH^i(\mc H\mc G)$, $\tau(\gamma)=0$. Moreover $\tau(1)=\mu\lambda^2$.}

    \vskip 0.5 em

    \begin{proof}[Proof of \textbf{Claim}]
        Note first that, if $A$ is a degree $4$ line bundle on a genus $6$ curve $C$ inducing a Gieseker--Petri special $\mathfrak g^1_4$, there exists an effective divisor $D\in W^0_2(C)$ such that 
        
        \[
        K_C\sim 2A+D.
        \]
        
        Consider now $\mc M_6^2$ to be the stack parametrising $(C,x_1,x_2)$ with $x_1,x_2\in C$ and let $\mc H\mc G_2$ be the closed substack of $\mc H\mc G\times_{\mc M_6}\mc M_{6}^2$ parametrising tuples $(C,A,x_1,x_2)$ such that $2A+x_1+x_2\sim K_C$ and let $\Delta$ be the closed substack defined by $x_1=x_2$. Let $\mc R\mc G_2$ be the base change of $\mc H\mc G_2$ to $\mc R_6^\BN$, let $\mc HY^-_2$ be the pullback of $\mc HY^-$ and let $\Nscr:=\Ascr\otimes \Pscr$ where $\Ascr$ and $\Pscr$ are the (pullbacks to the universal curve $\nu:\mc C\ra \mc R\mc G_2$ of the) universal degree $4$ pencil and the universal $2$--torsion line bundle. In particular, we have the following commutative diagram.
        
        \[
        \begin{tikzcd}
            \mc HY^-_2 \arrow[d,hook, "j_{Y_2}"'] \arrow[r,"\pi'"] \arrow[dr,phantom,"\square"] & \mc HY^- \arrow[d,hook, "j_{\mc HY}"] \arrow[r,"\beta'"] & Y^- \arrow[d,hook,"j_{Y}"] \arrow[dr,"\alpha_0"] & \\
            \mc R\mc G_2 \arrow[d,"u_2"'] \arrow[r,"\pi'"] & \mc R\mc G \arrow[d,"u_\mc H"] \arrow[r,"\beta'"] & \mc U \arrow[d,"u"] \arrow[dr,phantom, "\square"] \arrow[r,hook, "j_\mc U"] & \mc R_6^\BN \arrow[d,"u"]\\
            \mc H\mc G_2  \arrow[r,"\pi'"] & \mc H\mc G  \arrow[r,"\beta'"] & \mc G \arrow[r,hook, "j"] & \mc M_6^\BN.
        \end{tikzcd}
        \]
        
        Let now $\mc D_1\subseteq \mc C$ be the universal divisor given by the first marking and choose $n\gg0$ such that on each fibre $\Nscr(n\mc D_1)$ is non--special. Pushing forward the exact sequence:
        \[
        \begin{tikzcd}
            0 \arrow[r,] &[-1 em] \Nscr(\mc D_1) \arrow[r,] &  \Nscr(n\mc D_1) \arrow[r,"ev"] & \Nscr(n\mc D_1)_{|_{(n-1)\mc D_1}} \arrow[r,] &[-1 em] 0,
        \end{tikzcd}
        \]
        gives us
        \[
        \begin{tikzcd}
            0 \arrow[r,] &[-1 em] \nu_*\left(\Nscr(\mc D_1)\right) \arrow[r,] &  \Escr_0 \arrow[r,"ev"] & \Escr_1 \arrow[r,] & \R^1\nu_*\left(\Nscr(\mc D_1)\right) \arrow[r,] &[-1 em] 0,
        \end{tikzcd}
        \]
        where $\Escr_0$ and $\Escr_1$ are, by the theorem of Cohomology and Base Change, locally free sheaves of rank $n-1$. Let $X\subseteq \mc R\mc G_2$ be the closed substack defined by the vanishing of $\det(ev)$.
        Again by cohomology and base change, $X$ is supported over the locus of curves where $h^0(C,A\otimes \eta(x_1))>0$. In particular, calling $\Theta$ the substack parametrising tuples $(C,\eta,A,x_1,x_2)$ such that $A\otimes \eta(x_1)$ is an odd theta--characteristic (i.e. the pullback to $\mc R\mc G_2$ of $\Delta$) we have:
        \begin{equation}\label{equation of X}
            \left[X\right]= m_1\left[\mc HY^-_2\right]+m_2\left[\Theta\right],
        \end{equation}
        for some $m_1,m_2\in \mathbb Z_{>0}$. Indeed, off the diagonal, one may proceed as in \cite[Proposition 9.5]{farkas2014singThetaDiv} to show that the condition on the arrangement of the coplanar singularities of the quartic model is equivalent to $h^0(A\otimes \eta)>0$. Now, since $A^{\otimes 2}\cong \omega_C(-x_1-x_2)$, squaring a section $s$ of $A\otimes \eta(x_1)$ gives a section of $\omega_C(x_1-x_2)$. Since $\H^0(C,\omega_C(x_1))=\H^0(C,\omega_C)$, the inclusion $\H^0(C,\omega_C(x_1-x_2))\hookrightarrow \H^0(C,\omega_C(x_1)))$ shows that $s^2$ this must vanish at $x_1$. Since $x_1\neq x_2$, the inclusion $\omega_C(x_1-x_2)\hookrightarrow \omega_C(x_1)$ is an isomorphism near $x_1$, the vanishing of $s^2$ at $x_1$ implies the vanishing of $s$ at $x_1$, giving a section of $A\otimes \eta$. In particular, off the diagonal, the support of $X$ is exactly $\mc HY^-$. On the diagonal, $h^0(C,A\otimes \eta)=0$ and $h^0(C,A\otimes \eta(x))>0$ shows that the extra component must be $\Theta$. From Porteus' formula, we also have that 
        \begin{equation}\label{equation of X 2}
           \left[X\right]=u_2^*\left(\frac{\lambda}{2}+\frac{\psi_1+\psi_2}{8}+\frac{1}{4}\left[\Delta\right]\right), 
        \end{equation}
        where $u_2:\mc R\mc G_2\ra \mc H\mc G_2$ forgets the $2$--torsion sheaf. Now if $\gamma\in \CH^\bullet(\mc H\mc G)$, multiplying $(\ref{equation of X})$ by ${\pi'}^*\left(u_{\mc H}^*\gamma\right)$ and pushing forward to $\mc R_6^2$, we get:
        \[
        \alpha_*{\pi'}_*\left[{\pi'}^*\left(u_{\mc H}^*\gamma\right)[X]\right]=2m_1\tau(\gamma)+m_2\alpha'_*\left[\left({\pi'}^*\left(u_{\mc H}^*\gamma\right)\right)_{|_{\Theta}}\right],
        \]
        where $\alpha':\Theta\ra \mc R_6^2$ is the composition of all the projections. Substituting the equation given in $(\ref{equation of X 2})$, we thus get:
        \begin{equation}\label{equation of tau}
            2m_1\tau(\gamma)=u^*\left(j\circ \beta\right)_*\left[\gamma\cdot\pi_*\left(\frac{\lambda}{2}+\frac{\psi_1+\psi_2}{8}+\frac{1}{4}\left[\Delta\right]\right)\right]-m_2\alpha'_*\left[\left({\pi'}^*\left(u_{\mc H}^*\gamma\right)_{|_{\mc HY^-}}\right)_{|_{\Theta}}\right].
        \end{equation}
        In particular, by \cite{vakil2015chowRingM6}, if $\gamma=1$, there exists some $\mu\in \QQ$ such that 
        \[
        \left[Y^-\right]=\tau(1)=\mu\lambda^2-\frac{m_2}{2m_1}\alpha'_*\left[\left({\pi'}^*\left(u_{\mc H}^*\gamma\right)\right)_{|_{\Theta}}\right],
        \]
        while if $\deg(\gamma)>0$, 
        \[
        \tau(\gamma)=-\frac{m_2}{2m_1}\alpha'_*\left[\left({\pi'}^*\left(u_{\mc H}^*\gamma\right)\right)_{|_{\Theta}}\right].
        \]
        In particular, we are only left with computing $\alpha'_*\left[\left({\pi'}^*\left(u_{\mc H}^*\gamma\right)\right)_{|_{\Theta}}\right]$, which, by Proposition \ref{lem: GP special Chow}, is equivalent to understanding the pushforward of the powers of $\theta_{_{|_{\Theta}}}$, where $\theta$ is the first Chern class of the pushforward of the universal pencil $\Ascr$. 

        \vskip 0.5 em

        Let $f:\mc C_{\Theta}\ra \Theta$ be the universal curve. In what follows we will denote the pullbacks to $\mc C_{\Theta}$ (resp. $\Theta$) of the vector bundles we used on $\mc C$ (resp. $\mc U$) by adding a $\Theta$ pedix and using the same symbol. Note that, by definition, on each fibre we have that $x:=x_1=x_2$ is a base point of $A+x$. Indeed, since we are assuming $\eta\otimes A(x)$ odd theta characteristic, $h^0(A+x)$ must be even (and thus equal to $h^0(A)$). In particular, denoting by $\mc D$ the restriction of $\mc D_1$ to $\Theta$, we get an isomorphism 
        \[
        f_*\mc A_\Theta\cong f_*\mc A_\Theta(\mc D).
        \]
        Note now that, by \cite[Theorem 5.4]{vakil2015chowRingM6}, there exist line bundles $\mc L$, $\mc L'$ on $\Theta$ such that the following sequence is exact:
        \[
            0\ra \mc A_\Theta\otimes f^*\mc L\ra \Escr_\Theta\ra \omega_f\otimes \mc A_\Theta^\vee\otimes f^*\mc L'\ra 0.
        \]
        Notice that, by definition, $\theta_{|_{\Theta}}=c_1(\Ascr_\Theta)=\ch_1(f_*\mc A_{\Theta})+2c_1(\mc L)$ and, by Grothendieck--Riemann--Roch combined with relative duality, we have that 
        \[
        2c_1(f_*\mc A_{\theta})=2c_1(f_*\mc A_{\theta}(\mc D))=\left\{f_*\left(\left(\ch(\mc A_\Theta)\ch(\mc D)\right)\td(\omega_f)\right)\right\}_1.
        \]
        Now, by definition of $\Theta$, $\ch(\mc A_{\Theta})=\ch(\frac{1}{2}\omega_f)\ch(\mc O(-\mc D))$ so that, putting everything together we get
        \[
            2c_1(f_*\mc A_{\Theta})=f_*\left(\td_2(\omega_f)+\frac{1}{2}\td_1(\omega_f)\ch_1(\omega_f)
            +\frac{1}{4}\ch_2(\omega_f)\right),
        \]
        which immediately implies $c_1(f_*\mc A_{\Theta})\in \langle\lambda\rangle$. We are thus only left with showing that the same holds for $c_1(\mc L)$. Twisting the above exact sequence by $\mc O(\mc D)$, the above exact sequence, we have
        \[
        \ch(\mc A_{\Theta})f^*\ch(\mc L)=\ch(\Escr_{\Theta})-\left(\ch(\omega_f)+\ch(\mc A_{\Theta}^\vee)\right)f^*\ch(\mc L'),
        \]
        while by definition, we have that $\Escr_\Theta$ is the pullback to $\Theta$ of the tautological subbundle of $\mc Gr(2,\mc V)$. This in turn implies that $c_1(\mc L)+c_1(\mc L')$ is pulled back from $\mc U$ and is thus a multiple of $\lambda$. Note also that, as remarked in \cite{mukaig68}, since fibrewise $h^0(C,\mc E)=5=h^0(C,A)+h^0(C,\omega_C\otimes A^\vee)$, pushing forward the above exact sequence gives
        \[
        0\ra f_*\mc A_\Theta\otimes \mc L\ra f_*\Escr_\Theta\ra f_*\left(\omega_f\otimes \mc A_\Theta^\vee\right)\otimes \mc L'\ra 0
        \]

        Since $\rk(f_*\left(\omega_f\otimes \mc A_\Theta^\vee\right))=3$, while $\rk(f_*\mc A_\Theta)=2$ and, by Grothendeick--Riemann--Roch $c_1\left(f_*\left(\omega_f\otimes \mc A_\Theta^\vee\right)\right)\in \langle\lambda,\psi\rangle$, we also obtain that $3c_1(\mc L')+2c_1(\mc L)\in \langle\lambda,\psi\rangle$ so that
        \[
        \theta_{|_{\Theta}}\in\langle\lambda,\psi\rangle.
        \]
        In turn implies that we are only left with computing the pushforwards to $\mc R_6^2$ of $\psi_{|_\Theta}^k$. 

        \vskip 0.5 em

        Let $\mc S\ra \mc R_6^2$ be the finite cover given by the substack $\mc S\subseteq \mc S_6^+\times_{\mc M_6}\mc R_6^\BN$ parametrising Prym curves $(C,\eta)$ together with an even theta characteristic $\varkappa$ such that $\varkappa\otimes \eta$ is odd. Let $\mc S_{null}\subseteq \mc S$ be the divisor parametrising effective theta characteristics and let $f_{null}:\mc C_{null}\ra \mc S_{null}$ be the pullback to $\mc S_{null}$ of the universal family $\mc C\ra \mc R_6^\BN$. By definition, $\Theta$ is the closed substack of $\mc C_{null}$ parametrising those $(C,\eta,\varkappa,p)$ such that $h^0(C,\varkappa(-p))=2$, equivalently the closed substack given by asking for $p$ to be a base--point of $\varkappa$. Calling $f_i:\mc C^2_{null}:=\mc C_{null}\times_{\mc S_{null}}\mc C_{null}\ra \mc C_{null}$ the two projections, denoting by $\Delta\subseteq \mc C^2_{null}$ the universal divisor, by $\Kscr$ the universal theta characteristic on $\mc C_{null}$ and by $\Bscr$ the rank $2$ vector bundle $f_{null,*}\Kscr$, $\Theta$ is given by the locus where the following map drops rank
        \[
        ev:f_{null}^*\Bscr\ra f_{2,*}\left(f_1^*\Kscr_{|_\Delta}\right)\cong \Kscr,
        \]
        so that, by Porteus' Fromula, its class in $\CH^2(\mc C_{null})$ is given by 
        \[
        \left[\Theta\right]=\frac{1}{4}c_1(\omega_{f_{null}})^2+\frac{1}{2}c_1(\omega_{f_{null}})\cdot f_{null}^*c_1(\Bscr)+f_{null}^*c_2(\Bscr).
        \]
        In particular, the pushforward to $\mc S_{null}$ of $\psi^k_{|_\Theta}$ is 
        \[
        \frac{1}{4}\kappa_{k+1}-\frac{1}{2}\kappa_kc_1(\Bscr)+\kappa_{k-1}c_2(\Bscr).
        \]
        Note that, as an immediate consequence of Grothendieck--Riemann--Roch, $c_1(\Bscr)$ is a multiple of $\lambda$. Indeed, by relative duality we have $R^1f_{null,*}\Kscr=f_{null,*}(\omega_{f_{null}}\otimes \Kscr^\vee)^\vee\cong \Bscr^\vee$, so that 
        \[
        \left\{f_{null,*}\left[\ch(\Kscr)\td(\omega_{f_{null}}^\vee)\right]\right\}_1=\ch_1(f_{null,!}\Kscr)=2c_1(\Bscr).
        \]
        We are thus only left with proving that $c_2(\Bscr):=b_2$ pushes to $\mc R_6^\BN$ to a tautological class.

        \vskip 0.5 em

        We will actually prove that its class is tautological in $\mc S$. This will be handled in a way not too dissimilar from Corollary \ref{cor: all h push to 0}. First, as in Proposition \ref{prop: tautology of the classes of quintic loci} (cf. \cite[Section 1]{harristheta}), we exhibit $\mc S_{null}$, or rather its preimage in the universal family over $\mc S$, as an orthogonal degeneracy locus of expected dimension $1$.
        
        \vskip 0.5 em
        
        Let $\iota$ be the inclusion of $\mc S_{null}$ in $\mc S$, let $f_{\mc S}:\mc C_{\mc S}\ra \mc S$ be the universal family, call for each $i=1,2$, $f_i:\mc C_{\mc S}^2:=\mc C_{\mc S}\times_{\mc S}\mc C_{\mc S}\ra \mc C_{\mc S}$ the two projections, $\Delta$ the universal divisor in $\mc C_{\mc S}^2$ and $\Kscr$ the universal theta characteristic over $\mc C_{\mc S}$. Again, since fibrewise $\Kscr(6\Delta)$ is non special, calling $\Escr$ the rank $12$ vector bundle $f_{1,*}\left(\Kscr(6\Delta)/\Kscr(-6\Delta)\right)$, $\Fscr_1:=f_{1,*}\left(\Kscr/\Kscr(-6\Delta)\right)$ and $\Fscr_2:=f_{1,*}\Kscr(6\Delta)$, the residue pairing gives a quadratic form:
        \[
        \Escr\otimes \Escr\ra \mc O_{\mc S},
        \]
        with respect to which $\Fscr_1$ and $\Fscr_2$ define maximal isotropic subbundles such that, over each point $x=(C,\eta,\varkappa, p)$, $\Fscr_1(x)\cap \Fscr_2(x)=\H^0(C,\varkappa)$. We thus obtain $\mc S_{null}$ as the image under the forgetful morphism of the locus where this intersection has rank at least $2$, which then gives it the structure of an orthogonal degeneracy locus of expected codimension $1$. As in Proposition \ref{prop: tautology of the classes of quintic loci}, we can then obtain its class, up to a multiple, by multiplying the class of this locus by $\psi$. 
        
        \vskip 0.5 em
        
        Pushing forward through $f_1$ the exact sequence
        \[
        0\ra f_2^*\Kscr\ra f_2^*\Kscr(n\Delta)\ra f_2^*\Kscr(n\Delta)_{|_{n\Delta}}\ra 0,
        \]
        then gives the following equality in $K_0(\mc S)$: $\left[f_{1,!}f_2^*\Kscr\right]=\left[\Fscr_2\right]-\left[\Fscr_1^\vee\right]$.

        \vskip 0.5 em

        Consider now the orthogonal grassmann bundle $q:\mc O\mc Gr(2,\Escr)\ra \mc C_{\mc S}$ parametrising isotropic lines in $\PP\Escr$ and, denoting by $\mc W$ the tautological rank $2$ sub--bundle, let $\Theta'$ be the locus where the morphism $\mc W\ra q^*\left(\Escr/\Fscr_1\oplus \Escr/\Fscr_2\right)$ has rank $0$, i.e. the intersection of $\mc Gr(2, \Fscr_1)\cap \mc Gr(2,\Fscr_2)$. Note that, since by fibrewise $\Fscr_1\cap \Fscr_2$ is $\H^0(C,\varkappa)$ and, since we are excising the hyperelliptic and plane quintic loci, this has rank at most $2$, the projection sends $\Theta'_{red}$ to $\mc C_{null}$ with degree $1$ and, over $\Theta'$, $\mc W$ coincides with $\Bscr$. In particular, $\Theta'=\left[\mc Gr(2, \Fscr_1)\right]\left[\mc Gr(2, \Fscr_2)\right]$ happens in the expected dimension, so that there exists some $\alpha\in \QQ_+$ such that
        \[
        \iota_*c_2(\Bscr)=\alpha f_{\mc S,*}\left(q_*\left(c_2(\mc W)\left[\mc Gr(2, \Fscr_1)\right]\left[\mc Gr(2, \Fscr_2)\right]\right)\psi\right).
        \]
        Note now that, by definition, $\left[\mc Gr(2, \Fscr_2)\right]$ coincides with the sublocus of $\mc O\mc Gr(2,\Escr)$ where $\mc W$ is a subbundle of  $q^*\Fscr_2$. Since both $\mc W$ and $\Fscr_2$ are isotropic, by \cite[Section 4, Equation (10)]{fultonDegeneraciLoci}, $\left[\mc Gr(2, \Fscr_2)\right]$ is a polynomial in the Chern classes of $\mc W,\ \Escr$, $\Fscr_2$ and, using the notation of \cite[Section 4]{fultonDegeneraciLoci}, the Euler class $e(2)_2:=e_4(\mc W,\Fscr_2)$. Note now that, by definition, $\mc W$ restricts to the tautological subbundle of $\mc Gr(2,\Fscr_1)$, which in turn implies that, since $\Fscr_1$ is maximal isotropic, $e_2(2)$ restricts to the top Chern class of the universal quotient bundle. Since, by the self intersection formula, calling $q_1:\mc Gr(2,\Fscr_1)\ra \mc S$ the structure morphism, we have
        \[
        \iota_*c_2(\Bscr)=\alpha f_{\mc S,*}\left(q_{1,*}\left(c_2(\mc W_{|_{\mc Gr(2,\Fscr_1)}})\left[\mc Gr(2, \Fscr_2)\right]_{|_{\mc Gr(2,\Fscr_1)}}\right)\psi\right).
        \]
        Since, by Grothendieck--Riemann--Roch, one easily checks that all of the Chern classes of $\Escr,\Fscr_1$ and $\Fscr_2$ push forward via $f_{\mc S}$ to tautological classes, the result now follows from \cite[Proposition 14.6.3]{fulton}.
    \end{proof}

    The proof now immediately follows. Indeed, by definition of $\mc R_6^\BN$, the morphism forgetting the pencils is finite and surjective, so that, up to an element of $\QQ^\times$, 
    \[
    0=\tau\left(\left[S_i^{j,-}\right]\right)=j_{-,*}u^{-,*}\left[S_i^j\right]
    \]
    for each $i,j$ and the fundamental class of $Y^-$ will be a multiple of $\lambda^2$.
\end{proof}

\begin{remark}
    Note in passing that the vanishing we stated in the above \textbf{Claim} should be expected if one wants suspects that the Chow ring of $\mc R_6^\BN$ is tautological. Indeed, since the excision of the trigonal locus forces $\kappa_1^2$ and $\kappa_2$ to be proportional, the presentation given in Theorem \ref{thm: MAIN thm} for $\R^\bullet(\mc R_g)$, gives $\CH^i(\mc R_6^\BN)=0$ for each $i\geq 3$.
\end{remark}

\vskip 1 em

\section{The Bi--elliptic Locus}\label{section: biell locus}
The main objective of this section will be proving the following theorems.

\begin{theorem}\label{thm: RB_g is Chow free}
    For every genus $g\geq 6$ each component of the bi--elliptic locus has, with rational coefficients, trivial Chow ring.
\end{theorem}

\begin{theorem}\label{thm: bielliptics are taut}
Let $\mc B_6$ be the bi--elliptic locus in $\mc M_6$ and let $u:\mc R_6\ra \mc M_6$ be the forgetful morphism. Then the fundamental classes of each component of $u^{-1}\mc B_6:=\mc R\mc B_6$ are tautological.
\end{theorem}

Before we proceed with the constructions that will allow us to prove Theorem \ref{thm: bielliptics are taut}, we believe it will be useful to recall the relevant background on the components of the bi--elliptic locus in $\mc R_g$. For a more detailed treatment of this material, refer to \cite{debarre1988abVarPrymSingTheta} and \cite{naranjo1992prym}.

\vskip 0.5 em

\subsection{The Components of the Bi--elliptic Locus}\label{subsection: preliminaries biell curves}

In what follows we will assume $g\geq 6$. Given a bi--elliptic Prym curve $(C,\eta)$, we will denote by $\widetilde C\ra C$ the \'etale double cover induced by $\eta$ and by $f:C\ra E$ the bielliptic structure of $C$.

\vskip 0.5 em

For each $0\leq t \leq \left\lfloor \frac{g-1}{2}\right\rfloor$, we will denote by $\mc R\mc B_{g}^t$ the substack of $\mc R_g$ parametrising genus $g$ bi--elliptic Prym curves $(C,\eta)$, such that the composition $\widetilde C\ra C\ra E$ factors through a smooth curve of genus $t+1$.
We will instead denote by $\mc R\mc B_g'$ the substack of $\mc R_g$ parametrising those bi--elliptic $(C,\eta)$ where the composition $\widetilde C\ra C\ra E$ is not Galois.

\vskip 0.5 em

In \cite{debarre1988abVarPrymSingTheta} it shown that $\mc R\mc B_g=\mc R\mc B_g'\cup \bigcup_{t}\mc R\mc B_g^t$ and that these are precisely its irreducible components.
If $(C,\eta)\in \mc R\mc B_g^t$, we may use the factoring of $\widetilde C\ra E$ through a curve $C_t$ of genus $t+1$ to also characterise $\eta$. Indeed, ordering the branch points $q_1,\dots q_{2g-2}\in E$ of $f$ so that $q_1,\dots q_{2t}$ are the branch points of $C_t\ra E$ and calling $p_1,\dots p_{2g-2}$ the ramification points of $f$, we have that:
\[\eta\cong f^*\xi_t(-p_1-\dots -p_{2t}) \qquad \text{with $2\xi_t=q_1+\dots q_{2t}$}.\]
Notice that, by Riemann's existence theorem, this condition is equivalent to lying in $\mc R\mc B_g^t$. Calling $\tau$ the involution of $C$ giving rise to $f$, this also shows that if $(C,\eta)\in \mc R\mc B_g\backslash \mc R\mc B_g'$, then $\tau^*\eta=\eta$. In \cite[Corollary 4.3]{naranjo1992prym} it is shown that the converse also holds.

\vskip 0.5 em

This description allows us to immediately show the following well--known fact. Since it will be useful in the future we phrase it as a lemma.

\begin{lemma}\label{lem: degrees forgetful biell}
    Let $0\leq t \leq \left\lfloor \frac{g-1}{2}\right\rfloor$ and let $u_t:\mc R\mc B_g^t\ra \mc B_g$ be the forgetful morphism. Then $u_t$ is finite of degree:
    \[d_t:=\begin{cases}
        3 & \text{if t=0}\\
        \\
        4\binom{2g-2}{2t} & \text{if $1\leq t\leq \left\lfloor \frac{g-2}{2}\right\rfloor$}\\
        \\
        2\binom{2g-2}{g-1} & \text{if $t=\frac{g-1}{2}$}
    \end{cases}\]
    Denoting also by $u':\mc R\mc B_g'\ra \mc B_g$ the forgetful morphism, we have that $u'$ is finite of degree:
    \[d':=3\cdot 2^{2{g}-2}\]
\end{lemma}
\begin{proof}
    Since, fixed $(C,\eta)\in \mc R\mc B_g^t$, the map $f^*:\Pic(E)\ra \Pic(C)$ is injective, the first assertion immediately follows by the above characterisation of $\mc R\mc B_g^t$. Since a curve of genus $g$ has $2^{2g}-1$ non trivial $2$--torsion points, the second one then is just a matter of arithmetic.
\end{proof}

Although seemingly different, the components $\mc R\mc B_g^t$ and the component $\mc R\mc B_g'$ are closely related. Indeed, in \cite[Section 10]{naranjo1992prym}, J. Naranjo shows that we have an injective map $|\mc R\mc B_g'(\CC)|\hookrightarrow |\mc R\mc B_g^0(\CC)|$. While the original construction of Naranjo is only stated over $\CC$, the following lemma shows how it can be made to work in families to define a morphism. 

\begin{remark}
    Note that the rigidification that appears in the following Lemma should be seen as an obvious requirement if one wants to have any chance at having the morphism defined by Naranjo to become an open embedding. Indeed, as we remarked in the introduction to this section, the bi--elliptic involution is an automorphism for each point of $\mc R\mc B_g^0$, but it is never an automorphism for the geometric points of $\mc R\mc B_g'$. The remarkable fact is that this is enough to allow us to have a construction that normally works for elliptic curves, work for genus $1$ curves.
\end{remark}

\begin{lemma}
    Let $\mc R\mc B_g^0\ra \mathrm{RB}_g^0:=\mc R\mc B_g^0\hskip -3 pt\fatslash \mu_2$ be the $\mu_2$--rigidification of $\mc R\mc B_g^0$. We have a morphism of DM stacks
    \[
    \mc N_D:\mc R\mc B_g'\ra \mathrm{RB}_g^0.
    \]
\end{lemma}
\begin{proof}
    The idea will be to try and have Naranjo's construction in \cite[Section 10]{naranjo1992prym} work in families. The reason we will need to rigidify is due to the fact that, since we do not have a marked point, we cannot define the dual isogeny in families.

    \vskip 0.5 em

    By definition of rigidification, $\mathrm{RB}_g^0$ is the stackification of the prestack $\mathrm{RB}_g^{0,pre}$ whose objects are those of $\mc R\mc B_g^0$ with, for each objects $x,y$ over a $\CC$--scheme $S$, the group $Isom(x,y)$ replaced by $Isom(x,y)/\mu_2$, where $\mu_2\leq Isom(x,y)$ corresponds to the subgroup generated by the isomorphism $(\tau,id_\eta)$, where $\tau$ is the bi--elliptic involution (cf. Definition \ref{definition: R_g}). Since $\mc R\mc B_g'$ is a stack, to define $\mc N_D$, we need only define locally a morphism of prestacks to $\mathrm{RB}_g^{0,pre}$ that satisfy the cocycle conditions.

    \vskip 0.5 em

    Let now $S$ be an affine $\CC$--scheme, let $\{S_i\ra S\}_{i}$ be an \'etale cover and let $\widetilde C_S'\ra C_S'\ra S$ be an object of  $\Rcal\Bcal_g'(S)$. Since in genus $g\geq 6$ the bi--ellitpic structure is unique, we get a chain of $2:1$ covers over $S$
    \[
    \begin{tikzcd}
        \widetilde C'_S \arrow[r,"f"] & C'_S \arrow[r,"g"] & E_S'.
    \end{tikzcd}
    \]
    Let now $\widetilde{C}'_S{}^{(2)}$, ${C}'_S{}^{(2)}$ be the
    second symmetric powers of $\widetilde{C}'_S$ and $C_S'$ over $S$ and let $E'_S\ra {C'_S}^{(2)}$ be the morphism induced by the $2:1$ cover $C'_S\ra E'_S$. 
    Let $\iota_S'$ be the involution of ${\widetilde C'_S}$ giving rise to ${\widetilde{C}'_S}\ra {C'_S}$,
    $T_S:=E'_S\times_{{C}'_S{}^{(2)}}\widetilde{C}'_S{}^{(2)}$ and let $j:T_S\ra T_S$ be the involution induced by $\iota'_S{}^{(2)}$ through the universal property of $T_S$. 
    
    \vskip 0.5 em

    Note that the above construction is Donagi's bigonal construction, see \cite[Section 2.3]{donagiPrymmap} specialised to the case of bi--elliptic Prym curves. In particular, since the composition $f':\widetilde C_S'\ra E'_S$ is not Galois, $T_S$ is a family of smooth connected curves of genus $g$. Moreover, as observed in \cite[Section 2.3.iii)]{donagiPrymmap}, the map $T_S/j\ra E'_S$ is \'etale. In particular $E_S:=T_S/j$ is a family of smooth genus $1$ curves.
    
    \vskip 0.5 em

    Repeating Naranjo's construction would now require defining the dual isogeny $E_S'\ra E_S$. Since we do not have a marked $0$--section, in general this does not exist globally over $S$. However, up to refining the cover $\{S_i\ra S\}_i$, on each $S_i$ we do have sections $e_i:S_i\ra E_{S_i}$, $e'_i:=f_i'\circ e_i$, turning, non--canonically, $E_{S_i}$ and $E_{S_i}'$ into families of elliptic curves. These allow us to define the isogenies $b_i:E'_{S_i}\ra E_{S_i}$ that are dual to $E_{S_i}\ra E_{S_i}'$.

    \vskip 0.5 em

    Define for each $i$ the $S_i$--scheme $\widetilde C_{S_i}:=E_{S_i}'\times_{E_{S_i}}T_{S_i}$. Since $\widetilde C_{S_i}\ra T_{S_i}$ is $2:1$ \'etale, the geometric fibres of $\widetilde C_{S_i}$ are smooth with at most $2$ connected components. Since $\widetilde C_{S_i}\ra E_{S_i}'$ is branched on each fibre, its geometric fibres are connected. Thus showing that $\widetilde C_{S_i}$ is a family of smooth curves of genus $2g-1$. Calling $\iota_i$ the involution obtained by composing the involution giving rise to the two projections, and $C_{S_i}:=\widetilde C_{S_i}/\iota$, we get:
    \[
    \begin{tikzcd}
        & \widetilde C_{S_i} \arrow[dr,] \arrow[dl,] \arrow[d,] &\\
        T_{S_i} \arrow[dr,] & C_{S_i} \arrow[d,] & E_{S_i}'. \arrow[dl,]\\
        & E_{S_i} &
    \end{tikzcd}
    \]
    Thus each $\widetilde C_{S_i}\ra C_{S_i}$ is an $S_i$--point of $\mc R\mc B_g^0$. By definition, these define an $S$--point of $\mathrm{RB}_g^0$ if and only if the isomorphisms on overlaps respect the cocycle condition up to $\mu_2$.

    \vskip 0.5 em
    
    Let for each $i,j,k$, $S_{i,j,k}:=S_i\times_SS_j\times_SS_k$. Let now for each $\ell\in\{i,j,k\}$, $e_\ell,e'_\ell$ be choices of sections as above and $\pi_{S_\ell},\pi'_{S_\ell}:E_{S_\ell},E_{S_\ell}'\ra S_\ell$ be the projections. By definition, calling $A_{S_\ell}:=\Pic^0(E_{S_\ell}/S_\ell)$ and $A_{S_\ell}':=\Pic^0(E'_{S_\ell})$ and defining $\phi: A_{S_\ell}\ra A'_{S_\ell}$ and $\phi^\vee_\ell:A'_{S_\ell}\ra A_{S_l}$ respectively as the morphism induced by $f'_{\ell}$ and its dual, the isogeny dual to $f_{\ell}$ is defined as follows:
    \[
    b_\ell:E_{S_\ell}'\ra E_{S_\ell}: q\mapsto e_\ell(\pi_{S_\ell}(q))+\phi^\vee(q-e'_{\ell}(\pi_{S_\ell}(q)).
    \]
    Now for each $i,j$, there is some $a_{i,j}\in A_{S_{i,j}}$ such that $e_i$ and $e_j$ differ over $S_{i,j}$ by translation by $a_{i,j}$. Since $\phi^\vee\circ \phi=[2]$, we have that $b_j(\cdot)=b_i(\cdot)-a_{i,j}$. Choose now $a'_{i,j}$, which exists up to a further refinement of the cover, so that $\phi^\vee(a'_{i,j})=a_{i,j}$. We may rewrite the previous condition as $b_j(\cdot)=b_i(\cdot -a'_{i,j})$. In turn, this translates to the isomorphisms of fibre products being given by
    \[
    \widetilde{\alpha}_{i,j}:\widetilde C_{S_{i,j}}\ra \widetilde C_{S_{j,i}} \ |\  (t,q')\mapsto (t, q'+a'_{i,j}).
    \]
    Now, since any two lifts of $a_{i,j}$ differ by an element of $\Ker(\phi^\vee)$, we have that over $S_{i,j,k}$, $a'_{i,j}+a'_{j,k}=a'_{i,k}\ mod \ \Ker(\phi^\vee)$. Since $\Ker(\phi^\vee)\leq \mu_2\times \langle\iota\rangle$ where $\iota$ is the Prym involution and the inclusion is given by translation, this combined with Definition \ref{definition: R_g} translates to
    \[
    \alpha_{j,k}\circ \alpha_{i,j}=\alpha_{i,k}\in Isom_{\mathrm{RB}_g^{0,pre}}(\widetilde C_{S_{i,j,k}}\ra C_{S_{i,j,k}},\widetilde C_{S_{i,j,k}}\ra C_{S_{i,j,k}}).
    \]
    In particular the $\widetilde C_{S_i}\ra C_{S_i}$ all glue to an $S$--point of the stackification $\mathrm{RB}_g^0$.
    
    \vskip 0.5 em
    
    Since the only subtleties arise from the non--existence of a global dual isogeny, showing functoriality and that any morphism in $\mc R\mc B_g'(S)$
    \[
    \begin{tikzcd}
        \widetilde C_S' \arrow[d,"f'_S"'] \arrow[r,] & \widetilde C_S'' \arrow[d,"f''_S"]\\
        C_S' \arrow[d,] \arrow[r,"\psi_S"] & C''_S \arrow[d,]\\
        S \arrow[r,equal] & S,
    \end{tikzcd}
    \]
    gives a morphism in $\mathrm{RB}_g^0(S)$ between the corresponding objects defined by Naranjo's construction is a matter of repeating the previous argument. 
\end{proof}

Combining this fact with the symmetry of Donagi's bigonal construction we get the following fact.

\begin{proposition}\label{prop: donagi-Naranjo constr}
    With the above notations,
    \[
    \mc N_D:\mc R\mc B_g'\hookrightarrow \mathrm{RB}_g^0
    \]
    is an open immersion.
\end{proposition}
\begin{proof}
    Let $\mc E\ra \mathrm{RB}_g^0$ be the universal curve of genus $1$ and let $\xi\in \Pic^0(\mc E/\mathrm{RB}_g^0)[2]$ be the universal $2$--torsion class. Note that, while the universal curve of $\mc R\mc B_g^0$ does not descend to $\mathrm{RB}$, both $\mc E$ and $\xi$ descend from $\mc R\mc B_g^0$ because we are rigidifying the $\mu_2$--s induced by the bi--ellitpic involution. Now we have an obvious identification $\mc E\cong \Pic^1(\mc E/\mathrm{RB}_g^0)$. In particular we have an involution of $\mc E$ given by translation by $\xi$. 
    
    \vskip 0.5 em
    
    Let $\mc D\subseteq \mc E$ be the universal branch divisor, which again descends from $\mc R\mc B_g^0$ because we are rigidifying the $\mu_2$--s induced by the bi--ellitpic involution. By definition, the complement of $U$ is the image of $\mc D\times_{\mc E}\mc D$, where the two maps $\mc D\hookrightarrow \mc E$ are respectively the inclusion and the inclusion composed with the involution defined above. Since $\mc D$ is proper over $\mathrm{RB}_g^0$, the image of $\mc D\times_{\mc E}\mc D$ in $\mathrm{RB}_g^0$ is closed. Calling $U$ its complement, we will prove that $\mc N_D$ maps $\mc R\mc B_g'$ isomorphically onto $U$.

    \vskip 0.5 em

    Since both stacks are smooth DM, $\mc N_D$ is separated and we are working over $\CC$, by \cite[Lemma 6.2]{canning789} we will only need to prove that $\mc N_D$ induces a bijection on geometric points and that it induces an isomorphism of stabilisers of geometric points.

    \vskip 0.5 em
    
    The statement on the bijection of the geometric points follows from \cite{donagiPrymmap}. Note first that $\mc N_D$ sends any geometric point of $\mc R\mc B_g'$ to a geometric point of $U$. Indeed, by \cite[Section 2.3.iii)]{donagiPrymmap} if $\widetilde C\ra C\ra E$ is a geometric point of the image, calling $\widetilde C\ra T\overset{a}{\longrightarrow} E$ the factoring of $h:\widetilde C\ra E$ thorough a curve of genus $g$ and $\widetilde C\ra E'\overset{b}{\longrightarrow} E$, which exist by definition of $\mc R\mc B_g^0$, calling $\tau:E\ra E$ the involution giving rise to the isogeny dual to $b$ and $B$ the branch locus of $a$, we have that $B\cap\tau(B)=\emptyset$. Thus, by definition,  $\widetilde C\ra C$ is a point of $U$.

    \vskip 0.5em
    
    Now, since Donagi's bigonal construction is symmetric (cf. \cite[Lemma 2.7]{donagiPrymmap}), if $\widetilde C\ra C$ is a geometric point of $U$, we get a (unique!) preimage by defining $\widetilde C'\ra C'$ to be the $2:1$ \'etale morphism obtained by applying Donagi's bigonal construction to the chain of morphisms $T\ra E\ra E'$ defined as follows. $T\ra E$ is the morphism that factors $\widetilde C\ra E$ thorough a curve of genus $g$, while $E\ra E'$ is the dual isogeny to $E'\ra E$, i.e. the morphism that factors $\widetilde C\ra E$ through a family of curves of genus $1$. 

    \vskip 0.5 em

    Since we have rigidified $\mc R\mc B_g^0$, the statement on stabilisers follows similarly.
\end{proof}

\begin{remark}
    Since $\mc R\mc B_g^0$ is a $\mu_2$--banded gerbe over $\mathrm{RB}_g^0$, with rational coefficients the two have isomorphic Chow ring. The same holds for the open substack of $\mc R\mc B_g^0$ defined by the objects of $U$. In particular, from the point of view of intersection theory, we might regard $\mc N_D$ as an open immersion of $\mc R\mc B_g'$ in $\mc R\mc B_g^0$.
\end{remark}

\vskip 1 em 

\subsection{Each component of the bi-elliptic locus has tautological Chow ring}
The objective of this section will be to parametrise the components $\mc R\mc B_g^t$ via Chow--free opens inside some moduli spaces of divisors on elliptic curves. We will then leverage Proposition \ref{prop: donagi-Naranjo constr} to show that the same holds for $\mc R\mc B_6'$.
\begin{definition}
    Let $\Rcal_{1, 2g-2}^t$ be the moduli space parametrising isomrophism classes of tuples $[E, D_1, D_2, \delta_1, \delta_2]$, where $E$ is a curve of genus $1$, $D_1, D_2\ge0$ are divisors on $E$ of degree $2t$ and $2(g-1-t)$ satisfying $\delta_1^{\otimes 2} \cong \Ocal_E(D_1)$, $\delta_2^{\otimes 2} \cong \Ocal_E(D_2)$. Define $Y^t_g$ to be the open substack of $\Rcal_{1, 2g-2}^t$ parametrising those $[E, D_1, D_2, \delta_1, \delta_2]$ with $D_1+D_2$ reduced. 
\end{definition}

The lemma below trivially follows from the definitions.
\begin{lemma}\label{lem: xit finite}
    For each $0 \le t \le 2$, define
\[
\xi_t : Y^t_g \ra \Rcal\Bcal_{g}^{t}
\]
by mapping $[E, D_1, D_2, \delta_1, \delta_1]$ to $[C, \eta]$,
where $f: C \ra E$ is the double cover corresponding to the line bundle $\delta_1\otimes \delta_2$ while the line bundle $\eta = f^*\delta_1 \otimes \Ocal_E(-q_1 - \dots - q_t)$, where $q_1+\dots+q_t:=\frac{1}{2}f^*D_1$, i.e. is the divisor given by $f^{-1}(D_1)$ taken with the reduced structure. Then $\xi_t$ is finite.
\end{lemma}

\vskip 0.5em

We are now ready to prove the main result of this subsection.
\begin{proof}[Proof of Theorem \ref{thm: RB_g is Chow free}]
    Assume first that $1\leq t\leq \lfloor\frac{g-1}{2}\rfloor$ and define:
    \begin{align*}
    X^t_g := \left\{[E, e, p, D_1, D_2]\colon\begin{matrix}
         [E,e,p] \text{ pointed elliptic curve, $D_1, D_2$ divisors on $E$},\\
         \Ocal_E(2t\cdot e) \cong \Ocal_E(D_1),\ \Ocal_E((2g-2-2t)p) \cong \Ocal_E(D_2)
    \end{matrix}\right\}.
    \end{align*}
    There exists a natural map
    \[
    \psi: X^t \ra \Rcal_{1, 2g-2}^t\ |\ [E, e,p, D_1, D_2]\mapsto [E, D_1, D_2, \Ocal_E(t\cdot e), \Ocal_E((g-1 - t)\cdot p)].
    \]
    which is surjective (in fact finite) since for any degree $d \ne 0$ the map $E \ra \Pic^d(E)$, $p \mapsto d\cdot p$ is surjective and finite over any algebraically closed field of characteristic $0$. 
    
    \vskip 0.5 em
    
    Let now $\mc E\ra \mc A_1$ be the universal elliptic curve and let $\varphi :X^t \ra\mc E$ be the forgetful morphism. 
    By definition, $\varphi$ realises $X^t$ as a $\PP^{2t-1} \times \PP^{2g-3-2t}$--bundle over $\mc E$. More precisely, denoting by $p_{1},p_2:\mc E\times_{\mc A_1}\mc E\ra \mc E$ the morphisms forgetting $e$ and $p$ respectively and by $\Sigma_1$ and $\Sigma_2$ the two universal divisors in $\mc E$, we may identify $X^t$ with $\PP p_{1,*}\mc O(2t\cdot \Sigma_1)\times_{\mc E}\PP p_{2,*}\mc O((2g-2-2t)\Sigma_2)$. Let now $U^t$ be the preimage under $\psi$ of $Y^t$. We will show that $\CH^\bullet(U^t)\cong \QQ$.
    
    \vskip 0.5 em
    
    Since, by Lemma \ref{lem: xit finite}, we have a finite morphism $\xi_t:\Rcal_{1, 2g-2}^t\ra \mc R\mc B_g^t$, with $\QQ$ coefficients we have a surjective morphism
    \[
    (\xi_t\circ \psi)_*:\CH^\bullet(U^t)\ra \CH^\bullet(\mc R\mc B_g^t).
    \]
    This reduces the matter of showing $\CH^\bullet(\mc R\mc B_g^t)\cong \QQ$ to understanding the Chow ring of $\CH^\bullet(U^t)$.
    
    \vskip 0.5 em
    
    Note now that, by excision, we have the following exact sequence
    \[
    \CH_\bullet(X^t_g\backslash U^t)\ra \CH_\bullet(X^t_g)\cong \frac{\varphi^*\left(\QQ[\epsilon]/(\epsilon^2)\right)[\zeta_1,\zeta_2]}{\left(\zeta_1^{2t},\zeta_2^{2g-2-2t}\right)}\ra \CH_\bullet(U^t)\ra 0,
    \]
    where, denoting by $\zeta_1:=c_1(\mc O_{X^t_g}(1,0))$, $\zeta_2:=c_1(\mc O_{X^t_g}(0,1))$, the middle isomorphism follows by combining the projective bundle formula with $\CH^\bullet(\mc E)\cong \QQ[\epsilon]/(\epsilon^2)$, where $\epsilon$ is the class of the diagonal.
    
    \vskip 0.5 em
    
    Let now $\Delta_i\subseteq X^t$ be the locus where $D_i$ is non--reduced. Over each pointed elliptic curve $(E,e,p)$, the loci $\Delta_i\subseteq |\Ocal_E(D_i)|$ are hypersurfaces of degree $2\deg(D_i)$. Indeed, by definition, its intersection with a general line, $L$, in $|\Ocal_E(D_i)|$ consists of the fibres of the branch divisor of the map induced by the $\mathfrak g_{\deg(D_i)}^1$ defined by $L$. Since $L$ is general, we may assume this pencil to be base--point free so that, by Riemann--Hurwitz, we get the desired degree of $2\deg(D_i)$. In particular, there is some $a\in \QQ$ such that
    \[
    [\Delta_i]=2\deg(D_i)\zeta_i+a\varphi^*\epsilon.
    \]
    Notice now that, calling $\pi_i:X^t_g\ra P_i$ the projections onto the two factors, $\Delta_i$ is pulled back from $P_i$. Since $P_i$ is a projective bundle over $\mc A_1$, which is Chow--free, we get that $a=0$. 
    Since each $\Delta_i$ lies outside of $U^t$, we get that all monomials $\zeta_1^i\zeta_2^j$ vanish when restricted to $U^t$. To see now that also $\epsilon$ vanishes, consider the locus $\Delta$ parametrising those $[E,e,p,D_1,D_2]$ in $\mc X^t_g$ such that $D_1\cap D_2\neq \emptyset$.  By construction, we have 
    \[
    [\Delta]=(2g-2-2t)\zeta_1+2t\zeta_2+2t(2g-2-2t)\varphi^*\epsilon.
    \]
    Indeed, denoting by $q:\mc C\ra X^t_g$ the universal family and denoting by $\mc D_1,\mc D_2\subseteq \mc C$ the universal divisors, $[\Delta]=q_*\left([\mc D_1][\mc D_2]\right)$. By construction, denoting by $q_i:\mc C\ra \mc E$ the projections to the universal family of $\mc A_1$, we have $[\mc D_i]=q^*\zeta_i+\deg(D_i)q_i^*[\Sigma_i]$. This then translates to 
    \[
    [\Delta]=(2g-2-2t)\zeta_1+2t\zeta_2+2t(2g-2-2t)q_*(q_1^*[\Sigma_1]q_2^*[\Sigma_2]),
    \]
    proving the desired formula. 

    \vskip 0.5 em
    For $t=0$, define 
    \[
    X^0_g := \{[E, p, D, \delta]\colon [E, p] \in \Mcal_{1,1},\, D \in |2g-2 \cdot p| \text{ and }\delta^{\otimes 2} = \Ocal_E, \, \delta \ne \Ocal_E\}.
    \]
    As before, we have a finite map $X_g^0\ra \Rcal_{1, 2g-2}^0$. Define $U^0$ to be the preimage in $X_g^0$ of $Y^0_g$. Note now that, denoting by $\Rcal_{1;1}$ the moduli space of tuples $[E, p, \delta]$ such that $\delta$ is a non--trivial half--period, the forgetful morphism 
    \[
    \varphi:X_g^0\ra \mc R_{1;1},
    \]
    realises $X_g^0$ as a projective bundle over $\mc R_{1;1}$. More precisely, denoting by $\Sigma$ the universal divisor in the universal curve $p:\mc E\ra \mc R_{1;1}$, we may identify $X_g^0$ with $\PP p_*\mc O_{\mc E}((2g-2)\Sigma)$.
    
    \vskip 0.5 em
    
    By excision, we then have an exact sequence
    \[
    \CH_\bullet(X^0_g\backslash U^0)\ra \CH_\bullet(X^0_g)\cong \frac{\QQ[\zeta]}{(\zeta^{2g-2})}\ra \CH_\bullet(U^0)\ra 0,
    \]
    where, denoting by $\zeta:=c_1(\mc O_{X_g^0}(1))$, the middle isomorphism follows from $\CH^\bullet(\mc R_{1;1})=0$ combined with the projective bundle formula.
    Now, denoting by $\Delta\subseteq X_g^0$ the locus parametrising $(E,e,D,\delta)$ with $D$ non--reduced, reasoning as above we get $[\Delta]=(4g-4)\zeta$, showing the desired vanishing. 

    \vskip 0.5 em

    Finally $\CH^\bullet(\mc R\mc B_g')\cong \QQ$ follows immediately by combining $\CH^\bullet(\mathrm{RB}_g^0)\cong \CH^\bullet(\mc R\mc B_g^0)\cong \QQ$ with Theorem \ref{prop: donagi-Naranjo constr}.
\end{proof}

A remarkable corollary, which to our best efforts we were not able to locate in the existing literature is the following.
\begin{corollary}
    Let $g\geq 6$ and let $\mc B_g\subseteq\mc M_g$ be the bi--elliptic locus. Then
    \[
    \CH^\bullet(\mc B_g)_{\QQ}\cong \QQ.
    \]
    In particular, for any $g$, a non--zero class in $\CH^\bullet(\mc M_g)$ supported on the bi--elliptic locus is non--tautological and a multiple of the fundamental class.
\end{corollary}
\begin{proof}
    This follows trivially from Theorem \ref{thm: RB_g is Chow free} and the fact that pushing forward via the forgetful morphism is surjective.
    The second assertion follows immediately from the first by \cite{looijenga} and the explicit computation of $\CH^\bullet(\mc M_g)$ for $g<6$.
\end{proof}

Hence, to prove that the Chow ring of $\mc R_6$ is tautological, we are only left with showing that the fundamental classes of the components of the bi--elliptic locus are tautological. This will be the goal of the next subsections.
\vskip 1 em

\subsection{General facts about $\mathfrak g^1_4$--s on bi--elliptic Prym curves}
Since, by Castelnuovo--Severi's inequality, any degree $4$ cover $C\ra \mathbb P^1$ from a smooth bi--elliptic curve of genus $g\geq 6$ factors through the bielliptic structure $f:C\ra E$, the description of the components $\mc R\mc B_g$ given in Subsection \ref{subsection: preliminaries biell curves} can also be used to easily understand how $\eta$ interacts with $\mathfrak g^1_4$-s on the curve.
\begin{lemma}\label{lem: firstCharaBiell}
    Let $(C,\eta)\in \Rcal\Bcal_g^t$ be a bi--elliptic Prym--curve of genus $g\geq 6$. Then, calling $f:C\ra E$ the $2:1$ cover of an elliptic curve and $h:E\ra \mathbb P^1$ any $2:1$ cover, we have that:
    \begin{enumerate}[label=$\roman*)$]
        \item $h^0(\eta\otimes f^*h^*\mc O_{\mathbb P^1}(1))\geq 2$ if and only if $t=0$;
        \item if $t=1$, then $h^0(\eta\otimes f^*h^*\mc O_{\mathbb P^1}(1))= 1$;
        \item if $h^0(\eta\otimes f^*h^*\mc O_{\mathbb P^1}(1))= 1$ and $t>1$, then $t=2$ and there exist $q_1,\dots q_4$ branch points of $f$ such that $\eta\cong f^*h^*\mc O_{\mathbb P^1}(1)(-p_1-\dots -p_4)$ with $h^*\mc O_{\mathbb P^1}(2)\cong \mc O_E(q_1+\dots + q_4)$ and $f(p_i)=q_i$.
    \end{enumerate}
\end{lemma}
\begin{proof}
     As we recalled in the previous subsection, calling $p_1,\dots p_{2g-2}$ the ramification points of $p$ and $q_1,\dots, q_{2g-2}$ its branch points, $(C,\eta)\in \Rcal\Bcal_g^2$ tells us that there exists (up to reordering the points) $\xi\in \Pic^t(E)$ such that $\xi^{\otimes 2}\cong \mc O(q_1+\dots + q_{2t})$ and $\eta=f^*\xi(-p_1-\dots -p_t)$.
    \vskip 1 em
    From this it immediately follows that, if $t=0$, $h^0(\eta\otimes f^*h^*\Ocal_{\mathbb P^1}(1))\geq 2$. Notice now that, calling $\ol{ \mc A}:=h^*\Ocal_{\mathbb P^1}(1)$, $\ol{\mc A}\otimes \xi$ is a line bundle of degree $t+2$ on an elliptic curve. In particular, there exists $q\in E$ such that $\ol{\mc A}\otimes \xi\cong \Ocal(q_1+\dots+q_{t+1}+q)$. From this it follows that, if $t>0$, $f^*\ol{\mc A}\otimes \eta\cong \Ocal(p_1+\dots+ p_{t+1})\otimes f^*\Ocal_E(q)\otimes \Ocal(-p_{t+2}-\dots - p_{2t})$.
    \vskip 0.5 em
    Since $p_1+\dots + p_{t+1}$ is $p$--simple and $t+2\leq \lfloor \frac{g+3}{2}\rfloor < g-1$, by \cite[Lemma 3.1]{naranjo1992prym}, \[h^0(\Ocal(p_1+\dots +p_{t+1})\otimes f^*\Ocal_E(q))=h^0(\Ocal_E(q))=1.\] 
    This immediately implies $i)$ and $ii)$. Since the $p_i$--s are all distinct, it also shows that, if $t>2$, $\eta\otimes f^*h^*\Ocal_{\mathbb P^1}(1)$ is not effective.
    \vskip 0.5 em
    What is left to prove is, if $t=2$, for which $h$ we have that $\eta\otimes f^*h^*\Ocal_{\mathbb P^1}(1)$ is effective. The above discussion translates this into asking that $p_1+p_2+p_3+f^*q-p_4\geq 0$. Equivalently, that $q= q_4$. This happens if and only if $h$ is the map given by $\xi$. 
\end{proof}
One could have alternatively proven the Lemma by analysing the rank $2$--vector bundle $f_*\eta$ or, equivalently, by understanding what happens when we push the line bundle $\mc O_C(-p_1-\dots-p_{2t})$, where $p_1,\dots, p_{2t}$ are ramification points of $f$, forward to $E$. 
\vskip 0.5 em
Notice that, since the $p_i$--s are points of ramification, calling $\tau:C\ra C$ the involution giving rise to $f:C\ra E$, the bundle $f_*\mc O_C(-p_1-\dots-p_{2t})$ is $\tau^*$--invariant. In particular, we may canonically decompose it into $\mc L^+\oplus \mc L^-$ where $\mc L^+$ (resp. $\mc L^-$) is the sheaf of $\tau^*$--(anti) invariant sections. 
\vskip 0.5 em
Choosing now local coordinates $x_i$ and $y_i$ centred at $p_i$ and $q_i:=f(p_i)$ respectively such that $f$ is (locally around $p_i$) given by $y_i=x_i^2$, we may write a regular section of $\mc O_C(-p_1-\dots -p_{2t})$ as a power series $s_i=\sum_{j} a_{i,j}x_i^j$. Since we are taking sections vanishing at the $p_i$--s, by construction $a_{i,0}=0$ for each $i$. 
\vskip 0.5 em
By definition, locally around each $p_i$, we have that $\tau^*$ acts on sections by sending $x_i$ to $ -x_i$. This implies that the invariant sections of $\mc O_C(-p_1-\dots -p_{2t})$ correspond precisely to the sections of $\mc O_E(-q_1-\dots -q_{2t})$. Indeed, for a section to be $\tau^*$--invariant, we need $a_{i,j}=0$ for every odd $j$ and each $i$, which is in turn equivalent to being able to write $s_i$ as a function of $y_i$.
\vskip 0.5 em
Similarly the anti--invariant ones will correspond to those where $a_{i,j}=0$ for every even $j$ and each $i$. Notice that these are precisely the $\tau^*$--anti invariant sections of $\mc O_C$. Denoting by $\Tscr$ the Tschirnhausen bundle of $f$ we hence have that:
\[f_*\mc O_C(-p_1-\dots -p_{2t})\cong \mc O_E(-q_1-\dots -q_{2t})\oplus \Tscr^\vee.\]
Hence, if $(C,\eta)$ is a geometric point of $\mc R\mc B_g^t$, we have that:
\begin{equation}\label{splitting of eta}
f_*\eta\cong \xi(-q_1-\dots-q_{2t})\oplus \xi\otimes \Tscr^\vee.
\end{equation}
Since $\deg(\Tscr)=g-1$, it is very easy to see how the Lemma follows from this.
\vskip 0.5 em
This ``splitting type" perspective also allows us to give a characterisation to the geometric points of $\mc R\mc B_g'$.
\begin{lemma}\label{lem: stability}
    Let $[f : C\ra E, \eta]$ be a Prym bi--elliptic curve of even genus $g$. Then, $f_*\eta$ is stable if and only if $[C, \eta] \in \Rcal\Bcal_g'$.
\end{lemma}
\begin{proof}
    Notice that by Riemann--Roch,
    \[
    \deg f_*\eta = 1 - g.
    \]
    By assumption, there exists $\Lcal \hookrightarrow f_*\eta$ subbundle with $\deg \Lcal \ge \frac{1 - g}{2}$. By adjunction, there exists a non-zero morphism
    \[
    f^*\Lcal \ra \eta,
    \]
    which is injective as it is a morphism of line bundles. Thus, we have exact sequence
    \begin{align}\label{eq: eta = L + D}
    0 \ra f^*\Lcal \otimes \eta \ra \Ocal_C \ra \Ocal_D \ra 0
    \end{align}
    for some effective divisor $D$ of
    \[
    d := \deg D \le 2\left\lfloor\frac{g - 1}{2}\right\rfloor < g - 1.
    \]
    Since $\eta^{\otimes 2} = \Ocal_C$, we have that
    \[
    f^*\Lcal^{-2} \cong \Ocal_C(2D).
    \]
    Denote by $\Acal := \Lcal^{-2}$ so that $\Ocal_C(2D) = f^*\Acal$. Let $\varepsilon \in \Pic^{g - 1}(E)$ be the root of the branch divisor giving rise to the double cover $f : C \ra E$. Since $d < g - 1$, we have
    \[
    \H^0(C, \Ocal(2D)) = \H^0(C, f^*\Acal) = \H^0(E, f_*f^*\Acal) = \H^0(E, \Acal) \oplus \H^0(E, \Acal \otimes \varepsilon^\vee) = \H^0(E, \Acal).
    \]
    Therefore, we deduce an equality at the level of divisors
    \[
    2D = f^{-1}(F) \quad \text{for some $F \in |\Acal|$.}
    \]
    In particular, there exists $\xi \in \Pic(E)$ and ramification points $p_1, \dots, p_{2t}$ such that
    \[
    \Ocal_C(D) = f^*\xi \otimes \Ocal_C(-p_1 - \dots - p_{2t}).
    \]
    This readily implies that $[C, \eta] \in \Rcal\Bcal_g^t$.

    \vskip 0.5em
    The fact that, when $[C, \eta] \in \Rcal\Bcal_g^t$, we have that $f_*\eta$ is unstable follows from $(\ref{splitting of eta})$.
\end{proof}

\begin{corollary}\label{cor: over Rbg' you get PrymCan embedding}
    Assume $g \ge 6$ is even and $[C, \eta] \in \Rcal\Bcal_g'$. Then, for every $\gfrak^1_4$, $\alpha : C \ra \PP^1$, we have that $h^0(C, \eta(1)) = 0$. 
\end{corollary}

In genus $6$, Lemma \ref{lem: firstCharaBiell} and Corollary \ref{cor: over Rbg' you get PrymCan embedding} imply that we may distinguish all components of the bi--elliptic locus by how they interact with $\mathfrak g^1_4$--s on the curve. Indeed we have the following corollary.
\begin{corollary}\label{cor: compute splittings}
    Let $(C,\eta,\alpha)$ be a tetragonal Prym curve of genus $6$. Then:
    \begin{enumerate}[label=$\roman*)$]
        \item $(C,\eta)\in \mc R\mc B_6^0$ if and only if $\alpha_*\eta\cong \mc O_{\PP^1}(-1)^{\oplus 2}\oplus \mc O_{\PP^1}(-3)\oplus \mc O_{\PP^1}(-4)$;
        \item $\alpha_*\eta\cong \mc O_{\PP^1}(-1)\oplus\mc O_{\PP^1}(-2)\oplus \mc O_{\PP^1}(-2)\oplus \mc O_{\PP^1}(-4)$ if and only if $(C,\eta)\in \mc R\mc B_6^1$ and calling $f:C\ra E$ the $2:1$ cover, we have that $\eta=f^*\xi\otimes \mc O_C(-p_1-p_2)$ with $p_1,p_2$ points of ramification for $f$ and $\omega_C\cong \delta^*\xi\otimes \alpha^*\mc O_{\PP^1}(2)$;
        \item If $(C,\eta)\in \mc R\mc B_6^1$, then $\alpha_*\eta\cong \mc O_{\PP^1}(-1)\oplus \mc O_{\PP^1}(-2)\oplus \mc O_{\PP^1}(-3)\oplus \mc O_{\PP^1}(-3)$ if and only if $ii)$ fails;
        \item If $(C,\eta)\in \mc R\mc B_6^2$, then $\alpha_*\eta\cong \mc O_{\PP^1}(-1)\oplus \mc O_{\PP^1}(-2)\oplus \mc O_{\PP^1}(-3)\oplus \mc O_{\PP^1}(-3)$ if and only if, calling $f:C\ra E$ the $2:1$ cover, we have that $\eta=\alpha^*\mc O_{\PP^1}(1)\otimes \mc O_C(-p_1-\dots -p_4)$ with $p_1,\dots,p_4$ points of ramification for $f$;
    \end{enumerate}
    In all other cases, $\alpha_*\eta\cong \mc O_{\PP^1}(-2)\oplus \mc O_{\PP^1}(-2)\oplus \mc O_{\PP^1}(-2)\oplus \mc O_{\PP^1}(-3)$.
\end{corollary}
\begin{proof}
    This follows trivially from the previous discussion on the splitting types.
\end{proof}
\begin{remark}\label{rmk: splits idea}
    Corollary \ref{cor: compute splittings} tells us that there are finitely many Prym--bielliptic tetragonal curves $(C,\eta,\alpha)$ where $(C,\alpha)\in \mc R\mc B_6^1$ (resp. $(C,\alpha)\in \mc R\mc B_6^2$) where $\alpha_*\eta$ has splitting type $(-1,-2,-2,-4)$ (resp. $(-1,-2,-3,-3)$). Vice--versa, if  $(C,\alpha)\in \mc R\mc B_6^1$ (resp. $(C,\alpha)\in \mc R\mc B_6^2$), we may always find $\alpha:C\ra \PP^1$ $4:1$ such that $\alpha_*\eta$ has splitting type $(-1,-2,-2,-4)$ (resp. $(-1,-2,-3,-3)$). 
    \vskip 0.5 em
    In particular, if we found a good way of parametrising those loci inside the Prym--Hurwitz space $\mc R\mc H_{4,6}$, we would get the fundamental classes of these loci just by pushing forward. 
\end{remark}
\vskip 1 em
\subsection{The component $\mc R\mc B_6^0$} The goal of this section will be to explicitly realise $\mc R\mc B_6^0$ as a component of a degeneracy locus happening in the expected dimension. Although many of the lemmas that will allow us to do this may be stated and proven in much greater generality, we do not believe that the methods can be generalised in higher genus, so we decided to state everything for genus $6$ so as to simplify the exposition. 
\vskip 0.5 em
Note in passing that the fact that these methods do not generalise to higher genera should not be surprising. Indeed, in \cite{carascaRedigoloR8} the authors show that for every even genus $g\geq 8$, the fundamental class of $\mc R\mc B_g^0$ is non--tautological.

\begin{lemma}\label{lem: 4p+eta}
Let $(C,\eta)$ be a bi--elliptic Prym curve of genus $6$. Then there exists some $p\in C$ such that $h^0(\eta\otimes \mc O_C(4p))\geq 2$ if and only if $(C,\eta)\in \mc R\mc B_6^0$ and $|4p|$ is a $\mathfrak g^1_4$. 
\end{lemma}
\begin{proof}
    The $``\Leftarrow"$ implication follows immediately from Lemma \ref{lem: firstCharaBiell} $i)$. 
    \vskip 0.5 em
    Notice also that Lemma \ref{lem: firstCharaBiell} and Corollary \ref{cor: over Rbg' you get PrymCan embedding} show that if $(C,\eta)$ is a bi--elliptic Prym curve of genus $6$ that is not in $\mc R\mc B_6^0$, to have $h^0(\eta(4p))>1$ we need $p$ to not be a ramification point of the map $\delta:C\ra E$ where $g(E)=1$. Notice also that, in this case, $4p$ would not contain the pullback of any divisor on $E$, hence by \cite[Lemma $3.2$]{naranjo1992prym}, if $(C,\eta)\in\mc R\mc B_6^0$ we would have $h^0(\eta(4p))\leq 1$. In particular, we are only left with proving that if $(C,\eta)\in\mc R\mc B_6\backslash \mc R\mc B_6^0$ and $p$ is not a ramification point of $\delta$, we have that $h^0(\eta(4p))\leq 1$.
    \vskip 0.5 em
    If $(C,\eta)\in \mc R\mc B_6^1$, working as in Lemma \ref{lem: firstCharaBiell} shows that $h^0(\eta(4p))=0$. 
    \vskip 0.5 em
    Similarly, if $(C,\eta)\in \mc R\mc B_6^2$, there exist $q_1,\dots, q_4\in E$ distinct branch points of $\delta$ such that, denoting by $p_1,\dots,p_4\in C$ the corresponding ramification points, $\eta\cong \delta^*\xi(-p_1-\dots-p_4)$ with $\xi\in\Pic^2(E)$ such that $q_1+\dots + q_4\in |\xi^{\otimes 2}|$. Now, since $\xi$ has degree $2$ on $E$ of genus $1$, there exists a unique $q\in E$ such that $\delta^*\xi+4p-p_1-p_2-p_3-p_4=\delta^*q+4p+p_1-p_2-p_3-p_4$. If this were to be a $\mathfrak g_4^1$, Castelnuovo Severi's inequality would give $\psi\in \Pic^1(E)$ such that $4p+p_1\sim \delta^*\psi+p_2+p_3+p_4$.  By \cite[Lemma $3.1$]{naranjo1992prym}, since $\deg(\psi)+\deg(p_2+p_3+p_4)<g-1$ and $p_2+p_3+p_4$ is $\delta$--primitive by virtue of the $3$ points being ramification points, we have that $h^0(\delta^*\psi+p_2+p_3+p_4)=1$. In particular, the two divisors would have to be equal. Since $p$ is not a point of ramification, this cannot happen.
    \vskip 0.5 em
    Finally, assume that $(C,\eta)\in \mc R\mc B_6'$. Since the genus is even, calling $\tau\in \Aut(C)$ the involution giving rise to $\delta$, if we had that $\tau^*(\eta(4p))\neq \eta(4p)$ working as in Lemma \ref{lem: stability} we would be able to show that $h^0(\eta+4p)=0$ as $\delta_*(\eta(4p))$ would be a stable vector bundle of negative degree.
    \vskip 0.5 em
    Assume now that $\tau^*(\eta(4p))= \eta(4p)$. This would imply that there exists some $t\leq 2$ and some $\xi\in \Pic^{t+2}(E)$ such that \[
    \eta(4p)\cong \delta^*\xi(-p_1-\dots-p_{2t})\]
    with $p_1,\dots, p_{2t}$ ramification points of $\delta$. Since $\eta$ is $2$--torsion, this implies that there exists some $\xi'\in \Pic^4(E)$ such that $2\xi -q_1-\dots -q_{2t}=\xi'$ and $8p\in |\delta^*\xi'|$. Let now $\xi''$ be a square--root of $\xi'$ and define $\phi:=\xi-\xi''$. By construction we have that $\eta(4p)\cong \delta^*\phi(-p_1-\dots-p_{2t})\otimes \delta^*\xi''$ with $q_1+\dots+q_{2t}\in |2\phi|$ and $\xi''\in \Pic^2(E)$. In particular, we have that $(C,\phi)\in\mc R\mc B_g^t$ and thus, if we want $h^0(\eta(4p)):=h^0(\phi\otimes \delta^*\xi'')\geq 2$,  Lemma \ref{lem: firstCharaBiell} forces $t=0$. This in turn implies that $4p\in |\eta+\delta^*\xi|$ with $\xi\in \Pic^2(E)$. At this point Corollary \ref{cor: over Rbg' you get PrymCan embedding} gives the desired contradiction.  
\end{proof}

Consider now $\pi:\mc R_{6;1}\ra \mc R_6$, the space of pointed Prym curves of genus $6$, and let $\Xi^2$ be the closed substack parametrising triples $(C,\eta,p)$ such that $h^0(\eta(4p))\geq 2$. 
\vskip 0.5 em
More formally, let $p_1,p_2:\mc C:=\mc R_{6;1}\times_{\mc R_6}\mc R_{6;1}\ra \mc R_{6;1}$ be the two projections.
Calling $\Pscr$ the universal $2$--torsion sheaf on $\mc R_{6;1}$ and $\Delta\subseteq \mc C$ the the universal divisor, we define $\Xi^2$ as the locus where the morphism of vector bundles:
\[
ev: p_{1,*}p_2^*\left(\omega_{\mc R_{6;1}}\otimes \Pscr\right)\ra p_{1,*}\left(p_2^*\left(\omega_{\mc R_{6;1}}\otimes \Pscr\right)\right)_{|_{4\Delta}},
\]
has rank smaller or equal to $2$. 

\vskip 0.5 em

By Lemma \ref{lem: 4p+eta}, if we prove that over any point $(C,\eta)\in \mc R\mc B_6^0$, we have that $\Xi^2$ has the expected dimension, we will have shown that $\left[\mc R\mc B_6^0\right]\in \R^5(\mc R_6)$. Indeed we have the following.

\begin{corollary}\label{cor: rbg0 taut}
    With the above notation, assume that over any point $(C,\eta)\in \mc R\mc B_6^0$, we have that $\Xi^2$ has the expected dimension. Then $\left[\mc R\mc B_6^0\right]\in \R^5(\mc R_6)$.
\end{corollary}
\begin{proof}
    Lemma \ref{lem: 4p+eta} tells us that the projection $\pi:\Xi^2\ra \mc R_6$ has finite fibres over $\mc R\mc B_6^0$ and has image disjoint from every other component of $\mc R\mc B_6$. In particular, since 
    \[
    \mathrm{expdim}(\Xi^2)=10=\dim(\mc R\mc B_6^0),
    \]
    if we know that over any point $(C,\eta)\in \mc R\mc B_6^0$, the scheme $\Xi^2$ has the expected dimension, calling $Z$ the closure of $\pi(\Xi^2)\backslash \mc R\mc B_6^0$, its complement $U$ will be open dense and will contain all the bi--elliptic loci aside from some closed $Z'\subseteq \mc R\mc B_6^0$ of positive codimension in $\mc R\mc B_6^0$. 
    \vskip 0.5 em 
    In particular, we get a proper morphism $\pi:V:=\pi^{-1}U\ra U$ that preserves (restrictions of) tautological classes and whose restriction to $\Xi^2$ is finite onto $\mc R\mc B_6^0$. Now, since $\Xi^2\cap V$ has the expected dimension and, by the usual argument using Porteus' formula, has tautological virtual class, we get that the fundamental class of $\mc R\mc B_6^0$ is tautological in $U$.
    \vskip 0.5 em
    By excision, there would then be some tautological class $\beta\in \CH^5(\mc R_6)$ and some $\gamma\in \CH_{10}(Z)$ such that:
    \[
    \beta+\gamma=\left[\mc R\mc B_6^0\right].
    \]
    Since we have already proven that every class supported away from the bi--elliptic locus is tautological, and $Z$ is disjoint from it in dimension $\geq 10$, we also have the tautology of $\gamma$; concluding the proof of the corollary.
\end{proof}

We are hence only left with showing this expected dimension of $\Xi^2$.
To do that it will be sufficient to compute the tangent space of $\Xi^2$ at a generic point $(C,\eta,p)$ lying over $(C,\eta)\in\mc R\mc B_6^0$. 

\begin{lemma}\label{lem: tgt space}
    With the previous notations, any component of $\Xi^2$ dominating $\mc R\mc B_6^0$ has the expected dimension. In particular, calling $\pi: \Xi^2\ra \mc R_6$ the forgetful morphism, $Z\subseteq \mc R_6$ the closed substack defined by the closure of the image of $\Xi^2\backslash \pi^{-1}\mc R\mc B_6^0$ and $U$ its complement, we have that $U':=U\cap \mc R\mc B_6^0$ is open dense in $\mc R\mc B_6^0$ and $[U']$ is tautological in the Chow ring of $U$. 
\end{lemma}
\begin{proof}
    As noted in Corollary \ref{cor: rbg0 taut}, the only thing that we need to prove is the first sentence.
    \vskip 0.5 em
    The idea will be to explicitly compute the tangent space at a general point over  $\mc R\mc B_6^0$. By Lemma \ref{lem: 4p+eta} this translates to computing $T_x \Xi^2$ at $x=(C,\eta,p)$ where:
    \begin{enumerate}
        \item $C$ is a general bi--elliptic curve of genus $6$;
        \item calling $\delta:C\ra E$ the $2:1$ cover, $\eta=\delta^*\xi$ with $\xi\in \Pic^0(E)$;
        \item $p$ is a ramification point of $\delta$.
    \end{enumerate}
    Now, by definition, $T_x\Xi^2$ is given by those tangent directions $v\in T_x \mc R_{6;1}\cong \H^1(C,\omega_C^\vee(-p))$ corresponding to deformations of $(C,\eta,p)$ where both sections of $\H^0(\eta(4p))$ lift. Calling $\nabla_\eta$ the flat connection given by $\eta$, these correspond to the orthogonal complement to the image of the following morphism:
    \[
    \mu:\H^0(\eta(4p))\otimes \H^0(\omega_C\otimes \eta(-4p))\ra \H^0(\omega_C^{\otimes 2}(p))\ |\ s\otimes \phi\mapsto \nabla_\eta s\cdot \phi.
    \]
    Notice now that, calling $\tau:C\ra C$ the involution inducing the cover $\delta$, every section in the image of $\mu$ is anti--invariant under $\tau^*$. Indeed, calling $\mathscr T$ the square root of the branch divisor such that $\delta_*\mc O_C=\mc O_E\oplus \mathscr T^\vee$ and denoting $\delta(p)$ by $q$, we have that:
    \[
    \H^0(\eta(4p))=\H^0(E,\xi(2q))\oplus \H^0(E,\mathscr T^\vee\otimes \xi(2q))=\H^0(E,\xi(2q))
    \]
    and that:
    \[
    \H^0(\omega_C\otimes \eta(-4p))=\H^0(E,\mathscr T\otimes \xi(-2q))\oplus \H^0(E,\xi(-2q))=\H^0(E,\mathscr T\otimes \xi(-2q)).
    \]
    Thus, all sections of $ \H^0(\eta(4p))$ are $\tau^*$--invariant and all sections of $\H^0(\omega_C\otimes \eta(-4p))$ are $\tau^*$--anti invariant. Since $\nabla_\eta$ preserves invariance under $\tau^*$, every section in the image of $\mu$ is anti--invariant.
    \vskip 0.5 em
    Notice now that the global sections of $\H^0(\omega_C^{\otimes 2}(p))$ corresponding to meromorphic sections of $\omega_C^{\otimes 2}$ with a pole of order $1$ at $p$ are $\tau^*$--anti invariant. Indeed, since $p$ is a ramification point of $\delta$, calling $z$ a local coordinate centred around $p$, we have that $\tau^*$ acts on $z$ as multiplication by $-1$.
    \vskip 0.5 em
    Since, by pushing forward, we have also a splitting $\H^0(\omega_C^{\otimes 2})=\H^0(E,\mathscr T^{\otimes 2})\oplus \H^0(E,\mathscr T)$, we may identify the $\tau^*$--anti invariant part of $\H^0(\omega_C^{\otimes 2}(p))$ with $\H^0(E,\mathscr T(q))$. Calling $\nabla_\xi$ the connection given by $\xi$, we may then view the image of $\mu$ inside of  $\H^0(\omega_C^{\otimes 2}(p))$ as the image of:
    \[
    \nu: \H^0(E,\xi(2q))\otimes \H^0(E,\Tscr\otimes \xi(-2q))\ra \H^0(E,\Tscr(q))\ |\ s\otimes \phi\mapsto \nabla_\xi s\cdot \phi
    \]
    \textbf{Claim:} Let $E$ be an elliptic curve over $\CC$ and let $\xi\in \Pic(E)[2]$ be a non--trivial $2$--torsion point. Let $q\in E$ be any point. Then, calling $\nabla_\xi$ the flat connection given by $\xi$, we have that the map:
    \[\nabla_\xi:\H^0(\xi(2q))\ra \H^0(\xi(3q))\ |\ s\mapsto \nabla_\xi s\]
    is injective and its image defines a base point free pencil.
    \vskip 0.5 em
    Notice that, assuming the claim, we are done. Indeed, calling $V$ the image of $\nabla_\xi$, computing the kernel of $\nu$ is equivalent to computing the kernel of the multiplication map:
    \[
    V\otimes \H^0(\Tscr\otimes \xi(-2q))\ra \H^0(\Tscr(p)).
    \]
    Since $V$ defines a base point--free pencil, by \cite[The Base Point Free Pencil Trick]{ACGH}, we have that this coincides with $\H^0(\Tscr(-5q))$. Since $(C,\eta)$ is general, this is $0$ as we may always choose the $10$ branch points defining $\delta$ such that their sum is not equivalent to $10$ times any of them. 
    In particular, $\dim(\Im(\mu))=6$. 
    \vskip 0.5 em 
    Hence the dimension of $T_x\Xi^2$ is $h^0(\omega_C^{\otimes 2}(p))-6=10=\dim(\mc R\mc B_6^0)$. Thus $\Xi^2$, at a point $x$ lying above a general point of $\mc R\mc B_6^0$, is smooth of the expected dimension.
    \vskip 1 em
    \textit{Proof of the Claim:} Throughout we shall identify $E$ and $E^{an}$ (i.e. $E$ viewed with the analytic topology over $\CC$).
    \vskip 0.5 em
    Choose a lattice $\Lambda:=\ZZ\omega_1\oplus\ZZ\omega_2 \leq \mathbb C$ together with an isomorphism $\CC/\Lambda\ra E$ mapping $0$ to $q$ and identifying $\xi$ with the half period point: $a_1:=\frac{\omega_1}{2}$. Let now $\wp$ be the Weirstra\ss\ $p$--function of $\Lambda$ and let $e_i$ be its values at the half period points $a_1$, $a_2:=\frac{\omega_2}{2}$ and $a_3:=a_1+a_2$. Notice that, by construction, $s_1:=\sqrt{\wp-e_1}$ defines a global meromorphic section of $\xi$. Indeed, by construction it has a simple pole at $q$ and a simple zero at $a_1$ (recall that, $\wp'$ vanishes only at the half period points and that $\wp$ has the points of $\Lambda$ as its only poles and those have order $2$). In particular it defines a global section of $\xi(q)$ (and hence of $\xi(2q)$).
    \vskip 0.5 em
    Notice now that, since $\xi$ is $2$--torsion, on the universal cover $\nabla_\xi$ coincides with the usual derivative (as the transition functions are just the constants $\pm 1$). Let 
    \[
    s_2:=\nabla_\xi s_1=s_1'(z):=\frac{\wp'(z)}{2\sqrt{\wp(z)-e_1}}.
    \] 
    By construction, $s_2$ has a pole of order $2$ at $q$ and vanishes only at $a_2$ and $a_3$. Hence it also defines a global section of $\xi(2q)$ (recall that, by definition $a_2+a_3=a_1+\omega_2)$. Since the two sections $s_1$ and $s_2$ have different zeroes, they form a basis of $\H^0(\xi(2q))$. 
    \vskip 0.5 em
    Let now $s_3:=\nabla_\xi s_2=s_2'(z):=\frac{\wp''s_1-\wp's_2}{2s_1^2}$. Since $\wp$ is a solution to the differential equation: $(y')^2=4(y-e_1)(y-e_2)(y-e_3)$, we have that: 
    \[
    \wp''=2\left[(\wp-e_1)(\wp -e_2)+(\wp-e_3)(\wp -e_2)+(\wp-e_1)(\wp -e_3)\right].
    \]
    In particular, since the $e_i$--s are all distinct, it does not vanish at $a_2$ and $a_3$. Since neither does $s_1$, we also have that $s_3:=\nabla_\xi s_2$ does not vanish there. Since those are the only zeroes of $s_2:=\nabla_\xi s_1$, the claim follows. 
\end{proof}
\begin{remark}
    We note in passing that, by proceeding as in the previous lemma and replacing $6$ by $g$, one actually shows that $\Xi^2$ is smooth of the expected dimension at a point $x$ lying over $\mc R\mc B_g^0$ only when $g=6$.
\end{remark}
\vskip 1 em

\subsection{The component $\mc R\mc B_{6}^1$}

Similarly to what happened in the previous subsection, the main idea of this subsection will be to find a way of cutting a finite cover of $\mc R\mc B_6^1$ as a component of a degeneracy locus happening in the expected dimension inside some space dominating $\mc R_6$.
We will do so by realising $\mc R\mc B_6^1$ as a divisor in the locus $Z_2^2(h)$ described in Corollary \ref{cor: all h push to 0}.

\vskip 0.5 em

The fact that the only components of $\mc R\mc B_6$ contained in it are $\mc R\mc B_6^0$ and $\mc R\mc B_6^1$ follows immediately from the following lemmas.
\begin{lemma}\label{lem: biellipticjacob}
    Let $(C,\eta,z_1,z_2)$ be a $2$--pointed bi--elliptic Prym curve of genus $6$. Let $\delta:C\ra E$ be the bi--elliptic structure and $\xi_2$ be a degree $2$ bundle on $E$. Calling $\alpha:C\ra \PP^1$ the $4:1$ cover given by $\delta^*\xi_2$, if $\alpha_*\left(\omega_C\otimes \eta(-z_1-z_2)\right)\cong \mc O_{\PP^1}(2)\oplus\mc O_{\PP^1}\oplus\mc O_{\PP^1}(-1)\oplus\mc O_{\PP^1}(-2)$, then one of the following holds.
    \begin{enumerate}[label=$\roman*)$]
        \item $(C,\eta)\in \mc R\mc B_6^0$ and, calling $\xi\in\Pic^0(C)$ such that $\delta^*\xi=\eta$, there exists some $q\in E$ such that $\delta^*q=z_1+z_2$ and $\xi_2$ is a square root of $\mc T\otimes \xi(-q)$, where $\mc T$ is the Tschirnhausen bundle of $\delta$. 
        \item $(C,\eta)\in \mc R\mc B_6^1$ and, calling $\xi\in\Pic^1(C)$, $p_1,p_2\in C$ the line bundle on $E$ and the ramification points of $\delta$ such that $\eta=\delta^*\xi(-p_1-p_2)$, we have that $z_1+z_2=p_1+p_2$ and $\xi_2$ is a square root of $\mc T\otimes \xi^\vee$. 
    \end{enumerate}
    Vice versa, if $i)$ or $ii)$ hold, then $(C,\eta,z_1,z_2,\alpha:C\ra \PP^1)$ has $\alpha_*\left(\omega_C\otimes \eta(-z_1-z_2)\right)$ isomorphic to $ \mc O_{\PP^1}(2)\oplus\mc O_{\PP^1}\oplus\mc O_{\PP^1}(-1)\oplus\mc O_{\PP^1}(-2)$.
\end{lemma}
\begin{proof}
    Since the scrollar invariants of a bi--elliptic curve of genus $6$ are $(2,3,4)$, asking that $\alpha_*\left(\omega_C\otimes \eta(-z_1-z_2)\right)\cong \mc O_{\PP^1}(2)\oplus\mc O_{\PP^1}\oplus\mc O_{\PP^1}(-1)\oplus\mc O_{\PP^1}(-2)$ is equivalent to asking that 
    \[
    \omega_C\otimes \eta(-z_1-z_2)\cong \alpha^*\mc O_{\PP^1}(2).
    \]
    Since any $\mathfrak g^1_4$ is given by pulling back a $\mathfrak g^1_2$ on $E$, this is in turn equivalent to asking that $\omega_C\otimes \eta(-z_1-z_2)\cong\delta^*\xi_2$, with $\xi_2\in \Pic^2(E)$.
    \vskip 0.5 em
    Assume now that $(C,\eta)\in \mc R\mc B_6^0$. then $\eta=\delta^*\xi$ for some $\xi\in \Pic^0(E)[2]$. Thus the above isomorphism requires $\mc O_C(z_1+z_2)\cong \delta^*(\mc T\otimes \xi\otimes \xi_2^{\otimes -2})$. Thus we have $i)$.
    \vskip 0.5 em
    If instead $(C,\eta)\in \mc R\mc B_6^1$, we have that $\eta=\delta^*\xi(-p_1-p_2)$ for some $p_1,p_2$ ramification points of $\delta$ and $\xi\in \Pic^1(E)$ square root of $q_1+q_2:=\delta(p_1)+\delta(p_2)$. Thus the above isomorphism requires $\mc O_C(z_1+z_2-p_1-p_2)\cong \delta^*(\mc T\otimes \xi^\vee\otimes \xi_2^{\otimes -2})$. Since $p_1$ and $p_2$ are ramification points of $\delta$, the only way in which equality could hold is if $z_1+z_2=p_1+p_2$. This in turn requires $\mc T\cong \xi\otimes \xi_2^{\otimes 2}$, giving $ii)$.
    \vskip 0.5 em
    If $(C,\eta)\in \mc R\mc B_6^2$, we have that $\eta=\delta^*\xi(-p_1-\dots -p_4)$ for some $p_1,\dots,p_4$ ramification points of $\delta$ and $\xi\in \Pic^2(E)$ square root of $q_1+\dots+q_4:=\delta(p_1)+\dots+\delta(p_4)$. The above isomorphism then requires:
    \[
    p_1+\dots +p_4-z_1-z_2=\delta^*(\xi\otimes \xi_2^{\otimes 2}\otimes \mc T^\vee).
    \]
    Since $h^0(\mc O_C(p_1+\dots +p_4))=1$ as $p_1+\dots+p_4$ is a $\delta$--primitive divisor of degree $4<g-1$, we need $z_1$ and $z_2$ to be base points. Thus there are some $i\neq j$ such that $\delta^*(\xi\otimes \xi_2^{\otimes 2}\otimes \mc T^\vee)=p_i+p_j$. This contradicts the fact that $p_i$ and $p_j$ are distinct ramification points of $\delta$.
    \vskip 0.5 em
    Finally, if $(C,\eta)\in \mc R\mc B_6'$, the above isomorphism requires:
    \[
    \eta\otimes \alpha^*\mc O_{\PP^1}(1)\cong \delta^*(\mc T\otimes \xi_2^\vee)(-z_1-z_2).
    \]
    Since $\mc T\otimes \xi_2^\vee$ has degree $3$, the complete linear system of its pullback is a $\mathfrak g^2_6$. In turn this implies that $\delta^*(\mc T\otimes \xi_2^\vee)(-z_1-z_2)$ is effective, thus contradicting Corollary \ref{cor: over Rbg' you get PrymCan embedding}.
\vskip 0.5 em
    The second part of the statement is clear by definition.
\end{proof}

One easily checks that a Prym tetragonal curve $(C,\eta,a:C\ra \PP^1)$ satisfies both
\begin{enumerate}[label=$\roman*)$]
    \item $a_*\mc O_C^\vee\cong \mc O\oplus \mc O(2)\oplus \mc O(3)\oplus \mc O(4)$;
    \item $a_*\left(\omega_C\otimes \eta(-D)\right)\cong \mc O(-2)\oplus \mc O(-1)\oplus \mc O\oplus \mc O(2)$ for some $D\geq 0$ of degree $2$;
\end{enumerate}
if and only if, calling $A:=a^*\mc O(1)$, the pencil $A$ is Giseker--Petri special and $K_C\sim \eta+2A+D$.

\vskip 0.5 em

Thanks to our understanding of the Gieseker--Petri special loci in Section \ref{section: tot tg conic locus}, we may easily characterise the Brill--Noether general Prym curves satisfying those conditions. For the convenience of the reader we recall some of the notation used in Corollary \ref{cor: all h push to 0}.

\vskip 0.5 em

Let $\mc U:=\mc R_6^{\BN}$ be the locus of Brill--Noether general Prym curves of genus $6$ and let $\mc C^2\ra \mc U$ be the second symmetric power of the universal curve. Let $p:\mc X:=\mc C^2\times_\mc U\mc C^2\ra \mc U$ and let $f:\Cscr\ra \mc X$ be the universal curve. Let $\Delta_1,\Delta_2\subseteq \Cscr$ be the universal divisors and let $\Pscr$ be the universal $2$--torsion line bundle. Define $\mc Z\subseteq \mc X$ be the locus where the following map fails to have maximal rank
\[
ev:\mathscr G_0:=f_*\left(\omega_f\otimes \Pscr(\Delta_2)\right)\ra \mathscr G_1:=f_*\left(\omega_f\otimes \Pscr(\Delta_2)\right)_{|_{\Delta_1}}.
\]
Recall that we showed in Lemma \ref{lem: push h0} that $\mc Z$ has expected codimension $6$ in $\mc X$ and that any geometric point of $\mc Z$ corresponds to $(C,\eta,D_1,D_2)$ with $D_1,D_2$ effective of degree $2$ such that $\eta\cong \mc O(D_1-D_2)$. Since $\eta$ is non--trivial, this in turn implies that $2D_1$ defines a pencil. Keeping the notation of Lemma \ref{lem: push h0}, we will denote by $\phi:\mc Z\ra \mc H\ |\ (C,\eta,D_1,D_2)\mapsto (C,\mc O(2D_1))$.

\vskip 0.5 em

We will denote by $\mc Z_3(h)\subseteq\mc Z$ the locus given by asking that $K_C-4D_1\geq 0,$ $K_C-4D_1+\eta\geq 0$.
\begin{lemma}\label{lem: RB61 in Z3(h)}
    Let $x:=(C,\eta,D_1,D_2)$ be a geometric point of $\mc Z_3(h)$. Then, calling $\Gamma$ the image of the $\mathfrak g^2_6$ defined by the residual series $K_C-2D_1$, $\Gamma$ has a double point $p_5$ satisfying the following properties.
    \begin{enumerate}[label=$\roman*)$]
        \item $p_5$ is an $A_7$ singularity with tangent direction having multiplicity $6$;
        \item $\eta$ is induced by a reducible totally tangent conic $\Xi$ with vertex at $p_5$ with one component equal to the tangent line at $p_5$.
    \end{enumerate}
    Vice--versa, any $(C,\eta,D_1,D_2)$ satisfying the two conditions above, is a geometric point of $\mc Z_3(h)$. In particular, $\mc Z_3(h)$ has dimension at most $10$.
\end{lemma}
\begin{proof}
    Note first that the last assertion is an immediate consequence of Lemma \ref{lem: Y3- Chow} so that we are only left with characterising its geometric points.

    \vskip 0.5 em
    
    Recall first that, since we are assuming that the curve is Brill--Noether general, the plane curve $\Gamma$ must have $4$ possibly infinitely near double point singularities, $p_2,p_3,p_4,p_5$. Moreover, since $2D_1$ is assumed to be Gieseker--Petri special, it must be induced by projecting away from one of the $p_i$--s. Again by Gieseker--Petri speciality, assuming that up to relabelling this point was $p_5$, either $p_2,p_3,p_4$ are collinear, or $p_5$ is, at least, an $A_3$ singularity.

    \vskip 0.5 em

    Assume first by contradiction that $p_2,p_3,p_4$ were not collinear. Up to relabelling, assume that $p_2$ is infinitely near to $p_5$. Blow--up each of the $p_i$--s and let $E_i$ be the exceptional divisor. Now, by adjunction, the first condition implies that
    \[
    H.C-E_2.C-E_3.C\sim D,
    \]
    so that $D$ is forced to be the divisor given by the $2$ residual points of $C\cap \ol{p_2,p_3}$. Now applying the second condition gives $
    D\sim \eta+D'
    $
    so that, since $\eta$ is $2$--torsion, $2D\sim 2D'$ is forced to be a pencil. As such there must be some $E_j$ such that $2D\sim H.C-E_j.C$, thus giving the desired contradiction. We may hence assume that $p_2,p_3,p_4$ are collinear.

    \vskip 0.5 em

    By adjunction, the previous reasoning shows that $D=E_5.C$. Moreover, again by the previous reasoning, we must have $2D'\sim 2E_5.C\sim H.C-E_j.C$, which would then force the existence of a line tangent to both branches of $C$ at $p_5$. This forces $p_5$ to be at least an $A_3$ singularity and to have its tangent direction collinear with at least another singularity. Since $p_2,p_3,p_4$ must be collinear, this can only happen if $p_5,p_2,p_3$ are infinitely near, the tangent direction is collinear with $p_4$ and $j=4$. Moreover, since $\eta\cong \mc O(E_5.C-D')$, there must be a line $\ell$ through $p_4$ that is totally tangent to $\Gamma$. Moreover, calling $\Xi$ the conic defined by $\ell$ and $\ol{p_2,p_4}$, we have that $\eta$ is the $2$--torsion line bundle induced by $\Xi$ through Lemma \ref{lemma: Izadi's model: totally tangent conic}.\ref{item: totally tangent how to get eta}.

    \vskip 0.5 em

    Now though, by assumption, $2D_1\sim H.C-E_5.C$. If $p_4$ were not infinitely near to $p_5$, then $D_1\neq E_5.C$. Now the above discussion gives
    \[
    D_1+D'\sim E_5.C+D_2.
    \]
    Since $E_5.C$ is disjoint from $D'$, as otherwise the curve would be hyperelliptic, this defines another pencil. As such we must have either
    \[
    D_1+D'\sim H.C-E_5.C,
    \]
    which would force $p_4$ to be infinitely near to $p_5$, or
    \[
    E_5.C+D_2\sim H.C-E_4.C,
    \]
    which would force $D_2=E_5.C$, thus giving the desired contradiction.
\end{proof}
With the notation of Corollary \ref{cor: all h push to 0}, let now $\mc R$ be the open substack of $\mc R_6$ obtained by excising $Z_3(h),\ \mc R\mc B_6^0,\ \mc R\mc Q$ and the locus of trigonal curves. Lemma \ref{lem: biellipticjacob} combined with Lemma \ref{lem: RB61 in Z3(h)} show that the closed substack $\mc B\subseteq \mc X:=\mc C^2\times_\mc R\mc C^2$ parametrising $(C,\eta,D_1,D_2)$ such that:
\begin{enumerate}[label=$\roman*)$]
    \item\label{item: condition 1} $\eta\cong \mc O(D_1-D_2)$;
    \item\label{item: condition 2} $\H^0(C,\omega_C(-4D_1))\neq 0$;
    \item\label{item: condition 3} $\H^0(C,\omega_C\otimes \eta(-4D_1))\neq 0$,
\end{enumerate}
maps finitely under the forgetful morphism $p:\mc X\ra \mc R$ onto an open dense substack of $\mc R\mc B_6^1$. In particular, since we have already proven tautology of any dimension $10$ class in the locus we are excising, if we prove that the pushforward of the fundamental class of $\mc B$ is given by restrictions of tautological classes, we will have tautology of $\mc R\mc B_6^1$. As expected from the above presentation, this will be done exactly as in Corollary \ref{cor: all h push to 0}.

\begin{theorem}\label{thm: RB61}
    The fundamental class of $\mc R\mc B_6^1$ is tautological in $\mc R_6$.
\end{theorem}
\begin{proof}
    By the above remarks, we need only compute the pushforward of $\mc B$. Now, repeating the same exact reasoning as in Lemma \ref{lem: push h0}, calling $f:\Cscr\ra \mc X$ the universal curve, we may express the fundamental class of the $12$ dimensional locus of $(C,\eta,D_1,D_2)$ satisfying \ref{item: condition 1} and \ref{item: condition 2} in terms of the Chern characters of $f_*\left(\omega_f\right)$, $f_!\left(\Pscr(\Delta_1-\Delta_2)\right)$ and $f_!\left(\mc O(2\Delta_1)\right)$.

    \vskip 0.5 em

    Note now that asking for \ref{item: condition 3} is equivalent to asking for the sublocus where the following map fails to have maximal rank:
    \[
    ev: f_*\left(\omega_f\otimes \Pscr(-2D_1)\right)\otimes f_*\left(\mc O(2\Delta_1)\right)\ra f_*\left(\omega_f\otimes \Pscr\right).
    \]
    Since we are in the locus where $h^0(C,\mc O(2D_1))=2$, this locus has expected codimension $2$. In particular its class is given by Porteus' formula. Working exactly as in Lemma \ref{lem: push h0}, one checks that the Chern classes appearing in it are restrictions of classes in the subalgebra generated by the Chern characters of $f_*\left(\omega_f\right)$, $f_!\left(\Pscr(\Delta_1-\Delta_2)\right)$ and $f_!\left(\mc O(2\Delta_1)\right)$. The theorem now follows by Grothendieck--Riemann--Roch.
\end{proof}

\vskip 1 em

Thanks to the results of the previous subsection, we are finally ready to proceed with the proof of Theorem \ref{thm: bielliptics are taut}.
\begin{proof}[Proof of Theorem \ref{thm: bielliptics are taut}]
    The proof will follow the same lines as the proof of Corollary \ref{cor: hyp locus}. By the two previous subsections we have that $\left[\mc R\mc B_{6}^0\right]$ and $\left[\mc R\mc B_{6}^1\right]$ are tautological. Since $\CH^\bullet(\mc M_6)$ is tautological, we also have that $\sum_{t=0}^2\left[\mc R\mc B_6^t\right]+\left[\mc R\mc B_6'\right]$ is tautological. Working as in Corollary \ref{cor: hyp locus} and using Lemma \ref{lem: degrees forgetful biell} we also get that $2\left[\mc R\mc B_6^0\right]+180\left[\mc R\mc B_6^1\right]+840\left[\mc R\mc B_6^2\right]+3072\left[\mc R\mc B_6'\right]$ is tautological. 
    The theorem now follows by noticing that the following matrix has maximal rank:
    \[
    \left(
    \begin{matrix}
        1 & 0 & 1 & 2\\
        0 & 1 & 1 & 180\\
        0 & 0 & 1 & 840\\
        0 & 0 & 1 & 3072
    \end{matrix}
    \right).
    \]
\end{proof}

\section{Conclusions}
The goal of this short section is to prove, by putting together the results of the previous sections, the main theorem of this paper. That is the following.

\begin{theorem}\label{thm: R6}
    The rational Chow ring of $\mc R_6$ is:
    \vskip 0.5 em
    \[
    \CH^\bullet(\mc R_6)\otimes \QQ\cong \frac{\QQ[\kappa_1, \kappa_2]}{\langle 127\kappa_1^3 - 2304\kappa_1\kappa_2,\,  113\kappa_1^4 - 36864\kappa_2^2 \rangle},
    \]
    where we denote by $\kappa_i$ the pullback to $\mc R_6$ of the $i$--th kappa class on $\mc M_6$.
    In particular it is generated by tautological classes.
\end{theorem}
\begin{proof}
    Notice first that, since a class on $\mc R_6$ is tautological if and only if it is the pullback of a tautological on $\mc M_6$ and the forgetful morphism $u:\mc R_6\ra \mc M_6$ is \'etale, the two tautological rings are isomorphic.
    \vskip 0.5 em
    The fact that, with rational coefficients, the Chow ring of $\mc R_6$ coincides with the tautological ring is obtained by combining Corollary \ref{cor: hyp locus}, Corollary \ref{cor: trigonal done},  Proposition \ref{prop: chow of even prym quintics is tautological}, Proposition \ref{prop: chow of odd prym quintics is tautological}, Proposition \ref{prop: tautology of the classes of quintic loci}, Theorem \ref{thm: R6 0 has taut Chow}, Theorem \ref{thm: ramification divisor R6}, Theorem \ref{thm: RB_g is Chow free} and Theorem \ref{thm: bielliptics are taut}.
    
\end{proof}

We turn now to the task of showing how our results can be used to give generators for the Chow ring of $\mc A_5$. We begin with a lemma.
\begin{lemma}\label{lem: Chow W}
    With the notations of Section \ref{section: BN generla loc}, we have a surjective morphism
    \[
    \QQ[\lambda]/(\lambda^2)\twoheadrightarrow \CH^\bullet(\widetilde W),
    \]
    mapping the generator $\lambda$ to the Hodge class.
\end{lemma}
\begin{proof}
    Let $\widetilde{\mc R}_{3,2}^\BN$ be the open substack of $\widetilde{\mc R}_{3,2}$ parametrising non hyperelliptic stable curves. Let $\mc D\ra \widetilde{\mc R}_{3,2}^\BN$ be the $2:1$ finite cover determined by, for each $(C,\eta,p,q)\in \widetilde{\mc R}_{3,2}^\BN$, choosing an ordering of the divisor $K_C-p-q$. By construction, $\widetilde W$ can be realised as an open substack of the finite quotient of $\mc D\times\AA^1$ given by forgetting the ordering of the markings. Indeed, since we are excising the preimage of the Torelli locus and of the intermediate jacobians of cubic $3$--folds, we are excising curves that arise as degenerations of plane quintics. This implies that we are excising the section $\mc D\ra \mc D\times\PP^1$ mapping $(C,\eta, p_1,p_2,p_3,p_4)$ to the unique point $t$ such that, identifying the images $p_1,p_2,p_3$ under the canonical embedding with the points $0,1,\infty$ of a line, $p_4$ maps to $t$. We are hence left with computing $\CH^\bullet(\mc D)$.

    \vskip 0.5 em

    To do this we will use a slight extension of the model for $\mc R_{3,4}$ given in \cite{R34withCubics}. Recall first that, by \cite[Lemma 3.7]{R34withCubics}, if $(C,\eta,p_1,p_2,p_3,p_4)$ is a geometric point of $\mc D$ with $C$ smooth, calling $\ell$ the line in $\PP^2$ determined by the image of the $p_i$--s under the canonical, giving $\eta$ is equivalent to giving an odd theta characteristic $\varkappa$. Equivalently, $(C,\eta,p_1,p_2,p_3,p_4)$  is determined by a smooth quartic $C$, a line $\ell\subseteq \PP^2$ meeting $C$ transversely and a bitangent $m$. Since $m$ is a bitangent, calling $f_C$ a quartic form defining $C$, we may write $f_Q=mu_3+u_2^2$ for some forms $u_i$ of degree $i$. Similarly to what happened in Section \ref{section: tot tg conic locus}, we may then define a cubic surface $S_C:=V(mx_0^2+2u_2x_0-u_3)$ realising $C$ as the discriminant locus of the projection away from $p:=[1:0:0:0]$. One easily checks that this correspondence also works in the boundary points retained by our excisions. Indeed, note first that, when $C$ is irreducible, we may proceed exactly as above, the sole difference being that the bitangent will be required to pass through any exceptional node. Note also that, since we are excising the locus of curves whose Prym is decomposable, if $C$ is reducible it must have a rational component. For the construction to carry over we need only show that the $4$ markings still give a canonical divisor and that the sheaf $\eta$ determines a bitangent to the canonical model. Note first that, by our excisions, the only boundary strata that we are allowed to retain have stabilisations with dual graphs:
    \begin{enumerate}[label=$\roman*)$]
        \item $\#V(C)=2$, $g(v_1)=1$, $g(v_2)=0$, $e_{1,2}=3$, $l(v_1)=1$, $l(v_2)=3$;
        \item $\#V(C)=2$, $g(v_1)=1$, $g(v_2)=0$, $e_{1,2}=3$, $l(v_1)=3$, $l(v_2)=1$;
        \item $\#V(C)=2$, $g(v_1)=g(v_2)=0$,  $e_{1,2}=4$, $l(v_1)=l(v_2)=2$;
        \item $\#V(C)=2$, $g(v_1)=g(v_2)=0$,  $e_{1,2}=4$, $l(v_1)=0,\ l(v_2)=4$;
        \item $\#V(C)=3$, $g(v_i)=0$, $e_{1,2}=e_{1,3}=2$, $e_{2,3}=1$ $l(v_1)=2,$ $l(v_2)=l(v_3)=1$;
        \item the dual graph is $K_4$,
    \end{enumerate}
    where $l(v_i)$ denotes the number of legs attached to the vertex $v_i$ and $g(v_i)$ denotes the algebraic genus of the component giving the vertex $v_i$. By semi--continuity, there exists a section $s$ of $\H^0(C,\omega_C(-p_1-\dots-p_4))$. This in turn rules out $i)$ and $iv)$. Let now $\phi:\widetilde C\ra C$ be the cover induced by $\eta$. By construction, $\phi$ is branched at every node of $C$ and at each of the $p_i$--s. Moreover, by definition of $\widetilde W$, there exists a DVR $R$ and a family of covers $\phi_R:\widetilde C_R\ra C_R$ with sections $p_{i,R}:\Spec(R)\ra C_R$ such that $\phi_0=\phi$, $p_{i,0}=p_i$ for each $i=1,\dots, 4$ and $\phi_K:\widetilde C_K\ra C_K$ is a $2:1$ cover of a smooth curve of genus $3$ branched at $p_{1,K},\dots, p_{4,K}$ with $p_{1,K}+\dots+p_{4,K}\sim K_{C_K}$. Note now that, by \cite[Lemma 3.7]{R34withCubics}, $\phi_{K,*}\mc O_{\widetilde C_K}\cong \mc O_{C_K}\oplus \varkappa_K^\vee$ for some odd theta characteristic $\varkappa_K$. In particular, since $\varkappa_K$ is by definition the Tschirnhausen bundle of the cover, by upper semi--continuity, denoting by $\iota:\widetilde C\ra \widetilde C$ the cover involution, there exists a non--zero section $\sigma\in \H^0(\widetilde C,\phi^*\omega_C)$ such that $\iota^*\sigma=-\sigma$. This second condition immediately rules out $iii), v)$ and $vi)$. For $ii)$, the canonical model gives a cubic, possibly nodal, with a line meeting at $3$ points. The section of $\H^0(C,\omega_C(-p_1-\dots-p_4))$ gives a marked line $\ell\subseteq \PP^2$. Asking for the existence of an anti--invariant section then requires at least one component of $C$ to not be rational. In particular, the cubic will have to be smooth and the odd section will identify the limiting bitangent with the line image of the rational component.   
    Working exactly as in Lemma \ref{lemma: Izadi's model: singularities}, one easily checks that the cubic surface defined by any such plane quartic will be smooth.

    \vskip 0.5 em

    Fix now $\ell=V(x_3)$, $q=[1:0:0:0]$, $p_1=[1:0:0],p_2=[0:1:0]\in \ell$. Let $\mc U^\dagger$ be the scheme parametrising $(S,z,p_3,p_4)$ such that $S\in |\mc O_{\PP^3}(3)|$ is a smooth cubic surface passing through $q$, $z$ is an inflection point of $E:=S\cap V(x_3)$ and $\{p_1,p_2, p_3,p_4\}$ are the branch points of the morphism $E\ra V(x_3)$ determined by projecting away from $q$. One easily checks that the subgroup of $\PGL(4)$ fixing $q, \ell$ and the two lines through $q$ and $[0:1:0:0]$, $[0:0:1:0]$, is 
    \[
        H:=\left\{
        \left[
        \begin{matrix}
            \lambda_1 & *_1 & *_2 & *_3\\
            0 & \lambda_2 & 0 & *_4\\
            0 & 0 & \lambda_3 & *_5\\
            0 & 0 & 0 & \lambda_4
        \end{matrix}
        \right]
        \ |\ \lambda_i\in \GG_m,\ *_i\in \GG_a\right\}\cong \GG_a^5\rtimes \GG_m^3.
    \] 
    The above discussion shows that we have a proper surjective morphism $\mc U:=\left[\mc U^\dagger/H\right]\ra \mc D$, so that, as in Lemma \ref{lem: Y0+ Chow}, we are only left with computing the Chow ring of $\mc U$. Consider now the surface $\mc E\ra B:=\AA^1\backslash \{0,1\}$ given by the family of elliptic curves \[
    V(y^2z-x(x-z)(x-tz))\ra \Spec(\CC[t]).
    \]
    By our definition of $\mc U^\dagger$, \'etale locally around each point $(S,z,p_3,p_4)$, we may choose coordinates $x,y,z$ on $V(x_3)$ such that $E$ is in Legendre form with respect to $z$. In particular, since $E$ is defined as $S\cap V(x_3)$, in these coordinates we may write the polynomial defining $S$ as
    \[
    y^2z-x(x-z)(x-\mu(p_1,p_2,p_3,p_4)z)+x_3v_2+x_3^2v_1+x_3^3v_0,
    \]
    for some forms $v_i$ of degree $i$. Writing $\mc U'\subseteq \H^0(\PP^2,\mc O(2))\times \H^0(\PP^2,\mc O(1))\times \AA^1\times B$ to be the open substack parametrising those $v_2,v_1,v_0,\mu$ such that $V(y^2z-x(x-z)(x-\mu z)+x_3v_2+x_3^2v_1+x_3^3v_0)$ is smooth, we may then define a proper surjective morphism
    \[
    \left[\mc E\times_B \mc U'/H'\right]\ra \mc U\ |\ (u,z,v_2,v_1,v_0,\mu)\mapsto (S_\mu, z, p_3,p_4)
    \]
    where $\GG_a^3\rtimes \GG_m\cong H'\leq H$ is the subgroup of $H$ fixing $V(x_3)$ and $p_3,p_4$ are the unique points determined by $u+(1,0)$ and $u+(0,0)+(1,0)$ in the group law of the elliptic curve $E_\mu:=V(zy^2-x(x-z)(x-\mu z))$. The result now immediately follows. Indeed, by \cite{edidinGrahm}, we have a surjective morphism $\CH(\mc E)[t]\ra  \CH^\bullet\left(\left[\mc E\times_B \mc U'/H'\right]\right)$ where $t$ is the universal character class. Now, working exactly as in Lemma \ref{lem: Y0+ Chow}, excising the locus of singular cubic surfaces gives the relation $24t=0$. We are hence left with computing the Chow ring of $\mc E$. 
    \vskip 0.5 em

    Note first that, calling $0,1,\infty, t$ the sections $B\ra \mc E$ mapping $t$ to the corresponding point of $\mc E_t$, we have that $\mc E\backslash 0,1,\infty,t\cong U\subseteq\AA^2_{x,y}$ open. In particular, by excision, $\CH^i(\mc E)=0$ for each $i>1$ and $\CH^1(\mc E)=\langle\left[0\right],\left[1\right],\left[\infty\right],\left[t\right]\rangle$. Since for each $j=0,1,t$ we have $\mathrm{div}(x-j)=2\left[j\right]-2\left[\infty\right]$, denoting by $\lambda$ the class of $\infty$, we obtain the desired surjective morphism
    \[
    \QQ[\lambda]/(\lambda^2)\ra \CH^\bullet(\mc D).
    \]
    The fact that $\lambda$ gets mapped to a multiple of the Hodge class follows immediately by adjunction, cf. Lemma \ref{lem: Y0+ Chow}.
\end{proof}

Our arguments in Sections \ref{section: BN generla loc} and \ref{section: tot tg conic locus} then immediately gives the proof of the following corollary, which will in turn imply Theorem \ref{thm: corollary on A5}.

\begin{corollary}\label{cor: corollary on A5}
    With the notation of Section \ref{section: tot tg conic locus}, let $M_{i}^{j,\pm}$, $M_i^j(h)$ be the images under the Prym map of the fundamental classes of the $Y_i^{j,\pm}$ and of the $Z_{i}^j(h)$. Assume moreover that $\mc A_4$ had tautological Chow. Then, if any exist, denoting by $\mc J_5$ the closure of the locus of Jacobians and by $\mc J^2$ the closure of the locus of intermediate Jacobians of smooth cubic $3$--folds, non--tautological classes on $\mc A_5$ are either in the span 
    \[
    \QQ[\lambda_1,\lambda_3]\cdot \langle \left[\mc J_5\right], \left[\mc J^2\right], \left[\mc A_1\times \mc A_4\right], \left[\mc A_2\times \mc A_3\right], \left[\mc P(\widetilde W)\right], M_i^{j,\pm}, M_i^j(h)\ |\ i=0,1,2,3,\ j=1,2\rangle
    \]
    or are supported in the image of the boundary of the bi--elliptic loci.
\end{corollary}
\begin{proof}
    With the notation of \cite{farkas2014singThetaDiv}, let $\mc N_0'$ be the closure in $\mc A_5$ of the locus of Principally polarised abelian $5$--folds $(A,\Theta)$, with $\mathrm{Sing}(\Theta)\backslash \Theta[2]\neq \emptyset$. Let $\mc A_5^0$ be, as in Notation \ref{def: BN general locus}, the complement of the closure in $\mc A_5$ of the loci of Jacobians, $\mc J_5$, decomposable abelian varieties, $\mc D$, intermediate Jacobians of cubic $3$--folds, $\mc J^2$, Pryms of bi--elliptic curves $\mc B$ and the closure of $\mc P(\widetilde W)$. Since, as remarked in \cite{farkas2014singThetaDiv}, calling $\mc P:\widetilde{\mc R}_6^\BN\ra \mc A_5^2:=\mc A_5\backslash \mc A_5^3$ the restriction of the Prym map, we have that $\mc P^{-1}\mc N_0'$ is, when taken with its reduced structure, equal to $\mc Q\cup \mc U$. In particular, since $\left[\mc N_0'\right]$ is known to be a multiple of $\lambda_1$, to find generators of the Chow ring of $\mc A_5^2$ we may just pushforward the generators of the Chow ring of $\widetilde{\mc R}_6^\BN\backslash \widetilde{\mc Q}$ we have found in Section \ref{section: BN generla loc} and those of $\widetilde{\mc Q}^\BN$ we have found in Section \ref{section: tot tg conic locus}. To get the desired result we are thus only left with analysing $\mc J_5$, $\mc A_1\times \mc A_4\backslash =\mc D\backslash \mc J_5$, $\mc J^2\backslash \left(\mc D\cup \mc J_5\right)$ and $\mc B\backslash \left(\mc J_5\cup \mc D\cup \mc J^2\right)$. Furthermore, since the fibres of the Prym map restricted to $\widetilde W$ are positive dimensional, Lemma \ref{lem: Chow W} shows that the only contribution coming from $\mc P(\widetilde W)$ is potentially its fundamental class. The remaining loci are handled as follows.

    \vskip 0.5 em

    Note first that, since the pullback map
    \[
    \CH^\bullet(\mc A_{g-1})\ra \CH^\bullet(\mc A_{g-1}\times \mc A_1),
    \]
    is surjective, if $\CH^\bullet(\mc A_4)$ was generated by tautological classes, then $\CH^\bullet(\mc A_1\times \mc A_4)$ is generated by restrictions of tautological classes from $\mc A_5$.

    \vskip 0.5 em

    Note also that, since every indecomposable abelian variety of dimension $2$ and $3$ is a Jacobian and every curve of genus $2$ is hyperelliptic,  $\mc D_{2,3}:=\mc A_2\times \mc A_3\backslash \mc A_1\times \mc A_4$ is dominated by $\mc M_{0,6}\times \mc M_3$. Since again, denoting by $\mathrm{tor}_g$ the Torelli map, 
    \[
    \CH^\bullet(\mc M_3)\cong \QQ[\mathrm{tor_3^*\lambda_1}]/(\mathrm{tor_3^*\lambda_1}^2)\ra \CH^\bullet(\mc M_{0,6}\times \mc M_3),
    \]
    is surjective, we have that $\CH^\bullet(\mc D_{2,3})$ is generated by restrictions of tautological classes from $\mc A_5$.
    Since $\CH^\bullet(\mc M_5)$ is generated by $\mathrm{tor}_5^*\lambda_1$, the above discussion shows that $\CH^\bullet(\mc J_5\cup \mc D)$ is generated by restrictions of tautological classes, $\left[\mc A_1\times \mc A_4\right]$ and $\left[\mc A_2\times \mc A_3\right]$.

    \vskip 0.5 em
    
    By \cite[Theorem 0.3]{boundaryIJ} and Proposition \ref{prop: chow of odd prym quintics is tautological}, any class supported over $\mc J^2\backslash \left(\mc D\cup \mc J_5\right)$ will be tautological, thus Theorems \ref{thm: RB_g is Chow free} and \ref{thm: bielliptics are taut} give the desired result.
\end{proof}

\bibliography{bibliography}

@article{canning789,
 author = {Canning, Samir and Larson, Hannah},
 title = {The {Chow} rings of the moduli spaces of curves of genus 7, 8, and 9},
 fjournal = {Journal of Algebraic Geometry},
 journal = {J. Algebr. Geom.},
 issn = {1056-3911},
 volume = {33},
 number = {1},
 pages = {55--116},
 year = {2024}
}

@article{farkas2016Universal,
 author = {Farkas, Gavril and Verra, Alessandro},
 title = {The universal abelian variety over {{\(\mathcal{A}_5\)}}},
 fjournal = {Annales Scientifiques de l'{\'E}cole Normale Sup{\'e}rieure. Quatri{\`e}me S{\'e}rie},
 journal = {Ann. Sci. {\'E}c. Norm. Sup{\'e}r. (4)},
 issn = {0012-9593},
 volume = {49},
 number = {3},
 pages = {521--542},
 year = {2016}
}

@article{farkas2014singThetaDiv,
 author = {Farkas, G. and Grushevsky, S. and Salvati Manni, R. and Verra, Alessandro},
 title = {Singularities of theta divisors and the geometry of {{\(\mathcal A_5\)}}},
 fjournal = {Journal of the European Mathematical Society (JEMS)},
 journal = {J. Eur. Math. Soc. (JEMS)},
 issn = {1435-9855},
 volume = {16},
 number = {9},
 pages = {1817--1848},
 year = {2014}
}

@article{beauville2000determinantal,
 author = {Beauville, Arnaud},
 title = {Determinantal hypersurfaces.},
 fjournal = {Michigan Mathematical Journal},
 journal = {Mich. Math. J.},
 issn = {0026-2285},
 volume = {48},
 pages = {39--64},
 year = {2000}
}

@article{donagi1981prym,
 author = {Donagi, Ron and Smith, Roy Campbell},
 title = {The structure of the {Prym} map},
 fjournal = {Acta Mathematica},
 journal = {Acta Math.},
 issn = {0001-5962},
 volume = {146},
 pages = {25--102},
 year = {1981}
}

@article{ciliberto2020PrymCanNotEmbedding,
 author = {Ciliberto, Ciro and Dedieu, Thomas and Galati, Concettina and Knutsen, Andreas Leopold},
 title = {On the locus of {Prym} curves where the {Prym}-canonical map is not an embedding},
 fjournal = {Arkiv f{\"o}r Matematik},
 journal = {Ark. Mat.},
 issn = {0004-2080},
 volume = {58},
 number = {1},
 pages = {71--85},
 year = {2020}
}

@article{naranjo1992prym,
 author = {Naranjo, Juan-Carlos},
 title = {Prym varieties of bi-elliptic curves},
 fjournal = {Journal f{\"u}r die Reine und Angewandte Mathematik},
 journal = {J. Reine Angew. Math.},
 issn = {0075-4102},
 volume = {424},
 pages = {47--106},
 year = {1992}
}

@article{debarre1988abVarPrymSingTheta,
 author = {Debarre, Olivier},
 title = {On abelian varieties the theta divisor of which is singular in codimension 3},
 fjournal = {Duke Mathematical Journal},
 journal = {Duke Math. J.},
 issn = {0012-7094},
 volume = {57},
 number = {1},
 pages = {221--273},
 year = {1988}
}

@book{ACGH,
 author = {Arbarello, E. and Cornalba, M. and Griffiths, P. A. and Harris, J.},
 title = {Geometry of algebraic curves. {Volume} {I}},
 fseries = {Grundlehren der Mathematischen Wissenschaften},
 series = {Grundlehren Math. Wiss.},
 issn = {0072-7830},
 volume = {267},
 year = {1985},
 publisher = {Springer, Cham}
}

@article{vistoli1987chowGroupsQutients,
 author = {Vistoli, Angelo},
 title = {Chow groups of quotient varieties},
 fjournal = {Journal of Algebra},
 journal = {J. Algebra},
 issn = {0021-8693},
 volume = {107},
 pages = {410--424},
 year = {1987}
}

@article{canning2024hurwitzTaut,
 author = {Canning, Samir and Larson, Hannah},
 title = {Tautological classes on low-degree {Hurwitz} spaces},
 fjournal = {IMRN. International Mathematics Research Notices},
 journal = {Int. Math. Res. Not.},
 issn = {1073-7928},
 volume = {2024},
 number = {1},
 pages = {1--46},
 year = {2024}
}

@article{CanningLarsonLowDegHurw,
url = {https://doi.org/10.1515/crelle-2022-0024},
title = {Chow rings of low-degree Hurwitz spaces},
author = {Samir Canning and Hannah Larson},
pages = {103--152},
volume = {2022},
number = {789},
journal = {Journal für die reine und angewandte Mathematik (Crelles Journal)},
doi = {doi:10.1515/crelle-2022-0024},
year = {2022},
lastchecked = {2026-07-15}
}

@misc{carascaRedigoloR8,
      title={Non--tautological cycles on {Prym} moduli spaces}, 
      author={Bogdan Carasca and Riccardo Redigolo},
      year={2026},
      eprint={2605.21675},
      archivePrefix={arXiv},
      primaryClass={math.AG},
      url={https://arxiv.org/abs/2605.21675}, 
}

@article{castorGabi,
 author = {Castorena, Abel},
 title = {Gieseker-{Petri} locus in genus six},
 fjournal = {Results in Mathematics},
 journal = {Result. Math.},
 issn = {1422-6383},
 volume = {48},
 number = {3-4},
 pages = {197--202},
 year = {2005}
}

@article{recillasConstr,
 author = {Recillas, Sevin},
 title = {Jacobians of curves with {{\(g^1_4\)}}'s are the {Prym}'s of trigonal curves},
 fjournal = {Bolet{\'{\i}}n de la Sociedad Matem{\'a}tica Mexicana. Segunda Serie},
 journal = {Bol. Soc. Mat. Mex., II. Ser.},
 issn = {0037-8615},
 volume = {19},
 pages = {9--13},
 year = {1974}
 }

@misc{celaAitor,
 author = {Alessio Cela and Aitor Iribar Lopez},
 title = {The integral {Chow} ring of {$\mathcal{R}_2$}},
 year = {2025},
 howpublished = {Preprint, {arXiv}:2406.07309 [math.{AG}] (2025)},
 url = {https://arxiv.org/abs/2406.07309},
 arXiv = {arXiv:2406.07309}
}

@incollection{ratR3,
 author = {Katsylo, P. I.},
 title = {On the unramified 2-covers of the curves of genus 3},
 booktitle = {Algebraic geometry and its applications. Proceedings of the 8th algebraic geometry conference, Yaroslavl', Russia, August 10-14, 1992},
 isbn = {3-528-06599-0},
 pages = {61--65},
 year = {1994},
 publisher = {Braunschweig: Vieweg},
}

@incollection{donagiPrymmap,
 author = {Donagi, Ron},
 title = {The fibers of the {Prym} map},
 booktitle = {Curves, Jacobians, and Abelian varieties. Proceedings of an AMS-IMS-SIAM joint summer research conference on the Schottky problem, held June 21- 27, 1990 at the University of Massachusetts, Amherst, MA, USA},
 isbn = {0-8218-5143-8},
 pages = {55--125},
 year = {1992},
 publisher = {Providence, RI: American Mathematical Society}
}

@misc{mumford1983towardEnumerativeGeometryMg,
 author = {Mumford, David},
 title = {Towards an enumerative geometry of the moduli space of curves},
 year = {1983},
 howpublished = {Arithmetic and geometry, {Pap}. dedic. {I}. {R}. {Shafarevich}, {Vol}. {II}: {Geometry}, {Prog}. {Math}. 36, 271-328 (1983).}
}

@incollection{faber1999conjDescTautMg,
 author = {Faber, Carel},
 title = {A conjectural description of the tautological ring of the moduli space of curves},
 booktitle = {Moduli of curves and abelian varieties. The Dutch intercity seminar on moduli},
 isbn = {3-528-03125-5},
 pages = {109--129},
 year = {1999},
 publisher = {Braunschweig: Vieweg}
}

@article{vakil2015chowRingM6,
 author = {Penev, Nikola and Vakil, Ravi},
 title = {The {Chow} ring of the moduli space of curves of genus six},
 fjournal = {Algebraic Geometry},
 journal = {Algebr. Geom.},
 volume = {2},
 number = {1},
 pages = {123--136},
 year = {2015}
}

@incollection{izadi1995chowM5,
 author = {Izadi, Elham},
 title = {The {Chow} ring of the moduli space of curves of genus 5},
 booktitle = {The moduli space of curves. Proceedings of the conference held on Texel Island, Netherlands during the last week of April 1994},
 isbn = {0-8176-3784-2},
 pages = {267--304},
 year = {1995},
 publisher = {Basel: Birkh{\"a}user}
}

@article{faber199ChowRingM3,
 author = {Faber, Carel},
 title = {Chow rings of moduli spaces of curves. {I}: {The} {Chow} ring of $\overline{\Mcal}_3$},
 fjournal = {Annals of Mathematics. Second Series},
 journal = {Ann. Math. (2)},
 volume = {132},
 number = {2},
 pages = {331--419},
 year = {1990},
 language = {English}
}

@article{faber1990chowM4,
 author = {Faber, Carel},
 title = {Chow rings of moduli spaces of curves. {II}: {Some} results on the {Chow} ring of {{\(\overline{{\Mscr}_ 4}\)}}},
 fjournal = {Annals of Mathematics. Second Series},
 journal = {Ann. Math. (2)},
 issn = {0003-486X},
 volume = {132},
 number = {3},
 pages = {421--449},
 year = {1990}
}

@article{celaLandiI,
 author = {Cela, Alessio and Landi, Alberto},
 title = {The integral {Chow} rings of the moduli stacks of hyperelliptic {Prym} pairs. {I}},
 fjournal = {Mathematische Zeitschrift},
 journal = {Math. Z.},
 issn = {0025-5874},
 volume = {312},
 number = {1},
 pages = {47},
 note = {Id/No 23},
 year = {2026}
}

@misc{celaLandiII,
 author = {Alessio Cela and Alberto Landi},
 title = {The {Integral} {Chow} {Rings} of the {Moduli} {Stacks} of {Hyperelliptic} {Prym} {Pairs} {II}},
 year = {2025},
 howpublished = {Preprint, {arXiv}:2507.11478 [math.{AG}] (2025)},
 url = {https://arxiv.org/abs/2507.11478},
 arXiv = {arXiv:2507.11478}
}

@misc{celaLandiIII,
 author = {Alessio Cela and Alberto Landi},
 title = {The {Integral} {Chow} {Rings} of the {Moduli} {Stacks} of {Hyperelliptic} {Prym} {Pairs} {III}},
 year = {2025},
 howpublished = {Preprint, {arXiv}:2509.15186 [math.{AG}] (2025)},
 url = {https://arxiv.org/abs/2509.15186},
 arXiv = {arXiv:2509.15186}
}

@incollection{geerTautAg1999,
 author = {van der Geer, Gerard},
 title = {Cycles on the moduli space of abelian varieties},
 booktitle = {Moduli of curves and abelian varieties. The Dutch intercity seminar on moduli},
 isbn = {3-528-03125-5},
 pages = {65--89},
 year = {1999},
 publisher = {Braunschweig: Vieweg}
}

@article{farkasLudwig,
 author = {Farkas, Gavril and Ludwig, Katharina},
 title = {The {Kodaira} dimension of the moduli space of {Prym} varieties},
 fjournal = {Journal of the European Mathematical Society (JEMS)},
 journal = {J. Eur. Math. Soc. (JEMS)},
 issn = {1435-9855},
 volume = {12},
 number = {3},
 pages = {755--795},
 year = {2010}
}

@article{donagiA5,
 author = {Donagi, Ron},
 title = {The unirationality of {{\({\mathcal A}_ 5\)}}.},
 fjournal = {Annals of Mathematics. Second Series},
 journal = {Ann. Math. (2)},
 issn = {0003-486X},
 volume = {119},
 pages = {269--307},
 year = {1984}
}

@article{grushManni,
 author = {Grushevsky, Samuel and Salvati Manni, Riccardo},
 title = {The {Prym} map on divisors, and the slope of {{\(\mathcal{A}_{5}\)}}},
 fjournal = {IMRN. International Mathematics Research Notices},
 journal = {Int. Math. Res. Not.},
 issn = {1073-7928},
 volume = {2014},
 number = {24},
 pages = {6645--6660},
 year = {2014}
}

@article{burnsR15,
 author = {Bruns, Gregor},
 title = {{{\(\overline{\mathcal R}_{15}\)}} is of general type},
 fjournal = {Algebra \& Number Theory},
 journal = {Algebra Number Theory},
 issn = {1937-0652},
 volume = {10},
 number = {9},
 pages = {1949--1964},
 year = {2016}
}

@misc{vakilHurwitz,
 author = {Anand Patel and Ravi Vakil},
 title = {On the {Chow} ring of the {Hurwitz} space of degree three covers of {${\bf P}^{1}$}},
 year = {2015},
 howpublished = {Preprint, {arXiv}:1505.04323 [math.{AG}] (2015)},
 url = {https://arxiv.org/abs/1505.04323},
 arXiv = {arXiv:1505.04323}
}

@article{looijenga,
 author = {Looijenga, Eduard},
 title = {On the tautological ring of {{\(\mathcal{M}_ g\)}}},
 fjournal = {Inventiones Mathematicae},
 journal = {Invent. Math.},
 issn = {0020-9910},
 volume = {121},
 number = {2},
 pages = {411--419},
 year = {1995},
}

@article{harristheta,
 author = {Harris, Joe},
 title = {Theta-characteristics on algebraic curves},
 fjournal = {Transactions of the American Mathematical Society},
 journal = {Trans. Am. Math. Soc.},
 issn = {0002-9947},
 volume = {271},
 pages = {611--638},
 year = {1982}
}

@article{orthogonalDeg,
 author = {Pragacz, P. and Ratajski, J.},
 title = {Formulas for {Lagrangian} and orthogonal degeneracy loci; {{\(\tilde Q\)}}-polynomial approach},
 fjournal = {Compositio Mathematica},
 journal = {Compos. Math.},
 issn = {0010-437X},
 volume = {107},
 number = {1},
 pages = {11--87},
 year = {1997}
}

@article{edidinGrahm,
 author = {Edidin, Dan and Graham, William},
 title = {Equivariant intersection theory ({With} an appendix by {Angelo} {Vistoli}: {The} {Chow} ring of {{\({\mathcal M}_2\)}})},
 fjournal = {Inventiones Mathematicae},
 journal = {Invent. Math.},
 issn = {0020-9910},
 volume = {131},
 number = {3},
 pages = {595--644},
 year = {1998}
}

@book{fulton,
 author = {Fulton, William},
 title = {Intersection theory.},
 edition = {2nd ed.},
 fseries = {Ergebnisse der Mathematik und ihrer Grenzgebiete. 3. Folge},
 series = {Ergeb. Math. Grenzgeb., 3. Folge},
 issn = {0071-1136},
 volume = {2},
 isbn = {3-540-62046-X},
 year = {1998},
 publisher = {Berlin: Springer}
}

@article{muller,
 author = {M{\"u}ller, Fabian},
 title = {The final log canonical model of {{\(\overline{\mathcal{M}}_6\)}}},
 fjournal = {Algebra \& Number Theory},
 journal = {Algebra Number Theory},
 issn = {1937-0652},
 volume = {8},
 number = {5},
 pages = {1113--1126},
 year = {2014},
}

@article{beauvilleVarietePrym,
 author = {Beauville, Arnaud},
 title = {Vari{\'e}t{\'e}s de {Prym} et jacobiennes intermediaires},
 fjournal = {Annales Scientifiques de l'{\'E}cole Normale Sup{\'e}rieure. Quatri{\`e}me S{\'e}rie},
 journal = {Ann. Sci. {\'E}c. Norm. Sup{\'e}r. (4)},
 issn = {0012-9593},
 volume = {10},
 pages = {309--391},
 year = {1977}
}

@misc{farkasVerraM16,
 author = {Gavril Farkas and Alessandro Verra},
 title = {The moduli space of curves of genus 16 is uniruled},
 year = {2026},
 howpublished = {Preprint, {arXiv}:2610.12364 [math.{AG}] (2026)}
}

@article{izadiContactConic,
 author = {Izadi, Elham and Lo Giudice, Marco and Sankaran, Gregory Kumar},
 title = {The moduli space of {\'e}tale double covers of genus 5 curves is unirational},
 fjournal = {Pacific Journal of Mathematics},
 journal = {Pac. J. Math.},
 issn = {1945-5844},
 volume = {239},
 number = {1},
 pages = {39--52},
 year = {2009},
}

@article{Beauvilleallowable,
 author = {Beauville, Arnaud},
 title = {Prym varieties and {Schottky} problem},
 fjournal = {Inventiones Mathematicae},
 journal = {Invent. Math.},
 issn = {0020-9910},
 volume = {41},
 pages = {149--196},
 year = {1977},
}

@article{edidingrahmReimannRoch,
 author = {Edidin, Dan and Graham, William},
 title = {Riemann-{Roch} for equivariant {Chow} groups},
 fjournal = {Duke Mathematical Journal},
 journal = {Duke Math. J.},
 issn = {0012-7094},
 volume = {102},
 number = {3},
 pages = {567--594},
 year = {2000},
}

@incollection{mukaig68,
 author = {Mukai, Shigeru},
 title = {Curves and {Grassmannians}},
 booktitle = {Algebraic geometry and related topics. Proceedings of the international symposium, held in Incheon, Republic of Korea, February 11-13, 1992},
 isbn = {1-57146-013-6},
 pages = {19--40},
 year = {1993},
 publisher = {Cambridge, MA: International Press}
}

@article{fultonDegeneraciLoci,
 author = {Anderson, David and Fulton, William},
 title = {Chern class formulas for classical-type degeneracy loci},
 fjournal = {Compositio Mathematica},
 journal = {Compos. Math.},
 issn = {0010-437X},
 volume = {154},
 number = {8},
 pages = {1746--1774},
 year = {2018}
}

@article{CEdegree4,
 author = {Casnati, G. and Ekedahl, T.},
 title = {Covers of algebraic varieties. {I}: {A} general structure theorem, covers of degree 3, 4 and {Enriques} surfaces},
 fjournal = {Journal of Algebraic Geometry},
 journal = {J. Algebr. Geom.},
 issn = {1056-3911},
 volume = {5},
 number = {3},
 pages = {439--460},
 year = {1996}
}

@article{putmanPicard,
 author = {Putman, Andrew},
 title = {The {Picard} group of the moduli space of curves with level structures},
 fjournal = {Duke Mathematical Journal},
 journal = {Duke Math. J.},
 issn = {0012-7094},
 volume = {161},
 number = {4},
 pages = {623--674},
 year = {2012}
}

@article{aproduSernesiSyz,
title = {A characterization of bielliptic curves via syzygy schemes},
journal = {Journal of Pure and Applied Algebra},
volume = {223},
number = {11},
pages = {4689-4700},
year = {2019},
issn = {0022-4049},
doi = {https://doi.org/10.1016/j.jpaa.2019.02.011},
url = {https://www.sciencedirect.com/science/article/pii/S0022404919300453},
author = {Marian Aprodu and Andrea Bruno and Edoardo Sernesi}
}

@article{boundaryIJ,
 author = {Casalaina-Martin, Sebastian and Grushevsky, Samuel and Hulek, Klaus and Laza, Radu},
 title = {Complete moduli of cubic threefolds and their intermediate {Jacobians}},
 fjournal = {Proceedings of the London Mathematical Society. Third Series},
 journal = {Proc. Lond. Math. Soc. (3)},
 issn = {0024-6115},
 volume = {122},
 number = {2},
 pages = {259--316},
 year = {2021}
}

@misc{stacks-project,
  author       = {The {Stacks project authors}},
  title        = {The Stacks project},
  howpublished = {\url{https://stacks.math.columbia.edu}},
  year         = {2026},
}

@article{R34withCubics,
 author = {Casalaina-Martin, Sebastian and Zhang, Zheng},
 title = {The moduli space of cubic surface pairs via the intermediate {Jacobians} of {Eckardt} cubic threefolds},
 fjournal = {Journal of the London Mathematical Society. Second Series},
 journal = {J. Lond. Math. Soc., II. Ser.},
 issn = {0024-6107},
 volume = {104},
 number = {1},
 pages = {1--34},
 year = {2021}
}
\bibliographystyle{amsalpha}

\end{document}